\pdfoutput=1
\documentclass[11pt]{article}
\usepackage[a4paper,margin=0.85in]{geometry}
\usepackage[T1]{fontenc}
\usepackage{lmodern,microtype}
\usepackage{amsmath,amssymb,mathtools,amsthm,bm}
\usepackage{booktabs,array,tabularx}
\usepackage{graphicx,float}
\usepackage[dvipsnames]{xcolor}
\usepackage{enumitem}
\usepackage[labelfont=bf,labelsep=period,font=small]{caption}
\usepackage{authblk}
\usepackage[numbers,sort&compress]{natbib}
\usepackage{url}
\usepackage{hyperref}
\usepackage[capitalise,noabbrev]{cleveref}
\hypersetup{colorlinks=true,linkcolor=MidnightBlue,citecolor=ForestGreen,urlcolor=BrickRed,
 pdftitle={Koopman and Transfer Operators on Kolmogorov RKHSs and Solomonoff Gaussian Hilbert Spaces},
 pdfauthor={Boumediene Hamzi, Kamal Dingle, Marcus Hutter, Umesh Vaidya}}
\newtheoremstyle{plainbold}{12pt}{12pt}{\itshape}{}{\bfseries}{.}{.5em}{}
\theoremstyle{plainbold}
\newcounter{theorem}
\newtheorem{Theorem}[theorem]{Theorem}
\newcounter{proposition}
\newtheorem{Proposition}[proposition]{Proposition}
\newcounter{lemma}
\newtheorem{Lemma}[lemma]{Lemma}
\newcounter{corollary}
\newtheorem{Corollary}[corollary]{Corollary}
\newcounter{definition}
\newtheorem{Definition}[definition]{Definition}
\newcounter{assumption}
\newtheorem{Assumption}[assumption]{Assumption}
\newcounter{remark}
\newtheorem{Remark}[remark]{Remark}
\crefname{assumption}{Assumption}{Assumptions}
\crefname{definition}{Definition}{Definitions}
\crefname{remark}{Remark}{Remarks}

\newcolumntype{C}{>{\centering\arraybackslash}X}
\newcolumntype{R}{>{\raggedleft\arraybackslash}X}
\newlength{\widetw}
\newcommand{\appendixnumbering}{%
  \setcounter{equation}{0}\setcounter{table}{0}\setcounter{figure}{0}%
  \renewcommand{\theequation}{A\arabic{equation}}%
  \renewcommand{\thetable}{A\arabic{table}}%
  \renewcommand{\thefigure}{A\arabic{figure}}%
  \renewcommand*{\theHequation}{appendix.\arabic{equation}}%
  \renewcommand*{\theHtable}{appendix.\arabic{table}}%
  \renewcommand*{\theHfigure}{appendix.\arabic{figure}}%
  \def\apxreset##1{\setcounter{##1}{0}%
    \expandafter\renewcommand\csname the##1\endcsname{A\arabic{##1}}%
    \expandafter\renewcommand\csname theH##1\endcsname{appendix.##1.\arabic{##1}}}%
  \apxreset{theorem}\apxreset{proposition}\apxreset{lemma}\apxreset{corollary}\apxreset{definition}\apxreset{assumption}\apxreset{remark}}

\newcommand{\Hk}{\mathcal H_k}
\newcommand{\Hsol}{\mathcal H_{\mathrm S}}
\newcommand{\Kop}{\mathcal K}
\newcommand{\Pop}{\mathcal P}

\newcommand{\R}{\mathbb R}

\newcommand{\E}{\mathbb E}
\newcommand{\Id}{I}
\newcommand{\Ran}{\operatorname{Ran}}
\newcommand{\Tr}{\operatorname{Tr}}
\newcommand{\op}{\mathrm{op}}

\newcolumntype{L}[1]{>{\raggedright\arraybackslash}p{#1}}

\title{Koopman and Transfer Operators on Kolmogorov RKHSs and Solomonoff Gaussian Hilbert Spaces}
\author[1,2]{Boumediene Hamzi\thanks{Corresponding author: \href{mailto:boumediene.hamzi@gmail.com}{boumediene.hamzi@gmail.com}. Parts of this work were carried out while Boumediene Hamzi was a resident scholar at the Isaac Newton Institute for Mathematical Sciences, 20 Clarkson Road, Cambridge CB3 0EH, UK.}}
\author[3]{Kamal Dingle}
\author[4]{Marcus Hutter}
\author[5]{Umesh Vaidya}
\affil[1]{Department of Computing and Mathematical Sciences, California Institute of Technology, Pasadena, CA 91125, USA}
\affil[2]{The Alan Turing Institute, London NW1 2DB, UK}
\affil[3]{Department of Mathematics and Natural Sciences, Gulf University for Science and Technology, West Mishref, P.O. Box 7207, Hawally 32093, Kuwait}
\affil[4]{School of Computing, Australian National University, Canberra, ACT 2601, Australia}
\affil[5]{Department of Mechanical Engineering, Clemson University, Clemson, SC 29634, USA}
\date{Published in \emph{Entropy} \textbf{2026}, \emph{28}(12), 1361. \url{https://doi.org/10.3390/e28121361}}

\begin{document}
\maketitle

\begin{abstract}
We study Koopman and transfer operators on Kolmogorov reproducing kernel Hilbert spaces (RKHSs) and Solomonoff Gaussian Hilbert spaces (SGHSs), where descriptions determine observable geometry. A weighted-feature theorem separates bounded-composition algebra from algorithmic assumptions: compatible prefix compilers give description-length norm bounds, and uniform iterate interpreters give subexponential operator growth. Fixed-prefix evaluator changes preserve full SGHSs with equivalent norms. For stationary deterministic dynamics, compact lifts with injective inclusion are finite dimensional. Random-map averaging extends boundedness under measurability and integrability; effective expectations need separate assumptions. A nonlinear reversible circle diffusion has a compact adapted Sobolev lift, whereas a computable Ornstein--Uhlenbeck feature language acts noncompactly. A rough computable rotation conjugacy admits SGHS composition and an adapted classical kernel beyond a fixed Sobolev geometry. With uniform forward/inverse iterate compilers, the mixing cat map has SGHS spectral circle but a Sobolev annulus. Integer expanding maps have disk spectrum and boundary approximate point spectrum under uniform iterate and averaging interpreters. Matched-dictionary experiments cover deterministic and stochastic systems, held-out ODE parameters, coordinate changes, and encoding controls. Degree weights reproduce tested prefix predictions. Outcomes depend on geometry and regularization; finite studies certify neither approximation to the unrestricted universal SGHS nor a unique algorithmic-information advantage.
\end{abstract}


\section{Introduction}
\label{sec:introduction}
This paper studies Koopman and transfer operators on two classes of reproducing kernel Hilbert spaces: Kolmogorov RKHSs, defined by Kolmogorov kernels, and Solomonoff Gaussian Hilbert spaces (SGHSs), defined by Solomonoff kernels.
It is Part~XXII of the Bridging Algorithmic Information Theory and Machine Learning series, whose broader research program is presented in the monograph
\href{https://www.researchgate.net/publication/411158923_Toward_an_Algorithmic_Theory_of_Machine_Learning_Unifying_Machine_Learning_and_Algorithmic_Information_Theory_via_Kernel_Methods}{\emph{Toward an Algorithmic Theory of Machine Learning: Unifying Machine Learning and Algorithmic Information Theory via Kernel Methods}}.
The paper asks how description costs determine the geometry in which observables evolve. We give conditions for bounded composition, recover classical native spaces under explicit hypotheses, and construct dynamics whose behavior depends on the observable norm. Section~\ref{sec:three-levels} explains how the finite calculations relate to the ideal universal program construction and its computational limits.

The state space is denoted by \(X\). An observable is a scalar-valued function \(f:X\to\mathbb R\), such as a coordinate or a measured quantity. For a deterministic map \(T:X\to X\), the Koopman operator advances this measurement rule by
\begin{equation}
  (\Kop f)(x)=f(Tx).\label{eq:intro-deterministic-koopman}
\end{equation}
For a Markov transition law \(P(x,dy)\), the definition becomes
\begin{equation}
  (\Kop f)(x)=\int f(y)\,P(x,dy).\label{eq:intro-markov-koopman}
\end{equation}
In the stochastic formula, \(f\) is measurable and the integral is assumed finite; Section~\ref{sec:operators} fixes the later \(L^2(\rho)\) equivalence-class interpretation. These operators are linear in \(f\), although the state dynamics may be nonlinear. Their adjoints describe the evolution of densities or measures once the pairing and reference measure have been specified. This viewpoint connects classical dynamical systems with data-driven spectral \mbox{approximation \citep{koopman1931,williams2015edmd,williams2015kernel,klus2020}.}%

The choice of observable space is part of the model. A function can have a short algorithmic description while being expensive in a norm based on Euclidean smoothness. Conversely, a smooth function need not have a short description in a fixed programming language. A Kolmogorov or Solomonoff kernel puts this distinction into an RKHS norm. Koopman composition and transfer can then be studied relative to that norm. The resulting principle concerns representation and regularization; it does not select a canonical reference machine, make Kolmogorov complexity computable, or by itself identify a useful dynamical eigenfunction from finite data.

This viewpoint follows Kolmogorov's finite combinatorial account of information
(\citep{kolmogorov1983foundations}, \S9): descriptions of individual objects
provide a starting point for the choice of representation. Probability enters
separately through source measures, transition laws, and statistical sampling.
The description convention does not replace the assumptions required for those
probabilistic constructions.

\subsection{From Kernels to Spaces to Operators
}
A Kolmogorov kernel uses prefix complexity either in an explicit feature map or in weights on a specified family of features. A Solomonoff kernel sums rank-one feature kernels over self-delimiting programs, weighting each program by \(2^{-|p|}\). The RKHS associated with the latter is the SGHS. The word Gaussian refers to the Gaussian process associated with a covariance kernel; it does not mean that the kernel is a radial Gaussian function of Euclidean distance. We fix the underlying machine, representation of the state space, and auxiliary information throughout.

These constructions build on algorithmic-information kernels and the SGHS program \citep{hamzi2024,hamzi2026part4,hamzi2026part5}. Prefix complexity and algorithmic probability supply the prior weights \citep{solomonoff1964,li2019,hutter2005}. Standard RKHS theory supplies the Hilbert space, covariance operators, and regularized estimators \citep{steinwart2008,klus2020,fukumizu2013}. Keeping these layers explicit prevents a finite hand-designed code from acquiring guarantees that apply only to an ideal universal construction.

\subsection{General Mechanism and Algorithmic Contribution}
Proposition~\ref{prop:weighted-feature-composition} gives the general RKHS mechanism: an injective transformation of features with a bounded weight ratio transports coefficients at controlled cost. Prefix coding supplies this ratio from compiler overhead. A uniform interpreter for all iterates yields a separate growth estimate for spectral control. The universal eligible family covers the bounded total computable observables in the chosen representation. The compiler and evaluation results state the additional hypotheses needed for quantitative bounds and effective calculation.

\subsection{Construction Hierarchy}
Section~\ref{sec:three-levels} distinguishes the ideal universal construction, a restricted computable language, and an estimator on a finite dictionary. The sparse parity comparator and the exact identity between the forecasting prefix and degree-decay priors concern the dictionaries in Sections~\ref{sec:parity-numerics} and~\ref{sec:forecasting}. They show how to test the effect of the declared representation and weights.

\subsection{Contributions and Scope}
The \hyperlink{main-theorems-at-a-glance}{Main Theorems at a Glance} summary
links the principal results to their hypotheses and conclusions. The
settings distinguish general operator arguments, the full program space,
and classical or restricted constructions.

\noindent\begin{minipage}{\linewidth}
\hypertarget{main-theorems-at-a-glance}{}\textbf{Main Theorems at a Glance}
\par\smallskip
\small
\renewcommand{\arraystretch}{1.11}
\renewcommand{\tabularxcolumn}[1]{p{#1}}
\noindent
\begin{tabularx}{\linewidth}{@{}>{\raggedright\arraybackslash}p{0.16\linewidth}
  >{\raggedright\arraybackslash}p{0.39\linewidth}
  >{\raggedright\arraybackslash}X@{}}
\toprule
\textbf{Result} & \textbf{Setting and main hypotheses} & \textbf{Conclusion}\\
\midrule
Proposition~\ref{prop:weighted-feature-composition}
& General weighted RKHS with bounded feature diagonal and injective composition reindexing.
& A weight ratio \(w_i/w_{c(i)}\le C^2\) gives native composition norm at most \(C\).\\
Theorem~\ref{thm:sghs-composition}
& Ideal SGHS with a compatible injective prefix compiler of overhead at most \(c_T\).
& Kernel domination gives \(\|\Kop_T\|\le 2^{c_T/2}\).\\
Theorem~\ref{thm:sghs-iterate-spectrum}
& Program RKHS containing \(1\), with uniform injective iterate compilers of overhead \(K_U(n)+d_T\).
& Subexponential norm growth and spectral radius \(1\). The corresponding inverse bounds confine the spectrum to the unit circle.\\
Lemma~\ref{lem:machine-invariance}
& Full eligible families with mutual fixed-prefix evaluator simulations.
& The same pointwise RKHS, equivalent norms, and invariant spectra for a common bounded native action.\\
Lemma~\ref{lem:universal-wrappers}
& Full semantic program family with an acceptable evaluator numbering and universal prefix decoder.
& Injective wrappers realize composition, uniform iteration, and uniform circle averaging for the expanding maps.\\
\midrule
Theorem~\ref{thm:compact-circle-diffusion}
& Adapted Green-kernel RKHS for a smooth reversible periodic diffusion with positive diffusivity.
& Compact resolvent and Hilbert--Schmidt Koopman action at every positive time.\\
Proposition~\ref{prop:spectral-deterministic-noncompact}
& General Hilbert-space lift of a stationary deterministic action through a bounded injective inclusion.
& A compact lift forces the lifted space to be finite dimensional.\\
Theorem~\ref{thm:classical-program-embedding}
& Classical bounded computable features and positive computable weights with a supplied sum bound, realized by a fixed injective interpreter.
& An equivalent restricted program RKHS embeds continuously into the full SGHS.\\
Remark~\ref{rem:descriptor-short-indices}
& Infinite uniformly computable distinct descriptors and uniformly computable positive summable comparison weights.
& The prefix-to-classical weight ratio is unbounded.\\
\bottomrule
\end{tabularx}
\end{minipage}

\noindent\begin{minipage}{\linewidth}
\textbf{Main Theorems at a Glance (continued)}
\par\smallskip
\small
\renewcommand{\arraystretch}{1.11}
\renewcommand{\tabularxcolumn}[1]{p{#1}}
\noindent
\begin{tabularx}{\linewidth}{@{}>{\raggedright\arraybackslash}p{0.16\linewidth}
  >{\raggedright\arraybackslash}p{0.39\linewidth}
  >{\raggedright\arraybackslash}X@{}}
\toprule
\textbf{Result} & \textbf{Setting and main hypotheses} & \textbf{Conclusion}\\
\midrule
Theorem~\ref{thm:stationary-rough-extension} and Corollary~\ref{cor:rough-sghs-spectrum}
& Stationary rough circle conjugacy with compatible compilers. The spectral comparison assumes uniform forward and inverse iteration.
& The SGHS admits composition that fails on the original periodic \(H^1\). The adapted pullback space recovers it. Under uniform iteration the adapted and SGHS spectra are the unit circle.\\
Theorem~\ref{thm:cat-map-spectrum}
& Mixing cat map with uniform forward and inverse iterate compilers.
& The SGHS spectrum is the unit circle, while fixed isotropic \(H^s\), \(s>1\), gives an annulus.\\
Theorem~\ref{thm:expanding-circle-spectrum}
& Integer expanding circle map with compatible uniform iteration and averaging compilers.
& The SGHS spectrum is the closed unit disk, with approximate point spectrum on its boundary.\\
Proposition~\ref{prop:ou-frequency-language}
& Restricted computable frequency language for the Ornstein--Uhlenbeck transition.
& The kernel has an effective tail bound and the Koopman action is bounded and noncompact, with closed unit-disk spectrum.\\
\bottomrule
\end{tabularx}
\end{minipage}

The kernel constructions build on the static SGHS framework.
Proposition~\ref{prop:descriptor-equivalence} compares Kolmogorov and
Solomonoff weights on the same finitely described atoms. Kernel domination
characterizes bounded composition (Theorem~\ref{thm:kernel-composition-criterion}).
Descriptor and conditional-profile constructions require their own closure
arguments. The common covariance framework in Section~\ref{sec:operators}
distinguishes four regularized operators, their adjoints, and the spaces in
which finite matrices reconstruct eigenfunctions.

Classical recovery follows under matching Mercer data, comparable eigenvalues
in a common basis, commuting dynamics, invariant finite blocks, or weighted
smoothing conditions, as specified in Section~\ref{sec:spectral-recovery}.
The adapted pullback kernel yields explicit spectral data for the rough
conjugacy. The orbit-adapted classical cat-map kernel also has circle spectrum.
These examples identify the role of the observable space in each comparison.
Random-map bounds extend to countable mixtures and to measurable Hilbert-space
integrals under the stated integrability conditions. Effective expectations
require separate hypotheses. Section~\ref{sec:stochastic-extension} also
gives a coded Fourier language with a certified tail.

Deterministic perturbation bounds and finite-code experiments control errors
for specified representations. Spectral criteria require further resolvent
control, especially for nonnormal operators. The trajectory-information,
conditional transition-coding, MDL, Mercer-optimal approximation,
compositional-kernel, and neural-representation developments each specify
their geometry, assumptions, and computational evidence.

The proofs give the composition and iteration-compiler bounds on the declared program RKHS. Related compiler constructions appear in the unpublished companion Part~VI \citep{hamzi2026part6}.

The representer theorem, covariance construction, and finite-rank factorizations are established tools \citep{scholkopf2001representer,klus2020,mollenhauer2022}. Results on composition operators in other RKHSs \citep{ikeda2022composition,gonzalez2024kernel}, Mercer-based approximation \citep{philipp2023error}, and reliable Koopman spectral approximation \citep{colbrook2024rigorous,colbrook2023resdmd} provide the classical context. The finite-rank $LR/RL$ reductions specialize established empirical RKHS
operator algebra \citep{klus2020,mollenhauer2019,kostic2022regression}.
In Section~\ref{sec:empirical-algebra}, $L$ maps coefficient vectors to
functions and $R$ maps functions back to coefficient vectors. The paired
products $LR$ and $RL$ share their nonzero eigenvalues, and $L$ lifts a
matrix eigenvector to its function-space eigenfunction. Zero eigenvalues
require separate treatment because a proposed lift can vanish.
The parity example applies classical Walsh analysis---Fourier analysis on
binary strings using parity functions on subsets of coordinates---and local-kernel
limitations \citep{odonnell2014boolean,bengio2005variable}; its exponentially
degenerate invariant subspace does not identify parity from transition data.
These are supporting calculations, while the operator-domain, compiler, and
classical-recovery results specify the algorithmic geometries studied here.
The coding, Mercer allocation, and PAC--Bayes developments apply established principles to fully specified representations. PAC--Bayes bounds use a prior over models and a data-chosen distribution over models to control expected loss under stated sampling assumptions; PAC refers to probably approximately correct learning. The prior in the bound is fixed independently of the selection sample, and the model distribution need not be a Bayesian posterior. The paper does not claim a new general covariance estimator, coding theorem, or statistical spectral-consistency theorem.

\subsection{Supporting Developments and Reading Routes}
For the operator core, read Sections~\ref{sec:preliminaries}--\ref{sec:system-applicability} (pp.~\pageref{sec:preliminaries}--\pageref{page:operator-core-end}%
), then Section~\ref{sec:discussion}. For finite-model construction and evaluation, use Sections~\ref{sec:empirical-algebra}--\ref{sec:system-comparison}. Appendix~\ref{sec:series-context-appendix} gives the series history and contribution crosswalk. Section~\ref{sec:three-levels} relates these reading routes to their different hypotheses and computational guarantees.

\subsection{Roadmap}
Sections~\ref{sec:preliminaries}--\ref{sec:static-geometry} give the prerequisites, classical context, and two algorithmic RKHS constructions. Sections~\ref{sec:native-composition}--\ref{sec:system-applicability} develop native composition, density and kernel-mean transfer, stochastic averaging and diffusion, classical spectral recovery, and system comparisons. Section~\ref{sec:conditional-complexity-transition} links transition coding to cross-covariances at a specified observation resolution. The executable models, parity example, and numerical checks follow. Section~\ref{sec:system-comparison} uses shared finite dictionaries across system classes, with a pinned ODEBench subset, held-out parameters, and stochastic moment targets.

Appendix~\ref{sec:operator-ait} develops information retained by operator representations. Appendix~\ref{sec:kedmd-mdl} gives finite-model codes and conditional length-ordered matrix structure. Appendix~\ref{sec:mercer-shadows} develops optimal spectral approximations, and Appendices~\ref{sec:neural-shadows}--\ref{sec:budget-gaps} analyze learned representations and the error hierarchy. We use real Hilbert spaces and pass to their complexifications for spectral calculations.
\phantomsection\label{page:introduction-end}

\section{Preliminaries: States, Functions, Kernels, and Descriptions}
\label{sec:preliminaries}
This section collects the vocabulary shared by the two subjects. No result from an earlier part of the BAITML series is needed for the proofs below. The main construction has three steps: choose scalar measurements of a state, give their descriptions a cost, and ask whether evolution preserves the resulting function norm. Readers familiar with either operator theory or algorithmic information theory can use the corresponding subsections as a notation guide.

\subsection{States, Observations, and Probability}
\label{sec:prelim-states}
A state \(x\) belongs to a set \(X\), called the state space. An \emph{observable} is a scalar function \(f:X\to\mathbb R\), such as one coordinate of a state or a measured temperature. Complex-valued observables are used when discussing oscillations and spectra. A deterministic discrete-time system specifies a map \(T:X\to X\). Instead of evolving \(x\), its Koopman operator evolves the measurement rule: \(f\) becomes \(f\circ T\). For example, if \(T(x)=x^2\) and \(f(x)=x\), then \((\Kop f)(x)=x^2\). Composition is linear in the observable even when \(T\) is nonlinear.

A sigma-algebra \(\mathcal B\) specifies the measurable subsets of \(X\), those to which probabilities are assigned. A probability measure \(\rho\) has \(\rho(X)=1\). A Markov transition kernel \(P(x,A)\) is the probability of the next state lying in \(A\in\mathcal B\), given current state \(x\); it is a probability measure in \(A\) and measurable in \(x\). Its Koopman action averages the next observation. A deterministic transition is the special case \(P(x,A)=\mathbf1_A(Tx)\). The measure \(\rho\) is \emph{invariant}, or stationary, if
\begin{equation}
 \int_X P(x,A)\,d\rho(x)=\rho(A)\qquad(A\in\mathcal B).
 \label{eq:prelim-invariance}
\end{equation}
Thus a state drawn from \(\rho\) has the same distribution one step later. Stationarity does not mean that each state is fixed. On a topological space, \(\rho\) has \emph{full support} if every nonempty open set has positive probability. A standard Borel space, used below, is a measurable space isomorphic to a Borel subset of a complete separable metric space; it includes the usual Euclidean, compact metric, and countable state spaces.

The space \(L^2(\rho)\) consists of measurable functions with finite squared integral, with functions identified when they agree outside a set of \(\rho\)-measure zero. Its norm is
\begin{equation}
 \|f\|_{L^2(\rho)}^2=\int_X |f(x)|^2\,d\rho(x).
 \label{eq:prelim-L2}
\end{equation}
Writing \([f]_\rho\) emphasizes this equivalence class. An RKHS, by contrast, consists of pointwise functions. The inclusion \(Jf=[f]_\rho\) can therefore lose information on null sets. If \(q\ge0\) and \(\int q\,d\rho=1\), then \(q\) is the density of the probability measure \(q\,d\rho\); density transfer always refers to its stated reference measure.

\subsection{Hilbert Spaces and Operators}
\label{sec:prelim-operators}
A Hilbert space is a complete inner-product space: its inner product measures angles and gives the norm \(\|f\|^2=\langle f,f\rangle\), and every norm-Cauchy sequence has a limit in the space. Besides \(L^2(\rho)\), we use \(\ell^2\), the space of square-summable coefficient sequences. Orthogonality means zero inner product. An orthogonal projection \(\Pi_V\) onto a closed subspace \(V\) selects the closest vector in that subspace. A space is separable if it has a countable dense subset.

A linear operator \(A:H\to H\) is bounded if there is a finite \(C\) such that \(\|Af\|\le C\|f\|\) for every \(f\). The least such constant is its operator norm \(\|A\|_{\mathrm{op}}\). Boundedness includes preservation of the space: if \(Af\notin H\) for some \(f\in H\), there is no bounded operator on \(H\) with that action. The adjoint \(A^*\) is characterized by
\begin{equation}
 \langle Af,g\rangle=\langle f,A^*g\rangle.
 \label{eq:prelim-adjoint}
\end{equation}
A self-adjoint operator has \(A=A^*\); a positive operator additionally has \(\langle Af,f\rangle\ge0\). An isometry preserves norms; a unitary operator is a surjective isometry on a complex Hilbert space. A normal operator satisfies \(AA^*=A^*A\). A subspace \(V\) is invariant if \(A(V)\subseteq V\), and reducing if both \(V\) and \(V^\perp\) are invariant. These are distinct requirements.

An eigenfunction satisfies \(Af=\lambda f\) for nonzero \(f\). The spectrum \(\sigma(A)\) is the set of complex \(z\) for which \(zI-A\) has no bounded inverse on the whole space. It can contain points that are not eigenvalues. Outside it, \((zI-A)^{-1}\) is the resolvent. For example, a rotation can have eigenvalues dense in the unit circle, while its full spectrum contains their closure. Spectral claims below use the complexified space, obtained by allowing complex coefficients in the original real space.

The approximate point spectrum consists of the $z$ for which unit vectors $f_n$ satisfy $\|(A-zI)f_n\|\to0$. It can be smaller than the full spectrum, as the expanding-map example below shows. For a finite matrix, the closed $\varepsilon$-pseudospectrum is the set where the smallest singular value of $zI-A$ is at most $\varepsilon$; it measures sensitivity in the stated norm. A spectral measure is supplied by the spectral theorem for normal operators. A nonnormal native operator does not automatically carry the unitary spectral interpretation of stationary invertible dynamics on $L^2$.

A compact operator maps every bounded sequence to a sequence with a convergent subsequence after applying the operator. For an orthonormal basis \((h_j)\), a Hilbert--Schmidt operator has \(\sum_j\|Ah_j\|^2<\infty\); this sum is its squared Hilbert--Schmidt norm. In finite dimensions this is the squared Frobenius norm, the sum of squared absolute matrix entries. A trace-class operator has summable singular values; for a positive such operator, its trace \(\Tr A\) is the sum of its eigenvalues with multiplicities. Trace-class operators are Hilbert--Schmidt, and Hilbert--Schmidt operators are compact. Strong convergence \(A_n f\to Af\) for every fixed \(f\) is weaker than operator-norm convergence \(\|A_n-A\|_{\mathrm{op}}\to0\). Neither should be replaced by a claim about convergence of spectra without further hypotheses.

\subsection{Positive Kernels and the Geometry of Functions}
\label{sec:prelim-rkhs}
A positive-semidefinite (PSD) kernel \(k\) assigns a similarity \(k(x,y)\) to two states such that every finite Gram matrix \(G_{ij}=k(x_i,x_j)\) is PSD. For a complex kernel, this means that \(k(y,x)=\overline{k(x,y)}\) and \(\sum_{i,j}\overline{c_i}G_{ij}c_j\ge0\) for every coefficient vector \(c\). The overline denotes complex conjugation: \(\overline{a+ib}=a-ib\) for real \(a,b\). It changes nothing for real features.

The reproducing kernel Hilbert space (RKHS) \(\mathcal H_k\) is the unique Hilbert space of functions associated with \(k\), with continuous point evaluation and reproducing property
\begin{equation}
 f(x)=\langle f,k(x,\cdot)\rangle_{\mathcal H_k},\qquad
 |f(x)|\le \|f\|_{\mathcal H_k}\sqrt{k(x,x)}
 \quad\text{for real }k,f.
 \label{eq:prelim-reproducing}
\end{equation}
Its norm specifies which functions are inexpensive to represent. The term \emph{native space} means this RKHS with its kernel norm. A feature map represents \(k\) as an inner product; in the real weighted construction used here,
\begin{equation}
 k(x,y)=\sum_j w_j u_j(x)u_j(y),\qquad
 \varphi(x)=(\sqrt{w_j}u_j(x))_j,
 \qquad w_j>0.
 \label{eq:prelim-features}
\end{equation}
Uniformly bounded \(u_j\) and summable \(w_j\) ensure convergence. The \(u_j\) need not be independent: several coefficient sequences can describe the same function. The RKHS norm is the least coefficient cost among those descriptions, made precise in Proposition~\ref{prop:quotient}. When coefficient representations are unique, a coefficient \(a_j\) on \(u_j\) contributes \(|a_j|^2/w_j\) to the squared norm. Redundancy can reduce that cost, so a feature weight need not be a covariance eigenvalue.

The ordering \(k_1\preceq k_2\) means that \(k_2-k_1\) is a PSD kernel, a statement about all Gram quadratic forms rather than entrywise inequalities. It implies continuous inclusion \(\mathcal H_{k_1}\subseteq\mathcal H_{k_2}\). Two norms on the same function space are equivalent if each bounds the other by a fixed positive constant; a one-way inclusion does not give equivalence. With a probability measure \(\rho\), the integral operator
\begin{equation}
 (L_k f)(x)=\int_X k(x,y)f(y)\,d\rho(y)
 \label{eq:prelim-integral}
\end{equation}
measures static feature correlations. Its positive eigenvalues, called Mercer values here, determine RKHS coefficient costs under the inclusion assumptions in Section~\ref{sec:mercer}. They are different from Koopman eigenvalues, which describe time evolution. We write \(T\) for a state map.

Ridge, or Tikhonov, regularization minimizes a squared fitting error plus \(\eta\|f\|_{\mathcal H_k}^2\), where \(\eta>0\). It limits the cost of the fitted observable and replaces possibly singular covariance inverses by \((C+\eta I)^{-1}\). It changes the fitted operator, so regularized and exact dynamics must be distinguished.

\subsection{Descriptions, Prefix Programs, and Computability}
\label{sec:prelim-ait}
A finite binary string is a finite sequence of zeros and ones; \(|p|\) is its length in bits. A prefix-free family contains no string that is the beginning of another string in the family. It is therefore self-delimiting, like a code whose endpoint can be recognized without an extra separator. Kraft's inequality gives
\begin{equation}
 \sum_{p\text{ in a prefix-free family}}2^{-|p|}\le1.
 \label{eq:prelim-kraft}
\end{equation}
For example, the codewords \(0,10,110\) have weights \(1/2,1/4,1/8\). This inequality makes prefix weights suitable for a convergent feature mixture; it does not decide which programs compute valid features.

Fix a universal prefix machine \(U\), an interpreter able to simulate other prefix machines with a fixed description overhead. With auxiliary information \(c\) fixed, the conditional prefix Kolmogorov complexity of a finite string \(a\), given a finite string \(b\), is
\begin{equation}
 K_U(a\mid b,c)=\min\{|p|:U(p,b,c)=a\}.
 \label{eq:prelim-complexity}
\end{equation}
It is a shortest-description length, not a probability and not generally computable. For fixed conditions, the corresponding a priori mass sums \(2^{-|p|}\) over all programs producing an output, rather than retaining only the shortest one. A semimeasure has total mass at most one, allowing some program mass not to produce a finite output. The finite-output coding theorem compares the negative logarithm of this universal mass with \(K_U\), up to a machine-dependent additive constant. Section~\ref{sec:descriptor-bridge} states the exact comparison used here on common descriptors. The observable-mixture kernel is a separate covariance construction, not a sequence predictor.

A representation specifies how an algorithm receives a state. A finite string can be supplied exactly. A real state is usually supplied by rational approximations of requested accuracy. A computable real can be approximated within \(2^{-n}\) by an algorithm given \(n\); a computable function on a represented space similarly produces output approximations from input names. \emph{Total} means that it supplies an answer for every admitted input and requested accuracy. A lower semicomputable quantity has an increasing computable sequence of rational lower bounds; this alone supplies no certified two-sided error. The real-valued program features in this paper are total and bounded, but deciding whether an arbitrary program has those properties is generally impossible. A universal language can cover every bounded computable observable without providing an algorithm that lists exactly all its eligible programs or evaluates the full kernel to certified accuracy.

A compiler here rewrites a feature program to evaluate that feature after a state map. Injectivity means that distinct input program strings remain distinct output strings, even if they evaluate the same function. Bounded description overhead controls the change in prefix weights. A single interpreter for all iterates requires uniform description overhead beyond separate one-step bounds. Section~\ref{sec:native-composition} states these conditions; Lemma~\ref{lem:universal-wrappers} constructs them for the full universal evaluator model. Restricted languages require their own \mbox{closure checks.}

\subsection{Construction Hierarchy and a Reading Guide}
\label{sec:three-levels}
This hierarchy classifies how a kernel or model is specified and made
available for calculation. Its three levels concern computational access
and approximation, rather than three kinds of information. The separate
information questions in Section~\ref{sec:information-questions} concern
trajectory rates, descriptions of individual objects, and function costs.
\begin{enumerate}[leftmargin=*]
 \item \emph{Ideal universal construction.} The full eligible program family covers every total bounded computable observable admitted by the fixed representation. Its semantic definition need not be effectively enumerable, and its kernel need not be computable.
 \item \emph{Restricted computable language.} A declared family supplies evaluators and weights. An infinite such family yields a computable kernel only when its feature evaluation and omitted tail are effectively controlled. The restricted Fourier code in Proposition~\ref{prop:adapted-sobolev-recovery} has an explicit tail certificate.
 \item \emph{Finite estimator or experiment.} A finite dictionary, sampled transitions, and a regularization parameter specify a fitted model. Its prediction error or matrix residual concerns that model. It certifies approximation to an infinite kernel only with a separate tail and estimation argument.
\end{enumerate}
The
 same weighted-feature algebra can occur at all three construction
levels; their coverage and computational guarantees differ. A result about
an ideal space needs its own hypotheses even when the same matrix formula
is used by a finite model. The information questions are a different
classification: for example, an individual observable has a description
cost whether it belongs to an ideal program family or a finite dictionary.

\noindent\textbf{Scope boundaries.} A finite dictionary and a sampling protocol support conclusions about the specified estimator. Approximating a restricted infinite model also requires tail and estimation bounds. The full universal family has a semantic eligibility condition and supplies no general computable certificate for its omitted tail. Pointwise native composition concerns the action on functions in \(\Hk\); a bounded lift of an \(L^2(\rho)\) operator requires the corresponding intertwining relation through \(J\). The native Hilbert adjoint acts on kernel means, while density transfer is defined by duality with respect to the stated reference measure. Section~\ref{sec:operators} gives the distinctions and the conditions connecting these actions.

Strong convergence controls the error on each fixed vector. Operator-norm convergence gives uniform control on the unit ball, and spectral approximation needs separate hypotheses such as resolvent control on a contour. Likewise, empirical \(L^2\) residuals measure error in the stated model and sampling norm. A certificate for an infinite-dimensional operator, including one on functions of bounded variation (BV), requires estimates in its own function space. Sections~\ref{sec:empirical-algebra} and~\ref{sec:approximation} give the matrix-to-function reconstruction and approximation conditions. Sections~\ref{sec:finite-checks}--\ref{sec:forecasting} illustrate the finite-state identities, restricted-language checks, and prediction comparisons.

\noindent\textbf{Notation guide.} We write \(k\) for a kernel, \(\Hk\) for its native RKHS, \(\Hsol\) for the SGHS, and \(L_k\) for the integral operator computed with the stated measure. The state map \(T\) and transition law \(P(x,dy)\) give Koopman actions denoted generically by \(\Kop\). The inclusion \(Jf=[f]_\rho\) passes from native functions to \(L^2(\rho)\) equivalence classes. A star denotes the adjoint for the Hilbert space in which the operator acts. The reference evaluator is \(U\), its prefix complexity is \(K_U\), and \(|p|\) is program length. Standard background references are \citet{steinwart2008} for RKHSs, \citet{li2019,hutter2005} for algorithmic information, and \citet{klus2020} for kernel dynamical operators.
\phantomsection\label{page:preliminaries-end}

\section{Classical Dynamics, RKHS Methods, and the Choice of Observables}
\label{sec:background}
The common starting point is a state evolving under a deterministic or stochastic law. Nonlinear models of convection, excitable membranes, pattern formation, and population dynamics already display the range of behavior that motivates operator \mbox{methods \citep{lorenz1963,hodgkinhuxley1952,turing1952,may1976}}. The operator construction does not linearize the state equation. It makes the evolution linear as an action on functions or measures. Choosing the function space is therefore a substantive part of the model.

\subsection{Maps, Flows, Markov Processes, and Generators}
Let \(P_t(x,dy)\) be a Markov transition law on a measurable state space. With a fixed invariant probability measure \(\rho\),
\vspace{-6pt}
\begin{equation}
 (\Kop_t f)(x)=\int f(y)P_t(x,dy),\qquad
 \|\Kop_t f\|_{L^2(\rho)}^2
 \le \int\!\int |f(y)|^2P_t(x,dy)\rho(dx)
 =\|f\|_{L^2(\rho)}^2.
\end{equation}
The inequality is Jensen's inequality. Invariance is what makes the final integral the \(L^2(\rho)\) norm. The \(L^2(\rho)\) transfer operator is \(\Pop_t=\Kop_t^*\). The corresponding action on a measure \(\mu\) is
\begin{equation}
 (\mu P_t)(A)=\int P_t(x,A)\,\mu(dx).
\end{equation}
The density interpretation requires absolute continuity relative to the chosen reference measure. These pairings must be specified before calling an RKHS adjoint a \mbox{density-transfer operator.}

For a deterministic flow \(\Phi^t\), \(P_t(x,\cdot)=\delta_{\Phi^t(x)}\), so \(\Kop_t f=f\circ\Phi^t\). When a strongly continuous semigroup is available, its generator is defined on its domain by
\begin{equation}
 \mathcal Lf=\lim_{t\downarrow0}\frac{\Kop_t f-f}{t}.
\end{equation}
For sufficiently regular test functions, an ordinary differential equation
(ODE) \(\dot x=F(x)\) and an It\^o stochastic differential equation (SDE)
\(dX_t=b(X_t)\,dt+\sigma(X_t)\,dW_t\) give
\begin{align}
 \mathcal L_{\mathrm{ODE}}f&=F\cdot\nabla f,\\
 \mathcal L_{\mathrm{SDE}}f&=b\cdot\nabla f+
       \tfrac12\Tr(a\nabla^2f),\qquad a=\sigma\sigma^\top.
 \label{eq:background-generators}
\end{align}
Boundary conditions, domains, and well-posedness are part of these statements. A bounded discrete-time composition operator alone does not supply strong continuity or identify a generator domain on an algorithmic RKHS.

If \(\phi\) belongs to the generator domain and \(\mathcal L\phi=\omega\phi\), semigroup theory yields \(\Kop_t\phi=e^{t\omega}\phi\). The converse inference from one sampled eigenvalue \(\zeta\) to a continuous-time frequency is ambiguous:
\begin{equation}
 \omega=\frac{\log|\zeta|+i(\arg\zeta+2\pi m)}{\tau},
 \qquad m\in\mathbb Z,\quad \zeta\ne0.
\end{equation}
A single lag cannot resolve frequency aliases. For Lebesgue densities, suitable regularity and boundary conditions give the Liouville equation
\(\partial_t q=-\nabla\cdot(Fq)\) or the \mbox{Fokker--Planck equation}
\begin{equation}
 \partial_tq=-\nabla\cdot(bq)+\tfrac12\sum_{i,j}\partial_i\partial_j(a_{ij}q).
\end{equation}
These classical equations and the invariant-measure \(L^2\) adjoint use different density conventions unless the invariant density is uniform.

\subsection{DMD, EDMD, and the Kernel Representation}
For paired observations \((x_i,y_i)\), choose a vector of measurements \(z:X\to\mathbb R^q\). Form
\begin{equation}
 Z_X=[z(x_1)\ \cdots\ z(x_n)],\qquad
 Z_Y=[z(y_1)\ \cdots\ z(y_n)].
\end{equation}
The minimum-norm least-squares DMD fit is
\begin{equation}
 A_{\mathrm{DMD}}=Z_Y Z_X^\dagger.
\end{equation}
Right eigenvectors describe modes in measurement coordinates; left eigenvectors give linear combinations of the measured observables. The distinction matters when interpreting a numerical eigenvector as a function on state space \citep{rowley2009,schmid2010}.

EDMD chooses a dictionary \(\psi=(\psi_1,\ldots,\psi_m)^\top\). With rows \(\psi(x_i)^\top\) and \(\psi(y_i)^\top\) in \(\Psi_X,\Psi_Y\),
\begin{equation}
 K_{\mathrm{EDMD}}=\Psi_X^\dagger\Psi_Y,\qquad
 K_{\mathrm{EDMD}}v=\zeta v
 \ \Longrightarrow\ f_v(x)=\psi(x)^\top v.
\end{equation}
The least-squares residual measures closure of this chosen span on the observed pairs. A small residual neither proves the span is globally invariant nor excludes spectral pollution. Exact recovery on a genuinely invariant finite block requires the rank condition stated in Section~\ref{sec:spectral-recovery} \citep{williams2015edmd}.

A weighted dictionary defines
\begin{equation}
 k(x,y)=\psi(x)^\top W\psi(y),\qquad W\succeq0.
\end{equation}
Kernel EDMD expresses the same calculation through Gram matrices and covariance factorizations \citep{williams2015kernel,klus2020}. Finite primal and dual calculations agree on the appropriate ranges, with the same normalization and regularization. They are not interchangeable under arbitrary changes of feature scaling: replacing \(W\) changes the RKHS norm and hence the ridge penalty. An invertible coordinate change preserves an unregularized invariant subspace; an isotropic ridge penalty is preserved only under the corresponding \mbox{transformed norm.}

For a possibly infinite RKHS, let \(\varphi(x)=k(x,\cdot)\). Evaluation satisfies \(f(x)=\langle f,\varphi(x)\rangle\). Empirical ridge solutions and nonzero eigenfunction lifts lie in finite spans because the estimated covariance operators factor through the sample feature maps. The representer theorem explains the first fact; the \(LR/RL\) factorization explains the second \citep{scholkopf2001representer}. The correct span depends on which of the four regularized operators is estimated; Section~\ref{sec:empirical-algebra} derives all four reconstructions.

\subsection{Established RKHS Dynamical Frameworks}
The classical literature supplies several complementary approaches. Covariance and cross-covariance operators give kernel transfer estimators \citep{klus2020}; conditional mean embeddings connect these estimators to conditional expectations \citep{fukumizu2013,muandet2017}; and kernel autocovariance analysis addresses dependence in trajectory data \citep{mollenhauer2022}. Variational and singular-function formulations are useful for reversible, coherent, or nonnormal dynamics \citep{noe2013,mollenhauer2019}. Neural representations learn observables and a finite latent evolution jointly \citep{lusch2018,otto2019,froyland2026sabon}.

The broader RKHS dynamical-systems program includes balanced reduction and empirical system quantities \citep{bouvrie2010balanced,bouvrie2012empirical,bouvrie2017systems,bouvrie2017quantities}, Lyapunov functions and center manifolds \citep{giesl2020lyapunov,haasdonk2020center}, and generator approximations \citep{klusnuskehamzi2020}. Kernel Flows and related adaptive methods place kernel selection inside estimation \citep{hamziowhadi2021,hamzimaulik2021}. Applications include irregular or partial observations, SDE identification, sparse kernel mixtures, and attractor \mbox{reconstruction \citep{lee2023irregular,hamzi2023partial,darcy2023sde,yang2024sparse,yang2024hausdorff,darcy2025nonparametric}}. These are precedents for learning the observable geometry; their application-specific guarantees are not assumed here.

Composition-operator theory gives a different perspective: it asks whether the true dynamics preserves the native RKHS before introducing an estimator. Analytic kernels can impose severe restrictions on the map \citep{ikeda2022composition,gonzalez2024kernel}; Sobolev-based spaces admit other sufficient conditions \citep{kohne2024linfty}. Mercer-coordinate error analysis \citep{philipp2023error} and residual or resolvent \mbox{methods \citep{colbrook2024rigorous,colbrook2023resdmd}} clarify when finite approximations support spectral claims.

\subsubsection{Koopman-Invariant Kernels Built from Trajectories}

\citet{bevanda2023kkr} construct Koopman Kernel Regression through an invariance
transform on a non-recurrent trajectory domain. Their Theorem~1
 gives an eigenfunction kernel, and Theorems~2--3 give consistency and generalization
results under their stated sampling, universality, and norm assumptions.
Here the native program space is specified before choosing a computable map;
compiler closure then establishes bounded composition. The stationary rough
rotation in \Cref{thm:stationary-rough-extension} is recurrent and need not have
the Lipschitz regularity assumed in that trajectory construction. Our compiler
bounds do not import its prediction guarantees.

\subsubsection{Complexity-Indexed Kernels Before the SGHS Construction}
\citet{kontorovich2009universal} use complexity-bounded concepts as kernel
features. Their Theorem~1 establishes finite linear separability for countable
concept and instance spaces; Theorem~3 gives learning guarantees with a kernel
oracle, and Sections~6--7 develop approximation and regular-language cases.
Thus using descriptive complexity to define Hilbert geometry, and separating
an ideal kernel from its executable approximation, are established ideas.
The present question is how state evolution acts on an algorithmically weighted
observable space, including continuous represented domains and classical
native-space comparisons.

\subsubsection{Dynamical Questions Within the BAITML Series}
The unpublished Part~VI manuscript studies pullback kernels, learned representations, and compiled
Koopman action on a stated expression language \citep{hamzi2026part6}.
Part~VIII treats the kernel-learning algorithm itself as a random dynamical
system \citep{hamzi2026part8}; Part~X studies computational regimes of
kernel-based system identification \citep{hamzi2026part10}; and Part~XII
examines operator-adapted multiresolution \citep{hamzi2026part12}.
These are complementary questions. Here the evolving object is a state
observable or a transferred measure, and the main issue is how its evolution
acts on the chosen Kolmogorov or Solomonoff RKHS. Convergence of a kernel
learning algorithm, a static covariance spectrum, and boundedness of the
state-composition operator require separate hypotheses. The recovery results
below specify when their respective representations can be connected.

\subsection{Spectral Learning, Generalized Modes, and Stochastic Approximation}
\label{sec:recent-operator-learning}
Recent convergence and impossibility results sharpen the distinction between
specifying an observable space, determining the spectrum of its exact operator,
and learning that operator from data. The spectrum depends on the function
space and its norm. Within a fixed space, the \emph{approximate point spectrum}
consists of values admitting unit-norm observables whose eigen-equation
residuals tend to zero; it can differ from the full spectrum. A further
question is whether spectral values arise from actual eigenfunctions or from
continuous spectral components. These distinctions are relevant even when
all finite matrices can be computed accurately. Approximate-point
pseudospectra instead use a prescribed small residual tolerance.

\subsubsection{Limits of Data-Driven Spectral Identification}
\citet{colbrook2026adversarial} study algorithms receiving increasingly accurate
point evaluations of a map on a compact metric state space. In the supplementary
material to their article, Theorem~2.3
 separates classes according to measure preservation
and a known modulus of continuity: together these permit single-limit
approximate-point spectral computation. The lower bounds in Supplementary
Theorems~2.6 and 2.9 show why broader classes require additional limits.
Here a limit refers to an increasing sequence of
finite data calculations, rather than exact recovery from a finite sample.
For invertible measure-preserving maps, the Koopman operator is unitary and
its approximate point spectrum equals its full spectrum. Their circle-doubling
example instead has full \(L^2\) spectrum the closed unit disk and approximate
point spectrum the unit circle. Supplementary Theorem~2.12 shows that,
even among smooth invertible measure-preserving torus maps with common
Lipschitz bounds, recovering the closed eigenvalue set or deciding whether
there is an eigenvalue other than \(1\) requires two limits; a single sequence
cannot succeed uniformly, including randomized procedures with success
probability above \(1/2\). Thus structural spectral formulas for a specified
map and native space do not provide general finite-data certificates of
spectral type.

\subsubsection{Convergent Residual Methods in a Fixed RKHS}
\citet{boulle2025convergentrkhs} exploit the exact identity
\(\Kop^*k_x=k_{F(x)}\). Their Theorem~3.5 assumes exact snapshots and kernel
values, and a countable family of kernel sections whose span is a core for
\(\Kop^*\): both functions and their operator images can be approximated in
that span. Nested section spaces then give certified points inside each
fixed-tolerance approximate-point pseudospectrum of \(\Kop^*\), converging in
the local set metric used there. Theorem~3.9 and Corollary~3.10 recover the
full spectrum using direct and adjoint residuals, nested projection limits,
and a vanishing tolerance. Their Theorem~3.13 additionally states effective
kernel-continuity and evaluation assumptions for finite arithmetic
implementation. The adjoint here is the RKHS Hilbert adjoint; its
interpretation as a density-transfer operator requires a separate pairing.
These results supply convergent algorithms once a kernel and the required
information are available. An ideal universal program kernel is generally
noncomputable, so its formal definition alone does not supply that information.
Application to an executable restriction requires its own evaluation, tail,
and approximation hypotheses.

\subsubsection{Continuous Spectra and Generalized Eigenfunctions}
Rigged DMD \citep{colbrook2025riggeddmd} uses an invertible
measure-preserving system and a rigging
\(\mathcal S\subset L^2\subset\mathcal S^*\), where \(\mathcal S^*\) contains
continuous linear functionals on a space of test functions. Generalized
eigenfunctions can therefore exist outside \(L^2\). Theorem~4.1 proves strong
resolvent convergence off the unit circle for measure-preserving EDMD when
the dictionary becomes dense and snapshot quadrature converges, taking the
data limit before the dictionary limit. Unitary approximation is substantive:
strong convergence of ordinary EDMD does not by itself imply this resolvent
convergence. Theorems~5.6--5.7 give smoothed wave-packet convergence under local
spectral-density regularity and, for pointwise conclusions, additional uniform
integrability and continuity. Theorem~5.8 gives vanishing normalized residuals
under local spectral-mass conditions; Theorem~5.9 instead rescales packets to
recover an ordinary eigenprojection, yielding zero when the spectral value is
not an eigenvalue. Neither a small residual nor a generalized mode alone
certifies an ordinary native-space eigenfunction. Our bounded-composition and
invariant-block results require their own hypotheses and do not assume this
rigged spectral representation.

\subsubsection{Stochastic Conditional Expectations and Error Bounds}
\citet{hertel2026stochastic} analyze kernel EDMD for a Markov transition law
on a bounded Lipschitz domain. Their error bounds (Theorems~2.6 and~2.8
in the public full-text version) assume a continuous bounded strictly positive-definite kernel,
bounded Koopman action on its RKHS, preservation of bounded continuous
functions, and independent conditional future samples at each design state.
For each fixed RKHS observable, the high-probability uniform-in-state error
splits into an interpolation term and a Monte Carlo term amplified by Gram
matrix conditioning. For Wendland native spaces, the interpolation error is
controlled by the design fill distance, the largest distance to a design
state. Theorem~2.7 obtains Sobolev invariance
from square-integrable derivatives of the transition density in its initial
state variable. Regularization trades improved conditioning for deterministic
bias. These are prediction bounds under repeated conditional sampling, rather
than spectral-consistency guarantees for an arbitrary single trajectory.
Consequently, stochastic experiments must distinguish conditional-mean error,
sampling error, and numerical time-discretization error; algorithmic feature
weights do not automatically verify the invariance or \mbox{sampling assumptions.}

\subsubsection{Online Sparse Learning with Dependent Data}
\citet{hou2026sparseonline} allow Koopman images to leave the chosen RKHS by
placing the target in a larger function space with a weaker norm, constructed
by interpolation. Their source condition
requires Hilbert--Schmidt regularity into that space, alongside a bounded
kernel. Theorems~6.2 and 6.5 assume uniform geometric ergodicity of the sampled
Markov chain, meaning uniform exponential convergence to stationarity, and
control sparsification error by the square of the step size.
The almost-sure result additionally imposes nonsummable steps with summable squares, and
weighted conditional-bias and moment summability conditions. The finite-time
result controls mixing, compression, and step-size terms; its constant and
decaying step-size corollaries retain source-dependent regularization bias.
At fixed ridge parameter the stochastic approximation targets a regularized
conditional mean embedding, rather than proving zero error for the true
Koopman operator. This is a useful alternative to native-space invariance,
but its source and mixing assumptions are substantive. Neither online
compression nor these operator-error bounds alone identifies point versus
continuous spectral components.

\subsubsection{Benchmark Scope and the Present Comparison}
ODEBench supplies equations, parameters, and initial conditions for 63 ODE
systems of dimension one through four \citep{dascoli2024odeformer}. Its
two-dimensional Lotka--Volterra, pendulum, and Van der Pol systems provide
small, interpretable tests of operator prediction with distinct conservative
and dissipative behavior. A subset with new parameter and trajectory splits
is an adapted equation-based comparison, and should be reported with its own
solver and held-out protocol. SPDEBench \citep{zhu2026spdebench} poses a
different task: learning a solution path conditional on a noise path, with
fixed or random initial conditions. Its path-distribution metrics complement
samplewise errors, but this pathwise solution operator is not the
conditional-expectation Koopman operator. These precedents motivate explicit
targets and sampling protocols. The present structural results concern the
exact operator on a stated observable geometry; the numerical comparisons
concern restricted feature families and finite estimators. Agreement of finite
predictions or residuals does not establish recovery of the universal program
space or its complete spectrum.

\subsection{The Role of Algorithmic Geometry}
\label{sec:information-questions}
A Kolmogorov kernel and a Solomonoff kernel change the observable geometry within this established operator framework. Their defining information is a representation, a machine, a feature interpretation, and a description cost. The same covariance construction can be applied after these choices. What requires new analysis is which observables have finite norm, when composition preserves that norm, how the resulting spaces relate to classical native spaces, and what survives finite approximation.

\subsection*{Three Information Questions}
These questions distinguish what is being described or measured. They are
separate from the construction hierarchy of Section~\ref{sec:three-levels},
which distinguishes an ideal universal family, a restricted language, and
a finite estimator.
\begin{enumerate}[leftmargin=*]
\item \emph{Trajectory information.} How much information is generated per
observed time step? A trajectory can have a positive asymptotic information
rate even when the evolution rule is simple.
\item \emph{Individual description length.} How many bits describe a
particular observable or operator model at a stated resolution?
\item \emph{Representation cost.} What cost does a kernel assign to
representing a function? This is a property of the chosen observable norm,
independently of whether a fitted dynamical model predicts well.
\end{enumerate}
The information-theoretic and finite-model sections develop these questions
without equating their answers. Appendix~\ref{sec:operator-ait} treats
trajectory information and finite-resolution descriptions;
Section~\ref{sec:kernels} specifies function representation costs through
the weighted-feature quotient norm. The compiler bounds connect one
available description to a norm bound, rather than identifying description
length with that norm. In particular, a short program for a dynamical rule
does not imply a short code for a typical chaotic trajectory, and a short
program for an observable does not make it a Koopman eigenfunction.

Static learning results in the earlier SGHS work \citep{hamzi2026part4,hamzi2026part5}
concern the kernel integral operator and regression in its geometry. This paper
adds a separate evolution operator and asks whether it preserves that space.
Even when the two operators share eigenfunctions, their eigenvalues have
different meanings: Mercer values set representation and regularization costs;
Koopman values describe time evolution. The common-basis reductions below
state the extra hypotheses needed to connect them.

\section{Kolmogorov Kernels and Solomonoff Kernels}
\label{sec:kernels}
There are two places where a description can enter a kernel: it can describe
the encoded state, or it can describe an observable. The Kolmogorov profile
construction below uses the first route; the descriptor and program
constructions use the second. Each is a precise realization of an
algorithmic observable geometry. Table~\ref{tab:kernel-families} summarizes
their relationship.

\begin{table}[H]

\caption{Kolmogorov
 and Solomonoff kernel realizations. The common covariance
operator theory applies to every row under its measure-theoretic assumptions.
The native composition statements are proved in Section~\ref{sec:native-composition}.}
\label{tab:kernel-families}

\small
\renewcommand{\arraystretch}{1.2}
\begin{tabular}{L{0.1\textwidth}L{0.37\textwidth}L{0.44\textwidth}}
\toprule
\textbf{Kernel} & \textbf{Information in Its Construction} & \textbf{Native Composition}\\
\midrule
\(k_{\mathrm K}\) & Complexity profiles of finitely encoded states & Requires a separate kernel-domination condition.\\ \midrule
\(k_{\mathrm{K,desc}}\) & Shortest-description weights on observable descriptors & Bounded under an injective composition constructor.\\ \midrule
\(k_{\mathrm S}\) & Prefix-program weights on bounded observables; defines the SGHS & Bounded under a compatible injective program compiler.\\ \midrule
\(k_{\mathrm{S,desc}}\) & Solomonoff probabilities of observable descriptors & Equivalent to the matching Kolmogorov descriptor space.\\
\bottomrule
\end{tabular}

\end{table}

\subsection{Representations and the Reference Machine}
\label{sec:representations}
Let \(X\) be the state space. Fix a universal prefix machine \(U\), auxiliary information \(c\), and a representation of \(X\): a convention for supplying its states to an algorithm. A finite string can be supplied directly; a real state can instead be supplied through arbitrarily accurate rational approximations. Prefix complexity \(K_U(a\mid b,c)\) is defined for finite binary strings \(a,b\). If a state is used as an argument of \(K_U\), it must therefore have a declared finite encoding. For a continuous state space, a fixed finite-resolution observation \(Q_\delta(x)\) may supply that encoding; changing \(\delta\) changes the kernel. Complexity of an arbitrary exact real number is not substituted for a finite encoding.

A program-defined real function on a represented space is interpreted differently: given a name of \(x\) and a requested accuracy, its evaluator returns an approximation to the function value. For the usual Cauchy representation, a total computable real function is continuous \citep{weihrauch2000}. On symbolic spaces, the representation and topology are different. All computability claims below refer to the chosen representation. We also assume that the feature functions used in a measure-theoretic construction are measurable.

Fix a prefix-free set \(\Omega_{\mathrm S}\) of programs with the semantic property that each \(p\in\Omega_{\mathrm S}\) defines a total function
\begin{equation}
 u_p:X\longrightarrow[-1,1].
\end{equation}
It may include distinct programs defining the same function. We allow a restricted eligible subfamily or the full eligible family of the fixed universal prefix language. Eligibility, including totality and the global bound, is generally undecidable. Thus the full family is a mathematical set, not an effectively enumerable list of all admissible programs. Kraft's inequality gives
\begin{equation}
  \sum_{p\in\Omega_{\mathrm S}}2^{-|p|}\leq 1.
\end{equation}
The context \(c\) includes any fixed representation conventions and interpreter. Constants in subsequent bounds can depend on these choices.

\subsubsection*{Restricted and Universal Program Families}
\label{par:program-coverage}
A \emph{universal program kernel} in this paper uses the full eligible family of a fixed universal prefix language that can express every total computable feature \(X\to[-1,1]\). In particular, each such observable has at least one eligible program. A restricted family need not have this coverage, even when its interpreter is universal. The composition and recoding results additionally require the stated compatible injective compilers; coverage alone is not their quantitative hypothesis. This use of universality specifies feature coverage. Lemmas~\ref{lem:machine-invariance}--\ref{lem:universal-wrappers} give an explicit full universal evaluator model in which the compatible compilers are automatic and fixed-prefix machine changes preserve the RKHS up to equivalent norms. Density in a continuous-function space and effective evaluation of the kernel are \mbox{separate questions.}

\subsection{The Solomonoff Kernel and the SGHS}
\begin{Definition}[Solomonoff feature kernel]
\label{def:solomonoff}
For the preceding fixed program family, set
\begin{equation}
 k_{\mathrm S}(x,y)
   =\sum_{p\in\Omega_{\mathrm S}}2^{-|p|}u_p(x)u_p(y),
 \qquad
 \varphi_{\mathrm S}(x)
   =\bigl(2^{-|p|/2}u_p(x)\bigr)_{p\in\Omega_{\mathrm S}}.
 \label{eq:solomonoff-kernel}
\end{equation}
The SGHS is \(\Hsol=\mathcal H_{k_{\mathrm S}}\). Here \(\mathcal H_{k_{\mathrm S}}\) denotes the unique RKHS with reproducing kernel \(k_{\mathrm S}\), and \(\Hsol\) is its abbreviated name: it is a Hilbert space of functions on \(X\), with evaluation represented by the kernel sections.
\end{Definition}
The series is absolutely and uniformly convergent on \(X\times X\), because each term is bounded by \(2^{-|p|}\). It is positive semidefinite, since it is the inner product of the feature vectors \(\varphi_{\mathrm S}(x)\), and \(0\leq k_{\mathrm S}(x,x)\leq1\). Strict positive definiteness is a separate property and is not required here.

Equivalently, \(k_{\mathrm S}\) is a valid covariance kernel for a centred Gaussian process. For independent standard Gaussian variables \(Z_p\), the formal series
\begin{equation}
 G(x)=\sum_p 2^{-|p|/2}Z_p u_p(x)
\end{equation}
converges in mean square at each fixed \(x\) and has this covariance. This observation identifies the associated RKHS; it does not assert that a typical sample path belongs to \(\Hsol\), or that the process can be sampled effectively from the ideal program family.

\subsection{An Explicit Kolmogorov Profile Kernel}
\label{sec:kolmogorov-profile}
Let \(X\) now have a specified finite encoding \(\mathrm{enc}:X\to\{0,1\}^*\), or replace it by the image of a fixed finite-resolution observation. Let \(\Omega_{\mathrm K}\) be a nonempty prefix-free set of finite side descriptions. Define
\begin{align}
 q_p(x)&=2^{-K_U(\mathrm{enc}(x)\mid p,c)},\\
 k_{\mathrm K}(x,y)&=
       \sum_{p\in\Omega_{\mathrm K}}2^{-|p|}q_p(x)q_p(y).
 \label{eq:kolmogorov-kernel}
\end{align}
This is one explicit Kolmogorov kernel: complexity specifies a profile for each side description, and the kernel takes inner products of those profiles. The same argument as for \(k_{\mathrm S}\) proves positive semidefiniteness and \(k_{\mathrm K}(x,x)\leq1\). If two states have the same encoding, this kernel cannot distinguish them.

The raw conditional score \(2^{-K_U(\mathrm{enc}(x)\mid\mathrm{enc}(y),c)}\) need not be symmetric. Its use as a kernel would require an additional positive-definiteness argument; symmetry alone would not suffice. Equation~\eqref{eq:kolmogorov-kernel} supplies that argument by construction. Its feature values are generally uncomputable. In particular, they are not automatically among the total computable features \(u_p\) of Definition~\ref{def:solomonoff}. The two primary kernels are related by their design principle and shared RKHS theory, not by an assumed equality.

\subsection{The Common Quotient Norm}
Different features, including different programs, can represent the same
function. The function norm therefore uses the least coefficient cost
among all such representations. This is the meaning of the quotient norm
below: coefficient sequences that define the same function are identified.
\begin{Proposition}[Weighted-feature RKHS]
\label{prop:quotient}
Let \(v_j:X\to\R\), \(w_j>0\), and
\(\sup_x\sum_j w_j|v_j(x)|^2\leq\kappa^2<\infty\).
Then \(k(x,y)=\sum_j w_jv_j(x)v_j(y)\) is a bounded kernel and its RKHS consists of the functions representable as
\begin{equation}
 f=\sum_j a_jv_j,\qquad \sum_j\frac{|a_j|^2}{w_j}<\infty.
\end{equation}
Its norm is
\begin{equation}
 \|f\|_{\Hk}^2
  =\min_{\substack{f=\sum_j a_jv_j\\ \sum_j |a_j|^2/w_j<\infty}}
       \sum_j\frac{|a_j|^2}{w_j}.
 \label{eq:program-quotient-norm}
\end{equation}
The representations and their convergence are pointwise; under the stated uniform bound the corresponding series also converges uniformly.
\end{Proposition}
\begin{proof}
Define \(W:\ell^2\to\R^X\) by
\(Wb(x)=\sum_j b_j\sqrt{w_j}v_j(x)\).
Cauchy--Schwarz gives convergence and
\(\sup_x|Wb(x)|\leq\kappa\|b\|_{\ell^2}\).
The null space \(N=\ker W\) is closed, being the intersection of the null spaces of the bounded evaluation maps. Equip \(\Ran W\) with the quotient norm of \(\ell^2/N\). Every coset has a unique minimum-norm representative in \(N^\perp\). Evaluation is bounded, and its representing vector gives the kernel \(k\). Substituting \(a_j=\sqrt{w_j}b_j\) proves the formula. Uniform convergence follows by bounding each tail by \(\kappa\) times the corresponding \(\ell^2\) tail norm.
\end{proof}
The same coefficient construction works for complex-valued features, with
\(k(x,y)=\sum_jw_jv_j(x)\overline{v_j(y)}\) and complex coefficients.
We use the conjugation convention of Section~\ref{sec:preliminaries};
the absolute squares in the coefficient norm are unchanged.
In the SGHS, the cost of a particular representation is
\(\sum_p2^{|p|}|a_p|^2\). Hence a single program of length \(\ell\) defining \(u\) gives
\begin{equation}
 \|u\|_{\Hsol}^2\leq2^\ell.
\end{equation}
This is an upper bound. Other programs or linear combinations may lower the norm. Program features form a redundant dictionary, not an orthonormal basis. Their individual weights are not generally Mercer eigenvalues.

For complex-valued features we use an inner product linear in its first argument. The evaluation section is then \(k(\cdot,x)\), so \(f(x)=\langle f,k(\cdot,x)\rangle\). For real symmetric kernels this agrees with the notation \(k(x,\cdot)\) used above.

\subsection{A Precise Bridge Using Finite Descriptors}
\label{sec:descriptor-bridge}
There is a direct relation between Kolmogorov and Solomonoff weights when the \emph{same} features have finite syntactic descriptors. Let \(A\subseteq\{0,1\}^*\) index fixed functions \(v_a:X\to[-1,1]\). Let
\begin{equation}
 m_U(a\mid c)=\sum_{r:U(r,c)=a}2^{-|r|}
\end{equation}
be the universal a priori semimeasure of finite outputs. Define
\begin{equation}
 \begin{split}
 k_{\mathrm{K,desc}}(x,y)&=
   \sum_{a\in A}2^{-K_U(a\mid c)}v_a(x)v_a(y),\\
 k_{\mathrm{S,desc}}(x,y)&=
   \sum_{a\in A}m_U(a\mid c)v_a(x)v_a(y).
 \end{split}
 \label{eq:descriptor-kernels}
\end{equation}
Both kernels are bounded by one on the diagonal. The first sum satisfies Kraft's inequality by choosing one shortest program for each distinct output; the second uses the semimeasure bound. The latter is also a mixture indexed by programs: programs that output the same descriptor contribute to the weight of its feature. It is a kernel of computable observables only when the descriptors have a total computable feature evaluator. Even then it is a specified program family, not automatically the unrestricted kernel \(k_{\mathrm S}\).

\begin{Proposition}[Common-descriptor equivalence]
\label{prop:descriptor-equivalence}
There is a constant \(C\geq1\), depending on the fixed machine and context but not on \(a,x,y\), such that
\begin{equation}
 \begin{split}
 k_{\mathrm{K,desc}}&\preceq k_{\mathrm{S,desc}}
       \preceq Ck_{\mathrm{K,desc}},\\
 C^{-1}\|f\|_{\mathcal H_{\mathrm{K,desc}}}^2
 &\leq \|f\|_{\mathcal H_{\mathrm{S,desc}}}^2
 \leq \|f\|_{\mathcal H_{\mathrm{K,desc}}}^2.
 \end{split}
 \label{eq:descriptor-equivalence}
\end{equation}
Here \(\preceq\) denotes positive-semidefinite kernel order. The two RKHSs are equal as sets.
\end{Proposition}
\begin{proof}
The shortest program contributes to the sum defining \(m_U\), so
\(2^{-K_U(a\mid c)}\leq m_U(a\mid c)\).
The prefix coding theorem gives
\(m_U(a\mid c)\leq C2^{-K_U(a\mid c)}\) uniformly in \(a\), for fixed \(c\) \citep{li2019,vitanyi2013conditional}. Multiplying the coefficientwise inequalities by the rank-one kernels \(v_a(x)v_a(y)\) gives the kernel inequalities. Formula~\eqref{eq:program-quotient-norm} gives both norm inequalities and equality of the represented function sets.
\end{proof}
This statement concerns finite output descriptions. It does not apply the coding theorem to semantic equivalence classes of arbitrary total real functions. Such classes do not furnish an effective universal finite-output machine. Nor does it identify the conditional-profile kernel \(k_{\mathrm K}\) with either descriptor kernel. The bridge shows exactly when the two information weights induce equivalent geometry; it does not provide explicit numerical constants or useful numerical conditioning guarantees.

\subsection{Mercer Coordinates and Regularized Learning}
\label{sec:mercer}

Let \(\rho\) be a probability measure and suppose that \(\Hk\) is separable with measurable features. The inclusion \(J:\Hk\to L^2(\rho)\) is bounded, and the integral operator \(L_k=JJ^*\) is positive and trace class. If \(J\) is injective, the positive eigenpairs \((\sigma_j,e_j)\) of \(L_k\) give
\begin{equation}
 f=\sum_j\alpha_j e_j,\qquad
 \|f\|_{\Hk}^2=\sum_j\frac{|\alpha_j|^2}{\sigma_j}.
 \label{eq:mercer-norm}
\end{equation}
This is the Hilbert-space spectral expansion in \(L^2(\rho)\); continuity and suitable compactness assumptions are needed for the usual pointwise Mercer expansion. If \(J\) is not injective, the same formula describes the observable quotient by \(\ker J\), rather than all of \(\Hk\). On a compact space with continuous \(k\) and a measure of full support, continuity of RKHS functions makes \(J\) injective.

The eigenvalues in \eqref{eq:mercer-norm} depend on feature correlations and \(\rho\). Counting programs of a given length does not determine their asymptotics. Similarly, a zero spectral weight cannot represent a nonzero coefficient at finite norm. These restrictions matter when replacing a kernel by a finite spectral approximation.

For data \(x_1,\ldots,x_n\), minimizing
\begin{equation}
  \frac1n\sum_{i=1}^n |f(x_i)-y_i|^2+\eta\|f\|_{\Hk}^2,
  \qquad \eta>0,
\end{equation}
has the usual representer solution \(f=\sum_i b_i k(x_i,\cdot)\),
\((G+n\eta I)b=y\) \citep{scholkopf2001representer}. For the algorithmic kernels, the representer theorem changes neither the computability of \(G\) nor the meaning of the chosen machine. It identifies the finite algebra \emph{if} the kernel values are available.

\section{Description Weights, Mercer Capacity, and Ideal Geometry}
\label{sec:static-geometry}
The kernels in Section~\ref{sec:kernels} define RKHSs through weighted features. Their Mercer eigenvalues are properties of the resulting covariance relative to a measure. These eigenvalues need not equal the original description weights. This section states the distinction needed to connect code growth with classical spectral regularity.

\subsection{When Code Lengths Determine a Mercer Regime}
For Fourier modes we use complex-valued features and the conjugation
convention of Section~\ref{sec:preliminaries}. The kernel is Hermitian,
\(k(y,x)=\overline{k(x,y)}\), and reduces to the real feature expansion for
real \(u_j\).
Let \((u_j)_{j\ge1}\subset L^2(\rho)\), \(w_1\ge w_2\ge\cdots>0\), and
\begin{equation}
 k(x,y)=\sum_jw_j u_j(x)\overline{u_j(y)},\qquad \sum_j w_j<\infty.\label{eq:complex-feature-kernel}
\end{equation}
Assume the pointwise series defines the claimed measurable kernel. A sufficient condition is \(|u_j|\le1\). Write \(V a=\sum_j a_j u_j\).

To compare description weights with Mercer eigenvalues, the dictionary
must not create arbitrarily large amplification or near cancellation of
coefficient vectors. The next two-sided inequality is the precise
stability requirement, called a Riesz condition.
\begin{Proposition}[Spectral comparison under a Riesz condition]
\label{prop:code-mercer-riesz}
Suppose \(V:\ell^2\to L^2(\rho)\) is bounded and bounded below:
\begin{equation}
 a\|c\|_2^2\le\|Vc\|_{L^2(\rho)}^2\le b\|c\|_2^2
 \quad(c\in\ell^2),\qquad 0<a\le b<\infty.
\end{equation}
Then the nonzero eigenvalues of the integral operator \(L_k\), in decreasing order, obey
\begin{equation}
 a w_j\le\sigma_j(L_k)\le b w_j.
 \label{eq:code-mercer-riesz}
\end{equation}
\end{Proposition}
\begin{proof}
Let \(W=\operatorname{diag}(w_j)\). Then \(L_k=VWV^*\). Its nonzero eigenvalues equal those of the compact positive operator \(W^{1/2}V^*VW^{1/2}\), including multiplicities. The hypothesis gives
\(aW\preceq W^{1/2}V^*VW^{1/2}\preceq bW\).
The min--max principle proves the assertion.
\end{proof}
A full universal program family contains duplicates and linear dependencies, so it cannot satisfy this Riesz condition as indexed by all programs. The proposition applies to an independently justified restricted feature family. Merely bounding each \(\|u_j\|\) does not give a bounded synthesis operator on unweighted \(\ell^2\). For example, \(u_j=1\) for every \(j\) yields a rank-one kernel for any summable positive weights. Arbitrarily many long descriptions then create no additional Mercer directions.

\begin{Proposition}[A weaker trace-tail envelope]
\label{prop:code-mercer-envelope}
Suppose only that \(\|u_j\|_{L^2(\rho)}\le B\) and
\(\|\sum_jc_ju_j\|_2^2\ge a\sum_j|c_j|^2\) for every finitely supported \(c\), with \(a>0\). Then
\begin{equation}
 a w_j\le \sigma_j(L_k)\le B^2\sum_{i\ge j}w_i.
\end{equation}
In particular, if \(w_i=2^{-\ell_i}\), the lengths are ordered, and
\(\sum_{\ell_i\ge L}2^{-\ell_i}\le C2^{-(1-\alpha)L}\) with \(0\le\alpha<1\), then
\begin{equation}
 a2^{-\ell_j}\le\sigma_j(L_k)
       \le CB^2\,2^{-(1-\alpha)\ell_j}.
\end{equation}
\end{Proposition}
\begin{proof}
The weighted synthesis map \(A c=\sum_j\sqrt{w_j}c_j u_j\) is bounded and Hilbert--Schmidt because \(\sum_jw_j\|u_j\|_2^2<\infty\). The lower assumption gives \(A^*A\succeq aW\), first on finite sequences and then by continuity. The min--max principle gives the lower estimate. The sum of the first \(j-1\) rank-one terms has rank at most \(j-1\); the operator norm of the remaining positive tail is at most its trace \(B^2\sum_{i\ge j}w_i\). This proves the upper estimate and its \mbox{length-based consequence.}
\end{proof}
This weaker envelope does not establish \(\sigma_j\asymp w_j\). Uniform control of the unweighted synthesis map, or another sufficient upper comparison, is needed for that stronger conclusion. Duplicate removal alone supplies neither the lower bound nor the upper comparison.

Let \(w_j=2^{-\ell_j}\), with lengths in nondecreasing order, and
\(N(L)=\#\{j:\ell_j\le L\}\). Under Proposition~\ref{prop:code-mercer-riesz},
\begin{itemize}[leftmargin=*]
\item If \(N(L)\asymp 2^{\alpha L}\), \(0<\alpha<1\), then
 \(\ell_j=\alpha^{-1}\log_2j+O(1)\) and
 \(\sigma_j\asymp j^{-1/\alpha}\).
\item If \(N(L)\asymp L^q\), \(q>0\), then
 \(\ell_j=\Theta(j^{1/q})\) and
 \(\sigma_j=\exp[-\Theta(j^{1/q})]\).
\item If only \(r\) independent features are present, then
 \(\sigma_j=0\) for \(j>r\).
\end{itemize}
The second statement specifies bounds with possibly different constants in the exponent. It does not imply a particular coefficient \(\log 2\) in that exponent. Such a coefficient would require a sharper asymptotic for \(\ell_j\), not merely a two-sided growth order. The restriction \(\alpha<1\) is consistent with summability; \(N(L)\asymp2^L\) at all large lengths would make the ordered weights comparable to \(1/j\).

The effective dimension at ridge scale \(\eta>0\) is
\begin{equation}
 \mathcal N_k(\eta)=\Tr[L_k(L_k+\eta I)^{-1}]
                 =\sum_j\frac{\sigma_j}{\sigma_j+\eta}.
 \label{eq:static-effective-dimension}
\end{equation}
In the three cases above, respectively,
\begin{equation}
 \mathcal N_k(\eta)\asymp\eta^{-\alpha},\qquad
 \mathcal N_k(\eta)\asymp(\log(1/\eta))^q,\qquad
 \mathcal N_k(\eta)\longrightarrow r
 \quad(\eta\downarrow0).
\end{equation}
For the power law, split the sum at \(j\asymp\eta^{-\alpha}\) and bound the remaining tail by \(\eta^{-1}\sum_{j>J}\sigma_j\). For the stretched exponential law, the threshold is \(J\asymp(\log(1/\eta))^q\); integral comparison controls the tail at the same order. These are conditional descriptions of capacity, not a universal eigenvalue law for algorithmic kernels.

\subsection{Static Capacity and Dynamical Spectrum}
Two transitions can use exactly the same kernel and measure while having entirely different dynamics. On a probability space, the identity transition has \(\Kop=I\); independent resampling from \(\rho\) has \(\Kop f=\int f\,d\rho\). Their Mercer operator \(L_k\) is unchanged. Their Koopman spectra and mixing behavior are not.

Conversely, the same dynamics can be represented by different Mercer weights. In a common eigenbasis, these weights change the RKHS costs and the ridge filters even when the unregularized dynamical eigenvalues agree. For a circle rotation, Sobolev, analytic, and finite Fourier kernels all expose the familiar phases on their retained modes. Their approximation capacity and high-frequency penalties differ. Sections~\ref{sec:spectral-recovery} and \ref{sec:classical-embedding} make both directions precise.

For a reversible Markov process, the \(L^2(\rho)\) operator is self-adjoint. A regularized RKHS matrix can be related to a symmetric whitened matrix, but the appropriate covariance metric must be retained. Outside reversibility, singular values, residuals, and resolvents may be more stable than eigenvectors. Mercer eigenvalue decay alone controls none of these dynamical conditioning questions.

\subsection{What an Ideal Algorithmic Geometry Asserts}
The ideal-geometry motivation can be expressed through four requirements:
\begin{enumerate}[label=(P\arabic*),leftmargin=*,labelsep=1.8mm]
\item \emph{Coverage.} Every bounded computable observable admitted by the fixed representation has a program realization, after any declared rescaling.
\item \emph{Description-sensitive cost.} A program of length \(\ell\) representing a bounded feature supplies the upper bound \(\|u_p\|_{\Hsol}^2\le2^\ell\). A shorter available explanation can reduce this bound.
\item \emph{Compatible recoding.} Computable changes of representation with compatible injective compilers preserve the geometry up to constants depending on those compilers.
\item \emph{Finite realization.} Declared finite feature subsets give positive-semidefinite executable models when their constituent features can be evaluated.
\end{enumerate}
The quotient norm is an infimum over all representations. Requirement (P2) does not order every pair of functions by one chosen description length: two functions can have shorter alternative descriptions, and features can cancel or duplicate one another.

Requirement (P4) is existential for the ideal semantic program family. The set of programs computing total bounded functions is not effectively enumerable in general. There is therefore no automatic terminating algorithm that exhausts all valid programs with a known universal tail bound. Effective grammars, computable feature families, and resource-bounded languages provide useful finite models, but their coverage and tail guarantees require separate hypotheses.

The word \emph{Platonic} refers to this ideal specification relative to a fixed universal machine. It does not select a unique machine-independent kernel, imply practical computability, or assert convergence of independently trained neural networks as in the separate representation hypothesis of \citet{huh2024platonic}. Algorithmic universality also differs from density of an RKHS in a continuous-function space. The latter is a standard approximation property that classical kernels may already possess \citep{steinwart2008}.

\subsection{Sequence Prediction and RKHS Regularization}
A useful motivation comes from algorithmic sequence prediction, but its guarantee must remain attached to the correct predictor. Let \(\mu\) be a computable probability measure on finite prefixes over a finite alphabet, and let \(M\) be a universal enumerable sequence semimeasure. Universality supplies a constant \(c_\mu>0\), with a description bound \(c_\mu\ge2^{-K_U(\mu)-c_U}\) under a fixed coding convention, such that
\begin{equation}
 M(x_{1:n})\ge c_\mu\mu(x_{1:n})\qquad\text{for every }n,x_{1:n}.
\end{equation}
Consequently,
\begin{equation}
 \log_2\frac{\mu(x_{1:n})}{M(x_{1:n})}
 \le K_U(\mu)+c_U.
 \label{eq:sequence-dominance-bound}
\end{equation}
Using the unnormalized conditional ratios
\(M(x_{1:t})/M(x_{1:t-1})\), the cumulative excess log loss telescopes to this ratio, up to the initial mass \(M(\epsilon)\). Taking expectation gives the corresponding cumulative expected bound \citep{solomonoff1964,hutter2005,li2019}.

This theorem concerns a universal mixture of sequence-generating environments. The kernel
\(\sum_p2^{-|p|}u_p(x)u_p(y)\) is a covariance construction over observables. Its coefficients are not posterior probabilities of environments, and a regularized transfer estimator is not the sequence mixture. Finite dictionary selection, kernel approximation, sampling, and inverse regularization intervene. Neither \eqref{eq:sequence-dominance-bound} nor the finite-output coding theorem turns a kernel-regression score into a universal predictive-regret guarantee.

This distinction preserves the motivation without overclaiming it: description costs suggest a geometry for dynamics, and the theorems must then be proved for the operators in that geometry. The classical recovery results provide such theorems in explicit spectral regimes. The finite experiments test the declared approximations, including cases where ordinary geometric or sparse baselines perform better.

\section{Native Koopman Operators and Kernel Domination}
\label{sec:native-composition}

An RKHS transfer estimator can be defined through regularized covariances even
when composition does not preserve the underlying RKHS.  A stronger question is
whether the exact Koopman operator acts on that space.  We first state the
kernel criterion for this property, then verify it for the universal program
kernel.  The distinction matters: the covariance construction applies to both
of our kernels, whereas the program-composition argument has an additional
closure hypothesis. Here \emph{native composition} always means the pointwise map
$f\mapsto f\circ T$ on the RKHS. Sections~\ref{sec:operators} and
\ref{sec:spectral-recovery} also study bounded lifts of $L^2$ dynamics;
Proposition~\ref{prop:op-pointwise-lift} states when those lifts coincide
with pointwise composition.

For real positive-semidefinite kernels on a common set, write
$k_1\preceq k_2$ if $k_2-k_1$ is positive semidefinite.  This is an order on
all finite Gram quadratic forms, not an entrywise inequality.  Let
$k_x=k(x,\cdot)$ denote a kernel section.

\begin{Theorem}[Kernel criterion for bounded composition]
\label{thm:kernel-composition-criterion}
Let $k$ be a real positive-semidefinite kernel on $X$, let $T:X\to X$, and
let $B\ge0$.  The following statements are equivalent:
\begin{enumerate}
\item $\Kop_T f=f\circ T$ maps $\Hk$ into itself and
      $\|\Kop_T\|_{\op}\le B$;
\item the pullback kernel $T^*k(x,y)=k(Tx,Ty)$ satisfies
\begin{equation}
  T^*k\preceq B^2k.
  \label{eq:composition-domination}
\end{equation}
\end{enumerate}
When these conditions hold,
\begin{equation}
  \Kop_T^*k_x=k_{Tx}.
  \label{eq:native-adjoint-sections}
\end{equation}
Consequently the smallest admissible $B$ is the operator norm of $\Kop_T$.
\end{Theorem}
\begin{proof}
Suppose first that composition is bounded.  The reproducing property gives
$\langle\Kop_T f,k_x\rangle=f(Tx)=\langle f,k_{Tx}\rangle$, which proves
\eqref{eq:native-adjoint-sections}.  For arbitrary finite coefficients $a_i$,
\begin{align}
  \sum_{i,j}a_i a_j k(Tx_i,Tx_j)
  &=\left\|\Kop_T^*\sum_i a_i k_{x_i}\right\|_{\Hk}^2\\
  &\le B^2\left\|\sum_i a_i k_{x_i}\right\|_{\Hk}^2.
\end{align}
This is \eqref{eq:composition-domination}.

Conversely, that inequality makes the rule
$S\sum_i a_i k_{x_i}=\sum_i a_i k_{Tx_i}$ well defined: a zero-norm
representation has a zero-norm image.  It also gives $\|S\|\le B$ on the
span of the sections.  Extend $S$ to its closure, which is $\Hk$.
For $f\in\Hk$, evaluation of its adjoint gives
$(S^*f)(x)=\langle f,Sk_x\rangle=f(Tx)$.  Thus $S^*=\Kop_T$.
\end{proof}

This criterion is a standard RKHS composition principle
\citep{steinwart2008,ikeda2022rkbs}.  It applies without changing its form to
the conditional-complexity profile kernel and to the program kernel.  A bound
on the kernel diagonal alone does not establish it: one must control all
finite quadratic forms of the pullback kernel.

\paragraph{The native adjoint and transport of kernel means.
}
If $k$ is bounded and its canonical feature map is strongly measurable, let
$m_\nu=\int k_x\,\nu(dx)$ for a probability measure $\nu$.  For measurable
$T$ satisfying the theorem, bounded linearity and
\eqref{eq:native-adjoint-sections} imply
\begin{equation}
  \Kop_T^*m_\nu
  =\int k_{Tx}\,\nu(dx)
  =m_{T_\#\nu}.
  \label{eq:native-mean-transport}
\end{equation}
Thus the RKHS adjoint transports embedded measures exactly.  Recovering a
measure from its embedding additionally requires an injective mean embedding.
Likewise, identifying this adjoint with a Perron--Frobenius operator on densities
requires a reference measure and an appropriate pairing.  The native Hilbert
adjoint and an adjoint on $L^2(\rho)$ should therefore be specified separately.

\subsection{Composition in the Program-Observable SGHS}

The coefficient mechanism behind the compiler argument applies to any
weighted feature dictionary. We state it first to separate that elementary
RKHS fact from the algorithmic assumptions that will supply its hypotheses.

\begin{Proposition}[Composition by an injective feature transformation]
\label{prop:weighted-feature-composition}
Let \(I\) be a countable index set, let \(u_i:X\to\mathbb C\), and let
\(w_i>0\) satisfy
\(\sup_x\sum_{i\in I}w_i|u_i(x)|^2\le\kappa^2<\infty\).
For
\begin{equation}
 k(x,y)=\sum_{i\in I}w_i u_i(x)\overline{u_i(y)},
 \qquad
 \|f\|_{\Hk}^2
 =\min_{f=\sum_i a_i u_i}\sum_i\frac{|a_i|^2}{w_i},
 \label{eq:general-weighted-feature-kernel}
\end{equation}
the minimum is over finite-cost representations, as in
Proposition~\ref{prop:quotient}. Suppose \(T:X\to X\) admits an injective
map \(c:I\to I\) such that, for a constant \(C>0\),
\begin{equation}
 u_{c(i)}=u_i\circ T,
 \qquad \frac{w_i}{w_{c(i)}}\le C^2
 \quad(i\in I).
 \label{eq:general-feature-transform}
\end{equation}
Then pointwise composition \(\Kop_Tf=f\circ T\) is bounded on
\(\Hk\), with \(\|\Kop_T\|_{\mathrm{op}}\le C\).
The same statement holds for real-valued features and their real RKHS.
\end{Proposition}
\begin{proof}
Take any finite-cost representation \(f=\sum_i a_i u_i\).
Injectivity defines a coefficient sequence unambiguously by
\(b_{c(i)}=a_i\) and \(b_j=0\) outside \(c(I)\). Its cost satisfies
\begin{equation}
 \sum_j\frac{|b_j|^2}{w_j}
 =\sum_i\frac{|a_i|^2}{w_{c(i)}}
 \le C^2\sum_i\frac{|a_i|^2}{w_i}.
 \label{eq:general-feature-transport-cost}
\end{equation}
Cauchy--Schwarz and the diagonal bound give pointwise absolute convergence
of both feature series. Hence
\(\sum_j b_j u_j(x)=\sum_i a_i u_{c(i)}(x)=f(Tx)\).
The quotient norm bounds \(\|f\circ T\|_{\Hk}^2\) by the left-hand
side of \eqref{eq:general-feature-transport-cost}. Minimizing over all
representations of \(f\) proves the claim. No linear independence or
orthogonality of the features is required.
\end{proof}

This proposition is a weighted-feature statement and uses no algorithmic
information theory. For program features, algorithmic information supplies
the feature coverage, a semantics-preserving compiler, and a quantitative
bound on its description overhead. A uniform description of all iterates
will supply the additional spectral conclusion below. None of those
properties follows from an arbitrary choice of positive feature weights.

Use the semantic valid-program set $\Omega_{\mathrm S}$ and the program kernel
\begin{equation}
  k_{\mathrm S}(x,y)=\sum_{p\in\Omega_{\mathrm S}}2^{-|p|}u_p(x)u_p(y),
  \qquad |u_p(x)|\le1,
  \label{eq:structure-program-kernel}
\end{equation}
defined in the preceding section.  The representation of $X$, the evaluation
convention, and the prefix machine are fixed.  We require an actual compiler
construction, including injectivity, rather than only a shortest-description
inequality for individual functions.
Here a compiler rewrites a program for \(u_p\) into a program for
\(u_p\circ T\). Injectivity means that distinct input programs remain
distinct after rewriting, even when they happen to compute the same
function; it prevents their coefficient costs from being merged in the
\mbox{feature-transport argument.}

\begin{Assumption}[A compatible composition compiler]
\label{ass:program-composition}
For the represented computable map $T:X\to X$, there is an injective map
$\Gamma_T:\Omega_{\mathrm S}\to\Omega_{\mathrm S}$ and an integer $c_T\ge0$ such that
\begin{equation}
  u_{\Gamma_T(p)}=u_p\circ T,
  \qquad |\Gamma_T(p)|\le |p|+c_T.
  \label{eq:compatible-composition-compiler}
\end{equation}
The machine is chosen with a fixed interpreter for composition, so that
\begin{equation}
  c_T\le K_U(T)+c_0,
  \label{eq:compiler-overhead}
\end{equation}
where $c_0$ does not depend on $T$ or $p$.  Here $K_U(T)$ describes a program
for the map in the fixed input and output representations.
\end{Assumption}

In Proposition~\ref{prop:weighted-feature-composition}, take
\(I=\Omega_{\mathrm S}\), \(w_p=2^{-|p|}\), and
\(c(p)=\Gamma_T(p)\). The weight ratio is at most \(2^{c_T}\), so
\(C=2^{c_T/2}\). The following theorem also displays the corresponding
kernel domination explicitly.

A prefix interpreter can implement this assumption by retaining the input
program as an unchanged suffix and first running a self-delimiting description
of $T$.  The unchanged suffix makes the compilation injective, including when
distinct programs compute the same function.  Composition preserves totality
and the range bound.  The assumption concerns the ideal semantic class; it
does not supply an algorithm for deciding which arbitrary programs belong to
that class.

\begin{Theorem}[Description-length bound for native Koopman composition]
\label{thm:sghs-composition}
Under \linebreak\mbox{Assumption~\ref{ass:program-composition}},
\begin{equation}
  T^*k_{\mathrm S}\preceq 2^{c_T}k_{\mathrm S},
  \qquad
  \|\Kop_T\|_{\Hsol\to\Hsol}
  \le 2^{c_T/2}
  \le 2^{(K_U(T)+c_0)/2}.
  \label{eq:sghs-native-bound}
\end{equation}
\end{Theorem}
\begin{proof}
Let $k_{\Gamma_T}$ be the subseries of $k_{\mathrm S}$ indexed by the
injective image of $\Gamma_T$. Then
\begin{align}
  k_{\Gamma_T}(x,y)
  &=\sum_{p\in\Omega_{\mathrm S}}2^{-|\Gamma_T(p)|}u_p(Tx)u_p(Ty),\\
  2^{-c_T}T^*k_{\mathrm S}&\preceq k_{\Gamma_T}\preceq k_{\mathrm S}.
\end{align}
For the first comparison, the length bound makes each coefficient of
$k_{\Gamma_T}-2^{-c_T}T^*k_{\mathrm S}$ in the displayed feature expansion
nonnegative. The second comparison follows because the remaining terms
of $k_{\mathrm S}$ also form a positive-semidefinite kernel.
Theorem~\ref{thm:kernel-composition-criterion} now gives the operator bound.
\end{proof}

The quotient norm gives the same conclusion directly.  A representation
$f=\sum_p a_pu_p$ of finite cost becomes
$f\circ T=\sum_p a_pu_{\Gamma_T(p)}$, whose coefficient cost is at most
$2^{c_T}\sum_p2^{|p|}|a_p|^2$.  Taking the infimum over representations
recovers \eqref{eq:sghs-native-bound}.  No orthogonality, independence, or
Mercer interpretation of the raw program features is needed.

For clarity, if $e_p=2^{-|p|/2}u_p$ denotes a scaled feature, then
\begin{equation}
  \Kop_T e_p=2^{(|\Gamma_T(p)|-|p|)/2}e_{\Gamma_T(p)}.
  \label{eq:scaled-program-composition}
\end{equation}
These $e_p$ need not be a basis.  Duplicate programs and linear dependence
prevent reading this formula as an orthonormal matrix representation or as a
claim about the bandwidth of the Koopman operator in Mercer coordinates.

\subsubsection{Relation to the Deep-Kernel Branch}
A related prefix-compilation construction is developed in the unpublished
Part~VI manuscript \citep{hamzi2026part6}. We give the complete composition
and iteration bounds here for the declared program RKHS, including the
kernel comparison, polynomial norm growth, and spectral conclusions.
The arguments below depend only on the stated compiler hypotheses and the
proofs in this section.

\subsubsection{Complexification and Operator Norms}
For a real Hilbert space $\mathcal H$, its canonical complexification is
$\mathcal H_{\mathbb C}=\mathcal H\oplus i\mathcal H$. We use the inner
product linear in its first argument:
\begin{equation}
 \langle f+ig,u+iv\rangle_{\mathcal H_{\mathbb C}}
 =\langle f,u\rangle_{\mathcal H}+\langle g,v\rangle_{\mathcal H}
  +i\bigl(\langle g,u\rangle_{\mathcal H}-\langle f,v\rangle_{\mathcal H}\bigr).
 \label{eq:complexification-inner-product}
\end{equation}
Hence $\|f+ig\|_{\mathcal H_{\mathbb C}}^2
=\|f\|_{\mathcal H}^2+\|g\|_{\mathcal H}^2$.
For a bounded real operator $A$, define $A_{\mathbb C}(f+ig)=Af+iAg$.
The sum-of-squares identity gives $\|A_{\mathbb C}\|\le\|A\|$;
restricting to vectors with $g=0$ gives the reverse inequality. Since
$(A_{\mathbb C})^n=(A^n)_{\mathbb C}$, it follows that
\begin{equation}
 \|(A_{\mathbb C})^n\|=\|A^n\|\qquad(n\ge1).
 \label{eq:complexification-norm}
\end{equation}
For an RKHS with a real kernel, evaluation on $f+ig$ is $f(x)+ig(x)$,
so this construction also gives the complex RKHS with the same kernel.
All spectra below are taken in this complexification.

\subsubsection{Iterates and Spectral Radius}
An additional uniformity property has a spectral consequence that does
not require an invariant measure. Prefix complexity $K_U(n)$ below refers
to a fixed finite binary encoding of the positive integer $n$.

\begin{Theorem}[Iterate norm bound and spectral consequences]
\label{thm:sghs-iterate-spectrum}
Suppose the program RKHS contains the constant function $1$. For every
$n\ge1$, suppose there is an injective compiler
$\Gamma_n:\Omega_{\mathrm S}\to\Omega_{\mathrm S}$ such that
\begin{equation}
  u_{\Gamma_n(p)}=u_p\circ T^n,\qquad
  |\Gamma_n(p)|\le |p|+K_U(n)+d_T,
  \label{eq:iterate-compiler-bound}
\end{equation}
where $d_T$ is independent of $n$ and $p$. Then pointwise composition is
bounded and, on the complexified RKHS,
\begin{equation}
  \|\Kop_T^n\|\le 2^{d_T/2}2^{K_U(n)/2},\qquad
  r(\Kop_T)=1,\qquad
  \sigma(\Kop_T)\subseteq\{z:|z|\le1\}.
  \label{eq:sghs-iterate-spectrum}
\end{equation}
In particular, $\|\Kop_T^n\|\le C_T n$ for a constant $C_T$ independent
of $n$. If $T$ is bijective and $T^{-1}$ has analogous injective iteration
compilers, with its own constant $d_{T^{-1}}$, then
\begin{equation}
  \sigma(\Kop_T)\subseteq\{z:|z|=1\}.
  \label{eq:sghs-invertible-spectrum}
\end{equation}
\end{Theorem}
\begin{proof}
Fix $n\ge1$. Injectivity ensures that each compiled program appears
only once in the following subseries. For arbitrary finite points $x_i$
and real coefficients $a_i$, the length \mbox{bound gives}
\begin{align}
 \sum_{i,j}a_i a_j k_{\mathrm S}(x_i,x_j)
 &\ge \sum_{p\in\Omega_{\mathrm S}}2^{-|\Gamma_n(p)|}
       \left(\sum_i a_i u_p(T^n x_i)\right)^2\\
 &\ge 2^{-K_U(n)-d_T}\sum_{i,j}a_i a_j
       k_{\mathrm S}(T^n x_i,T^n x_j).
\end{align}
Thus $(T^n)^*k_{\mathrm S}\preceq2^{K_U(n)+d_T}k_{\mathrm S}$.
The kernel criterion proves bounded pointwise composition and its norm
bound. Pointwise iteration gives $\Kop_T^n=\Kop_{T^n}$; complexification
preserves these norms by \eqref{eq:complexification-norm}. A self-delimiting code consisting of the unary
length of the binary expansion followed by that expansion gives
$K_U(n)\le2\lfloor\log_2 n\rfloor+c_U$, with a fixed decoder constant.
Consequently $\|\Kop_T^n\|\le2^{(d_T+c_U)/2}n$.
The spectral-radius formula yields
\begin{equation}
  r(\Kop_T)=\lim_{n\to\infty}\|\Kop_T^n\|^{1/n}\le1.
\end{equation}
Since $\Kop_T1=1$, the radius equals one. Under the inverse hypothesis,
$\Kop_{T^{-1}}$ is a bounded inverse and the same argument gives its
spectral radius at most one. The spectral identity
$\sigma(\Kop_T^{-1})=\{\lambda^{-1}:\lambda\in\sigma(\Kop_T)\}$ then
forces every spectral value of $\Kop_T$ to have \mbox{modulus one.}
\end{proof}

A single compatible injective interpreter for all computable maps realizes
this iteration hypothesis. A fixed program for $T$, followed by a
self-delimiting program for $n$, specifies an evaluator that iterates the
represented map $n$ times. Consequently
$K_U(T^n)\le K_U(T)+K_U(n)+O(1)$. The unchanged observable-program suffix
keeps the composition compiler injective. A uniform overhead
$K_U(S)+c_0$ for compiling composition by any such map $S$ gives
\eqref{eq:iterate-compiler-bound} with a constant depending on $T$.
Equivalently, one fixed wrapper can decode $n$ and iterate the fixed map
evaluator before evaluating the retained observable program. This argument
requires neither computing a shortest description nor deciding semantic
eligibility. Totality and the feature bound are preserved, although
running times and precision requirements may grow. The uniform hypothesis
over iterates is stronger than merely supplying separate bounded compilers
for $T$ and $T^{-1}$. It is explicit in this theorem, and no power-uniform
operator-norm bound or unitarity is inferred from it. Lemma~\ref{lem:universal-wrappers} verifies these uniform hypotheses for the full standard evaluator model, and Lemma~\ref{lem:machine-invariance} makes the qualitative conclusions independent of its reference machine.

\subsubsection{Scope for the Conditional-Complexity Kernel}
The features $q_p(x)=2^{-K_U(\mathrm{enc}(x)\mid p,c)}$ have a
different definition from total computable observables.  They are generally
noncomputable, and composing a profile with $T$ does not automatically produce
another profile with an injective, constant-overhead index transformation.
Theorem~\ref{thm:kernel-composition-criterion} remains available for that
kernel, but Theorem~\ref{thm:sghs-composition} cannot be transferred merely
because both kernels use prefix weights.  Its application would require a
separate kernel-domination proof or a suitable closure hypothesis for the
profiles.  The regularized covariance operators below require neither claim.

\subsubsection{Represented Spaces and Discontinuities}
On real domains with ordinary Cauchy names, total computable real-valued
features are continuous.  Since the summands in
\eqref{eq:structure-program-kernel} are bounded by their summable prefix
weights, the kernel is then continuous by uniform convergence.  Its RKHS
functions are continuous as well.  In particular, binary-digit functions and
interval indicators on the full interval are not examples of such total
computable features.

On discrete finite strings or symbolic sequence spaces, the same computational
definition has a different topology: finite-symbol cylinder indicators are
continuous and computable.  Piecewise interval maps can sometimes be treated
on a specified invariant subspace that excludes discontinuity points, or
through an explicit symbolic model.  Either choice must be stated before
applying the theorem.  We use the finite symbolic example below and make no
claim here that the theorem covers discontinuous maps on the ordinary full
real interval.

\subsubsection{Comparison with Gaussian Native Spaces}
For Gaussian RKHSs on Euclidean space, bounded composition is subject to a
strong rigidity result: the inducing map must be affine in the setting of
the relevant native-space theorems
\citep{ikeda2022composition,gonzalez2024kernel}.  Affineness is a necessary
condition in this statement; further conditions determine which affine maps
are bounded.  Those domain hypotheses are essential.  On a finite set of
distinct Euclidean points, the Gaussian Gram matrix is strictly positive
definite, its RKHS contains every function, and every state map induces a
bounded operator.  The finite-state comparison below is consequently about
norms and regularization, rather than boundedness versus unboundedness.

\subsection{Native Composition for Kolmogorov Descriptor Kernels}
\label{sec:descriptor-composition}

A descriptor kernel admits its own closure argument.  Unlike a
conditional-complexity profile, its index directly describes the observable
being composed.  Let $A$ be a fixed set of finite descriptors for bounded
total computable atoms $v_a$, and use the two descriptor kernels of
\eqref{eq:descriptor-kernels}.

\begin{Proposition}[Composition of observable descriptors]
\label{prop:descriptor-composition}
Suppose a computable injective syntactic transformation
$\Gamma_T:A\to A$ satisfies $v_{\Gamma_T(a)}=v_a\circ T$.
There is a constant $d_T$, independent of $a$, such that
\begin{equation}
  K_U(\Gamma_T(a)\mid c)\le K_U(a\mid c)+d_T.
  \label{eq:descriptor-composition-complexity}
\end{equation}
Consequently,
\begin{equation}
  T^*k_{\mathrm{K,desc}}\preceq2^{d_T}k_{\mathrm{K,desc}},
  \qquad
  \|\Kop_T\|_{\mathcal H_{\mathrm{K,desc}}\to
                       \mathcal H_{\mathrm{K,desc}}}
     \le2^{d_T/2}.
  \label{eq:descriptor-native-bound}
\end{equation}
If $C$ is the constant in Proposition~\ref{prop:descriptor-equivalence},
composition on $\mathcal H_{\mathrm{S,desc}}$ is bounded by
$\sqrt C\,2^{d_T/2}$ as well.
\end{Proposition}
\begin{proof}
A prefix interpreter first runs a shortest program that outputs $a$ given
$c$, then applies the fixed algorithm for $\Gamma_T$.  The interpreter
overhead is independent of $a$, proving
\eqref{eq:descriptor-composition-complexity}.  Hence the weight at
$\Gamma_T(a)$ is at least $2^{-d_T}$ times the weight at $a$.
Injectivity makes these distinct terms of the descriptor kernel, so their
subseries gives
$k_{\mathrm{K,desc}}\succeq2^{-d_T}T^*k_{\mathrm{K,desc}}$.
The native composition criterion proves the first norm bound.  Finally,
\begin{equation}
  T^*k_{\mathrm{S,desc}}
  \preceq C T^*k_{\mathrm{K,desc}}
  \preceq C2^{d_T}k_{\mathrm{K,desc}}
  \preceq C2^{d_T}k_{\mathrm{S,desc}},
\end{equation}
which proves the second bound.
\end{proof}

For example, a descriptor language containing executable observable
descriptions and a composition constructor can retain $a$ as a literal
subrecord of $\Gamma_T(a)$.  This makes the transformation injective even
when different descriptors define the same observable.  The eligible
descriptor set must be closed under that constructor; its semantic
eligibility need not be decidable.  This establishes native composition for
an explicit Kolmogorov construction under a realizable closure condition.
It does not supply closure for the different conditional-profile kernel.

\subsection{Computable Changes of Representation}
\label{sec:recodings}

The native composition bound also controls changes of coordinates when both
directions have compatible program descriptions.  The result expresses norm
equivalence for a fixed recoding, with constants that may be large; it does
not select a machine-independent finite-data geometry.

\begin{Theorem}[Equivalence under compatible computable recodings]
\label{thm:program-recoding}
Let $g:X\to Z$ be a computable bijection with computable inverse.  Let
$k_{\mathrm S,X}$ and $k_{\mathrm S,Z}$ be program kernels with compatible
prefix compilers.  Suppose an injective compiler sends each program on $X$
to the feature $u_p\circ g^{-1}$ on $Z$ with overhead $c_+$, and another
sends each program on $Z$ to its composition with $g$ with overhead $c_-$.
Then
\begin{equation}
  2^{-c_+}k_{\mathrm S,X}
  \preceq g^*k_{\mathrm S,Z}
  \preceq 2^{c_-}k_{\mathrm S,X},
  \qquad g^*k_{\mathrm S,Z}(x,y)=k_{\mathrm S,Z}(gx,gy).
  \label{eq:recoding-kernel-equivalence}
\end{equation}
The RKHSs correspond under $f\mapsto f\circ g^{-1}$, and
\begin{equation}
  2^{-c_-/2}\|f\|_{\mathcal H_{\mathrm S,X}}
  \le \|f\circ g^{-1}\|_{\mathcal H_{\mathrm S,Z}}
  \le 2^{c_+/2}\|f\|_{\mathcal H_{\mathrm S,X}}.
  \label{eq:recoding-norm-equivalence}
\end{equation}
\end{Theorem}
\begin{proof}
The first compiler produces a subseries of $k_{\mathrm S,Z}$ whose pullback
is $2^{-c_+}k_{\mathrm S,X}$.  The complementary subseries is positive
semidefinite.  The second compiler similarly gives
$2^{-c_-}g^*k_{\mathrm S,Z}\preceq k_{\mathrm S,X}$.
These are \eqref{eq:recoding-kernel-equivalence}.  The RKHS domination
theorem converts each inequality into a continuous inclusion with the
displayed norm constant.  Pullback by the bijection identifies the functions
in the two spaces, so the two inclusions yield equality of the corresponding
function classes.
\end{proof}

For dynamics $T$ on $X$ and its conjugate $S=gTg^{-1}$ on $Z$, define
$V_gf=f\circ g^{-1}$.  The theorem makes $V_g$ bounded and invertible, and
direct evaluation gives
\begin{equation}
  \Kop_S V_g=V_g\Kop_T.
  \label{eq:recoding-koopman-conjugacy}
\end{equation}
Whenever the native operators are bounded, they are therefore similar and
have the same spectrum.  Their norms and numerical conditioning need not be
equal.  For a dimension-indexed family of recodings, uniform constants require
a uniform compiler; separate computability at each dimension is insufficient.
The theorem is specific to the program-observable kernels and their
compilers.  A comparable assertion for conditional-complexity profiles needs
its own proof.

\subsection{Reference-Machine Invariance and Realizable Uniform Interpreters}
\label{sec:machine-invariance}
The preceding compiler conditions can be verified for a full universal
language, rather than imposed separately on each dynamical system. The
representation of the state space, accuracy interface, auxiliary context,
and feature range $[-1,1]$ remain fixed. Here fixed-prefix simulation
preserves evaluation on every valid state name and precision request;
merely expressing the same collection of functions is a weaker property.

\begin{Lemma}[Reference-machine invariance of full program RKHSs]
\label{lem:machine-invariance}
Let $k_U,k_V$ use the full eligible observable-program families of two
prefix evaluators. Suppose fixed strings $s,t$, of lengths $a,b$, satisfy
$sp\in\Omega_V$, $u^V_{sp}=u^U_p$ for every $p\in\Omega_U$, and
$tq\in\Omega_U$, $u^U_{tq}=u^V_q$ for every $q\in\Omega_V$.
Then, in positive-semidefinite kernel order,
\begin{equation}
 2^{-a}k_U\preceq k_V\preceq2^b k_U,\qquad
 \mathcal H_U=\mathcal H_V,\qquad
 2^{-b/2}\|f\|_U\le\|f\|_V\le2^{a/2}\|f\|_U.
 \label{eq:machine-equivalent-norms}
\end{equation}
The equality is of pointwise function spaces. If the same pointwise linear
operator $A$ is bounded in one norm, it is bounded in both, and
\begin{equation}
 \|A^n\|_V\le\kappa\|A^n\|_U,\qquad
 \|A^n\|_U\le\kappa\|A^n\|_V,\qquad
 \kappa=2^{(a+b)/2}\quad(n\ge1).
 \label{eq:machine-power-comparison}
\end{equation}
Its full, point, and approximate point spectra agree after complexification;
compactness is preserved as well.
\end{Lemma}
\begin{proof}
Literal prefixing is injective even when different programs compute the
same observable. Its image contributes the subseries
$2^{-a}k_U$ to $k_V$; the complementary terms form a positive-semidefinite
kernel. Reversing the simulation gives the other kernel inequality.
Transporting coefficients to $sp$ multiplies their squared cost by $2^a$;
transporting them to $tq$ multiplies it by $2^b$. The quotient norm in
Proposition~\ref{prop:quotient} gives both inclusions and the norm bounds.
The identity $S:\mathcal H_U\to\mathcal H_V$ is bounded and invertible,
with $A_V=S A_U S^{-1}$. Its condition bound gives
\eqref{eq:machine-power-comparison} with one factor independent of $n$.
Bounded similarity preserves the resolvent, eigenvectors, approximate
eigenvector sequences after renormalization, and compactness, proving the remaining claims.
\end{proof}

\begin{Lemma}[A universal model with composition, iteration, and averaging wrappers]
\label{lem:universal-wrappers}
Fix an acceptable numbering $E_e$ of partial state-map realizers and
real-observable evaluators in the declared representations, covering all
such computable algorithms: it has a universal evaluator, and subroutines can be
composed and integer parameters inserted effectively. Choose a finite-string prefix decoder $W$ universal
by fixed-prefix simulation. A program $p$ evaluates the algorithm indexed by
$W(p)$; select the full semantic eligible family for which this algorithm
is total, independent of the chosen state name, and valued in $[-1,1]$.
Every total computable bounded observable has an evaluator index and hence an
eligible description, including the constant function $1$. This realizes
the program kernel of Definition~\ref{def:solomonoff}.
For every total computable $T:X\to X$, it admits injective compilers with
\begin{equation}
 \begin{aligned}
 u_{\Gamma_T(p)}&=u_p\circ T,&
 |\Gamma_T(p)|&=|p|+K_W(T)+c_0,\\
 u_{\Gamma_{T,n}(p)}&=u_p\circ T^n,&
 |\Gamma_{T,n}(p)|&\le |p|+K_W(n)+d_T.
 \end{aligned}
 \label{eq:universal-wrapper-bounds}
\end{equation}
In this model the paper's reference machine $U$ is $W$ with the fixed
evaluator convention. Thus $K_U(T)=K_W(T)$ is the shortest description of an
index realizing $T$, and $K_U(n)=K_W(n)$ uses the declared integer encoding.
The constants $c_0,d_T$ are independent of $p,n$. On
$\mathbb R/\mathbb Z$, with its quotient representation by real lifts,
there are also injective compilers for $B_q^n u_p$, $q\ge2$, of length at
most $|p|+K_W(n)+c_q$, where $B_q$ is \eqref{eq:expanding-average}.
\end{Lemma}
\begin{proof}
A partial prefix decoder reads self-delimiting $W$-programs $r_T,p$, obtains
their evaluator indices, and outputs the index of an algorithm which
supplies a computed name of $Tx$ on demand to the evaluator of $u_p$. A second decoder reads $r_T,r_n,p$
and outputs an evaluator which loops $n$ times before evaluating $u_p$.
These are effective transformations of finite algorithm descriptions;
they neither run a totality test nor enumerate the eligible family.
If $D=\operatorname{dom}W$, these decoders have domains in the prefix-free
concatenation sets $D^2,D^3$. Universality supplies fixed headers $h_C,h_I$,
so the resulting
$W$-programs are literally
\begin{equation}
 \Gamma_T(p)=h_Cr_Tp,\qquad
 \Gamma_{T,n}(p)=h_Ir_Tr_np.
 \label{eq:literal-universal-wrappers}
\end{equation}
Choose $r_T$ shortest for $T$ and $r_n$ shortest for $n$. Their lengths give
\eqref{eq:universal-wrapper-bounds}, with
$c_0=|h_C|$ and $d_T=|h_I|+|r_T|$; choosing shortest descriptions is only
an existence argument. Totality and the feature bound are preserved.

For averaging, a third decoder reads $r_q,r_n,p$ and outputs the evaluator
\begin{equation}
 [x]\longmapsto q^{-n}\sum_{j=0}^{q^n-1}u_p([(x+j)/q^n]).
 \label{eq:universal-average-wrapper}
\end{equation}
A name supplying a real lift of $x$ supplies all these preimage names
computably. Changing the lift by an integer permutes the summands, so the
output is independent of the name. Approximating every summand within
$2^{-r}$ approximates their average within $2^{-r}$. The finite average preserves totality
and $[-1,1]$. Its fixed header gives $h_Ar_qr_np$, with
$c_q=|h_A|+|r_q|$. Each constructor retains the source program unchanged,
which proves injectivity. Runtime may increase with $n$; all these bounds
concern description length.
\end{proof}

Every fixed-prefix-universal decoder using the same evaluator numbering
simulates every other one with a fixed header. A different acceptable
evaluator numbering is also allowed: composing its effective index translator
with the decoder is a partial prefix machine, so universality again supplies
a fixed header preserving the source-program suffix. Thus the full models in
Lemma~\ref{lem:universal-wrappers} satisfy
Lemma~\ref{lem:machine-invariance}. More generally the same conclusion holds
for evaluator interfaces admitting the stated mutual fixed-prefix simulations.
Consequently Assumption~\ref{ass:program-composition} and the uniform
hypotheses of Theorem~\ref{thm:sghs-iterate-spectrum} are realizable and hold
throughout this full standard class; inverse iteration applies whenever
$T^{-1}$ is computable. The averaging hypothesis of
Theorem~\ref{thm:expanding-circle-spectrum} holds throughout the corresponding
full circle class. The native boundedness, iterate-growth and spectral
conclusions therefore do not depend on a preferred reference machine in
this class.

These statements preserve equivalent norms, not their numerical values.
They do not imply unitarity, unchanged RKHS adjoints, identical Mercer
coordinates or ridge estimators, or equivalent finite-budget dictionaries.
\textls[-20]{A restricted eligible subfamily must be checked for closure under the
simulations and wrappers. The conditional-complexity profile kernel changes
its features with the machine and is not covered by this argument.
Effective expectation for an arbitrary stochastic transition still needs
its separate integration hypotheses.}
\phantomsection\label{page:machine-invariance-end}

\section{Koopman and Transfer Operators on Kolmogorov RKHS and SGHS}
\label{sec:operators}

Let $\mathcal H_K$ be the Kolmogorov RKHS defined by $k_K$, and let
$\mathcal H_S$ be the SGHS defined by the Solomonoff kernel $k_S$.
We now construct Koopman and transfer operators on these two spaces.
Their kernels specify costs for observables; a transition law and a sampling
measure specify the dynamics to be represented.  We use $\Hk$ for either
space while deriving their common covariance identities, and distinguish
the actual dynamics on $L^2$ from its regularized RKHS representations.
The additional composition hypothesis used for a pointwise native RKHS
Koopman operator must be established separately for the chosen kernel.
A bounded lift of the $L^2$ operator has a weaker, almost-everywhere meaning,
which we specify below.

\subsection{The Dynamical Operator and the RKHS Inclusion}

Let $(X,\mathcal B)$ be a standard Borel space, let $P(x,dy)$ be a Markov
transition kernel, and let $\rho$ be an invariant probability measure:
$\int P(x,A)\,d\rho(x)=\rho(A)$.  All spaces are real until eigenvalues are
considered, when we take their complexifications.  Write
\begin{equation}
  (\Kop f)(x)=\int f(y)P(x,dy),
  \qquad \Pop=\Kop^*
  \quad\hbox{on }L^2(\rho).
  \label{eq:op-actual-dynamics}
\end{equation}
Jensen's inequality and invariance give
$\|\Kop f\|_{L^2(\rho)}^2\le\int\!\int |f(y)|^2P(x,dy)d\rho(x)
=\|f\|_{L^2(\rho)}^2$; hence both operators are contractions.
For a deterministic map, $P(x,dy)=\delta_{T(x)}(dy)$ and
$\Kop f=f\circ T$.  The same notation covers a fixed time lag of a Markov
semigroup, including an ODE flow or an SDE transition law whenever these are
well defined and have the declared invariant measure.

The adjoint $\Pop$ transports densities relative to $\rho$.  Indeed, if
$q\in L^2(\rho)$ is nonnegative with integral one, then for every
$f\in L^2(\rho)$,
\begin{equation}
  \int f\,\Pop q\,d\rho
  =\int (\Kop f)q\,d\rho
  =\int\!\int f(y)P(x,dy)q(x)\,d\rho(x).
  \label{eq:op-density-duality}
\end{equation}
Thus the evolved measure has density $\Pop q$.  This fixes the reference
measure in the term ``Perron--Frobenius operator.''  It does not identify a
regularized matrix or a kernel mean with a density.

For vector-valued integrals, strong measurability means an almost-everywhere
norm limit of simple measurable functions, which take finitely many vector
values. A strongly measurable function with integrable norm has a Bochner
integral: approximate it by simple functions in integrated norm and take the
limit of their integrals. We use this notion for feature vectors and for
operator-valued moments, with the trace norm in the latter case.

\begin{Assumption}[Common covariance setting]
\label{ass:op-common}
For the chosen Kolmogorov or Solomonoff kernel, the RKHS $\Hk$ is separable, its
canonical feature map $\varphi(x)=k(x,\cdot)$ is strongly measurable, and
\begin{equation}
  \sup_{x\in X}k(x,x)\le\kappa^2<\infty.
  \label{eq:op-diagonal-bound}
\end{equation}
The transition law and invariant measure are as above.
\end{Assumption}

These hypotheses hold for the bounded countable feature constructions used
here when their features are measurable.  In particular, their coefficient
space is separable and the canonical RKHS is a quotient of a closed subspace
of that space.  No effective evaluation of the ideal kernel is implied.
Let
\begin{equation}
  J:\Hk\longrightarrow L^2(\rho),\qquad Jf=[f]_\rho.
  \label{eq:op-inclusion}
\end{equation}
The reproducing property gives $\|Jf\|_{L^2(\rho)}\le\kappa\|f\|_{\Hk}$.
The map $J$ need not be injective: functions that differ only on a
$\rho$-null set have the same $L^2$ image.  When injectivity is needed below,
it is an explicit additional assumption.  Full support of $\rho$ and
continuity of every RKHS function are sufficient, but are not required for
the covariance construction itself.

\begin{Definition}[A bounded lift of the dynamics]
\label{def:op-bounded-lift}
A bounded operator $\Kop_{\Hk}:\Hk\to\Hk$ is a \emph{bounded lift} of
$\Kop$ when
\begin{equation}
  J\Kop_{\Hk}=\Kop J.
  \label{eq:op-bounded-lift}
\end{equation}
A bounded lift of density transfer satisfies the analogous identity with
$\Pop$. If $J$ is injective, each lift, when it exists, is unique.
\end{Definition}
For deterministic dynamics, bounded pointwise composition always supplies
such a lift. The converse requires a condition that identifies the
pointwise representatives, not only injectivity of $J$.

\begin{Proposition}[When a lift is pointwise composition]
\label{prop:op-pointwise-lift}
Suppose $X$ is a compact metric space, $k$ is continuous, $\rho$ has full
support, and the deterministic map $T:X\to X$ is continuous and preserves
$\rho$. Then $J$ is injective, and every bounded lift of its $L^2$ Koopman
operator is the pointwise native operator $f\mapsto f\circ T$.
\end{Proposition}
\begin{proof}
The RKHS functions are continuous. A continuous function that vanishes
$\rho$-almost everywhere vanishes everywhere, because every nonempty open
set has positive measure. This proves injectivity. For a bounded lift $A$,
both $Af$ and $f\circ T$ are continuous and have the same $L^2$ class.
The same argument gives $Af=f\circ T$ at every state.
\end{proof}

\begin{Remark}[Injectivity alone does not identify composition]
\label{rem:op-lift-counterexample}
Let $X=\{a,b\}$, $\rho=\delta_a$, $T(a)=T(b)=a$, and let a bounded
computable feature have values $v(a)=1/2$, $v(b)=1$. The restricted program
kernel $k=w\,v\otimes v$, with program weight $w=2^{-\ell}>0$, has
$\Hk=\operatorname{span}\{v\}$ and injective $J$. Its sole positive Mercer
value is $w/4$. The $L^2$ dynamics and its bounded RKHS lift are identities,
but $v\circ T=1/2$ is not in $\Hk$. The constant kernel $k_0=w/4$ has
identical positive Mercer data while its pointwise RKHS differs. Thus
Mercer data identify these $L^2$ images, not their values on null-set states.
This example uses a restricted dictionary; the full universal dictionary
on two states contains all functions and would make this $J$ noninjective.
\end{Remark}

For $(X_0,X_1)\sim\rho(dx)P(x,dy)$, define
\begin{equation}
  C_{00}=\mathbb E[\varphi(X_0)\otimes\varphi(X_0)],\qquad
  C_{10}=\mathbb E[\varphi(X_1)\otimes\varphi(X_0)],\qquad
  C_{01}=C_{10}^*,
  \label{eq:op-covariances}
\end{equation}
where $(a\otimes b)f=a\langle b,f\rangle_{\Hk}$.
On complexification, with the inner product linear in its first argument, the complex-linear rank-one extension is $(a\otimes b)f=a\langle f,b\rangle_{\Hk}$. These are uncentered moments.  Centering changes the represented
observables and should be declared as a separate modeling choice.

\begin{Proposition}[Covariance identities]
\label{prop:op-covariance-identities}
Under Assumption~\ref{ass:op-common}, $C_{00}$ is positive and trace class,
$C_{01}$ and $C_{10}$ are trace class, and
\begin{equation}
  C_{00}=J^*J,\qquad C_{01}=J^*\Kop J,\qquad C_{10}=J^*\Pop J.
  \label{eq:op-J-identities}
\end{equation}
Their operator norms are at most $\kappa^2$, and
$\operatorname{Tr}C_{00}=\int k(x,x)\,d\rho(x)\le\kappa^2$.
\end{Proposition}
\begin{proof}
The trace norm of $a\otimes b$ is $\|a\|\|b\|$.  Strong measurability of the
features and the diagonal bound therefore make all integrands in
\eqref{eq:op-covariances} Bochner integrable in trace norm, with norm at most
$\kappa^2$.  Positivity of $C_{00}$ follows by taking its quadratic form;
its trace follows by integrating the rank-one trace.
For $f,g\in\Hk$,
\[
  \langle f,C_{01}g\rangle_{\Hk}
  =\mathbb E[f(X_0)g(X_1)]
  =\langle Jf,\Kop Jg\rangle_{L^2(\rho)}.
\]
This proves the middle identity.  The first follows from
$\mathbb E[f(X_0)g(X_0)]=\langle Jf,Jg\rangle$, and the last follows by
taking adjoints.  The trace-norm estimates imply the operator-norm bounds.
\end{proof}

The static integral operator $L_k=JJ^*$ and $C_{00}=J^*J$ have the same
positive eigenvalues, with multiplicities.  Neither determines the spectrum
of $\Kop$: the cross-covariance also depends on the transition law.  Even
with the same $k$ and $\rho$, identity dynamics and independent resampling
from $\rho$ give, respectively, the identity and the projection onto
constant functions on $L^2(\rho)$.

\subsection{Four Regularized Representations and Their Meanings}

Fix $\eta>0$.  Following the covariance convention in
\citet{klus2020}, define
\begin{align}
  \Kop_{k,\eta}&=(C_{00}+\eta I)^{-1}C_{01},
  &\Pop_{k,\eta}&=(C_{00}+\eta I)^{-1}C_{10},\label{eq:op-kernel-operators}\\
  \Pop_{k,E,\eta}&=C_{10}(C_{00}+\eta I)^{-1},
  &\Kop_{k,E,\eta}&=C_{01}(C_{00}+\eta I)^{-1}.
  \label{eq:op-embedded-operators}
\end{align}
Every operator in these displays acts on $\Hk$.  The subscript $E$ records
the order of covariance multiplication, rather than a change to $L^2$.
In particular, the symbols in \eqref{eq:op-kernel-operators} are
regularized kernel representations of the dynamics; they are not assumed
to equal the actual operators in \eqref{eq:op-actual-dynamics}.

\begin{Proposition}[Ridge objectives, boundedness, and adjoints]
\label{prop:op-ridge}
All four regularized operators have norm at most $\kappa^2/\eta$.  For
each $f\in\Hk$, their two left-regularized forms satisfy
\begin{align}
  \Kop_{k,\eta}f
  &=\underset{g\in\Hk}{\operatorname{argmin}}
       \bigl\{\|Jg-\Kop Jf\|_{L^2(\rho)}^2+\eta\|g\|_{\Hk}^2\bigr\},
       \label{eq:op-koopman-ridge}\\
  \Pop_{k,\eta}f
  &=\underset{g\in\Hk}{\operatorname{argmin}}
       \bigl\{\|Jg-\Pop Jf\|_{L^2(\rho)}^2+\eta\|g\|_{\Hk}^2\bigr\}.
       \label{eq:op-perron-ridge}
\end{align}
Their adjoint pairs are
\begin{equation}
  \Kop_{k,\eta}^*=\Pop_{k,E,\eta},\qquad
  \Pop_{k,\eta}^*=\Kop_{k,E,\eta}.
  \label{eq:op-adjoint-pairs}
\end{equation}
\end{Proposition}
\begin{proof}
Positivity gives $\|(C_{00}+\eta I)^{-1}\|_{\mathrm{op}}\le\eta^{-1}$;
Proposition~\ref{prop:op-covariance-identities} then proves the bounds.
The objectives are strictly convex and coercive, and their normal equations
are $(J^*J+\eta I)g=J^*\Kop Jf$ and
$(J^*J+\eta I)g=J^*\Pop Jf$, respectively.  The covariance identities give
the stated solutions.  Taking adjoints proves
\eqref{eq:op-adjoint-pairs}.
\end{proof}

The first objective has the same minimizer as
$\mathbb E|g(X_0)-f(X_1)|^2+\eta\|g\|_{\Hk}^2$: conditional expectation
separates an additive conditional-variance term independent of $g$.
This explains its empirical regression interpretation.  The second objective
concerns the $L^2(\rho)$ density adjoint.  Kernel ridge regularization does
not generally preserve nonnegativity, total mass, or the constant function.
These properties cannot be inferred from the terminology alone.

The embedded Perron--Frobenius form has a precise kernel-mean
interpretation.  For $q\in L^2(\rho)$, its input mean is $\mu_q=J^*q$;
the true evolved mean is $J^*\Pop q$.  Define
\begin{equation}
  R_\eta=J(C_{00}+\eta I)^{-1}J^*
        =L_k(L_k+\eta I)^{-1}
        \quad\hbox{on }L^2(\rho).
  \label{eq:op-L2-filter}
\end{equation}
The resolvent intertwining identity
$(J^*J+\eta I)^{-1}J^*=J^*(JJ^*+\eta I)^{-1}$ proves the second equality.
Substitution into \eqref{eq:op-embedded-operators} gives the exact formula
\begin{equation}
  \Pop_{k,E,\eta}\mu_q=J^*\Pop R_\eta q.
  \label{eq:op-embedded-density}
\end{equation}
If $\mathcal M=\overline{\operatorname{Ran}J}^{\,L^2(\rho)}$, the spectral
theorem gives $R_\eta\to\Pi_{\mathcal M}$ strongly.  Thus the limit of
\eqref{eq:op-embedded-density} is $J^*\Pop\Pi_{\mathcal M}q$.
It equals the true evolved mean for $q\in\mathcal M$; equality for arbitrary
densities requires an additional invariance or identifiability condition.
Pointwise conditional-mean formulas require their own regularity assumptions
\citep{fukumizu2013}.  We do not obtain them merely from bounded kernel
diagonals.

\subsection{Bounded Lifts: What Regularization Recovers}

The covariance construction did not assume that $\Kop$ has a bounded lift
to the RKHS. The following result applies when such a lift has been proved.
For deterministic program-observable kernels, bounded pointwise composition
supplies one route. For the Kolmogorov profile kernel it remains a separate
condition. The limit below recovers the bounded lift; its interpretation
as pointwise composition requires the distinction \mbox{just established.}

\begin{Proposition}[Strong ridge limit under a bounded lift]
\label{prop:op-native-limit}
Assume $J$ is injective and there is a bounded operator
$\Kop_{\Hk}:\Hk\to\Hk$ such that
$J\Kop_{\Hk}=\Kop J$.  Then
\begin{equation}
  C_{01}=C_{00}\Kop_{\Hk},\qquad
  \Kop_{k,\eta}=S_\eta\Kop_{\Hk},\qquad
  \Pop_{k,E,\eta}=\Kop_{\Hk}^*S_\eta,
  \quad S_\eta=C_{00}(C_{00}+\eta I)^{-1}.
  \label{eq:op-native-factorization}
\end{equation}
Consequently, as $\eta\downarrow0$,
\begin{equation}
  \Kop_{k,\eta}f\longrightarrow\Kop_{\Hk}f,\qquad
  \Pop_{k,E,\eta}f\longrightarrow\Kop_{\Hk}^*f
  \quad\text{in }\Hk\text{ for each }f\in\Hk.
  \label{eq:op-strong-limits}
\end{equation}
Both operator norms are at most $\|\Kop_{\Hk}\|_{\mathrm{op}}$.
\end{Proposition}
\begin{proof}
The intertwining assumption and \eqref{eq:op-J-identities} give
$C_{01}=J^*J\Kop_{\Hk}$.  Functional calculus makes $C_{00}$ commute with
its resolvent, proving the formula for $\Kop_{k,\eta}$; taking adjoints
proves the formula for $\Pop_{k,E,\eta}$.  The filters $S_\eta$ are
contractions.  For the spectral measure $E_C$ of $C_{00}$,
\[
  \|(I-S_\eta)f\|^2
  =\int_{[0,\infty)}\left(\frac{\eta}{t+\eta}\right)^2
       d\langle E_C(t)f,f\rangle.
\]
Since $\ker C_{00}=\ker J=\{0\}$, dominated convergence makes this integral
tend to zero.  Apply this first to $\Kop_{\Hk}f$, and then use boundedness
of $\Kop_{\Hk}^*$ on $(S_\eta-I)f$.  The norm bounds follow from
\eqref{eq:op-native-factorization}.
\end{proof}

\begin{Remark}[Strong convergence is not spectral consistency]
\label{rem:op-no-norm-limit}
Take identity dynamics on an infinite-dimensional RKHS with injective $J$.
Then $\Kop_{\Hk}=I$ and $\Kop_{k,\eta}=S_\eta$.  The positive eigenvalues
$\lambda_j$ of the trace-class $C_{00}$ tend to zero, so
\[
  \|S_\eta-I\|_{\mathrm{op}}
  =\sup_j\frac{\eta}{\lambda_j+\eta}=1
  \qquad(\eta>0).
\]
Moreover, $S_\eta$ is compact and has $0$ in its spectrum, whereas
$\sigma(I)=\{1\}$.  Thus neither operator-norm convergence nor convergence
of the full spectra follows from Proposition~\ref{prop:op-native-limit}.
Finite-data spectral conclusions need further approximation, sampling, and
spectral-separation \mbox{assumptions \citep{mollenhauer2022,colbrook2024rigorous}.}
\end{Remark}

\section{Random Maps, Stochastic Semigroups, and Compact Diffusion Lifts}
\label{sec:stochastic-extension}

Randomness changes an observable by averaging its compositions with
possible state maps. Bounded deterministic composition can therefore give
a bounded stochastic Koopman operator, but two further questions remain:
whether the average is a well-defined Hilbert-space integral, and whether
a time-indexed family is strongly continuous. Smoothing is a third,
separate property. The finite random-map result below applies to general
weighted-feature RKHSs. Compiler descriptions supply one sufficient bound
for the program kernel. Explicit Fourier and reversible-diffusion examples
then identify settings in which the stronger spectral properties hold.
We write $\Kop_P$ for the pointwise Koopman action associated with the
transition law $P$.

\subsection{Averaging Bounded Compositions}

\begin{Proposition}[Finite and countable random-map bounds]
\label{prop:random-map-bound}
Let $k(x,y)=\sum_{i\in I}w_i u_i(x)\overline{u_i(y)}$ satisfy the
weighted-feature assumptions of
Proposition~\ref{prop:weighted-feature-composition}, and suppose the
features are measurable. Let $T_j:X\to X$ be measurable maps and
$\pi_j\ge0$ with $\sum_j\pi_j=1$. Suppose
$\Kop_j f=f\circ T_j$ is bounded on $\Hk$, with
$\|\Kop_j\|\le C_j$, and
\begin{equation}
 B=\sum_j\pi_j C_j<\infty.
 \label{eq:random-map-integrable-bound}
\end{equation}
Then the transition law $P(x,\cdot)=\sum_j\pi_j\delta_{T_jx}$ has a
pointwise stochastic Koopman operator on \mbox{$\Hk$ satisfying}
\begin{equation}
 (\Kop_P f)(x)=\sum_j\pi_j f(T_jx),\qquad
 \Kop_P=\sum_j\pi_j\Kop_j,\qquad
 \|\Kop_P\|\le\sum_j\pi_j\|\Kop_j\|\le B.
 \label{eq:random-map-norm-bound}
\end{equation}
The operator series converges in operator norm. In particular, the
assumptions hold when each $T_j$ has an injective feature transformation
$\gamma_j:I\to I$ with
$u_{\gamma_j(i)}=u_i\circ T_j$ and
$w_i/w_{\gamma_j(i)}\le C_j^2$. Finite mixtures require no summability
condition beyond the individual bounds.
\end{Proposition}
\begin{proof}
The feature-transformation assertion is
Proposition~\ref{prop:weighted-feature-composition}, whose coefficient
transport uses the quotient norm and permits redundant features.
Condition~\eqref{eq:random-map-integrable-bound} makes
$\sum_j\pi_j\Kop_j$ absolutely convergent in operator norm.
Evaluation at a fixed $x$ is a bounded linear functional on $\Hk$, so it
commutes with that limit and gives the pointwise expression in
\eqref{eq:random-map-norm-bound}. This expression is exactly integration
against $P(x,\cdot)$. The triangle inequality gives the displayed norm
bound. The bounded kernel diagonal also makes every RKHS function bounded
and measurable, so the scalar transition integral exists at every state.
\end{proof}

For program features, a compatible injective compiler for $T_j$ with
overhead $c_j$ gives $C_j=2^{c_j/2}$. Consequently,
\vspace{-6pt}
\begin{equation}
 \|\Kop_P\|_{\Hsol\to\Hsol}
 \le\sum_j\pi_j2^{c_j/2},
 \qquad
 c_j\le K_U(T_j)+c_0
 \quad\hbox{when the common interpreter bound holds}.
 \label{eq:stochastic-compiler-bound}
\end{equation}
This is the algorithmic specialization of an averaging argument, not a
new mechanism for boundedness. It requires the actual compilers and, for
an infinite mixture, the stated summability. A Markov operator is a
contraction in the uniform norm, but need not be a contraction in an
arbitrarily chosen RKHS norm. The upper bound in
\eqref{eq:stochastic-compiler-bound} is not asserted to be sharp.

\begin{Proposition}[Hilbert-space random-map integrals]
\label{prop:bochner-random-map}
Let $(\Omega,\mathcal F,\pi)$ be a probability space, let $X$ be a
measurable space, and let $(\omega,x)\mapsto T_\omega x$ be jointly
measurable. Let $\Hk$ have measurable functions and
$\sup_x k(x,x)\le\kappa^2<\infty$, and suppose
$\Kop_\omega f=f\circ T_\omega$ is bounded on $\Hk$ for
$\pi$-almost every $\omega$. Assume explicitly that, for every
$f\in\Hk$, the map $\omega\mapsto\Kop_\omega f$ is strongly
measurable as an $\Hk$-valued function. Suppose there is a measurable
majorant $C:\Omega\to[0,\infty)$ such that
\begin{equation}
 \|\Kop_\omega\|\le C(\omega)\quad\hbox{almost everywhere},
 \qquad \int C(\omega)\,d\pi(\omega)<\infty.
 \label{eq:bochner-composition-majorant}
\end{equation}
Then
\begin{equation}
 \Kop_P f=\int_\Omega\Kop_\omega f\,d\pi(\omega),
 \qquad
 P(x,A)=\int_\Omega\mathbf1_A(T_\omega x)\,d\pi(\omega),
 \qquad
 \|\Kop_P\|\le\int C\,d\pi
 \label{eq:bochner-stochastic-koopman}
\end{equation}
defines a bounded pointwise stochastic Koopman operator. The first
integral is a Bochner integral \mbox{in $\Hk$.}
\end{Proposition}
\begin{proof}
Strong measurability and
$\|\Kop_\omega f\|\le C(\omega)\|f\|$ give Bochner
integrability for every $f$. Its integral is linear and has the claimed
norm bound. Bounded point evaluation commutes with this integral, giving
$(\Kop_P f)(x)=\int f(T_\omega x)\,d\pi(\omega)$.
Joint measurability makes $P$ a transition kernel: the integrand is
measurable, and countable additivity follows from monotone convergence.
This proves both the pointwise formula and the \mbox{Markov interpretation.}
\end{proof}

The measurability and norm-integrability requirements are those in
Section~\ref{sec:operators}. Computability of each realization supplies
neither requirement. If the canonical kernel features are strongly measurable,
the native adjoint transports kernel means by
$\Kop_P^*m_\nu=m_{\nu P}$: test against an RKHS function and use
the pointwise transition formula. Identifying this adjoint with a density
operator still requires the reference-measure pairing of
Section~\ref{sec:operators}. Neither averaging proposition claims an
effective procedure for expectations. Such a procedure needs its own
effective integration hypotheses; availability of sample trajectories is
not used here as a deterministic error certificate. Finite mixtures of
computable maps with computable probabilities are an explicit effective
case for computable retained features.

\subsection{When Averaging Yields a Strongly Continuous Semigroup}

\begin{Proposition}[A separate continuity criterion]
\label{prop:stochastic-semigroup-continuity}
Let $(P_t)_{t\ge0}$ be transition kernels with $P_0(x,\cdot)=\delta_x$
and the Chapman--Kolmogorov identities. Suppose their pointwise Koopman
actions preserve a bounded-kernel RKHS $\Hk$ and define bounded operators
$\Kop_t$. Then $\Kop_{s+t}=\Kop_s\Kop_t$.
They form a strongly continuous semigroup if, additionally, for some
$t_0>0$,
\begin{equation}
 \sup_{0\le t\le t_0}\|\Kop_t\|<\infty,
 \qquad
 \|\Kop_tg-g\|_{\Hk}\longrightarrow0\quad(t\downarrow0)
 \quad\hbox{for every }g\hbox{ in a dense subspace }\mathcal D.
 \label{eq:stochastic-semigroup-continuity}
\end{equation}
\end{Proposition}
\begin{proof}
RKHS functions are bounded, so Fubini and Chapman--Kolmogorov identify
the two compositions pointwise. The inclusion of all intermediate
functions in $\Hk$ makes this an operator identity there. Write $M$ for
the local bound. For $g\in\mathcal D$,
\begin{equation}
 \|\Kop_tf-f\|
 \le(M+1)\|f-g\|+\|\Kop_tg-g\|\qquad(0\le t\le t_0).
 \label{eq:semigroup-dense-extension}
\end{equation}
Density proves continuity at zero for every $f$. The semigroup identity
and local boundedness then give continuity at every time.
\end{proof}

Thus a bound for each fixed time does not by itself identify a generator
domain or supply strong continuity. The next example checks these
properties directly in an \mbox{executable representation.}

\subsection{A Prefix-Coded Fourier Language for Random Translations}
\label{sec:stochastic-fourier-language}

Let $\mathbb T^d=\mathbb R^d/\mathbb Z^d$ with normalized Haar (uniform) measure,
and set $e_m(x)=\exp(2\pi i m\cdot x)$ for $m\in\mathbb Z^d$.
Dimension $d$ is fixed side information. Use the prefix code
$\mathtt0$ for the integer zero, $\mathtt{10}1^{n-1}\mathtt0$ for
$n\ge1$, and $\mathtt{11}1^{n-1}\mathtt0$ for $-n$.
Its lengths are $\ell(0)=1$ and $\ell(\pm n)=n+2$, and its Kraft sum
is one. Concatenate $d$ such words to encode $m$, with total length
$L(m)=\sum_{r=1}^d\ell(m_r)$. Append one bit selecting cosine or sine.
These programs evaluate $\cos(2\pi m\cdot x)$ or
$\sin(2\pi m\cdot x)$, both total bounded computable real features.
This is a declared restricted language; its lengths are not asserted to
be shortest descriptions.

\begin{Proposition}[Exact stochastic Fourier models with a certified tail]
\label{prop:stochastic-fourier-model}
Put $q_m=2^{-L(m)-1}$. The preceding program mixture has the real kernel
\begin{align}
 k_{\rm F}(x,y)
 &=\sum_{m\in\mathbb Z^d}q_m\{
 \cos(2\pi m\cdot x)\cos(2\pi m\cdot y)
 +\sin(2\pi m\cdot x)\sin(2\pi m\cdot y)\}\nonumber\\
 &=\sum_{m\in\mathbb Z^d}q_m e_m(x)\overline{e_m(y)},
 \qquad k_{\rm F}(x,x)=\tfrac12.
 \label{eq:prefix-fourier-kernel}
\end{align}
Its complexified RKHS has norm
$\|\sum_m a_m e_m\|^2=\sum_m|a_m|^2/q_m$.
For an integer $R\ge0$, truncate to $\|m\|_\infty\le R$. Then
\begin{equation}
 \sup_{x,y}|k_{\rm F}(x,y)-k_{{\rm F},R}(x,y)|
 =\frac12\{1-(1-2^{-R-1})^d\}
 \le\frac d2\,2^{-R-1}.
 \label{eq:prefix-fourier-certified-tail}
\end{equation}
For a random translation $x\mapsto x+a$ with law $\mu$ on
$\mathbb T^d$, the Koopman action $\Kop_\mu$ on the full restricted
space or any such finite Fourier span is
\begin{equation}
 \Kop_\mu e_m=\chi_\mu(m)e_m,
 \qquad \chi_\mu(m)=\int e^{2\pi i m\cdot a}\,d\mu(a),
 \qquad \|\Kop_\mu\|=1.
 \label{eq:random-translation-multipliers}
\end{equation}
For a finite computable mixture, these multipliers are computable finite
sums. If $\mu_t$ is the wrapped Gaussian displacement with mean $tv$
and covariance $2DtI$, $D>0$, then
\begin{equation}
 \chi_t(m)=\exp(2\pi i t m\cdot v-4\pi^2Dt\|m\|^2).
 \label{eq:heat-translation-multipliers}
\end{equation}
The operators $\Kop_{\mu_t}$ form a strongly continuous contraction
semigroup on the full restricted RKHS and are Hilbert--Schmidt, hence compact,
for $t>0$.
\end{Proposition}
\begin{proof}
The integer code is prefix free. Its positive and negative words each
have total weight $1/4$, while the zero word has weight $1/2$.
Concatenating a fixed number of self-delimiting words preserves prefix
freeness, and the final selector bit makes the program Kraft sum one.
The trigonometric identity and $q_m=q_{-m}$ give
\eqref{eq:prefix-fourier-kernel}. Haar-orthogonality of the $e_m$ gives
the stated norm, including the redundancy of the real feature programs.
The weight outside $[-R,R]$ in one integer coordinate is $2^{-R-1}$.
Product weights therefore give the exact omitted mass in
\eqref{eq:prefix-fourier-certified-tail}; it bounds the absolute kernel
tail and is attained at $x=y$.

Translation multiplies the $m$th coefficient by a unit-modulus phase,
so its composition operator is unitary on this RKHS. For each fixed $f$,
these translated functions depend continuously on $a$ in RKHS norm,
by dominated convergence of the weighted squared coefficients.
Proposition~\ref{prop:bochner-random-map} therefore applies with majorant
one. Integrating each Fourier mode gives
\eqref{eq:random-translation-multipliers}; $|\chi_\mu(m)|\le1$, and
the constant mode makes the norm equal to one. The Gaussian
characteristic function gives \eqref{eq:heat-translation-multipliers}.
Its multipliers tend to one as $t\downarrow0$, so dominated convergence
of coefficient norms proves strong continuity and the multiplier products
prove the semigroup law. In the orthonormal RKHS basis
$\sqrt{q_m}e_m$, its squared Hilbert--Schmidt norm is
\begin{equation}
 \sum_{m\in\mathbb Z^d}|\chi_t(m)|^2
 =\sum_{m\in\mathbb Z^d}e^{-8\pi^2Dt\|m\|^2}<\infty.
 \label{eq:heat-fourier-hs}
\end{equation}
\end{proof}

Every frequency box is invariant, so its finite stochastic matrix has
exactly the multipliers in \eqref{eq:random-translation-multipliers}; no
sampled eigenvalue identification is needed to define this model. Both
its kernel tail and its Gaussian multipliers have certified evaluation
procedures. A fixed compatible interpreter embeds this language into a
universal prefix language with a common overhead, scaling its kernel by
one constant. This supplies a restricted classical/program subspace, not
the Mercer decomposition of the full SGHS.

A numerical check constructs the prefix words and a two-translation mixture
in dimension two. At integer cutoff $R=3$, the restricted language uses 98
real feature programs, with finite Kraft mass $0.87890625$ and exact omitted
kernel mass $0.060546875$. A $17\times17$ Fourier quadrature reconstructs
the conditional-expectation matrix with maximum entrywise error
$2.41\times10^{-15}$. The heat semigroup identity has error below
$1.2\times10^{-16}$. In the separate 32-coordinate OU chain of
Section~\ref{sec:ou-native-example}, the finite compression has only zero
eigenvalues despite the proved infinite disk spectrum. Its smallest-singular-value
diagnostics illustrate the limits of using raw compression eigenvalues to
certify the spectrum.

Nontrivial randomness alone does not imply compactness. On $\mathbb T$,
choose translation by zero or $1/2$, each with probability $1/2$. Then
$\chi(m)=(1+(-1)^m)/2$, so infinitely many orthonormal RKHS modes have
eigenvalue one. This stochastic operator is not compact. Gaussian
smoothing, rather than stochastic averaging by itself, gives
\eqref{eq:heat-fourier-hs}.

\subsection{A Nonlinear Reversible Diffusion and Its Green-Kernel RKHS}
\label{sec:compact-circle-diffusion}

The Fourier example diagonalizes a translation-invariant stochastic law.
A broader nonlinear class is obtained by adapting the kernel to a
reversible elliptic generator. Use the angular coordinate $\theta$ on
$\mathbb S^1=\mathbb R/(2\pi\mathbb Z)$ with $d\nu=d\theta/(2\pi)$.
Fix $D>0$ and let $V$ be a smooth real periodic potential. Define
\begin{equation}
 r(\theta)=Z^{-1}e^{-V(\theta)/D},\qquad
 Z=\int e^{-V/D}\,d\nu,\qquad d\rho=r\,d\nu,
 \qquad \mathcal Lf=Df''-V'f'.
 \label{eq:circle-diffusion-law}
\end{equation}
Here $H^j_{\rm per}$ denotes periodic functions with square-integrable weak derivatives through order $j$. A weak derivative $g$ is characterized by $\int f\phi'= -\int g\phi$ for every smooth periodic test function $\phi$; this extends integration by parts to nonsmooth functions.

The associated periodic diffusion is
$d\Theta_t=-V'(\Theta_t)\,dt+\sqrt{2D}\,dW_t$ modulo $2\pi$.
For instance, $V(\theta)=\beta\cos(2\theta)$ with computable
$\beta>0$ and $D>0$ gives a computable nonlinear drift
$2\beta\sin(2\theta)$ and two potential
wells. The theorem applies to every smooth periodic $V$; it does not
assume that its eigenfunctions are explicitly known.

Differential generators can be unbounded: their domain $D(A)$ specifies the
allowed functions and boundary conditions, and their action $Af$ must lie in $L^2$. The associated
energy form can be defined on a larger domain; being closed means that this domain
is complete in the $L^2$-plus-energy norm. Spectral powers in the theorem
below act on eigenfunction coefficients: for $f=\sum_j a_j\psi_j$,
$f\in D((I+A)^{1/2})$ means $\sum_j(1+\lambda_j)|a_j|^2<\infty$.
The Green kernel is the integral kernel of the resolvent $(I+A)^{-1}$.

\begin{Theorem}[Compact diffusion action on an adapted Sobolev RKHS]
\label{thm:compact-circle-diffusion}
The nonnegative self-adjoint realization $A=-\mathcal L$ on $L^2(\rho)$
has domain $H^2_{\rm per}$ and compact resolvent. Its closed quadratic
form and form domain are
\begin{equation}
 \mathcal E(f,g)=D\int f'\overline{g'}\,d\rho,
 \qquad D(A^{1/2})=H^1_{\rm per}.
 \label{eq:circle-diffusion-form}
\end{equation}
In particular,
\begin{equation}
 \mathcal H_V=D((I+A)^{1/2})=H^1_{\rm per},\qquad
 \|f\|_{\mathcal H_V}^2=\|f\|_{L^2(\rho)}^2+\mathcal E(f,f)
 \label{eq:diffusion-adapted-h1}
\end{equation}
is an RKHS of continuous pointwise representatives, with continuous
bounded Green kernel $k_V$. Its integral operator relative to $\rho$ is
$(I+A)^{-1}$. If $0=\lambda_0<\lambda_1\le\lambda_2\le\cdots$ are
the eigenvalues of $A$, with multiplicities, and
$(\psi_j)_{j\ge0}$ is an orthonormal eigenbasis in $L^2(\rho)$, then
\begin{equation}
 k_V(\theta,\theta')=\sum_{j\ge0}
 \frac{\psi_j(\theta)\overline{\psi_j(\theta')}}{1+\lambda_j}.
 \label{eq:diffusion-green-kernel}
\end{equation}
Let $r_{\min}=\min r>0$, $r_{\max}=\max r$, and
$\mu_0=0$, $\mu_j=\lceil j/2\rceil^2$ for $j\ge1$. Then
\begin{equation}
 D\frac{r_{\min}}{r_{\max}}\mu_j
 \le\lambda_j\le
 D\frac{r_{\max}}{r_{\min}}\mu_j.
 \label{eq:diffusion-minmax-growth}
\end{equation}
The stochastic Koopman semigroup $\Kop_t=e^{-tA}$ is reversible
and stationary on $L^2(\rho)$. It is also a strongly continuous
self-adjoint contraction semigroup on $\mathcal H_V$, with
\begin{equation}
 \Kop_t\frac{\psi_j}{\sqrt{1+\lambda_j}}
 =e^{-t\lambda_j}\frac{\psi_j}{\sqrt{1+\lambda_j}},\qquad
 \|\Kop_t\|_{\mathcal H_V}=1,
 \qquad
 \|\Kop_t\|_{\mathrm{HS}(\mathcal H_V)}^2
 =\sum_{j\ge0}e^{-2t\lambda_j}<\infty\quad(t>0).
 \label{eq:compact-diffusion-rkhs-spectrum}
\end{equation}
Thus the diffusion has an infinite-dimensional compact RKHS lift at
every positive time.
\end{Theorem}
\begin{proof}
The positive smooth density $r$ is bounded above and below. Consequently,
the norm in \eqref{eq:diffusion-adapted-h1} is equivalent to the usual
periodic $H^1$ norm, and the form is closed. For smooth periodic $f,g$,
integration by parts and $Dr'=-V'r$ give
$\langle-\mathcal Lf,g\rangle_{L^2(\rho)}=\mathcal E(f,g)$.
More explicitly, the Riesz theorem applied to the inner product
$b(f,g)=\langle f,g\rangle_\rho+\mathcal E(f,g)$ gives, for every
$h\in L^2(\rho)$, a unique $u\in H^1_{\rm per}$ satisfying
$b(u,g)=\langle h,g\rangle_\rho$ for all $g\in H^1_{\rm per}$.
The resulting operator $R:h\mapsto u$ is positive self-adjoint on
$L^2(\rho)$ and equals $(I+A)^{-1}$ for the form realization of $A$.
Its range is bounded in $H^1$ on bounded $L^2$ sets. The periodic Rellich
embedding $H^1\hookrightarrow L^2$ is compact: the high-frequency
Fourier tails of an $H^1$-bounded set tend uniformly to zero in $L^2$,
while every fixed Fourier cutoff has finite-dimensional range.
Equivalence of the weighted norms therefore makes $R$ compact.
The weak equation gives
$Du''=u+V'u'-h$ in distributions, so $u\in H^2_{\rm per}$.
Conversely $H^2_{\rm per}$ functions satisfy the form identity with
$-\mathcal L u\in L^2$, identifying the operator domain. The
self-adjoint form construction gives
$D(A^{1/2})=H^1_{\rm per}$ and the norm identity above. Zero form
energy forces a function to be constant, so the zero eigenvalue is simple.

The min--max characterization uses the Rayleigh quotient
$D\int|f'|^2r\,d\nu/\int|f|^2r\,d\nu$ on the common domain $H^1$.
It lies between $D r_{\min}/r_{\max}$ and
$D r_{\max}/r_{\min}$ times the unweighted quotient.
The periodic Laplacian has the ordered eigenvalues $\mu_j$, proving
\eqref{eq:diffusion-minmax-growth}. This also proves
$\lambda_j\asymp j^2$ for $j\ge1$ without assuming a closed-form
eigenbasis for $V$.

One-dimensional Sobolev estimates give
$\sup_\theta|f(\theta)|\le C\|f\|_{\mathcal H_V}$ and
$|f(\theta)-f(\theta')|\le C|\theta-\theta'|^{1/2}
\|f\|_{\mathcal H_V}$ along the shorter arc, with constants independent
of $f$. Thus point evaluation is bounded, and its representing sections
depend continuously on the evaluation point in $\mathcal H_V$ norm.
Their reproducing kernel is jointly continuous and has bounded diagonal.
Testing the weak equation against an evaluation section gives
$Rh(\theta)=\int k_V(\theta,\theta')h(\theta')\,d\rho(\theta')$.
The spectral theorem and the continuous-kernel Mercer expansion on this
compact full-support space give \eqref{eq:diffusion-green-kernel}; its
RKHS is precisely the form space in
\eqref{eq:diffusion-adapted-h1}.

For completeness, the form defines a Markov semigroup. If $h\ge0$, test
the equation for $(I+sA)^{-1}h$, $s>0$, against its negative part.
Both terms on the left are nonpositive and the right is nonnegative,
forcing the negative part to vanish. The resolvent therefore preserves
positivity; it preserves constants because $A1=0$, and is a contraction
on bounded real functions by comparison with constants. The Euler limit
$(I+tA/n)^{-n}\to e^{-tA}$ gives the same properties to $\Kop_t$.
Self-adjointness and preservation of constants imply invariance of $\rho$.
For $t>0$, the spectral estimate
$\sup_{\lambda\ge0}(1+\lambda)e^{-2t\lambda}<\infty$ maps
$L^2(\rho)$ into $H^1$, so bounded continuous functions are sent to
continuous functions. Positivity and the constant bound hold pointwise,
since $\rho$ has full support. Strong continuity in $H^1$ follows from
the coefficient formula below, and its uniform embedding, together with
density of smooth functions in $C(\mathbb S^1)$, gives the Feller
property. Hence these operators have transition kernels. Their generator
on smooth functions is $\mathcal L$; repeated use of the elliptic domain
identity makes its positive-time solutions smooth. Equivalently these
operators are the semigroup of the periodic SDE associated with
\eqref{eq:circle-diffusion-law}. This identification
also follows by applying It\^o's formula to the smooth backward equation;
the smooth periodic coefficients give the unique diffusion law.

Finally $h_j=\psi_j/\sqrt{1+\lambda_j}$ is an orthonormal basis of
$\mathcal H_V$. In these coordinates $\Kop_t$ is diagonal with
real multipliers $e^{-t\lambda_j}\in(0,1]$. Dominated convergence of
the squared coefficients proves strong continuity. The constant mode
gives norm one, and \eqref{eq:diffusion-minmax-growth} makes the
Hilbert--Schmidt series in
\eqref{eq:compact-diffusion-rkhs-spectrum} converge for every $t>0$.
\end{proof}

This compact lift lives in an adapted classical Green-kernel space.
Diffusion damps every nonconstant mode and is not an $L^2(\rho)$
isometry, so the deterministic compactness obstruction does not apply.
Neither universal SGHS compactness nor norm equivalence with
$\mathcal H_V$ follows. Computable $\beta,D>0$ in
$V(\theta)=\beta\cos(2\theta)$ specify the drift and invariant density;
the proof supplies no algorithm for the eigenfunctions or uniform
pointwise spectral tails in \eqref{eq:diffusion-green-kernel}.
Certified spectral computation requires additional numerical analysis.

\section{Classical Operator Results Recovered Through Mercer Structure}
\label{sec:spectral-recovery}

The Kolmogorov RKHS and SGHS extend the choice of observable geometry while
retaining the operator constructions of classical RKHS theory.  Particular
Mercer structures make that continuity exact: bounded lifts of Koopman
dynamics are characterized by a weighted matrix condition, aligned modes
reproduce familiar ridge filters, and equivalence to a classical kernel
transfers its bounded lifts.  These are conditional reductions.  Program weights alone do not
establish the hypotheses, and a finite surrogate can satisfy a condition
that the unrestricted universal kernel does not.

Table~\ref{tab:spectral-reductions} summarizes the conditions for the classical spectral reductions above.

\begin{table}[H]
\small
\caption{Conditional
 reductions to classical RKHS operator results.
Every condition is about the declared kernel and dynamics together;
algorithmic weights do not establish it automatically.}
\label{tab:spectral-reductions}

\renewcommand{\arraystretch}{1.2}
\begin{tabular}{p{0.31\textwidth}p{0.63\textwidth}}
\toprule
\textbf{Spectral Structure} & \textbf{Classical Result Recovered}\\
\midrule
Equal Mercer data & Isometric RKHS images in $L^2$ and corresponding
population operators; identical empirical constructions with pointwise kernel equality.\\ \midrule
Comparable eigenvalues in a common basis & The same RKHS images in $L^2$ with
equivalent norms and similar bounded lifts; ridge estimators may differ.\\ \midrule
A reducing common dynamics basis & Diagonal Koopman and density-transfer
modes, with the explicit Mercer ridge filter.\\ \midrule
A finite invariant feature block & Exact noiseless EDMD under full design
rank, and fixed-block consistency under a moment law of large numbers.\\ \midrule
A compact weighted operator matrix & Operator-norm convergence of two-sided
cutoffs and recovery of isolated nonzero spectral clusters.\\
\bottomrule
\end{tabular}

\end{table}

The coordinate interpretation is useful before reading the proofs. Mercer
modes are orthogonal directions in $L^2(\rho)$, while their positive
eigenvalues determine the cost of those directions in the RKHS. A small
eigenvalue makes its direction expensive. The question is whether evolution
mixes inexpensive and expensive directions in a way that preserves a uniform
norm bound. The weighted matrix below expresses exactly that question;
the operator terminology is collected in Section~\ref{sec:preliminaries}.

Here a bounded lift means Definition~\ref{def:op-bounded-lift}. It agrees
with pointwise native composition under
Proposition~\ref{prop:op-pointwise-lift}, but injectivity of $J$ alone does
not establish that interpretation. Equal Mercer data likewise identify the
RKHS images in $L^2$; identifying pointwise functions requires coherent
representatives.

\subsection{The Mercer Matrix of a Bounded Koopman Lift}

Use the stationary setting of Section~\ref{sec:operators}, with
$k\in\{k_K,k_S\}$ and injective $J:\Hk\to L^2(\rho)$.  Put
$\mathcal M=\overline{\Ran J}^{\,L^2(\rho)}$.
The same statements apply to the descriptor-weighted Kolmogorov and
Solomonoff kernels of Section~\ref{sec:descriptor-bridge} when they meet
these assumptions; those are the continuous Kolmogorov constructions used
in the examples below.
The positive eigenpairs of $L_k=JJ^*$ are denoted by
$(\sigma_j,e_j)$, where the $e_j$ form an orthonormal basis of
$\mathcal M$.  Sums are finite when the rank is finite.  Define
\begin{equation}
  h_j=\sigma_j^{-1/2}J^*e_j,
  \qquad Jh_j=\sqrt{\sigma_j}\,e_j.
  \label{eq:spectral-native-basis}
\end{equation}
These are an orthonormal basis of $\Hk$: orthogonality follows from
$JJ^*e_j=\sigma_je_j$, and a vector orthogonal to all $h_j$ has $Jf=0$.
Consequently, when $f\in\mathcal M$ is identified with an \mbox{RKHS element,}
\begin{equation}
  f\in J\Hk\quad\Longleftrightarrow\quad
  \sum_j\frac{|\langle e_j,f\rangle_{L^2}|^2}{\sigma_j}<\infty,
  \qquad
  \|J^{-1}f\|_{\Hk}^2
  =\sum_j\frac{|\langle e_j,f\rangle_{L^2}|^2}{\sigma_j}.
  \label{eq:spectral-membership}
\end{equation}
All following coefficient formulas are on the complexifications.  No
pointwise Mercer convergence is needed for them.

\begin{Proposition}[Weighted Mercer criterion]
\label{prop:spectral-weighted-criterion}
Suppose $\Kop\mathcal M\subseteq\mathcal M$ and set
$B_{ij}=\langle\Kop e_j,e_i\rangle_{L^2(\rho)}$.
There is a bounded lift $\Kop_{\Hk}$ satisfying
$J\Kop_{\Hk}=\Kop J$ if and only if the matrix
\begin{equation}
  A_{ij}=\sqrt{\frac{\sigma_j}{\sigma_i}}\,B_{ij}
  \label{eq:spectral-weighted-matrix}
\end{equation}
defines a bounded operator on $\ell^2$.  In that case $A$ is the matrix
of $\Kop_{\Hk}$ in the basis $(h_j)$, and their operator norms agree.
Here boundedness of the matrix means that its action on every finitely
supported sequence belongs to $\ell^2$ and has a uniform $\ell^2$ bound.
\end{Proposition}
\begin{proof}
If the bounded lift exists, expand $\Kop_{\Hk}h_j$ in the basis
$(h_i)$ and apply $J$.  Comparing its $e_i$ coefficient with that of
$\Kop Jh_j=\sqrt{\sigma_j}\Kop e_j$ gives
\eqref{eq:spectral-weighted-matrix}.  Conversely, a bounded $A$ defines
an operator on $\Hk$ through its orthonormal basis.  The same coefficient
calculation proves the intertwining identity on finite sums.  Boundedness
of $J$, $\Kop$, and $A$ extends it to all of $\Hk$.  The basis map is
unitary, proving equality of norms.
\end{proof}

This is a weighted similarity calculation, not a bounded similarity between
$L^2$ and $\Hk$: the diagonal map with entries $\sqrt{\sigma_j}$ usually
has an unbounded inverse.  A bounded $L^2$ Koopman operator can therefore
fail the criterion.  If $J\Hk$ is preserved, the proof identifies the
unique lift; invariance of the larger closed space $\mathcal M$ alone
does not imply preservation of $J\Hk$.

The distinction between density transfer and the RKHS Hilbert adjoint is
also visible in these coordinates.  Suppose $\mathcal M$ reduces $\Kop$,
meaning it is invariant under both $\Kop$ and $\Pop=\Kop^*$.
The $L^2$ matrix of $\Pop|_{\mathcal M}$ is $B^*$, whereas
\begin{equation}
  (\Kop_{\Hk}^*)_{ij}
       =\sqrt{\frac{\sigma_i}{\sigma_j}}\,\overline{B_{ji}},
  \qquad
  (\Pop_{\Hk})_{ij}
       =\sqrt{\frac{\sigma_j}{\sigma_i}}\,\overline{B_{ji}}.
  \label{eq:spectral-two-adjoints}
\end{equation}
The second formula defines a bounded density-transfer lift only when
that weighted matrix is bounded.  Without the reducing assumption,
$B^*$ represents the compression of $\Pop$ to $\mathcal M$ and may omit
an output component. Thus a bounded Koopman lift and its bounded Hilbert
adjoint do not by themselves provide a bounded lift of density transfer.

\subsection{Commuting Kernels, Classical Modes, and Finite EDMD Blocks}

\begin{Proposition}[Reduction under Mercer commutation]
\label{prop:spectral-commuting}
If $\Kop L_k=L_k\Kop$ on $L^2(\rho)$, then $\mathcal M$ reduces
$\Kop$, both Koopman and density-transfer lifts are bounded contractions,
and
\begin{equation}
  \Kop_{\Hk}\simeq\Kop|_{\mathcal M},\qquad
  \Pop_{\Hk}=\Kop_{\Hk}^*.
  \label{eq:spectral-commuting-equivalence}
\end{equation}
The equivalence is unitary through the coefficient bases, rather than
through the inclusion $J$.  If a common orthonormal basis can be chosen
with $\Kop e_j=\lambda_je_j$, then all four regularized operators have
the corresponding modes $h_j$, with eigenvalues
\begin{equation}
  \lambda_j\frac{\sigma_j}{\sigma_j+\eta}
    \quad\text{for both Koopman forms},\qquad
  \overline{\lambda_j}\frac{\sigma_j}{\sigma_j+\eta}
    \quad\text{for both Perron--Frobenius forms}.
  \label{eq:spectral-aligned-ridge}
\end{equation}
\end{Proposition}
\begin{proof}
Taking adjoints of the commutation relation shows that $\Kop^*$ also
commutes with $L_k$.  Both operators preserve its null space and each
positive eigenspace, so $\mathcal M$ is reducing.  Moreover,
$(\sigma_i-\sigma_j)B_{ij}=0$.
Every nonzero entry of \eqref{eq:spectral-weighted-matrix} therefore has
$\sigma_i=\sigma_j$, so $A=B$.  The same holds for $B^*$, proving
\eqref{eq:spectral-commuting-equivalence} and the contraction claims.
The covariance in the $h_j$ basis has diagonal entries $\sigma_j$.
Commutation thus makes each regularized operator its corresponding lift
multiplied by the diagonal filter $\sigma_j/(\sigma_j+\eta)$.
This proves \eqref{eq:spectral-aligned-ridge} when the common basis
diagonalizes $\Kop$.
\end{proof}

Commutation always produces invariant finite-dimensional Mercer
eigenspaces, but need not diagonalize a nonnormal action inside a repeated
Mercer eigenspace.  A common orthonormal eigenbasis exists, for example,
when the restriction of $\Kop$ to every positive Mercer eigenspace is
normal.  A simple positive Mercer spectrum is another sufficient case.
Without that extra condition, the conclusion is a collection of finite
matrix blocks with a scalar ridge filter on each block.
In particular, if the dynamics is invertible and measure preserving and
$\mathcal M=L^2(\rho)$, its Koopman operator is unitary.  Commutation
with the injective compact Mercer operator then decomposes it into
finite-dimensional unitary blocks, so it has pure point spectrum.
The commutation hypothesis therefore excludes a full-space continuous
spectral component in this setting.

The finite-block statement also explains ordinary EDMD recovery.  Let
\[
  V_R=\operatorname{span}\{h_1,\ldots,h_R\}
\]
be invariant under the bounded Koopman lift, with matrix $A_R$, and put
$D_R=\operatorname{diag}(\sigma_1,\ldots,\sigma_R)$.
The population covariance and cross-covariance on this block are
$D_R$ and $D_RA_R$, respectively.  Its ridge EDMD matrix is therefore
\begin{equation}
  A_{R,\eta}=(D_R+\eta I)^{-1}D_RA_R,
  \qquad
  \|A_{R,\eta}-A_R\|_{\op}
  \le\frac{\eta}{\sigma_{\min,R}+\eta}\|A_R\|_{\op},
  \label{eq:spectral-finite-block}
\end{equation}
where $\sigma_{\min,R}=\min_{j\le R}\sigma_j>0$.
This follows by subtracting $A_R$ and taking the diagonal-filter norm.
Thus a fixed invariant block is recovered as $\eta\downarrow0$;
letting $R$ grow requires controlling its increasingly small Mercer
values as well as the approximation error.

For noiseless deterministic pairs, define the design matrices
$X_{ij}=h_j(x_i)$ and \mbox{$Y_{ij}=h_j(y_i)$}.  If the invariance identities
hold at the sampled states, then $Y=XA_R$.  Hence full column rank of
$X$ gives exact unregularized EDMD recovery,
$(X^*X)^{-1}X^*Y=A_R$; ridge has the same form as
\eqref{eq:spectral-finite-block} with $D_R$ replaced by $X^*X/n$.
For stochastic transitions this finite-sample identity is replaced by a
conditional-mean identity.  For independent stationary pairs and fixed
$R$, bounded RKHS features give a strong law for the sample covariance
and cross-covariance.  They converge to $D_R$ and $D_RA_R$.
Since $D_R$ is positive definite, matrix inversion is continuous there,
so any $\eta_n\downarrow0$ yields convergence to $A_R$ in matrix norm.
These are the familiar finite-dictionary EDMD conclusions
\citep{williams2015edmd,williams2015kernel,klus2020}; the kernel enters
through the feature costs and conditioning.  They do not establish
identification of a preferred mode inside a degenerate eigenspace.
Statistical error bounds for Mercer-based Koopman approximation additionally
require the sampling and invariance assumptions in their respective
theorems \citep{philipp2023error}; no such rate is inferred from
\eqref{eq:spectral-finite-block} alone.

\subsection{Smoothing and Justified Spectral Truncations}

\begin{Proposition}[A weighted smoothing condition]
\label{prop:spectral-compact}
Assume $\Kop\mathcal M\subseteq\mathcal M$.  If
\begin{equation}
  \sum_{i,j}\frac{\sigma_j}{\sigma_i}|B_{ij}|^2<\infty,
  \label{eq:spectral-HS-condition}
\end{equation}
then the Koopman lift exists and is Hilbert--Schmidt.
Let $Q_R$ be the RKHS orthogonal projection onto the first $R$ functions
$h_j$, and extend $Q_R\Kop_{\Hk}Q_R$ by zero off that subspace.  Then
\begin{equation}
  \|\Kop_{\Hk}-Q_R\Kop_{\Hk}Q_R\|_{\op}^2
  \le
  \sum_{\substack{i,j:\,i>R\ {\rm or}\ j>R}}
       \frac{\sigma_j}{\sigma_i}|B_{ij}|^2
  \longrightarrow0.
  \label{eq:spectral-HS-tail}
\end{equation}
More generally, compactness of $\Kop_{\Hk}$ suffices for operator-norm
convergence of these two-sided truncations.
\end{Proposition}
\begin{proof}
The sum in \eqref{eq:spectral-HS-condition} is exactly the squared
Hilbert--Schmidt norm of the matrix $A$ in
\eqref{eq:spectral-weighted-matrix}.  A square-summable matrix defines a
bounded Hilbert--Schmidt operator, so
Proposition~\ref{prop:spectral-weighted-criterion} applies.  Removing
the leading $R\times R$ block leaves the displayed Hilbert--Schmidt
tail, which bounds the operator norm.  For the more general statement,
strong convergence $Q_R\to I$ is uniform on the image of the unit ball
under a compact operator.  Thus
$\|(I-Q_R)\Kop_{\Hk}\|_{\op}\to0$.  Applying the same fact to the
compact adjoint gives $\|\Kop_{\Hk}(I-Q_R)\|_{\op}\to0$.
The decomposition into these two errors proves the claim.
\end{proof}

Consequently, for a compact lift each isolated nonzero
eigenvalue is recovered by these truncations with its algebraic
multiplicity.  To see the relevant qualification, choose a contour
enclosing that eigenvalue and no other spectrum.  Norm convergence and
the resolvent identity give uniform convergence of resolvents on the
contour and hence of the Riesz projections, as in
\eqref{eq:empirical-cluster-bound}.  The limiting projection has finite
rank, and projections within norm less than one have the same rank.
Contours of decreasing radius give convergence of the enclosed
eigenvalues.  The corresponding claims require the analogous weighted
condition for a density-transfer lift; compactness of the Koopman lift
guarantees compactness of its Hilbert adjoint, but does not establish a
bounded lift of density transfer.

The weighting in \eqref{eq:spectral-HS-condition} matters.  Rapid decay
of the kernel eigenvalues alone does not imply smoothing of the dynamics:
identity dynamics has $A=I$ for every Mercer spectrum.  Its finite
orthogonal truncations stay distance one from $I$ in operator norm.
Likewise, nonnormal finite sections need resolvent control before small
matrix error can be read as small spectral error
\citep{colbrook2023resdmd,colbrook2024rigorous}.

There is a stronger restriction in the stationary deterministic setting.

\begin{Proposition}[A compact deterministic lift has finite dimension]
\label{prop:spectral-deterministic-noncompact}
Let $T$ preserve a probability measure $\rho$, let
$J:\mathcal H\to L^2(\rho)$ be bounded and injective, and suppose a bounded
operator $A$ satisfies $JA=\Kop J$, where $\Kop f=f\circ T$ on $L^2(\rho)$.
If $A$ is compact, then $\mathcal H$ is finite dimensional.
\end{Proposition}
\begin{proof}
Work on the complexifications. Since $T$ preserves $\rho$, $\Kop$ is an
isometry, even when $T$ is not invertible. If $Af=\lambda f$ with $f\ne0$,
then $Jf\ne0$ and
$|\lambda|\|Jf\|=\|\Kop Jf\|=\|Jf\|$; hence $|\lambda|=1$.
For compact $A$, every nonzero spectral value is an eigenvalue. There
are only finitely many on the unit circle, each with a finite-dimensional
generalized eigenspace. The associated Riesz projections give a
finite-dimensional invariant subspace $E$ and a closed invariant complement
$F$ on which the spectrum is contained in $\{0\}$. If there are no nonzero
spectral values, take $E=\{0\}$ and $F=\mathcal H$.
The spectral-radius formula gives $\|(A|_F)^n\|\to0$. For $f\in F$,
\[
  \|Jf\|_{L^2}=\|\Kop^nJf\|_{L^2}
      =\|JA^nf\|_{L^2}
      \le\|J\|\,\|(A|_F)^n\|\,\|f\|\longrightarrow0.
\]
Injectivity forces $F=\{0\}$, so $\mathcal H=E$ is finite dimensional.
\end{proof}
Consequently Proposition~\ref{prop:spectral-compact} cannot provide compact
cutoff recovery for an infinite-dimensional stationary deterministic
Koopman lift with injective inclusion. Deterministic examples can still
have exact invariant modes and finite blocks. The compact recovery route
instead applies to settings such as the stochastic heat transition below,
where smoothing is compatible with stationarity.

\subsection{Reduction to a Classical Reference Kernel}

\begin{Proposition}[Equivalent Mercer norms and operator similarity]
\label{prop:spectral-reference-equivalence}
Let a reference kernel $k_0$ and the chosen algorithmic kernel $k$ have
injective inclusions into the same $L^2(\rho)$ and the same positive
spectral subspace $\mathcal M$.  Suppose their integral operators have
a common orthonormal basis $(e_j)$, with positive eigenvalues
$\tau_j$ and $\sigma_j$, and constants $0<c\le C<\infty$ such that
\begin{equation}
  c\tau_j\le\sigma_j\le C\tau_j\qquad\text{for every }j.
  \label{eq:spectral-reference-comparison}
\end{equation}
Their RKHS images in $L^2(\rho)$ coincide.  The identification
$S:\mathcal H_{k_0}\to\Hk$ of the same $L^2$ functions is bounded and
invertible, and
\begin{equation}
  C^{-1}\|f\|_{\mathcal H_{k_0}}^2
  \le\|Sf\|_{\Hk}^2
  \le c^{-1}\|f\|_{\mathcal H_{k_0}}^2.
  \label{eq:spectral-equivalent-norms}
\end{equation}
If the reference space has a bounded Koopman lift, then
\begin{equation}
  \Kop_{\Hk}=S\Kop_{\mathcal H_{k_0}}S^{-1},\qquad
  \|\Kop_{\Hk}\|_{\op}
       \le\sqrt{C/c}\,\|\Kop_{\mathcal H_{k_0}}\|_{\op},
  \quad
  \sigma(\Kop_{\Hk})=\sigma(\Kop_{\mathcal H_{k_0}}).
  \label{eq:spectral-reference-similarity}
\end{equation}
The same statement holds for a bounded density-transfer lift, when it
exists on the reference space.
\end{Proposition}
\begin{proof}
Apply \eqref{eq:spectral-membership} to both kernels.  The inequalities
on the positive eigenvalues give equal weighted coefficient domains and
\eqref{eq:spectral-equivalent-norms}.  The candidate in
\eqref{eq:spectral-reference-similarity} intertwines with the same
$L^2$ dynamics, because $J S=J_0$; it is thus the unique bounded lift.
The norm bound follows from $\|S\|\le c^{-1/2}$ and
$\|S^{-1}\|\le C^{1/2}$.  Finally,
$zI-\Kop_{\Hk}=S(zI-\Kop_{\mathcal H_{k_0}})S^{-1}$, so the two
resolvents exist for exactly the same $z$.  The density-transfer proof
uses the same argument with $\Pop$.
\end{proof}

For pointwise identification of these RKHSs, the Mercer eigenfunctions
must also have coherent representatives.  Continuous kernels on a compact
space with full-support $\rho$ provide one standard setting.  The
proposition itself identifies the injective RKHS images in $L^2$.
When $\sigma_j=\tau_j$ for every $j$, this is an isometric reduction:
the population covariance and regularized operator constructions agree.
With pointwise Mercer equality the kernels, Gram matrices, and empirical
operators agree as well.  Comparability gives the bounded similarity of
bounded lifts, but not identical ridge estimators at a fixed $\eta$.
For deterministic dynamics, pointwise composition follows under
Proposition~\ref{prop:op-pointwise-lift}; equality of $L^2$ images alone
cannot supply it.

A concrete classical reference is the periodic Sobolev kernel on the
angular torus $(\mathbb R/(2\pi\mathbb Z))^d$ with normalized Haar measure,
\begin{equation}
  k_0(x,y)=\sum_{m\in\mathbb Z^d}
       (1+|m|^2)^{-s}e^{im\cdot(x-y)},\qquad s>d/2.
  \label{eq:spectral-sobolev-kernel}
\end{equation}
The weights are summable, so this is a bounded continuous kernel; its
real RKHS is the periodic Sobolev space $H^s$ by the Fourier norm
\eqref{eq:spectral-membership}.  If a descriptor-weighted Kolmogorov kernel
or a specified program kernel on this domain has the same Fourier
eigenfunctions and weights comparable to these, the proposition recovers
the bounded lifts and their spectra on $H^s$. For continuous deterministic
maps the full-support setting also identifies pointwise composition.
For an infinite uniformly computable list of distinct Fourier descriptors,
Remark~\ref{rem:descriptor-short-indices} rules out coefficientwise
comparability with computable positive summable Sobolev weights.
Thus the usual effective descriptor list gives one-sided inclusion, not
this two-sided classical reduction.  The restricted program construction
in Section~\ref{sec:classical-embedding} gives a constructive equivalent
kernel for the bounded Fourier expansion.  Finite descriptor families also
give finite-dimensional reductions; uniform comparability in an infinite
family is a separate requirement.
For example, rotation by $a$ has modes $e^{im\cdot x}$ and eigenvalues
$e^{im\cdot a}$, with density-transfer eigenvalues $e^{-im\cdot a}$.
It commutes with the Mercer operator, and the native action is unitary.
The heat transition with generator $\Delta$ instead has eigenvalues
$e^{-t|m|^2}$ at lag $t>0$.  Its bounded lift is Hilbert--Schmidt
because $\sum_m e^{-2t|m|^2}<\infty$, and its Fourier cutoffs converge
in operator norm.  These two examples separate exact mode recovery
from compact spectral approximation within the same RKHS geometry.

For a fixed Gaussian kernel, domain, bandwidth, and measure, take its
actual Mercer pairs as the reference $(\tau_j,e_j)$ instead.  Exact
matching or uniform comparability then gives the corresponding reduction
or norm-equivalence conclusion.  This is a conditional statement about
the entire spectrum and eigenfunctions, not a claim that Solomonoff
weights generate Gaussian Mercer values.  The hypotheses can fail for
an unrestricted universal dictionary because it contains observables
outside the classical reference space.  Likewise, a profile kernel on
finite symbolic codes needs an explicit extension before the continuous
torus example applies; a finite-resolution analogue has a finite
spectrum and different uniform-in-resolution questions.

Finally, one-sided kernel domination gives only a continuous RKHS
embedding.  It does not give the bounded inverse $S^{-1}$ used above,
nor does it imply equality of the spectra of the bounded lifts.  The converse construction
in Section~\ref{sec:classical-embedding} places suitable classical
feature kernels inside the SGHS and exhibits strict extension.  Together,
the two directions explain precisely when classical theory is recovered
and when the algorithmic observable space is genuinely larger.

\section{Classical Kernels Inside the Program Geometry}
\label{sec:classical-embedding}

The comparison can also be made in the opposite direction: a classical kernel
with an effective bounded-feature expansion can be realized, up to equivalent
weights, by a restricted program mixture.  A universal program kernel then
contains that mixture.  This gives a sufficient condition for inclusion of a
classical RKHS in the SGHS.  It does not identify the two spaces or their
operator spectra.

\begin{Theorem}[Embedding a classical bounded-feature kernel]
\label{thm:classical-program-embedding}
Let
\begin{equation}
  k_0(x,y)=\sum_{j\ge0}a_jv_j(x)v_j(y),
  \qquad a_j>0,\quad |v_j(x)|\le1,
  \label{eq:classical-effective-expansion}
\end{equation}
where the $a_j$ are uniformly computable real numbers, the $v_j$ are uniformly
total computable on the fixed represented space, and a rational number
$A>0$ is supplied with $\sum_j a_j\le A$.  Suppose the universal machine has
a fixed injective prefix interpreter for the feature evaluator constructed
below, with overhead $d$, and its valid-program family contains the resulting
programs.  There is a restricted program kernel $k_{\mathrm R}$ such that
\begin{equation}
  \frac{2^{-d}}{8A}k_0
  \preceq k_{\mathrm R}
  \preceq \frac{2^{-d}}{2A}k_0,
  \qquad k_{\mathrm R}\preceq k_{\mathrm S}.
  \label{eq:classical-program-comparison}
\end{equation}
Consequently
\begin{equation}
  \mathcal H_{k_0}=\mathcal H_{k_{\mathrm R}}
       \subseteq\Hsol,
  \qquad
  \|f\|_{\Hsol}^2
       \le 8A\,2^d\|f\|_{\mathcal H_{k_0}}^2.
  \label{eq:classical-sghs-inclusion}
\end{equation}
The equality denotes equality of function classes with equivalent norms.
\end{Theorem}
\begin{proof}
Because each $a_j$ is positive and uniformly computable, one can effectively
find a positive rational $q_j$ with $a_j/2<q_j\le a_j$.  For example, refine
a rational enclosure until its positive lower endpoint exceeds half its upper
endpoint.  Choose the largest dyadic number $b_j=2^{-\ell_j}$ not exceeding
$q_j/(2A)$.  Then
\begin{equation}
  \frac{a_j}{8A}<b_j\le\frac{a_j}{2A},
  \qquad \sum_j2^{-\ell_j}\le\frac12.
  \label{eq:effective-dyadic-weights}
\end{equation}
The integers $\ell_j$ are uniformly computable.  The constructive Kraft
theorem supplies distinct prefix-free words $p_j$ of these lengths
\citep{li2019}.  An auxiliary machine recognizes a valid $p_j$ by enumerating
the code construction and then evaluates $v_j$ on the state input at the
requested precision.  It is total as a feature evaluator for each valid code;
it need not halt on invalid codes.  Uniform computability of the $v_j$ makes
this a single interpreter.

Compiling the auxiliary machine into the fixed reference machine gives
distinct eligible programs of length $d+\ell_j$.  Their restricted kernel is
\begin{equation}
  k_{\mathrm R}(x,y)=2^{-d}\sum_jb_jv_j(x)v_j(y).
  \label{eq:restricted-classical-program-kernel}
\end{equation}
The coefficient inequalities in \eqref{eq:effective-dyadic-weights} give the
first two kernel inequalities in \eqref{eq:classical-program-comparison}.
The unrestricted program kernel contains this subseries, and all its remaining
terms are positive semidefinite.  RKHS domination, or the quotient norm in
Proposition~\ref{prop:quotient}, gives the asserted function-class equality and
continuous inclusion.
\end{proof}

If the classical weights already have the form $a_j=2^{-\ell_j}$ with
computable lengths and $\sum_j2^{-\ell_j}\le1$, the same construction gives
$k_{\mathrm R}=2^{-d}k_0$ exactly.  For general weights, the factor bounds
above are sufficient; computing their exact sum is unnecessary because the
known bound $A$ supplies the Kraft budget.  In particular,
\begin{equation}
  2A\,2^d\|f\|_{\mathcal H_{k_0}}^2
  \le\|f\|_{\mathcal H_{k_{\mathrm R}}}^2
  \le8A\,2^d\|f\|_{\mathcal H_{k_0}}^2.
  \label{eq:restricted-classical-norm-equivalence}
\end{equation}

The theorem covers Mercer expansions when the eigenfunctions can be
effectively normalized to bounded computable atoms and their rescaled weights
have a known summable upper bound.  Those are assumptions on the expansion;
they are not inferred solely from computability of kernel evaluations.  The
constructed restricted family is effectively described, even though enumerating
every eligible program in the universal family remains impossible in general.
Nor does the argument apply the finite-output coding theorem to semantic
equivalence classes of functions.  It constructs actual prefix programs and
retains their multiplicity.

\paragraph{Inclusion in a Kolmogorov descriptor space.}%

Suppose a uniformly computable list of distinct finite descriptors $d_j$
labels the same atoms $v_j$, and the descriptor kernel contains all these
indices.  A prefix machine can decode the constructed word $p_j$ and output
$d_j$.  With a fixed interpreter overhead $e$, this gives
$K_U(d_j\mid c)\le\ell_j+e$.  The associated kernel therefore satisfies
\begin{equation}
  k_{\mathrm{K,desc}}
  \succeq\sum_j2^{-K_U(d_j\mid c)}v_j\otimes v_j
  \succeq\frac{2^{-e}}{8A}k_0.
  \label{eq:classical-kolmogorov-inclusion}
\end{equation}
Thus $\mathcal H_{k_0}$ embeds continuously into this Kolmogorov descriptor
RKHS as well.  The same holds for its Solomonoff descriptor counterpart,
which dominates it.  Additional descriptor terms preserve this lower bound.
No shortest-description equality for the constructed prefix code is needed.

\paragraph{When a Kolmogorov descriptor kernel also recovers the space.}
A two-sided reduction requires a separate hypothesis.  Suppose distinct
finite descriptors $d_j$ label the same atoms $v_j$, without assuming an
effective infinite enumeration, and there are constants
$0<\alpha\le\beta<\infty$ such that
\begin{equation}
  \alpha a_j\le2^{-K_U(d_j\mid c)}\le\beta a_j
  \qquad\hbox{for every }j.
  \label{eq:classical-descriptor-comparability}
\end{equation}
Form the descriptor kernels on exactly the index set $\{d_j:j\ge0\}$.
Then $\alpha k_0\preceq k_{\mathrm{K,desc}}\preceq\beta k_0$ by the
same coefficientwise argument.  Proposition~\ref{prop:descriptor-equivalence}
also gives equivalence with $k_{\mathrm{S,desc}}$, so all three RKHSs have
the same functions and equivalent norms.  Condition
\eqref{eq:classical-descriptor-comparability} is additional: prescribing a
prefix code of length $\ell_j$ does not make it a shortest description of
$d_j$.  The Kraft construction alone therefore gives no such two-sided
Kolmogorov comparison.  This conditional bridge concerns descriptor kernels;
it does not identify the conditional-profile kernel with a classical kernel.

\begin{Remark}[Limits of computable descriptor lists]
\label{rem:descriptor-short-indices}
For an infinite uniformly computable list of distinct descriptors $d_j$, the
upper inequality in \eqref{eq:classical-descriptor-comparability} cannot hold
with uniformly computable positive summable $a_j$.  To see this, effectively
choose increasing indices $j_n$ with $a_{j_n}<2^{-2n}$ by dovetailing rational
enclosures over indices $j>j_{n-1}$.  Such a search terminates because
$a_j\to0$ and strict upper bounds on computable reals can be certified.
The string $d_{j_n}$ is computable from $n$, so
$K_U(d_{j_n}\mid c)\le K_U(n\mid c)+O(1)\le n+O(1)$, using a unary
prefix code for the last inequality.  Hence
$2^{-K_U(d_{j_n}\mid c)}/a_{j_n}\ge 2^{n-O(1)}$, which is unbounded.
Thus an effective Fourier descriptor list does not deliver the proposed
two-sided classical weighting.  A finite list has no such obstruction, but
its comparison constants need not remain uniform under refinement.  This
argument concerns the coefficients of the specified expansion; it makes no
claim about the Mercer spectrum of an arbitrary Kolmogorov profile kernel.
\end{Remark}

\subsection{A Strict Extension of a Periodic Sobolev Space}

Here $H^1_{\rm per}$ consists of periodic square-integrable functions with a
square-integrable weak derivative in the periodic test-function sense of
Section~\ref{sec:stochastic-extension}. In one dimension these functions have
continuous representatives, which are used for point evaluation below.

The inclusion can be proper on a standard continuous state space.  Let
$X=\R/\mathbb Z$ be the unit circle with its usual computable representation,
and let $H^1_{\rm per}$ have norm
\begin{equation}
  \|f\|_{H^1_{\rm per}}^2
     =\int_0^1\bigl(|f(t)|^2+|f'(t)|^2\bigr)\,dt.
  \label{eq:periodic-h1-norm}
\end{equation}
Its reproducing kernel is
\begin{equation}
  k_0(s,t)=1+
   2\sum_{m\ge1}
    \frac{\cos(2\pi ms)\cos(2\pi mt)+
          \sin(2\pi ms)\sin(2\pi mt)}{1+4\pi^2m^2}.
  \label{eq:periodic-h1-kernel}
\end{equation}
The Fourier norm identity verifies this kernel and the identification with
$H^1_{\rm per}$; equivalently its normalized sine and cosine Mercer functions
have weights $(1+4\pi^2m^2)^{-1}$.  In the bounded-atom convention of
\eqref{eq:classical-effective-expansion}, take $v_0=1$, $a_0=1$, and sine
and cosine atoms with weights $2/(1+4\pi^2m^2)$.  They are uniformly
computable and bounded by one, and
\begin{equation*}
  \sum_j a_j
    =1+4\sum_{m\ge1}\frac1{1+4\pi^2m^2}
    \le 1+\frac1{\pi^2}\sum_{m\ge1}\frac1{m^2}
    =\frac76<2.
\end{equation*}
Thus $A=2$ is a valid effective bound.

\begin{Proposition}[Proper Sobolev inclusion]
\label{prop:strict-sobolev-extension}
For a universal program kernel satisfying
Theorem~\ref{thm:classical-program-embedding} on the circle,
\begin{equation}
  H^1_{\rm per}\subsetneq\Hsol.
  \label{eq:strict-sobolev-inclusion}
\end{equation}
\end{Proposition}
\begin{proof}
The preceding expansion and the embedding theorem prove the inclusion.
The function
\begin{equation}
  f(t)=|\sin(\pi t)|^{1/4}
      =\left(\frac{1-\cos(2\pi t)}2\right)^{1/8}
  \label{eq:computable-sobolev-counterexample}
\end{equation}
is well defined on the circle, bounded by one, continuous, and total
computable.  A finite program computes it to arbitrary precision, so the
universal feature family contains it and $f\in\Hsol$.
For $t>0$ near zero its classical derivative satisfies
\begin{equation*}
  |f'(t)|^2
    =\frac{\pi^2}{16}\cos^2(\pi t)|\sin(\pi t)|^{-3/2}
    \asymp t^{-3/2}.
\end{equation*}
This is not integrable.  A weak derivative in $L^2$ would agree with the
classical derivative on the open smooth interval $(0,1)$, so none exists.
Hence $f\notin H^1_{\rm per}$, proving strictness.
\end{proof}

\begin{Corollary}[A native Koopman operator beyond the Sobolev space]
\label{cor:koopman-beyond-sobolev}
With $f$ as in \eqref{eq:computable-sobolev-counterexample}, define the circle
map
\begin{equation}
  T(t)=\frac14 f(t)\pmod 1.
  \label{eq:computable-rough-circle-map}
\end{equation}
This map is continuous and computable.  For an SGHS satisfying the compatible
composition-compiler assumption, $\Kop_T$ is bounded on $\Hsol$, but
composition by $T$ does not map $H^1_{\rm per}$ into itself.
Its bounded RKHS adjoint transports kernel mean embeddings according to
\eqref{eq:native-mean-transport}.
\end{Corollary}
\begin{proof}
The formula for $f$ in terms of $\cos(2\pi t)$ establishes its computability
on the circle without choosing a discontinuous angular coordinate.  Scaling
and taking the circle-valued image preserves computability.  Thus
Theorem~\ref{thm:sghs-composition} gives
$\|\Kop_T\|\le2^{(K_U(T)+c_0)/2}$.

Take $g(t)=\sin(2\pi t)\in H^1_{\rm per}$.  Then
$g\circ T=\sin(\pi f/2)$, and near $t=0$ on the \mbox{smooth side,}
\begin{equation*}
  |(g\circ T)'(t)|^2
    =\frac{\pi^2}{4}\cos^2\!\left(\frac\pi2 f(t)\right)|f'(t)|^2
    \asymp t^{-3/2}.
\end{equation*}
The same weak-derivative argument excludes $g\circ T$ from $H^1_{\rm per}$.
The adjoint assertion follows from boundedness and
\eqref{eq:native-mean-transport}.  No invariant measure or density
representation is used; in particular, preservation of Haar measure is not
assumed.
\end{proof}

This particular map cannot supply the injective stationary inclusion used
in Section~\ref{sec:spectral-recovery}. Its image is $[0,1/4]$, so every
invariant probability assigns that interval mass one: the preimage of the
image is all of $X$. A nonzero computable continuous bump supported in the
complement belongs to the universal SGHS and vanishes almost everywhere
for every such invariant measure. Thus $J$ is noninjective in each case.
The example establishes pointwise composition and kernel-mean transport;
the stationary example below supplies the stronger joint setting.

The same example extends to a Kolmogorov descriptor kernel whose language
contains the uniformly described Fourier atoms, a descriptor for $f$, and
the injective composition constructor of
Proposition~\ref{prop:descriptor-composition}.  Equation
\eqref{eq:classical-kolmogorov-inclusion} embeds $H^1_{\rm per}$, while
the positive weight of the descriptor for $f$ makes that inclusion proper.
The descriptor-composition proposition gives bounded native composition by
$T$, which still fails to preserve $H^1_{\rm per}$.  The equivalent
Solomonoff descriptor space has the same extension.  These conclusions use
the stated descriptor language, not the conditional-profile construction.

This example places a familiar smoothness space inside a program geometry
that also represents a particular computable function of lower regularity.
The corollary also exhibits a continuous computable map whose native Koopman
operator is available on the SGHS and fails to preserve the classical space.
Neither statement shows that a given dynamical system has more recoverable
eigenvalues in the larger space.
If a Koopman operator acts boundedly on both spaces, inclusion intertwines
their actions, but is not a bounded isomorphism onto the larger space.
Spectral equality therefore does not follow.  The two-sided norm and spectral
comparisons in Section~\ref{sec:spectral-recovery} require the stronger
equivalence hypotheses stated there.

\subsection{A Stationary Extension and Its Adapted Classical Kernel}
\label{sec:stationary-rough-extension}

The next construction combines full-support stationarity with failure of
composition on the original-coordinate Sobolev space. It also admits an
adapted classical RKHS on which the same dynamics is unitary. These are
compatible conclusions: a change of observable geometry can restore
bounded composition without making the universal SGHS the only available
space.

The construction uses a change of coordinates, or \emph{conjugacy}:
$H$ maps an orbit of $T$ to an orbit of the simpler rotation $R_a$.
Pulling a function back means composing it with $H$; pushing a measure
forward means transporting its mass, with $F_\#\mu(A)=\mu(F^{-1}A)$.
Haar measure on the circle is the uniform probability measure. These
operations let us compare different observable norms on the same dynamics.

\begin{Theorem}[Stationary rough conjugacy and native composition]
\label{thm:stationary-rough-extension}
On $X=\R/\mathbb Z$ with its usual computable representation, define
\vspace{-6pt}
\begin{equation}
  H([t])=[t^{1/4}],\qquad H^{-1}([s])=[s^4],\qquad
  a=\sqrt2-1,\qquad T=H^{-1}R_aH,
  \quad R_a([s])=[s+a],
  \label{eq:rough-conjugacy}
\end{equation}
where the formulas for $H$ and $H^{-1}$ use representatives in $[0,1]$.
Then $H$, $T$, and $T^{-1}$ are computable circle homeomorphisms. The
invariant probability
\begin{equation}
  \rho=(H^{-1})_\#\mathrm{Haar},\qquad
  \rho([0,t])=t^{1/4},\qquad
  d\rho(t)=\tfrac14t^{-3/4}\,dt\quad(0<t<1)
  \label{eq:rough-invariant-measure}
\end{equation}
has full support and no atom at the identified endpoint.

Let $k_{\mathrm S}$ use the full universal program family specified in
Section~\ref{sec:kernels} on this represented circle, satisfying
the classical embedding assumption and compatible composition compilers
for $T$ and $T^{-1}$. Then $H^1_{\rm per}\subsetneq\Hsol$, and
$J:\Hsol\to L^2(\rho)$ is injective with dense range. Both pointwise
composition operators are bounded, with
\begin{equation}
  \|\Kop_{T^{\pm1}}\|_{\Hsol\to\Hsol}
       \le 2^{c_{T^{\pm1}}/2}
       \le 2^{(K_U(T^{\pm1})+c_0)/2}.
  \label{eq:rough-bidirectional-native-bound}
\end{equation}
They lift the $L^2(\rho)$ Koopman and density-transfer operators,
respectively. Nevertheless, composition by $T$ does not preserve
$H^1_{\rm per}$.
\end{Theorem}
\begin{proof}
The endpoint values of $t^{1/4}$ are $0$ and $1$, which represent the same
circle point. Hence this strictly increasing interval homeomorphism and
its inverse descend to circle homeomorphisms. They are computable also
at the seam. Indeed, for circular distance $\delta\le1/2$, pairs on the
same side satisfy the effective bound
$|t^{1/4}-s^{1/4}|\le|t-s|^{1/4}$. Across the seam the output distance
is at most $t^{1/4}+1-s^{1/4}\le2\delta^{1/4}$, with the smaller
representative denoted by $t$. The inverse has the effective bound
$d(H^{-1}x,H^{-1}y)\le4d(x,y)$. Rational approximations therefore compute
both maps in the circle metric without deciding an angular branch at
the seam. Computability of rotation and composition proves the claim for
$T$ and $T^{-1}=H^{-1}R_{-a}H$.

The identity $T H^{-1}=H^{-1}R_a$ and Haar invariance prove stationarity
of $\rho$. Its distribution function follows from
$\Pr(U^4\le t)=t^{1/4}$ for uniform $U$, giving the displayed density.
Every nonempty open arc has positive measure, so the support is all of
$X$. The derivative of the distribution function is integrable at zero
and its endpoint limits show there is no endpoint atom.

Every eligible feature is continuous in the standard circle representation.
The summable program weights therefore give a continuous kernel by uniform
convergence. Its RKHS functions are continuous, and full support makes $J$
injective. The full universal family contains the constant and all ordinary
sine and cosine features. Trigonometric polynomials are uniformly dense in
$C(X)$, which is dense in $L^2(\rho)$; thus $J\Hsol$ is dense in
$L^2(\rho)$. Proposition~\ref{prop:strict-sobolev-extension} gives the proper
Sobolev inclusion. The two compatible compilers give
\eqref{eq:rough-bidirectional-native-bound}. Since $T$ is invertible and
preserves $\rho$, its $L^2$ Koopman operator is unitary and its density
adjoint is $\Pop q=q\circ T^{-1}$. The two bounded pointwise compositions
are consequently the unique bounded lifts of these $L^2$ operators.

For sufficiently small $t>0$, no rotation wrap occurs and
\[
  T(t)=(a+t^{1/4})^4,\qquad
  T'(t)=(a+t^{1/4})^3t^{-3/4}.
\]
At $t=0=1$ both one-sided circle limits are $[a^4]$. At the internal
wrap point $t=(1-a)^4$ the two limits are $1$ and $0$, again the same
circle point. For $g(t)=\sin(2\pi t)\in H^1_{\rm per}$,
$g'(a^4)\ne0$, and hence
\begin{equation}
  |(g\circ T)'(t)|^2
     \sim 4\pi^2\cos^2(2\pi a^4)a^6t^{-3/2}
       \quad(t\downarrow0).
  \label{eq:rough-sobolev-divergence}
\end{equation}
An $L^2$ weak derivative would coincide with this classical derivative
on every smooth interval to the right of zero. Its nonintegrable square
excludes $g\circ T$ from $H^1_{\rm per}$.
\end{proof}

The two SGHS composition operators are bounded inverses. They need not
be Hilbert adjoints in the SGHS norm: the identity between density transfer
and $\Kop^*$ above uses the $L^2(\rho)$ pairing. The native SGHS adjoint
instead transports kernel means as in \eqref{eq:native-mean-transport}.
No commutation of the universal Mercer operator with these dynamics has
been asserted.

\begin{Corollary}[A computable family of stationary extensions]
\label{cor:rough-conjugacy-family}
For each rational $0<\beta\le1/2$, replace $H$ by
$H_\beta([t])=[t^\beta]$ and set $T_\beta=H_\beta^{-1}R_aH_\beta$.
The same fixed universal SGHS admits bounded composition by $T_\beta$ and
$T_\beta^{-1}$ under their compatible compiler assumptions. The invariant
probability has full-support density $\beta t^{\beta-1}$, and composition
by $T_\beta$ fails to preserve the original $H^1_{\rm per}$.
The compiler bounds may depend on $\beta$; no uniform bound is claimed.
\end{Corollary}
\begin{proof}
Rational powers and their inverses give computable circle homeomorphisms
by the same endpoint and effective-continuity argument. The pushforward
calculation gives the stated density. Near zero,
\[
  T_\beta(t)=(a+t^\beta)^{1/\beta},\qquad
  T_\beta'(t)=(a+t^\beta)^{1/\beta-1}t^{\beta-1}.
\]
Here $0<a^{1/\beta}\le a^2<1/4$, so the derivative of $g(t)=\sin(2\pi t)$
is nonzero at $T_\beta(0)$. The square derivative of $g\circ T_\beta$
is comparable to $t^{2\beta-2}$ and is not integrable; at $\beta=1/2$
the divergence is logarithmic. The compiler theorem proves the two
bounded SGHS actions, with the same space for every rational $\beta$.
\end{proof}

\begin{Proposition}[Adapted Sobolev recovery and an effective program kernel]
\label{prop:adapted-sobolev-recovery}
For $H$, $T$, and $\rho$ in Theorem~\ref{thm:stationary-rough-extension},
let $k_0$ be the periodic Sobolev kernel
\eqref{eq:periodic-h1-kernel} and define
\begin{equation}
  k_H(x,y)=k_0(Hx,Hy),\qquad
  \mathcal H_H=\{g\circ H:g\in H^1_{\rm per}\},\qquad
  \|g\circ H\|_{\mathcal H_H}=\|g\|_{H^1_{\rm per}}.
  \label{eq:adapted-sobolev-kernel}
\end{equation}
Then $\mathcal H_H$ is exactly the RKHS of $k_H$. Relative to the same
stationary measure $\rho$, its complex Mercer functions and values are
\[
  e_m^H(x)=e^{2\pi i mH(x)},\qquad
  \tau_m=(1+4\pi^2m^2)^{-1},\qquad m\in\mathbb Z.
\]
Pointwise composition by $T$ is unitary on $\mathcal H_H$, with modes
$e_m^H$ and phases $e^{2\pi i ma}$. Its Hilbert adjoint is composition
by $T^{-1}$, which also lifts density transfer. Its Mercer operator
commutes with the $L^2(\rho)$ dynamics.

There is also an explicit restricted program realization. Put
$b_0=1/8$ and $b_m=2^{-(2\lceil\log_2(m+1)\rceil+3)}$ for $m\ge1$, and
write $c_m(x)=\cos(2\pi mH(x))$, $s_m(x)=\sin(2\pi mH(x))$. Define
\begin{equation}
  k_{\mathrm D}(x,y)=b_0+
      \sum_{m\ge1}b_m\{c_m(x)c_m(y)+s_m(x)s_m(y)\}.
  \label{eq:adapted-dyadic-kernel}
\end{equation}
With an injective prefix interpreter of overhead $d$ for the explicit
codes below, $k_{\mathrm R}=2^{-d}k_{\mathrm D}$ is a restricted subkernel
of $k_{\mathrm S}$ and
\begin{equation}
  2^{-(d+3)}k_H\preceq k_{\mathrm R}
       \preceq \pi^2 2^{-(d+2)}k_H,
  \qquad k_{\mathrm R}\preceq k_{\mathrm S}.
  \label{eq:adapted-program-comparison}
\end{equation}
Thus $\mathcal H_{k_{\mathrm R}}=\mathcal H_H$ with equivalent norms and
$\mathcal H_H$ embeds continuously in $\Hsol$. The equal sine/cosine
weights also make composition unitary on $\mathcal H_{k_{\mathrm R}}$.
For the truncation $k_{\mathrm D,R}$ retaining frequencies $m\le R$,
\begin{equation}
  \sup_{x,y}|k_{\mathrm D}(x,y)-k_{\mathrm D,R}(x,y)|
      =\sum_{m>R}b_m
      =\frac1{16}-\sum_{m=1}^R b_m
      \le\frac1{8(R+1)}.
  \label{eq:adapted-effective-tail}
\end{equation}
The corresponding compiled-kernel tail is multiplied by $2^{-d}$.
\end{Proposition}
\begin{proof}
Pullback $U_Hg=g\circ H$ is a bijective isometry from $H^1_{\rm per}$
onto the function space in \eqref{eq:adapted-sobolev-kernel}. Applying the
reproducing property to the pulled-back sections gives $k_H$. Since
$H_\#\rho=\mathrm{Haar}$, the same pullback is unitary from
$L^2(\mathrm{Haar})$ onto $L^2(\rho)$. It conjugates rotation to $T$:
$\Kop_TU_H=U_H\Kop_{R_a}$. The ordinary Fourier Mercer expansion therefore
gives the displayed pairs, phases, and commutation. Rotation is unitary
in the Fourier Sobolev norm. This proves the RKHS unitarity and identifies
the inverse with both its Hilbert adjoint and the bounded density lift.

All $c_m,s_m$ are uniformly total computable bounded features. For $m\ge1$,
let $\gamma(m)$ be its Elias gamma code: if its binary expansion has length
$r$, prepend $r-1$ zeros to that expansion. The code has length $2r-1$.
Use \texttt{000} for the constant feature, \texttt{0010}$\gamma(m)$ for
$c_m$, and \texttt{0011}$\gamma(m)$ for $s_m$. These words are prefix free
and distinct. Since $r=\lceil\log_2(m+1)\rceil$, they have exactly the
weights $b_0,b_m,b_m$. Grouping integers by $r$ gives
\[
  \sum_{m\ge1}b_m=\sum_{r\ge1}2^{r-1}2^{-(2r+3)}=\frac1{16}.
\]
The total prefix mass is $1/4$, and $k_{\mathrm D}(x,x)=3/16$.
An injective interpreter with fixed overhead $d$ compiles these words to
distinct eligible programs, proving $k_{\mathrm R}=2^{-d}k_{\mathrm D}
\preceq k_{\mathrm S}$.

In the bounded-atom expansion of $k_H$, the constant weight is one and
the sine/cosine weight at frequency $m$ is $a_m=2/(1+4\pi^2m^2)$.
The inequalities
\[
  \frac1{32(m+1)^2}<b_m\le\frac1{8(m+1)^2},\qquad
  \frac18\le\frac{b_m}{a_m}\le\frac{\pi^2}{4}
\]
follow from $m+1\le2m$ and $\pi^2>8$ for the lower comparison, and
$1+4\pi^2m^2\le4\pi^2(m+1)^2$ for the upper comparison. The constant
weight has ratio $1/8$. Coefficientwise PSD comparison gives
\eqref{eq:adapted-program-comparison}; RKHS domination gives the norm
equivalence and inclusion. In each two-dimensional sine/cosine block,
composition acts by a rotation and the two RKHS weights coincide. Thus
it is unitary also for the restricted kernel, whose Mercer eigenvalues
are $2^{-d}b_0$ for the constant and $2^{-d}b_m/2$ for each normalized
sine and cosine.

Finally, the addition formula turns the omitted kernel into
$\sum_{m>R}b_m\cos(2\pi m(Hx-Hy))$. Its absolute value is at most
$\sum_{m>R}b_m$, with equality on the diagonal. The exact total above
makes this tail computable, and
$\sum_{m>R}(m+1)^{-2}\le\int_{R+1}^\infty t^{-2}\,dt$ gives the bound.
\end{proof}

\begin{Corollary}[Coincident spectra under uniform iteration compilers]
\label{cor:rough-sghs-spectrum}
In Theorem~\ref{thm:stationary-rough-extension}, assume in addition the
uniform iteration-compiler hypotheses of
Theorem~\ref{thm:sghs-iterate-spectrum} for both $T$ and $T^{-1}$. On the
complexifications, the SGHS Koopman operator, its density-transfer lift,
and its Hilbert adjoint all have spectrum
\begin{equation}
  \sigma(\Kop_T|_{\Hsol})
    =\sigma(\Pop_{\Hsol})
    =\sigma((\Kop_T|_{\Hsol})^*)
    =\{z\in\mathbb C:|z|=1\},
  \qquad \Pop_{\Hsol}=\Kop_{T^{-1}}|_{\Hsol}.
  \label{eq:rough-sghs-spectrum}
\end{equation}
This is also the Koopman spectrum on the adapted classical RKHS
$\mathcal H_H$ and the equivalent restricted program RKHS
$\mathcal H_{k_{\mathrm R}}$. Their inverse-composition and Hilbert-adjoint
spectra agree with the same unit circle.
\end{Corollary}
\begin{proof}
The uniform iteration theorem places the SGHS spectrum on the unit circle.
Each real sine and cosine part of $e_m^H$ is a bounded total computable
feature, so $e_m^H$ belongs to the complexified full universal SGHS.
Pointwise conjugacy gives
$\Kop_T e_m^H=e^{2\pi i ma}e_m^H$ for every integer $m$.
Since $a$ is irrational, these eigenvalues are dense in the unit circle.
Closedness of the spectrum gives the reverse inclusion. The spectrum of
the inverse is its reciprocal, and the spectrum of the Hilbert adjoint
is its complex conjugate, proving the remaining SGHS statements. On the
two adapted spaces, the unitary Fourier descriptions in
Proposition~\ref{prop:adapted-sobolev-recovery} give the same spectral set.
\end{proof}
The stationary example combines strict extension in the original
coordinates with recovery in the adapted coordinates. The original
$H^1_{\rm per}$ is properly contained in the universal SGHS and fails to be
invariant under $T$. Proposition~\ref{prop:adapted-sobolev-recovery} gives
unitary action and explicit Mercer and density-transfer modes on the adapted
classical space $\mathcal H_H$ and its equivalent restricted program space.
Its computable tail bound \eqref{eq:adapted-effective-tail} applies to that
restricted program family.

The corollary reaches the same spectral set on the full SGHS through uniform
iteration compilers and computable eigenfunctions. Here the density lift is
inverse composition, and the native adjoint is defined by the SGHS inner
product. Spectral-set equality leaves their equality, unitarity, commutation
with the universal Mercer operator, and norm equivalence with the adapted
space undetermined. These questions require more than the one-sided kernel
domination used for the inclusion.

\section{System Classes, Spectral Distinctions, and Computable Dynamics}
\label{sec:system-applicability}
The compiler hypothesis is a condition on an observable language and its
interpreters, rather than a restriction to rotations. The next results
separate two questions: whether dynamics acts boundedly, and what its full
spectrum is in the chosen norm. Periodic points, left inverses, and explicit
feature coordinates supply additional information for the latter question.
They also show why comparison with one fixed smoothness norm does not imply
superiority over every adapted classical kernel.

\subsection{Periodic Orbits and the Native Spectrum}
\label{sec:periodic-spectrum}
Write $\mathbb T^d=\mathbb R^d/\mathbb Z^d$. In this section an RKHS is
complexified when discussing spectra; its evaluation vector is
$k_x=k(\cdot,x)$ with the inner product linear in its first argument.

The point spectrum $\sigma_{\mathrm p}(\Kop_T)$ is the set of eigenvalues
of $\Kop_T f=f\circ T$. This set need not be closed. For an invariant probability $\rho$, mixing means
that observations become uncorrelated at long time separation:
$\int f(g\circ T^m)\,d\rho\to(\int f\,d\rho)(\int g\,d\rho)$ for
all $f,g\in L^2(\rho)$ as $m\to\infty$.

\begin{Proposition}[Periodic-orbit spectral inclusion]
\label{prop:periodic-orbit-spectrum}
Suppose $\Kop_T f=f\circ T$ is bounded on an RKHS $H$. If $T$ has an orbit of
least period $n$ and the kernel Gram matrix on that orbit is positive
 definite, then every $n$th root of unity belongs to $\sigma(\Kop_T)$.
If such least periods are unbounded, then $\mathbb S^1\subseteq\sigma(\Kop_T)$.
If, in addition, $T$ is invertible and both $\|\Kop_T^m\|$ and
$\|\Kop_T^{-m}\|$ have subexponential growth, then
$\sigma(\Kop_T)=\mathbb S^1$.
\end{Proposition}
\begin{proof}
For the orbit $x_j=T^j x_0$, the adjoint satisfies $\Kop_T^*k_{x_j}=k_{x_{j+1}}$,
with indices modulo $n$. Positive definiteness makes these evaluation
vectors independent. For $\zeta^n=1$, the nonzero vector
$\sum_{j=0}^{n-1}\zeta^{-j}k_{x_j}$ is a $\Kop_T^*$ eigenvector with eigenvalue
$\zeta$. Since $\sigma(\Kop_T^*)=\overline{\sigma(\Kop_T)}$ and the root set is
conjugation invariant, the first conclusion follows. Root grids of
unbounded order are dense in the circle, and spectra are closed. The final
hypothesis gives $r(\Kop_T),r(\Kop_T^{-1})\le1$ by the spectral-radius formula, so the
spectrum is contained in that same circle.
\end{proof}

For a universal SGHS on the usual represented torus, the Gram hypothesis
holds for every finite set of distinct states. Indeed, all real sines and
cosines with integer frequencies are bounded computable features and hence
belong to the space. Trigonometric polynomials interpolate any finite set
of distinct torus points: products of the functions
$\sum_{r=1}^d[1-\cos(2\pi(x_r-a_r))]$ vanish at prescribed other points and
are positive at the chosen point. Their coefficients need not themselves
be computable for the resulting finite linear combination to belong to
the RKHS. Thus the evaluation functionals are independent. This argument
uses feature coverage, not a Mercer eigenvalue formula.

\begin{Corollary}[Quasiperiodic translations]
\label{cor:quasiperiodic-spectrum}
For $T(x)=x+\alpha$ on $\mathbb T^d$ with computable $\alpha$, assume the
compatible uniform forward and inverse iterate interpreters of
Theorem~\ref{thm:sghs-iterate-spectrum}. If at least one coordinate of
$\alpha$ is irrational, the universal SGHS Koopman spectrum is
$\mathbb S^1$. Haar probability is invariant. The same spectral set is
obtained on periodic $H^s$, $s>d/2$.
\end{Corollary}
\begin{proof}
Translation preserves Haar integrals by change of variables. The characters
$e_k(x)=\exp(2\pi i k\cdot x)$ have eigenvalues
$\exp(2\pi i k\cdot\alpha)$. They belong to the complexified universal
SGHS and to $H^s$. An irrational coordinate gives a dense set of these
phases. The uniform iterate theorem bounds the SGHS spectrum by the
circle; the $H^s$ operator is diagonal and unitary in its Fourier basis.
Closedness supplies equality in both cases.
\end{proof}

\begin{Theorem}[A mixing toral automorphism]
\label{thm:cat-map-spectrum}
Let
\begin{equation}
 A=\begin{pmatrix}2&1\\1&1\end{pmatrix},\qquad
 T_A[x]=[Ax],\qquad \Lambda=(3+\sqrt5)/2.
 \label{eq:cat-map-definition}
\end{equation}
Write $\Kop_{T_A}f=f\circ T_A$. Haar probability is invariant and $T_A$
is invertible and mixing. Under compatible uniform forward and inverse
iterate interpreters, the universal SGHS action satisfies
\begin{equation}
 \sigma(\Kop_{T_A})=\mathbb S^1,\qquad \sigma_{\mathrm p}(\Kop_{T_A})=\{1\}.
 \label{eq:cat-universal-spectrum}
\end{equation}
In contrast, on the fixed isotropic periodic Sobolev space $H^s(\mathbb T^2)$,
$s>1$, its spectrum is
\begin{equation}
 \sigma(\Kop_{T_A}|_{H^s})=\{z:\Lambda^{-s}\le |z|\le\Lambda^s\}.
 \label{eq:cat-sobolev-spectrum}
\end{equation}
The point spectrum in that Sobolev space is also $\{1\}$.
\end{Theorem}
\begin{proof}
The integer matrix is unimodular, with integer inverse, so it induces a
bijective torus map preserving Haar probability. For Fourier characters,
$e_k\circ T_A^m=e_{(A^\top)^m k}$. Both eigendirections of $A$ have
irrational slope. A nonzero integer vector therefore has nonzero components
in both directions, and its frequency tends to infinity as $m\to+\infty$.
Correlations of nonconstant trigonometric polynomials consequently vanish
for all sufficiently large $m$. Their density and the $L^2$ isometry extend
this to mixing. In particular, any $L^2$ eigenfunction is constant with
eigenvalue one: a nonconstant unit-modulus eigenfunction would contradict
mixing after subtracting its mean.

The fixed-point group of $T_A^m$ has cardinality
$|\det(A^m-I)|$. To see this, the integer covering $A^m-I$ has kernel on
the torus isomorphic to $\mathbb Z^2/(A^m-I)\mathbb Z^2$, whose cardinality
is its determinant in absolute value. This grows like $\Lambda^m$.
Least periods cannot be bounded, since any bounded collection of periods
would give only a finite union of finite fixed-point sets.
Proposition~\ref{prop:periodic-orbit-spectrum} now gives the full universal
spectral set. The universal kernel is continuous, being a uniformly
convergent sum of bounded continuous feature products. Haar has full support,
so inclusion into $L^2$ is injective. The mixing argument therefore excludes
all native eigenfunctions except constants.

For the Sobolev claim, use Mercer weights
$\sigma_k=(1+4\pi^2|k|^2)^{-s}$. The nonzero lattice splits into disjoint
bi-infinite orbits $k_n=(A^\top)^n k_0$. In the orthonormal native basis
\mbox{$h_n=\sqrt{\sigma_{k_n}}e_{k_n}$}, each orbit carries a bilateral weighted
shift with weights \vspace{-6pt}
\begin{equation}
 \begin{aligned}
 \Kop_{T_A} h_n&=a_n h_{n+1},\qquad
 a_n=\sqrt{\sigma_{k_n}/\sigma_{k_{n+1}}},\\
 a_n&\longrightarrow\Lambda^{s}\ (n\to+\infty),\qquad
 a_n\longrightarrow\Lambda^{-s}\ (n\to-\infty).
 \end{aligned}
 \label{eq:cat-weighted-shift}
\end{equation}
Since $\|A\|_2=\|A^{-1}\|_2=\Lambda$, both native operator norms are at
most $\Lambda^s$. Hence the spectrum is contained in the stated annulus.
For any $\Lambda^{-s}<|z|<\Lambda^s$, the adjoint shift has an eigenvector:
its coefficients satisfy $v_{n+1}=zv_n/a_n$, so they decay geometrically
at both ends. This gives the open annulus in the adjoint spectrum and
therefore in the original spectrum after conjugation. Closure gives its
boundary. The constant block adds only the point one, already in the
annulus. Injective inclusion and the same mixing argument identify the
point spectrum.
\end{proof}

The adjoint eigenvectors constructed from periodic orbits represent weighted point masses, which are singular relative to Haar probability. They are not $L^2$ density eigenfunctions and do not contradict mixing. In fact, a nontrivial periodic orbit together with $\sigma_{\mathrm p}(\Kop_{T_A})=\{1\}$ implies that this native operator is nonnormal: a normal operator and its adjoint have conjugate point spectra.

On Haar $L^2$, the nonconstant cat-map characters instead form orthogonal bilateral \emph{unweighted} shift chains. The Fourier transform from $\ell^2(\mathbb Z)$ to $L^2(\mathbb S^1)$ turns each into multiplication by the circle coordinate. Its scalar spectral measures have densities relative to circle arc length, giving Lebesgue spectral type on the nonconstant subspace. The constant subspace contributes the point mass at one. A quasiperiodic translation instead has a complete orthonormal Fourier eigenbasis, called pure point spectral type, although both full spectral sets are the circle. These type statements follow from the explicit analytic representations, not from the finite residual diagnostics.

This comparison is not an obstruction to classical adaptation. Select one
representative $k_{r,0}$ from each nonzero $A^\top$ frequency orbit and put
$k_{r,n}=(A^\top)^n k_{r,0}$. The positive weights
$b_r(1+|n|)^{-2}$ with $\sum_r b_r<\infty$ define a bounded Fourier kernel
(the real version pairs conjugate characters). Its composition powers have
norm at most $1+|m|$, uniformly over all orbits. It contains every character,
so the periodic-orbit proposition gives spectrum $\mathbb S^1$ as well.
This is an orbit-adapted classical kernel, rather than the fixed isotropic
Sobolev geometry. Algorithmic iteration codes supply another route to tame
norm growth; spectral-set equality does not identify these native norms.

\subsection{Expanding Maps and an Averaging Left Inverse}
\label{sec:expanding-spectrum}
Invertibility is not needed for bounded composition, but it changes the
spectral argument. The following operator result isolates the additional
hypothesis useful for finite-to-one expanding maps.

\begin{Proposition}[A tame left inverse gives a disk spectrum]
\label{prop:tame-left-inverse-spectrum}
Let $U,B$ be bounded operators on a complex Hilbert space, with $BU=I$ and
$\ker B\ne\{0\}$. Suppose
$\limsup_m\|U^m\|^{1/m}\le1$ and
$\limsup_m\|B^m\|^{1/m}\le1$. Then
\begin{equation}
 \sigma(U)=\{z:|z|\le1\},\qquad
 \sigma_{\mathrm{ap}}(U)=\mathbb S^1.
 \label{eq:tame-left-inverse-disk}
\end{equation}
For $|z|<1$, $U-zI$ is injective with closed proper range.
\end{Proposition}
\begin{proof}
The first growth condition puts the spectrum in the closed disk. For
$|z|<1$, the second makes $I-zB$ invertible. Then
$M_z=(I-zB)^{-1}B$ is a bounded left inverse of $U-zI$.
This proves injectivity and closed range. If $0\ne g\in\ker B$ were in
that range, applying $B$ to $(U-zI)f=g$ would give
$(I-zB)f=0$, hence $f=0$ and $g=0$, a contradiction. The open disk is
therefore spectral, and closure yields the full disk. No interior point
is approximate point spectrum, because a bounded left inverse bounds
$U-zI$ below. Every boundary point of the spectrum of a bounded operator
belongs to its approximate point spectrum; this follows by approaching it
from the resolvent, normalizing resolvent vectors, and using divergence
of the resolvent norms. Thus the approximate point spectrum is exactly \mbox{the
circle.}
\end{proof}

\begin{Theorem}[Integer expanding circle maps]
\label{thm:expanding-circle-spectrum}
For an integer $q\ge2$, let $T_q[x]=[qx]$ and write $\Kop_{T_q}f=f\circ T_q$.
Define the Haar averaging operator
\begin{equation}
 (B_q f)([x])=\frac1q\sum_{j=0}^{q-1}f([(x+j)/q]).
 \label{eq:expanding-average}
\end{equation}
Assume a universal SGHS on the represented circle has compatible injective
interpreters both for $u_p\circ T_q^m$ and for $B_q^m u_p$, with output
length at most $|p|+K_U(m)+c_q$ for every eligible feature program $p$.
Then its native composition has the disk spectrum and circle approximate
point spectrum in \eqref{eq:tame-left-inverse-disk}. Its point spectrum is
$\{1\}$. On fixed periodic $H^s$, $s>1/2$, the full spectrum instead is
\begin{equation}
 \sigma(\Kop_{T_q}|_{H^s})=\{z:|z|\le q^s\}.
 \label{eq:doubling-sobolev-disk}
\end{equation}
\end{Theorem}
\begin{proof}
Splitting a Haar integral into $q$ branches shows both its invariance under
$T_q$ and the $L^2$ adjoint identity for $B_q$. Directly $B_q\Kop_{T_q}=I$.
The nonzero feature $e_1$ satisfies $B_qe_1=0$. The quotient-norm compiler
argument also applies to the linear average: uniformly convergent feature
series can be averaged term by term, and the injective output-program map
bounds the coefficient cost. The two uniform interpreters therefore give
subexponential bounds for $\Kop_{T_q}^m$ and $B_q^m$.
Proposition~\ref{prop:tame-left-inverse-spectrum} applies with
$U=\Kop_{T_q}$ and $B=B_q$. Haar mixing follows
from $e_k\circ T_q^m=e_{q^m k}$ by the same Fourier-density argument as
above, so injective continuous inclusion excludes \mbox{nonconstant eigenfunctions.}

In $H^s$, nonzero frequencies split into chains $k_n=q^n r$, where
$q\nmid r$. The orthonormal Fourier basis carries a unilateral shift with
weights $a_n=\sqrt{\sigma_{k_n}/\sigma_{k_{n+1}}}\to q^s$ and norm at
most $q^s$. For $|z|<q^s$, an adjoint eigenvector has coefficients
$v_n=z^n/(a_0\cdots a_{n-1})$, which are square summable; the denominator
grows like $q^{sn}$. Thus the entire open disk belongs to the adjoint
spectrum, and the norm bound and closure give the stated disk. The constant
mode contributes the point one already inside it.
\end{proof}

For restricted languages the averaging-interpreter assumption is separate from one-step composition. Lemma~\ref{lem:universal-wrappers} realizes it for the full standard evaluator class; Lemma~\ref{lem:machine-invariance} shows that the displayed native spectral sets do not depend on a particular reference machine in that class.
It has an explicit effective realization here: $B_q^m u$ is the average of
$u$ over the $q^m$ preimages, a finite computation with a self-delimiting
integer $m$ and the unchanged evaluator program. On the circle the preimages
form an unordered finite set; branch labels can exchange at a coordinate
cut, but the symmetric sum is continuous and computable with the evaluator's
uniform modulus on this computably compact domain. Its runtime can grow
like $q^m$; the description bound is not a runtime bound. Compatible
prefix constructors retaining the evaluator string make the syntactic map
injective. This argument uses an effective finite average and does not
infer effective expectation from a random simulator. In particular, a
restricted language consisting only of explicitly written Fourier integers
need not supply the short iterate interpreters of this theorem.

Although $B_q$ is the Haar $L^2$ adjoint, its native RKHS action is not being
identified with $\Kop_{T_q}^*$ in the description-weighted norm. The closed proper
ranges in the preceding proposition also distinguish approximate point
spectrum from full spectrum: estimating the former alone would miss the
open disk. Neither result supplies a compact lift for this deterministic
stationary system.

\subsection{Intermittency and the Representation of a Coordinate Cut}
\label{sec:intermittent-system}
For computable $0<\alpha<1$, consider the Liverani--Saussol--Vaienti map
\begin{equation}
 T_\alpha(x)=\begin{cases}
 x(1+2^\alpha x^\alpha),&0\le x<1/2,\\
 2x-1,&1/2\le x<1.
 \end{cases}
 \label{eq:intermittent-map}
\end{equation}
Its interval formula has a jump, so it is not a total computable continuous
map under the usual interval Cauchy representation. On the circle it has
the continuous computable degree-two lift
$F(x)=x(1+2^\alpha x^\alpha)$ for $0\le x\le1/2$ and $F(x)=2x$ for
$1/2\le x\le1$, with $F(0)=0,F(1)=2$. Values at the joining point agree
modulo one. Compatible compilers consequently give bounded pointwise
composition on the universal circle SGHS; no exact native spectrum is
asserted from that fact alone.

This family has an absolutely continuous invariant probability for
$0<\alpha<1$ \citep{liverani1999intermittency}. If $g_0$ is the inverse of
the left branch, its normalized invariant density satisfies, for Lebesgue-almost every $y\in(0,1)$,
\begin{equation}
 h(y)=\frac{h(g_0(y))}{1+(1+\alpha)2^\alpha g_0(y)^\alpha}
             +\frac12h((y+1)/2),\qquad \int_0^1h(y)\,dy=1.
 \label{eq:intermittent-density-equation}
\end{equation}
The invariance assertion follows from substituting this equation into
$\int f(y)h(y)\,dy$ and changing variables separately on the two branches.
Existence of this integrable fixed density is the cited intermittent-map
result; it is not deduced from a simulated histogram. At $\alpha=1/2$,
Corollary~7.1 of \citet{gouezel2004sharp} supplies polynomial correlation
asymptotics for its stated observables supported away from the neutral
fixed point, explaining the slow-mixing regime. The numerical design in
Section~\ref{sec:system-comparison} starts independent finite trajectories
from a declared design law. It does not claim exact draws from $h$ or a
certified invariant-density estimate.

\subsection{An Ornstein--Uhlenbeck Geometry Without Compact Smoothing}
\label{sec:ou-native-example}
Stochastic noise does not make every native observable geometry compact.
An explicit bounded-feature example makes the extra smoothing assumptions
in Section~\ref{sec:stochastic-extension} essential.

\begin{Proposition}[A bounded computable OU feature language]
\label{prop:ou-frequency-language}
Let $0<a<1$ and $\omega>0$ be computable. The transition
$Y=ax+\sqrt{1-a^2}Z$, $Z\sim N(0,1)$, preserves $N(0,1)$.
Take the constant feature and
$u_n^c(x)=\cos(a^n\omega x)$, $u_n^s(x)=\sin(a^n\omega x)$ for $n\ge0$.
Assign the constant code \texttt{0} and codes \texttt{10}, respectively
\texttt{11}, followed by the Elias gamma code of $n+1$. Their weights are
\begin{equation}
 b_*=1/2,\qquad b_n=2^{-(2\lfloor\log_2(n+1)\rfloor+3)},\qquad
 b_*+2\sum_{n\ge0}b_n=1.
 \label{eq:ou-code-weights}
\end{equation}
They define a bounded, computable restricted kernel, with a computable
uniform tail. The stochastic Koopman action $\Kop$ on the resulting
RKHS is bounded and noncompact, with full spectrum the closed unit disk.
\end{Proposition}
\begin{proof}
If $X,Z$ are independent standard Gaussians, $aX+\sqrt{1-a^2}Z$ is standard
Gaussian, proving stationarity. Gaussian characteristic functions give
\begin{equation}
 \Kop u_n^{c,s}=d_n u_{n+1}^{c,s},\qquad
 d_n=\exp[-(1-a^2)a^{2n}\omega^2/2].
 \label{eq:ou-frequency-action}
\end{equation}
Thus each expectation is explicitly computable. Gamma codes are prefix-free
and have Kraft mass one; the three tags give the mass identity. Grouping
$n+1$ into dyadic blocks gives a geometric upper bound for each omitted
weight tail, so the kernel is effectively approximable uniformly.

Every finite-cost coefficient sequence is absolutely summable, by
Cauchy--Schwarz and summability of the weights. Its function series converges
uniformly. These representations are unique: averaging $f(x)e^{-i\xi x}$
over $[-R,R]$ and letting $R\to\infty$ extracts the coefficient at any
fixed frequency $\xi\in\{0,\pm a^n\omega\}$. Absolute summability justifies
interchanging the series and limit. Distinct frequencies therefore have
unique coefficients, even though they accumulate at zero. The normalized
features are consequently an orthonormal native basis.

On each sine or cosine chain the operator is a unilateral shift with weights
$\beta_n=d_n\sqrt{b_n/b_{n+1}}\le2$. Since $d_n\to1$ and
$b_n/b_{n+1}\ge1$, images of infinitely many orthonormal basis vectors have
norm bounded below and remain orthogonal; the operator is not compact.
The dyadic weights give
$\sqrt{b_k/b_{k+m}}\le2(1+m)$, hence
$\|\Kop^m\|\le2(1+m)$ and spectral radius at most one.
Also $\prod_{j=0}^{n-1}d_j$ converges to a positive limit and
$\sqrt{b_0/b_n}\asymp n+1$. For every $|z|<1$, the adjoint shift's
coefficients $z^n/(\beta_0\cdots\beta_{n-1})$ are square summable.
The adjoint spectrum therefore contains the open disk; conjugation and
closure, together with the upper bound, prove the full disk spectrum.
The constant feature adds only the eigenvalue one.
\end{proof}

Here $a=e^{-\theta\tau}$ is the exact time-$\tau$ transition of
$dX_t=-\theta X_t\,dt+\sqrt{2\theta}\,dW_t$. A finite truncation has an
explicit kernel tail but does not converge in native operator norm to the
noncompact shift. This is a restricted computable language, not a claim
about the full universal SGHS. For the stationary Gaussian realization
$\Kop_{L^2}$, normalized Hermite polynomials diagonalize the transition with
values $a^n$. The generating function
$\exp(tx-t^2/2)=\sum_n\operatorname{He}_n(x)t^n/n!$ gives
$\Kop_{L^2}\operatorname{He}_n=a^n\operatorname{He}_n$.
The usual Gaussian Hermite basis is complete, so that operator is compact.
The circle-diffusion construction in Section~\ref{sec:stochastic-extension}
gives a separate bounded-kernel RKHS in which smoothing is proved compact.
These examples identify the observable norm as an essential hypothesis.

\subsection{Applicability Is Distinct from a Numerical Target}
\label{sec:system-coverage-table}
Table~\ref{tab:system-applicability} records which assumptions are used for
which system. Haar or Gaussian stationarity below is exact; the nonlinear
circle diffusion's invariant density follows from its reversible form.
An Euler transition used in an experiment is an approximation to that
diffusion, and its discretization error is checked separately. The
finite-horizon ODE comparisons use disjoint initial conditions and parameters,
without assuming that their design law is invariant.

\begin{table}[H]
\small
\caption{System
 coverage, additional hypotheses, and finite numerical targets. Restricted languages need uniform iterate/averaging closure beyond one step; Lemma~\ref{lem:universal-wrappers} supplies it for the full standard evaluator class.}\label{tab:system-applicability}

\setlength{\tabcolsep}{3pt}
\renewcommand{\arraystretch}{1.10}

\centering
\begin{tabular}{@{}L{.26\widetw}L{.29\widetw}L{.39\widetw}L{.35\widetw}@{}}
\toprule
\textbf{System and Type} & \textbf{Invariant Law/Invertibility} & \textbf{Theoretical Guarantee and Needed Geometry} & \textbf{Actual Finite Target}\\
\midrule
Irrational or quasiperiodic translation; deterministic
& Haar; invertible
& Uniform forward/inverse interpreters and computable Fourier modes give SGHS spectral circle; $H^s$ is unitary.
& Common held-out observables; supplied coordinate changes available to every method.\\ \midrule
Cat map; deterministic mixing
& Haar; invertible
& Uniform forward/inverse interpreters plus periodic evaluation independence give SGHS spectral circle. Fixed isotropic $H^s$ has an annulus, not equivalent native geometry.
& Held-out prediction and independent residual/pseudospectral diagnostics; no compact deterministic recovery claim.\\

\bottomrule
\end{tabular}%
\end{table}

\begin{table}[H]\ContinuedFloat
\small
\caption{\textit{Cont.}}

\setlength{\tabcolsep}{3pt}
\renewcommand{\arraystretch}{1.10}
\centering
\begin{tabular}{@{}L{.26\widetw}L{.29\widetw}L{.39\widetw}L{.35\widetw}@{}}
\toprule
\textbf{System and Type} & \textbf{Invariant Law/Invertibility} & \textbf{Theoretical Guarantee and Needed Geometry} & \textbf{Actual Finite Target}\\
\midrule

Integer expansion; deterministic mixing
& Haar; noninvertible
& Composition plus uniform averaging interpreters give full disk and circle approximate point spectrum. Fixed $H^s$ gives radius $q^s$.
& Common observables and held-out conditional-feature residuals; finite-matrix eigenvalues are not the full-spectrum theorem.\\ \midrule

LSV intermittency; deterministic
& Invariant density from \eqref{eq:intermittent-density-equation}; noninvertible
& Circle representation makes the map computable; compatible compilers give bounded composition. No exact native spectrum asserted.
& Independent finite trajectories from declared design, not exact invariant draws; size/encoding sensitivity.\\ \midrule
OU; stochastic
& Standard Gaussian for normalized coefficients; Markov transition
& Explicit computable Fourier expectations give bounded noncompact action in Proposition~\ref{prop:ou-frequency-language}; smoothing depends on geometry.
& Exact transition sampling, conditional mean/variance errors, common held-out prediction.\\ \midrule
Periodic double-well diffusion; stochastic
& $Z^{-1}e^{-V/D}$; Markov transition
& Weighted $H^1$ Green-kernel construction gives compact Hilbert--Schmidt semigroup at positive time. No claim of universal-SGHS compactness.
& Common moments of $\cos x,\sin x$, independent noise paths, repeated futures, and coupled time-step refinement.\\ \midrule
Selected ODEBench flows; deterministic
& No invariant design law assumed; finite horizon
& Compiler closure applies only to a supplied total computable flow on its stated domain. Numerical integration alone does not certify native closure or spectra.
& Shared observables/dictionaries; held-out trajectories, initial conditions and parameters; integration refinement.\\
\bottomrule
\end{tabular}
\end{table}
\phantomsection\label{page:operator-core-end}

\section{Conditional Information, Transition Laws, and Observation Scale}
\label{sec:conditional-complexity-transition}

The kernel and the transition law play separate roles.  A Kolmogorov or
Solomonoff kernel determines feature geometry.  A conditional algorithmic
semimeasure instead assigns weights to possible next observations.
Either can be inserted into a cross-covariance, but they should not be
identified.  The distinction is particularly important for continuous
states, where an observation cell and a full state description contain
different information.

\subsection{Joint Feature Moments and Conditional Transition Weights}

Write $X_0=y$ for the present state and $X_1=x$ for the next state.
For a declared present law $\rho$ and transition kernel $P_\tau$, the
cross-covariance is
\begin{equation}
  C_{10}=\E[\varphi(X_1)\otimes\varphi(X_0)].
  \label{eq:cross-covariance-transition}
\end{equation}
It is a joint feature moment, not a transition probability.  On a finite
state space, take the delta kernel and $\varphi(x)=e_x$.  If
$p_\tau(x\mid y)=\Pr(X_1=x\mid X_0=y)$, then
\begin{align}
  \langle e_x,C_{10}e_y\rangle&=\rho(y)p_\tau(x\mid y),
  &C_{00}e_y&=\rho(y)e_y,\label{eq:delta-cross-covariance}\\
  \langle e_x,C_{10}C_{00}^{-1}e_y\rangle
      &=p_\tau(x\mid y)
  \qquad(\rho(y)>0).
  \label{eq:delta-conditional-operator}
\end{align}
The inverse is taken on the observed support.  With ridge regularization,
the corresponding entry is
$\rho(y)p_\tau(x\mid y)/(\rho(y)+\eta)$: regularization changes the
column mass.  With general features the operation is an inverse
covariance correction rather than entrywise \mbox{division
\citep{klus2020,fukumizu2013}}.  Its exact kernel-mean interpretation
and limitations are given by \eqref{eq:op-embedded-density}.

For finite strings, conditional prefix complexity and its direct
conditional a priori semimeasure are
\begin{align}
  K_U(x\mid y,c)&=\min\{|p|:U(p,y,c)=x\},
       \label{eq:conditional-kolmogorov-transition}\\
  \mathbf m_U(x\mid y,c)&=
          \sum_{p:U(p,y,c)=x}2^{-|p|},
  &\sum_x\mathbf m_U(x\mid y,c)&\le1.
       \label{eq:conditional-algorithmic-probability}
\end{align}
The direct conditional coding theorem gives, uniformly in the finite
arguments for the fixed machine and context,
\begin{equation}
  -\log_2\mathbf m_U(x\mid y,c)=K_U(x\mid y,c)+O(1).
  \label{eq:conditional-coding-theorem}
\end{equation}
This is not generally obtained by dividing a joint universal
semimeasure by its \linebreak marginal \citep{vitanyi2013conditional,li2019}.
The integer complexity is a description length; its exponential is a
weight, not automatically the transition probability of a measured
dynamical system.

For comparison with a specified computable conditional law $\nu$, a
program describing that law and a conditional probability code imply
\begin{equation}
  K_U(x\mid y,c)
     \le -\log_2\nu(x\mid y)+K_U(\nu\mid c)+O(1).
  \label{eq:conditional-law-code}
\end{equation}
Equivalently, the universal conditional semimeasure dominates the law
up to its description-dependent constant.  There is no corresponding
equality with $-\log\nu$ for every outcome of every law.  A short
noise mechanism can produce a long incompressible realization.
This one-sided statement is the justified relation between algorithmic
surprisal and the statistical surprisal of a chosen transition model.

\subsection{Algorithmic Cross-Covariances and Their Domains}

Let states have distinct finite codes in a countable represented set,
and let $\rho$ be a probability mass function on that set.  For either
of the bounded kernel feature maps, define
\begin{align}
  C_{10}^{U,\rho}
    &=\sum_y\rho(y)\sum_x\mathbf m_U(x\mid y,c)
                        \varphi(x)\otimes\varphi(y),
       \label{eq:algorithmic-cross-covariance}\\
  C_{00}^{\rho}&=\sum_y\rho(y)\varphi(y)\otimes\varphi(y),
  &\Pop_{U,E,\eta}&=C_{10}^{U,\rho}(C_{00}^{\rho}+\eta I)^{-1}.
       \label{eq:algorithmic-conditional-operator}
\end{align}
On a finite state set with delta features and positive present masses,
the unregularized column formula becomes
\begin{equation}
  \langle e_x,\Pop_{U,E,0}e_y\rangle
        =\mathbf m_U(x\mid y,c).
  \label{eq:algorithmic-delta-transition}
\end{equation}
On a countable set this formula holds on each eligible coordinate
column, but does not assert a bounded inverse of $C_{00}^\rho$.
A column-substochastic matrix acts contractively on $\ell^1$ masses;
it need not define a bounded operator on unweighted $\ell^2$.
For example, sending every input state to one fixed output state is
bounded on $\ell^1$ but sums coordinates without an $\ell^2$ bound.
The space and the use of regularization are therefore essential.

The missing mass in \eqref{eq:conditional-algorithmic-probability}
represents nonhalting programs; restricting the output alphabet to
valid state codes can discard additional halting outputs.  One may retain it as a sub-Markov
law, assign it to a cemetery state, or normalize the columns as an
additional modeling decision.  Normalizing a lower-semicomputable
semimeasure need not yield a computable probability law.  Neither the
directed weight $\mathbf m_U(x\mid y,c)$ nor a generic normalized
version is a symmetric positive-semidefinite state kernel.  It
belongs in the transition law, while $k_K$ or $k_S$ supplies the
feature inner products.

\begin{Proposition}[Well-posed algorithmic covariance operators]
\label{prop:wellposed}
Assume the RKHS is separable, its feature map is strongly measurable,
and $k(x,x)\le\kappa^2$.  Let $C_{01}^{U,\rho}=(C_{10}^{U,\rho})^*$.
Then $C_{00}^{\rho}$ is positive trace class,
$C_{10}^{U,\rho}$ and $C_{01}^{U,\rho}$ are trace class, and each of
\begin{equation}
  (C_{00}^\rho+\eta I)^{-1}C_{01}^{U,\rho},\quad
  (C_{00}^\rho+\eta I)^{-1}C_{10}^{U,\rho},\quad
  C_{10}^{U,\rho}(C_{00}^\rho+\eta I)^{-1},\quad
  C_{01}^{U,\rho}(C_{00}^\rho+\eta I)^{-1}
  \label{eq:algorithmic-four-operators}
\end{equation}
has norm at most $\kappa^2/\eta$ for $\eta>0$.
The first and third are adjoints; the second and fourth \mbox{are adjoints.}
\end{Proposition}
\begin{proof}
The trace norm of $\varphi(x)\otimes\varphi(y)$ is at most
$\kappa^2$.  The sum of the joint weights
$\rho(y)\mathbf m_U(x\mid y,c)$ is at most one, so the cross-covariance
series converges in trace norm with that bound.  Positivity and the
trace bound for $C_{00}^\rho$ follow from its rank-one expansion.
Its resolvent has norm at most $\eta^{-1}$, proving all four bounds.
Taking adjoints proves the pairings.
\end{proof}

No invariance of $\rho$ under this algorithmic law is assumed here.
These operators are therefore well-defined regularized feature
operators; their existence alone does not make them the stationary
$L^2(\rho)$ transfer operators of Section~\ref{sec:operators}.

\subsection{Effective Observation Covers for Deterministic Dynamics}

A finite measurement identifies a cell rather than an exact continuous
state. Even deterministic evolution may send the states in one input cell
to several output cells. An outer cover lists every possible output cell,
possibly with extra cells; its size measures the remaining ambiguity at the
declared resolution. This is a coding problem about measurements, separate
from the feature geometry of the RKHS.

For a represented continuous state, let $Q_\varepsilon(x)$ denote
a finite code of its observation cell.  The observation scheme,
boundary convention, and finite codes for the scales are fixed.
An observation code may be supplied as data even when exact cell
membership is not computable from arbitrary Cauchy names at a boundary.
The algorithmic transition weight is the discrete object
\begin{equation}
  \mathbf m_{U,\varepsilon,\tau}(x\mid y)
   \asymp 2^{-K_U(Q_\varepsilon(x)\mid
                   Q_\varepsilon(y),\tau,\varepsilon,c)}.
  \label{eq:finite-resolution-algorithmic-transition}
\end{equation}
A density value, whose units change under coordinates, cannot replace
this cell probability or description weight.

Write $C_\delta(a)=\{y:Q_\delta(y)=a\}$.  An effective cover procedure
for a computable map $F$ is a fixed program $\mathcal C_F$ that, given
$(a,\tau,\delta,\varepsilon)$, terminates with a finite ordered list of
distinct output codes
\begin{equation}
  \mathcal C_F(a;\tau,\delta,\varepsilon)
       =(b_1,\ldots,b_N),\qquad
  Q_\varepsilon(F^\tau y)\in\{b_1,\ldots,b_N\}
       \quad(y\in C_\delta(a)).
  \label{eq:effective-observation-cover}
\end{equation}
The list may be an outer cover; it need not be the exact reachable
set.  For a nonempty input cell, $N\ge1$.  Its cardinality is known
to the decoder because the program terminates with the whole list.

\begin{Proposition}[Finite-resolution deterministic transition]
\label{prop:deterministic-transition}
Suppose the cover procedure in
\eqref{eq:effective-observation-cover} is available, and
$a=Q_\delta(y)$.  Then
\begin{equation}
  K_U(Q_\varepsilon(F^\tau y)\mid a,\tau,\delta,\varepsilon,c)
       \le K_U(\mathcal C_F\mid c)+\lceil\log_2N\rceil+O(1).
  \label{eq:simple-deterministic-transition}
\end{equation}
If a uniform cover compiler satisfies
$K_U(\mathcal C_F\mid c)\le K_U(F\mid c)+d$, the first term can be
replaced by $K_U(F\mid c)+d$.  In particular, an effective singleton
cover gives
\begin{equation}
  K_U(Q_\varepsilon(F^\tau y)\mid a,\tau,\delta,\varepsilon,c)
       \le K_U(\mathcal C_F\mid c)+O(1).
  \label{eq:refined-deterministic-transition}
\end{equation}
\end{Proposition}
\begin{proof}
Describe the cover program with a self-delimiting description and run
it on the conditional inputs.  Its terminating output tells the
decoder $N$.  Append the index of the correct member using exactly
$\lceil\log_2N\rceil$ bits.  For each decoded first part and fixed
conditional input, the second part has a known length, so the
concatenated descriptions remain prefix-free.  Unused binary indices
can be rejected.  When $N=1$ no index bits are required.  A fixed
interpreter supplies the additive constant, and the compiler
inequality gives the optional bound in terms of $F$.
\end{proof}

The decoder-known cardinality is what permits a fixed-length index.
An enumeration of unknown size without a termination certificate would
instead require a known upper bound or an additional self-delimiting
integer code.  Also, $\tau$ and both scales are already conditioned
on in \eqref{eq:simple-deterministic-transition}; they do not require
an additional $O(\log\tau)$ transmission charge.

Computability and a modulus of continuity do not by themselves give
an exact cell-list procedure.  For a concrete boundary obstruction,
let the computable constant $r_e$ equal $1/2-2^{-t-2}$ if machine
$e$ halts at time $t$, and $1/2$ otherwise.  These reals are uniformly
computable by finite simulation, and the constant maps $F_e(y)=r_e$
have trivial continuity moduli.  With cells $[0,1/2)$ and $[1/2,1]$,
an algorithm returning the exact singleton image cell for every $e$
would decide nonhalting.  Returning both cells is a valid effective
outer cover.  This example explains why a cover hypothesis, rather
than an implicit exact boundary decision, appears in the proposition.

For aligned dyadic observations of the doubling map on the circle,
the useful singleton situation is explicit.  If the output scale is
$2^{-m}$ and the input scale is $2^{-(m+\tau)}$, each input cylinder
determines the $m$ output bits after $\tau$ shifts.  On a symbolic
presentation the decoder reads those bits directly.  For an ODE flow,
the same proposition applies when the chosen finite lag and input
cells admit a certified effective outer cover of the flow image.
For stochastic dynamics, a singleton cover is generally unavailable;
the conditional law of the output cells becomes the relevant object.

\subsection{Worst-Case Cell Counts and Metric Entropy Are Different}

\begin{Remark}[The index term is necessary]
\label{rem:expansion-index}
For the one-sided binary shift, let $Q_m$ reveal the first $m$ symbols.
The number of possible output $m$-blocks after $\tau$ shifts from any
given input $m$-block is
\begin{equation}
  N_\tau(m)=2^{\min(\tau,m)}.
  \label{eq:shift-endpoint-cover-count}
\end{equation}
When $\tau=m$, every $m$-bit output block is possible.  For fixed
conditional input, fewer than $2^{m-r}$ outputs can have prefix
complexity below $m-r$.  Hence a uniformly selected output requires
at least $m-r$ bits with probability at least $1-2^{-r}$.
This proves a necessity statement for some or typical endpoints,
not for every endpoint: the all-zero output has a short description.
The same calculation represents dyadic doubling away from the
binary-expansion ambiguity, or directly in symbolic coordinates.
\end{Remark}

There are two reasons that this index cost is not automatically a
Kolmogorov--Sinai entropy rate.  First, a fixed observation scheme with
$M$ cells always satisfies $N_\tau\le M$.  Thus
$\log_2N_\tau/\tau\to0$ at fixed resolution, including for
positive-entropy dynamics.  Brudno's theorem instead counts the
information in a growing trajectory name.

Second, even a growing worst-case count depends on support rather
than on typical probabilities.  Equip the binary shift with Bernoulli
measure $\mu_p$, where the probability of a one is $p\in(0,1)$.
Every finite block remains possible, so
\eqref{eq:shift-endpoint-cover-count} is unchanged.  In the coupled
limit $\tau=m\to\infty$, the normalized worst-case logarithm is
one bit.  The generating-partition entropy and Brudno rate are instead
\begin{equation}
  h_{\mu_p}(T)=H_2(p)
       =-p\log_2p-(1-p)\log_2(1-p).
  \label{eq:biased-bernoulli-entropy}
\end{equation}
For $p=1/4$ this is approximately $0.811278$, strictly below one.
Even counting all length-$n$ histories gives $2^n$ in each of these
systems, while their metric entropies vary with $p$.  A worst-case
cover estimate cannot be converted into a measure-specific
information rate without additional assumptions.

A computable output-cell law $\nu(b\mid a)$ provides the appropriate
average comparison.  Conditional prefix coding yields
\begin{equation}
  H_2(\nu(\cdot\mid a))
  \le \E_{b\sim\nu(\cdot\mid a)}K_U(b\mid a,c)
  \le H_2(\nu(\cdot\mid a))+K_U(\nu\mid c)+O(1).
  \label{eq:conditional-cell-entropy}
\end{equation}
The upper bound follows from \eqref{eq:conditional-law-code}; the
lower bound uses Kraft's inequality for the fixed conditional input.
For independent biased Bernoulli blocks, this entropy is $mH_2(p)$,
rather than the worst-case $m$.  Computability of this conditional
cell law must be supplied; it is not implied just by continuity of
the underlying state map.

\subsection{A Prior over Transition Mechanisms}

The shortness of a stochastic mechanism is most directly represented
by a mixture over laws.  Let $a$ range over distinct finite model
descriptors specifying computable Markov semikernels
$\nu^a_\tau(x\mid y)$ on a declared coded state space.  With
$w_a=2^{-K_U(a\mid c)}$, define
\begin{align}
  M_\tau(x\mid y)&=\sum_a w_a\nu^a_\tau(x\mid y),
       \label{eq:universal-markov-mixture}\\
  C_{10}^{M}&=\sum_y\rho(y)\sum_x
             M_\tau(x\mid y)\varphi(x)\otimes\varphi(y).
       \label{eq:universal-mixture-cross-covariance}
\end{align}
Choosing one shortest prefix description for each finite descriptor
gives $\sum_aw_a\le1$.  Thus this is a sub-Markov law, and bounded
features give the same well-posedness result as
Proposition~\ref{prop:wellposed}.  If the true law is represented by
$a_*$, then
\begin{equation}
  M_\tau(x\mid y)\ge 2^{-K_U(a_*\mid c)}\nu^{a_*}_\tau(x\mid y).
  \label{eq:transition-model-dominance}
\end{equation}
This is the model-level simplicity guarantee; it does not force each
noisy realization to have a short description
\citep{solomonoff1964,hutter2005}.

There are two distinct extensions to paths.  Selecting one model
for the whole \mbox{path gives}
\begin{equation}
  M^{\rm path}(x_{1:n}\mid x_0)
     =\sum_aw_a\prod_{t=0}^{n-1}\nu^a_\tau(x_{t+1}\mid x_t)
     \ge w_{a_*}\prod_{t=0}^{n-1}
                         \nu^{a_*}_\tau(x_{t+1}\mid x_t).
  \label{eq:fixed-transition-model-path}
\end{equation}
Taking negative logarithms charges the true descriptor once.
In contrast, $\prod_tM_\tau(x_{t+1}\mid x_t)$ mixes the model
separately at each transition; its direct dominance bound pays the
same descriptor cost at every step.  A one-step mixture operator
should not be assigned the whole-path bound without specifying
which of these models is used.

The two algorithmic constructions therefore answer different
questions.  The direct conditional semimeasure assigns description
weights to endpoints; the model mixture assigns weights to
transition mechanisms and averages their outcomes.  Either law may
be combined with a Kolmogorov or Solomonoff observable kernel.
Changing that law changes the modeled dynamics, whereas changing
the kernel changes its feature geometry.  Finite models for maps,
flow observations, and discretized SDEs must state both choices,
together with their observation scale and approximation errors.

\section{Finite-Data Operators for Kolmogorov and Solomonoff Kernels}
\label{sec:empirical-algebra}

An executable calculation on the Kolmogorov RKHS or SGHS replaces its ideal
kernel by a declared finite kernel or other evaluable positive-semidefinite
surrogate.  We derive the resulting Koopman and transfer eigenfunctions and
quantify the effect of changing that surrogate.  The algebra holds for
arbitrary lagged pairs; stationarity, independence, or mixing is needed only
when interpreting the resulting matrices as statistical estimates.

The reduction uses established empirical RKHS factorizations
\citep{klus2020,mollenhauer2019,kostic2022regression}. Its role here is to
state the four reconstructions under one convention, including singular
present Grams and future features outside the present span. It is not a
new general finite-rank \mbox{spectral principle.}

\subsection{A Reduction That Preserves the Eigenfunction}

The calculation has two coordinate systems: vectors of sample coefficients
and functions in the RKHS. A synthesis map converts the former into the
latter. Gram matrices record inner products of the synthesized kernel
sections: $(G_{00})_{ij}=k(x_i,x_j)$ and
$(G_{01})_{ij}=k(x_i,y_j)$. Keeping the synthesis map in the reduction is
what allows a matrix eigenvector to be turned back into an observable.

Let $(x_i,y_i)_{i=1}^n$ be observed pairs, with $y_i$ one lag after $x_i$.
For the chosen RKHS define the synthesis maps
\[
  \Phi v=\sum_{i=1}^n v_i\varphi(x_i),\qquad
  \Psi v=\sum_{i=1}^n v_i\varphi(y_i),
  \qquad v\in\mathbb R^n,
\]
and let
\begin{equation}
 \begin{aligned}
  G_{00}=\Phi^*\Phi,\qquad G_{01}=\Phi^*\Psi,\qquad
  G_{10}=\Psi^*\Phi=G_{01}^*,\\
  A_\eta=\Phi\Phi^*+n\eta I_{\Hk},\qquad
  B_\eta=(G_{00}+n\eta I_n)^{-1}.
 \end{aligned}
  \label{eq:empirical-grams}
\end{equation}
The sample covariances are $\widehat C_{00}=n^{-1}\Phi\Phi^*$,
$\widehat C_{10}=n^{-1}\Psi\Phi^*$, and
$\widehat C_{01}=n^{-1}\Phi\Psi^*$.  Inserting these in
\eqref{eq:op-kernel-operators}--\eqref{eq:op-embedded-operators} gives
\begin{align}
  \widehat\Kop_{k,\eta}&=A_\eta^{-1}\Phi\Psi^*,
  &\widehat\Pop_{k,\eta}&=A_\eta^{-1}\Psi\Phi^*,\label{eq:empirical-kernel-operators}\\
  \widehat\Pop_{k,E,\eta}&=\Psi\Phi^*A_\eta^{-1},
  &\widehat\Kop_{k,E,\eta}&=\Phi\Psi^*A_\eta^{-1}.
  \label{eq:empirical-embedded-operators}
\end{align}
The factor $n\eta$ in \eqref{eq:empirical-grams} follows from averaging
the covariances.  Changing this convention changes the effective
regularization.

\begin{Lemma}[Finite-rank reduction without cancellation]
\label{lem:empirical-reduction}
Let $L:\mathbb C^n\to\mathcal H$ and $R:\mathcal H\to\mathbb C^n$ be
bounded, and put $S=LR$, $M=RL$.  If $Mv=\zeta v$ with $v\ne0$ and
$\zeta\ne0$, then $f=Lv\ne0$ and $Sf=\zeta f$.
Conversely, if $Sf=\zeta f$ with $f\ne0$ and $\zeta\ne0$, then
$v=Rf\ne0$ satisfies $Mv=\zeta v$, and $f=\zeta^{-1}Lv$.
No independence assumption on the columns of $L$ is needed.
\end{Lemma}
\begin{proof}
The identities $SL=LM$ and $RS=MR$ give both eigenvalue equations.
If $Lv=0$, then $Mv=RLv=0$, contradicting $\zeta v\ne0$.
Similarly, $Rf=0$ contradicts $Sf\ne0$.  Finally,
$Lv=LRf=Sf=\zeta f$ in the converse direction.
\end{proof}

\begin{Proposition}[Four empirical reductions]
\label{prop:empirical-four}
For $\eta>0$, each row of Table~\ref{tab:empirical-four} gives a matrix
eigenproblem and its corresponding nonzero-eigenvalue eigenfunction for
\eqref{eq:empirical-kernel-operators}--\eqref{eq:empirical-embedded-operators}.
The formulas remain valid when either feature array is rank deficient.
\end{Proposition}
\vspace{-12pt}
\begin{table}[H]
\small
\caption{Exact empirical eigenfunction reconstructions.  The operators act
on the common RKHS, and the displayed matrices act on coefficient vectors.
The Perron--Frobenius reconstructions retain the future feature sections.}
\label{tab:empirical-four}

\begin{tabularx}{\textwidth}{lll}
\toprule
\textbf{Operator} & \textbf{Matrix Equation,} \bm{$\zeta\ne0$} & \textbf{Eigenfunction in} \bm{$\Hk$}\\
\midrule
Kernel Koopman & $B_\eta G_{10}v=\zeta v$ & $\Phi v$\\
Kernel Perron--Frobenius & $B_\eta G_{01}v=\zeta v$ & $A_\eta^{-1}\Psi v$\\
Embedded Perron--Frobenius & $G_{01}B_\eta v=\zeta v$ & $\Psi B_\eta v$\\
Embedded Koopman & $G_{10}B_\eta v=\zeta v$ & $\Phi v$\\
\bottomrule
\end{tabularx}

\end{table}

\begin{proof}
From $A_\eta\Phi=\Phi(G_{00}+n\eta I_n)$ and invertibility,
\begin{equation}
  A_\eta^{-1}\Phi=\Phi B_\eta,\qquad
  \Phi^*A_\eta^{-1}=B_\eta\Phi^*.
  \label{eq:empirical-intertwining}
\end{equation}
For the kernel Koopman operator take $L=\Phi$ and $R=B_\eta\Psi^*$.
Then $LR=\widehat\Kop_{k,\eta}$ and $RL=B_\eta G_{10}$.
For the kernel Perron--Frobenius operator take
$L=A_\eta^{-1}\Psi$, $R=\Phi^*$, giving $RL=B_\eta G_{01}$.
For its embedded counterpart take $L=\Psi B_\eta$, $R=\Phi^*$, giving
$LR=\widehat\Pop_{k,E,\eta}$ and $RL=G_{01}B_\eta$.
Finally take $L=\Phi$, $R=\Psi^*A_\eta^{-1}$ for embedded Koopman;
then $RL=G_{10}B_\eta$.  Apply Lemma~\ref{lem:empirical-reduction} to each
factorization.
\end{proof}

These formulas use neither $G_{00}^{-1}$ nor a cancellation of $\Phi$.
For a zero matrix eigenvalue, the proposed lift may vanish; a zero vector
is not an eigenfunction.  If the lift is nonzero it is an operator
eigenfunction at zero, but the matrix does not represent every vector in
the full operator kernel.  In particular, an infinite-dimensional
finite-rank operator has additional zero modes.  Computations must check
the norm of the lifted function and distinguish those modes from the
nonzero spectrum.  An unregularized pseudoinverse construction is a
different estimator and needs a separate specification.

All reconstructions admit ordinary kernel evaluation.  Define the vectors
\[
  g_x=(k(x_i,x))_{i=1}^n,\qquad h_x=(k(y_i,x))_{i=1}^n.
\]
The Koopman rows
evaluate as $g_x^\top v$, and embedded Perron--Frobenius evaluates as
$h_x^\top B_\eta v$.  For kernel Perron--Frobenius the identity
\begin{equation}
  A_\eta^{-1}
  =\frac1{n\eta}\bigl(I_{\Hk}-\Phi B_\eta\Phi^*\bigr)
  \label{eq:empirical-woodbury}
\end{equation}
gives
\begin{equation}
  (A_\eta^{-1}\Psi v)(x)
  =\frac1{n\eta}\left(h_x^\top v-g_x^\top B_\eta G_{01}v\right).
  \label{eq:empirical-pf-evaluation}
\end{equation}
To verify \eqref{eq:empirical-woodbury}, multiply its right side by
$A_\eta$ and use
$(G_{00}+n\eta I_n)B_\eta=I_n$; all terms containing $\Phi$ cancel.
Thus even the reconstruction that includes $A_\eta^{-1}$ is executable
from kernel evaluations and finite matrices.

\subsection{A Counterexample That Tests the Future-Feature Directions}

A finite eigenproblem can have the correct eigenvalue and an incorrect
function reconstruction.  Consider a two-dimensional feature space and
one observed \mbox{transition, with}
\begin{equation}
  \Phi=e_1,\qquad\Psi=\frac{e_1+e_2}{\sqrt2},\qquad n=\eta=1.
  \label{eq:empirical-counterexample-features}
\end{equation}
This is a valid positive-definite kernel on two states, with both diagonal
values equal to one.  Here $G_{00}=1$, $G_{01}=G_{10}=1/\sqrt2$, and
both Perron--Frobenius matrix problems have
$v=1$ and $\zeta=1/(2\sqrt2)$.  Nevertheless,
\begin{equation}
  \widehat\Pop_{k,\eta}
    =\begin{pmatrix}1/(2\sqrt2)&0\\1/\sqrt2&0\end{pmatrix},
  \qquad
  \widehat\Pop_{k,E,\eta}
    =\begin{pmatrix}1/(2\sqrt2)&0\\1/(2\sqrt2)&0\end{pmatrix}.
  \label{eq:empirical-counterexample-operators}
\end{equation}
The candidate $\Phi G_{00}^{-1}v=e_1$ is an eigenfunction of neither:
its residual norms are $1/\sqrt2$ and $1/(2\sqrt2)$, respectively.
Table~\ref{tab:empirical-four} instead gives
$A_\eta^{-1}\Psi=(1/(2\sqrt2),1/\sqrt2)^\top$ and
$\Psi B_\eta=(1/(2\sqrt2),1/(2\sqrt2))^\top$, both with zero residual.
The discrepancy is present even though $G_{00}$ is invertible.

The obstruction is the component of $\Psi$ outside
$\operatorname{Ran}\Phi$.  Tests in which $\Phi$ already spans the entire
feature space cannot detect that omission.  This example motivates tests
with fewer samples than feature dimensions, future features outside the
present span, and genuinely repeated sample features.  Numerical evidence
for a reduction should include the residual of its reconstructed function,
in addition to agreement between lists of \mbox{matrix eigenvalues.}

\subsection{What a Gram Approximation Controls}

For the kernel Koopman row, let
\begin{equation}
  M=(G_{00}+n\eta I_n)^{-1}G_{10},\qquad
  \widetilde M=(\widetilde G_{00}+n\eta I_n)^{-1}\widetilde G_{10}.
  \label{eq:empirical-perturbed-matrices}
\end{equation}
The comparison is in the shared $n$-dimensional coefficient coordinates.
If the two kernels differ, their eigenfunction lifts also differ; a
matrix bound alone does not identify the reconstructed observables.

\begin{Proposition}[Deterministic Gram perturbation]
\label{prop:empirical-gram-perturbation}
Suppose $G_{00}$ and $\widetilde G_{00}$ are positive semidefinite, and
write $E_0=\widetilde G_{00}-G_{00}$,
$E_1=\widetilde G_{10}-G_{10}$, and
$\delta_i=\|E_i\|_{\mathrm{op}}$.  Then
\begin{equation}
  \|\widetilde M-M\|_{\mathrm{op}}
  \le\frac{\delta_1}{n\eta}
      +\frac{\delta_0\|G_{10}\|_{\mathrm{op}}}{(n\eta)^2}.
  \label{eq:empirical-PSD-perturbation}
\end{equation}
If the kernel values differ by at most $\delta$ on every required present
and lagged pair, and the reference kernel satisfies
$k(z,z)\le\kappa^2$ on those states, then
\begin{equation}
  \|\widetilde M-M\|_{\mathrm{op}}
  \le\frac{\delta}{\eta}
       +\frac{\kappa^2\delta}{\eta^2}.
  \label{eq:empirical-uniform-perturbation}
\end{equation}
\end{Proposition}
\begin{proof}
Put $D=G_{00}+n\eta I_n$ and $\widetilde D=D+E_0$.  The resolvent
identity gives
\[
  \widetilde M-M
  =\widetilde D^{-1}E_1-\widetilde D^{-1}E_0D^{-1}G_{10}.
\]
Both inverse norms are at most $(n\eta)^{-1}$ by positive
semidefiniteness.  Taking norms proves
\eqref{eq:empirical-PSD-perturbation}.  An $n\times n$ matrix whose
entries have modulus at most $\delta$ has operator norm at most
$n\delta$.  Also $\|G_{10}\|_{\mathrm{op}}
\le\|\Psi\|_{\mathrm{op}}\|\Phi\|_{\mathrm{op}}
\le n\kappa^2$.  Substitution proves the second bound.
\end{proof}

Positive semidefiniteness removes the need for a smallness condition on
$\delta_0$ in this proposition.  If only $G_{00}\succeq0$ is known, an
alternative bound follows when $\delta_0<n\eta$ by replacing the first
inverse bound with $(n\eta-\delta_0)^{-1}$.  An indefinite compression
dissimilarity is therefore not interchangeable with a PSD kernel.
The proposition controls surrogate error at a fixed sample and ridge
level.  It supplies no estimate of an unknown ideal-kernel remainder,
and contains no sampling bound.  Decreasing $\eta$ requires correspondingly
better Gram accuracy, as the explicit $\eta^{-2}$ factor shows.

\subsection{Spectral Consequences Require Resolvent Control}

A small operator error need not imply a comparably small eigenvalue error.
We use the resolvent and finite-matrix pseudospectrum introduced in
Section~\ref{sec:preliminaries}. The Riesz projection for an isolated cluster
is the integral of the resolvent around a positively oriented contour enclosing
that cluster, divided by $2\pi i$. It projects onto the enclosed generalized
eigenspaces.

Let $\epsilon\ge\|\widetilde M-M\|_{\mathrm{op}}$.  Define the closed
$\epsilon$-pseudospectrum by
\begin{equation}
  \sigma_\epsilon(M)
  =\{z\in\mathbb C:s_{\min}(zI_n-M)\le\epsilon\}.
  \label{eq:empirical-pseudospectrum}
\end{equation}
Every eigenvalue of $\widetilde M$ belongs to this set: for a unit
eigenvector $v$ at $z$,
$\|(zI_n-M)v\|=\|(\widetilde M-M)v\|\le\epsilon$.
For normal $M$ this implies distance at most $\epsilon$ to
$\sigma(M)$.  A nonnormal matrix need not obey that eigenvalue bound.
For example, adding $\epsilon e_m e_1^\top$ to the size-$m$ nilpotent
Jordan block with ones on its superdiagonal moves its eigenvalues from
zero to the roots of $z^m=\epsilon$.  A perturbation of norm $\epsilon$
can therefore move them a distance $\epsilon^{1/m}$.

One useful conditional statement concerns an isolated spectral cluster.
Let $\Gamma$ be a positively oriented rectifiable simple closed contour
in the resolvent set of $M$, and put
$r_\Gamma=\sup_{z\in\Gamma}\|(zI_n-M)^{-1}\|_{\mathrm{op}}$.
If $\epsilon r_\Gamma<1$, the Neumann series places $\Gamma$ in the
resolvent set of $\widetilde M$ and bounds its resolvent by
$r_\Gamma/(1-\epsilon r_\Gamma)$.  For the Riesz projections onto the
enclosed clusters, the resolvent identity and contour integral give
\begin{equation}
  \|\widetilde\Pi_\Gamma-\Pi_\Gamma\|_{\mathrm{op}}
  \le\frac{\operatorname{length}(\Gamma)}{2\pi}
       \frac{\epsilon r_\Gamma^2}{1-\epsilon r_\Gamma}.
  \label{eq:empirical-cluster-bound}
\end{equation}
Indeed, the difference of resolvents is
$(zI_n-\widetilde M)^{-1}(\widetilde M-M)(zI_n-M)^{-1}$;
integrating its norm proves the display.  The same argument applies along
$M+t(\widetilde M-M)$, $0\le t\le1$, so the enclosed algebraic
multiplicity is preserved.  This is a conditional cluster bound, not an
assertion that every computed mode approximates a dynamical eigenfunction.

Application to an infinite-dimensional Koopman or transfer operator still
requires a justified link between that operator and the empirical matrix,
including the relevant function space, sampling assumptions, approximation
error, and resolvent or residual \mbox{control
\citep{mollenhauer2022,colbrook2023resdmd,colbrook2024rigorous}.}
For comparisons across kernels, reconstructed functions should additionally
be normalized and compared in a common space, for example held-out
$L^2(\rho)$ residuals or principal angles between represented subspaces.
Agreement of eigenvalues from two implementations tests their algebra; it
does not by itself establish dynamical accuracy.

\section{From Ideal Kernels to Finite Operator Models}
\label{sec:approximation}
The preceding operator constructions accept any kernel satisfying their assumptions. For \(k_{\mathrm K}\) and \(k_{\mathrm S}\), however, writing a finite matrix does not make its entries computable. The distinction between the ideal geometry and its executable model is therefore part of \mbox{the method.}

\subsection{Truncation and Feature Error}
There are two distinct approximation costs: discarding features creates an error bounded by their
total weight, and evaluating retained features at finite accuracy perturbs
their values. The following bound separates these costs before either is
propagated through an operator estimator. A universal kernel, a restricted
executable feature language, and a finite regularized estimator are therefore
three different objects; an error bound is needed to connect them.

\begin{Proposition}[A deterministic kernel approximation bound]
\label{prop:finite-kernel-error}
Let \(k(x,y)=\sum_j w_jv_j(x)v_j(y)\), where \(w_j>0\),
\(\sum_jw_j\leq1\), and \(|v_j|\leq1\). For a finite index set \(F\), let
\[
 \widetilde k_F(x,y)=\sum_{j\in F}w_j\widetilde v_j(x)\widetilde v_j(y),
 \qquad |\widetilde v_j|\leq1,\qquad
 \sup_x|v_j(x)-\widetilde v_j(x)|\leq\epsilon_j.
\]
Then
\begin{equation}
 \sup_{x,y}|k(x,y)-\widetilde k_F(x,y)|
 \leq \sum_{j\notin F}w_j+2\sum_{j\in F}w_j\epsilon_j
 =:\varepsilon_F.
 \label{eq:finite-kernel-error}
\end{equation}
For either an \(n\)-point Gram matrix or an \(n\)-by-\(n\) cross-Gram matrix,
the corresponding operator-norm error is at most \(n\varepsilon_F\).
\end{Proposition}
\begin{proof}
The omitted terms contribute at most their total weight. For a retained
term, write \(v(x)v(y)-\widetilde v(x)\widetilde v(y)
=[v(x)-\widetilde v(x)]v(y)+\widetilde v(x)[v(y)-\widetilde v(y)]\).
Its absolute value is at most \(2\epsilon_j\). Finally the spectral norm
of an \(n\)-by-\(n\) matrix with entries bounded by \(\varepsilon_F\) is
at most its Frobenius norm \(n\varepsilon_F\).
\end{proof}
For a known increasing exhaustion of the ideal features, the tail in
\eqref{eq:finite-kernel-error} tends to zero. In the SGHS, such an
exhaustion exists set-theoretically, but determining all valid programs
below a length cutoff requires semantic decisions about totality and
boundedness. No effective tail rate is supplied by Kraft's inequality.
The Kolmogorov profile kernel presents a different obstruction: even the
retained exact conditional complexities are \mbox{generally uncomputable.}

Consequently a finite \emph{declared code} is a model in its own right.
One can enumerate a restricted language with known bounded total evaluators,
or specify finite conditional prefix-code tables
\(\ell(x\mid p,c)\) and set
\[
 \widetilde q_p(x)=2^{-\ell(x\mid p,c)}.
\]
These tables define a valid finite profile kernel. They are not certified
approximations to \(K_U\) unless an additional error estimate is proved.
Likewise, a feature given an advantageous short code represents an explicit
prior judgment, which must be exposed to the reader and compared with
alternatives.

\subsection{What Operator Approximation Requires}
A convergent kernel approximation, a sampling argument, and a regularization
schedule answer different questions. The Gram perturbation results of Section~\ref{sec:empirical-algebra} control finite regularized algebra at a fixed \(\eta>0\).
Their inverse powers of \(\eta\) explain why reducing regularization can
amplify feature or covariance error. A claim involving \(n\to\infty\) and
\(\eta_n\to0\) must control these errors jointly, as well as dependence
between observations \citep{mollenhauer2022}.

Even an accurate finite operator need not have stable individual
eigenvalues. The additional spectral structures discussed above supply
special cases where classical RKHS results can be recovered; they are
conditions on the kernel and dynamics, not consequences of short programs
alone. In applications without those conditions, residuals, resolvents,
and invariant-subspace diagnostics are more defensible than an
unqualified claim of spectral convergence
\citep{colbrook2024rigorous,colbrook2023resdmd}.

\subsubsection*{A Reproducible Finite Procedure}
Declare the state representation, feature evaluators, code lengths,
normalization, and output loss. Fix training, validation, and test
boundaries before fitting preprocessing. Form the feature or Gram
covariances with a documented orientation and solve the regularized
operator problem. Evaluate every method using the same observable
prediction or independently specified spectral target. Report
conditioning, residuals, and sensitivity to regularization alongside
predictive error. This procedure studies a particular finite prior;
evidence about the ideal kernels requires the extra approximation
assumptions just stated.

\section{Comparing Algorithmic and Classical Geometries}
\label{sec:comparison}
The comparison concerns RKHS representation and regularization before it concerns a numerical prediction score. If the same observable is an eigenfunction of the same true Koopman operator in two invariant spaces, its dynamical eigenvalue does not change with the kernel. What can change is its norm, approximation error, the conditioning of an estimator, and the amount of data needed to expose it.

\subsection{A Common Target and a Common Loss}
For a bounded inclusion \(J_k:\mathcal H_k\to L^2(\rho)\) and a fixed target \(\phi\in L^2(\rho)\), define
\begin{equation}
 \mathcal A_k(\eta;\phi)=
 \inf_{f\in\mathcal H_k}
 \left\{\|J_kf-\phi\|_{L^2(\rho)}^2+\eta\|f\|_{\mathcal H_k}^2\right\},
 \qquad \eta>0.
 \label{eq:approx-regularization-gap}
\end{equation}
The unique minimizer is
\[
 f_{k,\eta}=(J_k^*J_k+\eta I)^{-1}J_k^*\phi.
\]
This formula holds even when \(\phi\) is not in the range of \(J_k\). Under the compact Mercer assumptions of Section~\ref{sec:mercer}, write
\(\phi=\sum_j\phi_j e_j+\phi_\perp\), where \(e_j\) are the positive Mercer modes and \(\phi_\perp\perp\overline{\Ran J_k}\). Then
\begin{align}
 J_k f_{k,\eta}
   &=\sum_j\frac{\sigma_j}{\sigma_j+\eta}\phi_j e_j,\nonumber\\
 \mathcal A_k(\eta;\phi)
   &=\|\phi_\perp\|_2^2+
      \sum_j\frac{\eta}{\sigma_j+\eta}|\phi_j|^2,
 \label{eq:comparison-mercer-functional}\\
 \|J_kf_{k,\eta}-\phi\|_2^2
   &=\|\phi_\perp\|_2^2+
      \sum_j\frac{\eta^2}{(\sigma_j+\eta)^2}|\phi_j|^2,\nonumber\\
 \|f_{k,\eta}\|_{\mathcal H_k}^2
   &=\sum_j\frac{\sigma_j}{(\sigma_j+\eta)^2}|\phi_j|^2.
 \nonumber
\end{align}
Each identity follows by minimizing the independent quadratic in the normalized RKHS coordinate \(h_j\), where \(J_kh_j=\sqrt{\sigma_j}e_j\). This is a classical Tikhonov calculation; using a Kolmogorov or Solomonoff kernel changes the spectral data supplied to it.

If \(\phi=J_kg\), comparison with the candidate \(g\) gives
\[
 \mathcal A_k(\eta;\phi)\le\eta\|g\|_{\mathcal H_k}^2.
\]
The pure prediction error has the sharper bound
\[
 \|J_kf_{k,\eta}-\phi\|_2^2
 \le\frac{\eta}{4}\|g\|_{\mathcal H_k}^2,
\]
because \(\eta^2\sigma/(\sigma+\eta)^2\le\eta/4\). Thus the short-program norm bound has a direct approximation consequence. It is still a population regularization bound for a supplied target, not a finite-sample discovery theorem.

For nonzero \(\phi\), a fixed pair of kernels and a fixed scale define the descriptive ratio
\[
 D_{1/2}(\eta;\phi)=
 \log\frac{\mathcal A_{k_1}(\eta;\phi)}
               {\mathcal A_{k_2}(\eta;\phi)}.
\]
Both denominators are positive for \(\eta>0\). The sign depends on the target and both geometries. Selecting a bandwidth or feature family after inspecting the test target makes this an oracle comparison. Selecting it on independent validation data gives a different, executable procedure. An unrestricted target-dependent kernel \(k_\phi(x,y)=\phi(x)\overline{\phi(y)}\) supplies the answer as a feature; it cannot be used to establish general kernel-selection performance.

\subsection{Gaussian Comparison and Exact Separation}
A fixed Gaussian RKHS gives one regularized approximation to an SGHS observable through \eqref{eq:comparison-mercer-functional}. This statement needs no inclusion of the two entire RKHSs. Where a constructive inclusion is available, such as Section~\ref{sec:classical-embedding}, it is stated with the requisite effective feature hypotheses.

The Boolean parity example of Section~\ref{sec:parity-example} supplies an exact comparison. With the paper's Gaussian convention and a parity program of length \(L_{\mathrm{par}}\),
\[
 \|\chi_d\|_{\mathcal H_{\gamma,d}}^2
 =\left(\frac{2}{1-e^{-\gamma}}\right)^d,\qquad
 \|\chi_d\|_{\Hsol,d}^2\le2^{L_{\mathrm{par}}}.
\]
Hence the logarithm of the ratio of squared norms is at least
\[
 d\log_2\!\left(\frac{2}{1-e^{-\gamma}}\right)-L_{\mathrm{par}}.
\]
The normalized Gaussian Mercer value is
\(\mu_d=((1-e^{-\gamma})/2)^d<2^{-d}\). Its population ridge prediction error is
\((\eta/(\mu_d+\eta))^2\), whereas the SGHS error is bounded by
\(\eta\,2^{L_{\mathrm{par}}}/4\). Along any polynomial schedule
\(\eta_d=d^{-q}\) with \(q>0\), the first tends to one and the second to zero. This is a precise asymptotic regularization separation with a supplied parity target. It does not say that an unspecified learner finds parity from unlabeled cyclic-shift trajectories.

The hypothesis that dimension is available as side information, or is read from the input representation, is part of the constant program length. Giving parity a short code also gives a modeling advantage that a sparse feature-selection baseline can exploit without universal weighting. The finite comparison includes that baseline.

\subsection{Capacity, Variance, and Dependent Data}
The effective dimension $\mathcal N_k(\eta)$ in
\eqref{eq:static-effective-dimension} counts Mercer directions at the
resolution set by the ridge: a direction contributes
$\sigma_j/(\sigma_j+\eta)$. It is a weighted count, not necessarily an
integer. In the schematic expression below, $\sigma_{\mathrm{noise}}^2$
denotes a noise variance, $n_{\mathrm{eff}}$ a sample-size term justified
by a particular dependence analysis, and
$\mathcal E_{\mathrm{approx}}(\eta)$ a surrogate-approximation term.

A classical statistical analysis often balances an approximation term with an effective-dimension term, schematically
\begin{equation}
 \mathcal A_k(\eta;\phi)+
 \frac{\sigma_{\mathrm{noise}}^2\mathcal N_k(\eta)}{n_{\mathrm{eff}}}
 +\mathcal E_{\mathrm{approx}}(\eta).
 \label{eq:comparison-risk-diagnostic}
\end{equation}
This expression is a diagnostic template, not a theorem for every transfer estimator. A rigorous risk bound must specify the noise model, estimator, source condition, mixing or independence assumption, and the way kernel approximation affects prediction \mbox{loss \citep{caponnetto2007,mollenhauer2022}}. An effective sample size cannot be introduced solely by counting overlapping windows. Nor can an operator-norm perturbation term be added to squared prediction risk without an appropriate conversion.

The template explains a legitimate tradeoff. A favorable target norm may coexist with a large effective dimension, poor covariance conditioning, or a missing feature in a finite surrogate. A smooth low-dimensional target may be better served by a specialized geometric kernel. Noise can have short descriptions under the wrong proxy, and compressor features can emphasize irrelevant regularity. No code principle rules out these outcomes.

\subsection{Empirical Matrix Gaps and Their Interpretation}
For two PSD Gram constructions on the same \(n\) paired states, set
\[
 M_r=(G_{00}^{(r)}+n\eta I)^{-1}G_{10}^{(r)},\qquad r=1,2.
\]
The resolvent identity gives
\begin{equation}
 \|M_1-M_2\|_{\op}
 \le\frac{\|G_{10}^{(1)}-G_{10}^{(2)}\|_{\op}}{n\eta}
 +\frac{\|G_{00}^{(1)}-G_{00}^{(2)}\|_{\op}
             \|G_{10}^{(2)}\|_{\op}}{(n\eta)^2}.
 \label{eq:cross-kernel-operator-gap}
\end{equation}
Both inverse norms are at most \(1/(n\eta)\), so no additional smallness condition on the Gram difference is needed. This specializes the perturbation calculation of Section~\ref{sec:empirical-algebra}.

The difference compares coefficient matrices in their common sample coordinates. It does not automatically compare reconstructed operators between different RKHSs. Their lifts, norms, and evaluation maps must also be aligned. Furthermore, a small difference between two estimators does not show either is accurate. If a true isolated eigenvalue \(\zeta\) is known, a signed comparison can instead use
\[
 |\widehat\zeta_1-\zeta|-|\widehat\zeta_2-\zeta|,
\]
together with held-out function residuals, invariant-subspace angles, and the relevant spectral conditioning. Nonnormal eigenvalues require resolvent or pseudospectral control beyond a small matrix residual.

Scale is part of every comparison. Multiplying a kernel by \(a>0\) changes a ridge calculation unless \(\eta\) is multiplied by the same factor. The experiments state their diagonal or trace normalization and their ridge selection. Scores based on a method's own weighted output coordinates are closure diagnostics in different losses; they cannot rank common physical prediction accuracy.

\subsection{What Each Representation Contributes}
Table~\ref{tab:representation-comparison} distinguishes the capabilities and assumptions of the classical and algorithmic representations.

\begin{table}[H]
\small
\caption{Classical
 and algorithmic representations within one operator framework. The listed conditions are part of the comparison, not universal performance rankings.}
\label{tab:representation-comparison}

\centering
\begin{tabular}{@{}L{0.31\widetw}L{0.48\widetw}L{0.48\widetw}@{}}

\toprule
\textbf{Representation} & \textbf{Available Structure} & \textbf{Qualification for Operator Learning}\\
\midrule

DMD & Linear measurement coordinates; direct least squares. & Cannot represent modes outside the measurement span.\\ \midrule
EDMD & Declared nonlinear dictionary; exact finite-block recovery under invariance and rank. & Dictionary completeness and conditioning are separate assumptions.\\ \midrule
Gaussian RKHS & Analytic geometric prior; executable Gram matrices. & Native composition may impose strong restrictions; finite regularized fitting remains possible.\\ \midrule
Sobolev or Mat\'ern RKHS & Derivative-based regularity and classical approximation rates. & Preservation requires appropriate regularity of the dynamics and domain.\\ \midrule
Learned neural features & Adaptive finite basis and latent evolution. & Training and representation selection require separate validation or complexity control.\\ \midrule
Kolmogorov profile RKHS & Positive features built from conditional description complexity. & Exact complexity is uncomputable; closure under composition needs its own proof.\\

\bottomrule
\end{tabular}%
\end{table}

\begin{table}[H]\ContinuedFloat
\small
\caption{\textit{Cont.}}
\centering
\begin{tabular}{@{}L{0.31\widetw}L{0.48\widetw}L{0.48\widetw}@{}}

\toprule
\textbf{Representation} & \textbf{Available Structure} & \textbf{Qualification for Operator Learning}\\
\midrule

Kolmogorov descriptor RKHS & Complexity weights on declared, interpretable atoms. & Coding equivalence is for the same descriptors and machine convention.\\ \midrule
Universal SGHS & Program-weighted observables and compiler-based composition bounds. & Semantic eligibility and exact kernel evaluation are generally noncomputable.\\\midrule
Finite coded features & Executable, explicit prior and verifiable matrices. & Does not certify approximation to the universal kernel without a tail bound.\\\midrule

Compressor features & Operational description proxy and sample-dependent representation. & PSD must be constructed; compressor cost is not exact prefix complexity.\\\midrule
Cookbook mixtures & PSD combinations of ordinary kernels with a code penalty. & The admissible cone can leave an approximation floor.\\
\bottomrule
\end{tabular}

\end{table}

\section{Compositional Kernels and Sparse Kernel-Alignment Flows}
\label{sec:cookbook-shadows}
A finite operator model need not start from individual scalar programs. It can combine familiar PSD kernels whose descriptions encode geometric structure. This section develops that route, including the limits of its reachable geometry and a correct treatment of a possibly singular optimization problem.
We call the resulting nonnegative mixture fitting procedure a sparse
kernel-alignment flow (SKAF). Alignment means approximating a supplied target
Gram matrix; it is distinct from fitting the dynamical operator after the
kernel has been chosen. Positive semidefiniteness (PSD), Gram matrices, and
prefix-code weights are reviewed in Section~\ref{sec:preliminaries} of the
main article.

\subsection{A Grammar of Valid Kernel Constructions}
Let \(\mathcal G\) be a declared countable grammar of kernels \(k_g\), with prefix lengths \(\ell(g)\) and \(k_g(x,x)\le1\). Linear, Gaussian, Laplace, Mat\'ern, periodic, and polynomial kernels supply familiar atoms when their parameter and domain conditions hold. Compositional kernel search combines such structures \citep{duvenaud2013,duvenaud2014}. Nonnegative sums, pointwise products, and pullbacks \(k(g_0(x),g_0(y))\) preserve positive semidefiniteness. A gated construction does \mbox{as well:}
\[
 k_{\mathrm{gate}}(x,y)
 =s(x)s(y)k_1(x,y)+(1-s(x))(1-s(y))k_2(x,y).
\]
If \(0\le s\le1\) and both atom diagonals are at most one, the gated diagonal is also at most one. A formula valid in one dimension is not automatically a radial PSD kernel in every dimension. Every grammar rule must preserve PSD on the actual input domain.

The finite prefix-weighted construction is
\begin{equation}
 k_{\mathrm C}^{(L)}(x,y)
 =\sum_{\ell(g)\le L}2^{-\ell(g)}k_g(x,y).
 \label{eq:cookbook-shadow}
\end{equation}
If the cutoff selects finitely many executable expressions, it gives an executable kernel. Kraft's inequality bounds its diagonal by one.

\begin{Proposition}[Group-level description geometry]
\label{prop:cookbook-direct-sum}
For a finite family in \eqref{eq:cookbook-shadow}, let \(\mathcal H_g\) be the RKHS of \(k_g\). The sum-kernel norm satisfies
\begin{equation}
 \|f\|_{\mathcal H_{\mathrm C}^{(L)}}^2
 =\inf_{f=\sum_{\ell(g)\le L}f_g}
       \sum_{\ell(g)\le L}2^{\ell(g)}\|f_g\|_{\mathcal H_g}^2.
 \label{eq:cookbook-shadow-norm}
\end{equation}
\end{Proposition}
\begin{proof}
Take a feature map \(\psi_g\) for each atom. Then
\[
 \varphi_{\mathrm{mix}}(x)=(2^{-\ell(g)/2}\psi_g(x))_g
\]
has kernel \eqref{eq:cookbook-shadow}. Its coefficient space maps onto the
RKHS by synthesis. Minimizing the coefficient norm over all representations
gives the formula and accounts for dependencies between the component spaces.
\end{proof}
The construction prices groups of observables. It is literally a truncated Solomonoff scalar-feature kernel only if its components and internal code costs have the appropriate program realization. A finite collection of ordinary kernels does not acquire universal coverage through repeated outer summation. Exact recovery of a chosen universal kernel requires matching feature semantics and weights; a compatible compiler generally gives a domination or equivalence statement instead.

\subsection{Compressor Targets and PSD Feature Maps}
A compressor dissimilarity need not be conditionally negative definite, so exponentiating it does not generally produce a PSD kernel. One safe construction is to choose landmarks \(z_1,\ldots,z_q\), a declared scalar response \(r\), and the explicit map
\[
 \varphi_{\mathrm{land}}(x)=\bigl(r(d(x,z_1)),\ldots,r(d(x,z_q))\bigr).
\]
With a fixed centering vector \(m\),
\begin{equation}
 k_{\mathrm{land}}(x,y)=q^{-1}\langle\varphi_{\mathrm{land}}(x)-m,\varphi_{\mathrm{land}}(y)-m\rangle
 \label{eq:centered-kc-target}
\end{equation}
is PSD by construction. This is the feature-map logic of dissimilarity-to-kernel \mbox{methods \citep{wu2018d2ke}}. The same map must be used for training and future inputs. Landmarks or centering estimated using test inputs define a transductive procedure; an inductive evaluation estimates them from training data only.

On a finite sample, eigenvalue clipping can repair a Gram matrix, but it does not by itself specify a consistent kernel for unseen points or cross-Grams. The explicit landmark map supplies that missing extension. Neither repair certifies that the compressor proxy approximates a Kolmogorov kernel.

\subsection{The Alignment Objective and Its Exact Optimality Conditions}
For matrices, the Frobenius inner product is
$\langle A,B\rangle_{\mathrm F}=\operatorname{Tr}(A^\top B)$ and its norm
is the square root of the sum of squared entries. The objective below is a
convex quadratic program (QP) with nonnegative weights. Its
Karush--Kuhn--Tucker (KKT) conditions state that an active positive weight
has zero gradient and a zero weight has nonnegative gradient; they can be
checked even when the quadratic matrix is singular.

Let \(K_\star\ne0\) be a target Gram matrix and \(K_1,\ldots,K_m\succeq0\) fixed candidate Grams. With costs \(c_i>0\) and \(\lambda>0\), define
\begin{align}
 F(w)&=\frac{\|K_\star-\sum_iw_iK_i\|_{\mathrm F}^2}
                   {\|K_\star\|_{\mathrm F}^2}
        +\lambda c^\top w,\qquad w\ge0,\label{eq:skaf-objective}\\
 Q_{ij}&=\frac{\langle K_i,K_j\rangle_{\mathrm F}}{\|K_\star\|_{\mathrm F}^2},
 &b_i&=\frac{\langle K_i,K_\star\rangle_{\mathrm F}}{\|K_\star\|_{\mathrm F}^2}.
 \nonumber
\end{align}
Thus \(F(w)=1+w^\top Qw-2b^\top w+\lambda c^\top w\). The matrix \(Q\) is a Gram matrix and is PSD, possibly singular. The penalty is a code-weighted mass when \(c_i=\ell(i)\). It is an expected code length only under a simplex constraint. A KL penalty relative to a normalized prefix prior is a different objective.

\begin{Proposition}[KKT conditions, existence, and identifiable fitted geometry]
\label{prop:skaf-kkt}
The objective has a minimizer. A feasible \(w\) is a global minimizer if and only if \vspace{-6pt}
\begin{equation}
 g(w)=2Qw-2b+\lambda c\ge0,\qquad w_i g_i(w)=0\quad\text{for all }i.
 \label{eq:skaf-kkt}
\end{equation}
The optimal weights may be nonunique. Nevertheless, all optimal weights produce the same fitted Gram matrix \(K(w)=\sum_iw_iK_i\).
\end{Proposition}
\begin{proof}
Since \(F(0)=1\), it suffices to minimize on the sublevel set \(F(w)\le1\), where \(c^\top w\le1/\lambda\). This is a bounded closed set, so continuity gives existence. The first-order condition for differentiable convex optimization on the nonnegative orthant is exactly \eqref{eq:skaf-kkt}; convexity makes it sufficient. If two minimizers produced different Grams, the squared Frobenius loss at their midpoint would be strictly smaller than its average at the endpoints. The cost term is linear, contradicting optimality.
\end{proof}
A factorization \(Q=R^\top R\) does not authorize \(R^{-\top}\) when \(Q\) is singular. In particular, the replacement of this QP by a least-squares problem containing that inverse is invalid without further rank conditions. A tiny diagonal perturbation is an additional regularizer, not an exact algebraic identity for the original problem.

For step size \(0<\alpha\le 1/(2\|Q\|_{\op})\) when \(Q\ne0\), projected gradient uses
\begin{equation}
 w^{t+1}=[w^t-\alpha(2Qw^t-2b+\lambda c)]_+.
 \label{eq:skaf-flow}
\end{equation}
Here $[v]_+$ replaces each negative coordinate of $v$ by zero, keeping
the iterate feasible.
Standard convex descent gives convergence of objective values to the optimum in this finite problem; the KKT conditions provide a directly checkable stopping criterion. Sampling principal submatrices generally changes normalization and entry weights. A stochastic implementation must show that its gradient targets the intended full objective or explicitly identify its sampled objective.

\begin{Proposition}[A computable objective-gap bound]
\label{prop:skaf-gap}
Let \(c_{\min}=\min_i c_i>0\), \(R=1/(\lambda c_{\min})\), and \(g_-=(-g)_+\). For every feasible \(w\),
\begin{equation}
 0\le F(w)-F_\star
 \le g(w)^\top w+R\|g_-(w)\|_\infty.
 \label{eq:skaf-gap}
\end{equation}
If \(w_\epsilon\) minimizes \(F(w)+\epsilon\|w\|_2^2\), \(\epsilon>0\), then
\begin{equation}
 0\le F(w_\epsilon)-F_\star\le\epsilon R^2.
 \label{eq:skaf-jitter-gap}
\end{equation}
\end{Proposition}
\begin{proof}
For any optimum \(w_\star\), the sublevel argument gives
\(\|w_\star\|_1\le R\). Convexity implies
\(F(w)-F_\star\le g(w)^\top(w-w_\star)\).
Bound the second term by \(R\|g_-\|_\infty\). For the second assertion, optimality in the perturbed objective gives
\(F(w_\epsilon)+\epsilon\|w_\epsilon\|^2
 \le F_\star+\epsilon\|w_\star\|^2\le F_\star+\epsilon R^2\).
\end{proof}
The bound can be conservative, but it is valid for a singular \(Q\). Numerical permutation agreement does not prove uniqueness. Exact uniqueness of the weights requires a separate argument about feasible directions in \(\ker Q\) and the linear penalty. Even verified weight uniqueness on one sample says nothing about statistical support stability on new samples.

\subsection{Reachable Geometry and Unavoidable Error}
Let \(S=\sum_i\Ran K_i\), and let \(P_S\) be its orthogonal projector. Every admissible \(K(w)\) has range in \(S\). Consequently,
\begin{equation}
 \|K_\star-K(w)\|_{\mathrm F}^2
 \ge\|K_\star-P_SK_\star P_S\|_{\mathrm F}^2.
 \label{eq:skaf-range-floor}
\end{equation}
Indeed, matrices of the form \(P_SAP_S\) form a linear subspace, and \(P_SK_\star P_S\) is the orthogonal projection of \(K_\star\) onto it. The nonnegative cone generated by the atoms is smaller than this subspace, so a further cone obstruction can remain even if \(S\) is the entire sample space.

If all atoms share an orthogonal eigenbasis,
\[
 K_i=U\Lambda_iU^\top,\qquad
 K(w)=U\Bigl(\sum_iw_i\Lambda_i\Bigr)U^\top.
\]
Reweighting changes the spectral values inside the available cone; it cannot rotate that common basis. This is a finite analogue of the common-basis comparison in Section~\ref{sec:spectral-recovery}. Adding genuinely new features can remove a missing-direction obstruction. Adding another weight to existing directions cannot.

For a target and fitted kernel, the present and lagged Gram gaps \(\delta_0,\delta_1\) propagate to the regularized sample matrix through
\[
 \|M_{\mathrm C}-M_\star\|_{\op}
 \le\frac{\delta_1}{n\eta}
       +\frac{\delta_0\|G_{10}^{(\star)}\|_{\op}}{(n\eta)^2}.
\]
Here \(M=(G_{00}+n\eta I)^{-1}G_{10}\) is the kernel-Koopman sample matrix, as in Proposition~\ref{prop:empirical-gram-perturbation}. An objective that aligns only present Grams gives no independent guarantee on the lagged gap. The same learned kernel must be evaluated on future inputs, or a combined alignment criterion must explicitly include both sets. Operator comparison then still requires the spectral conditions discussed earlier.

\subsection{A Reproducible Singular-QP Check}
The finite check uses three PSD atoms,
\[
 K_1=K_2=\begin{pmatrix}1&0\\0&0\end{pmatrix},\qquad
 K_3=\begin{pmatrix}0&0\\0&1\end{pmatrix},\qquad
 K_\star=\begin{pmatrix}0.7&0\\0&0.3\end{pmatrix},
\]
with \(c=(1,1,1)\), \(\lambda=0.1\), and \(\|K_\star\|_{\mathrm F}^2=0.58\).
Writing \(s=w_1+w_2\) and \(t=w_3\), the problem separates into two scalar quadratics. Every
\[
 w=(a,\,0.671-a,\,0.271),\qquad 0\le a\le0.671,
\]
is optimal, with \(F_\star=0.0971\). The weights are nonunique; the fitted matrix is unique. The supplied script checks the KKT conditions, the objective-gap bound, and a perturbed solution in which \(\epsilon\|w\|^2\) selects a unique equal split of the first two coordinates. It also checks a rank-one dictionary with a missing second target direction, for which \eqref{eq:skaf-range-floor} gives the nonzero floor \(0.3^2\) in squared Frobenius units.

These checks distinguish the singular unperturbed alignment problem from its diagonally regularized counterpart. Section~\ref{sec:extended-experiments} gives larger descriptive comparisons and their optimization diagnostics.

\section{A Finite Symbolic Example: Parity and Regularization}
\label{sec:parity-example}

This example isolates a representation effect with an exact calculation. The Walsh decomposition and local-kernel obstruction are established tools; the calculation applies them to a specified program norm and does not assert unsupervised discovery of parity.
Parity records whether the number of ones in a binary string is even or
odd, using the values $+1$ and $-1$. Walsh characters apply the same rule
to a chosen subset of coordinates; together they form a Fourier basis for
functions on the binary cube. The full-coordinate character below is simple
to describe even as the input dimension grows.
Choose one program kernel on the discrete space of all finite binary strings
and restrict it to $X_d=\{0,1\}^d$.  Thus the reference machine does not change
with $d$.  Equip $X_d$ with the uniform probability measure $\rho_d$, and let
\begin{equation}
  T_d(x_1,\ldots,x_d)=(x_d,x_1,\ldots,x_{d-1}),
  \qquad \chi_d(x)=(-1)^{\sum_{j=1}^d x_j}.
  \label{eq:parity-system}
\end{equation}
Then $\|\chi_d\|_{L^2(\rho_d)}=1$ and
$\Kop_{T_d}\chi_d=\chi_d$.  A fixed program can read a finite binary string
and compute its parity without a dimension-specific description.

\begin{Theorem}[Program and Gaussian costs of parity]
\label{thm:parity-cost}
There is a constant $L_{\rm par}$ independent of $d$ such that
\begin{equation}
  \|\chi_d\|_{\mathcal H_{\mathrm S,d}}^2\le2^{L_{\rm par}}.
  \label{eq:parity-program-cost}
\end{equation}
For the normalized isotropic Gaussian kernel
$k_{\gamma,d}(x,y)=\exp(-\gamma\|x-y\|_2^2)$, $\gamma>0$,
\begin{equation}
  \|\chi_d\|_{\mathcal H_{\gamma,d}}^2
  =\left(\frac{2}{1-e^{-\gamma}}\right)^d>2^d.
  \label{eq:parity-gaussian-cost}
\end{equation}
The lower bound holds for every bandwidth schedule $\gamma=\gamma_d>0$.
\end{Theorem}
\begin{proof}
The parity program supplies the positive-semidefinite summand
$2^{-L_{\rm par}}\chi_d\otimes\chi_d$ in the restricted program kernel.
The quotient norm, or RKHS domination by this summand, gives
\eqref{eq:parity-program-cost}.

Write $a=e^{-\gamma}$.  The Gaussian kernel is $a^{d_H(x,y)}$ on the cube.
Its integral operator under $\rho_d$ is the tensor product of $d$ copies of
$\frac12\left(\begin{smallmatrix}1&a\\a&1\end{smallmatrix}\right)$.
The Walsh characters $\chi_A(x)=(-1)^{\sum_{j\in A}x_j}$ are therefore
orthonormal eigenfunctions, with eigenvalues
\begin{equation}
  \mu_A=2^{-d}(1+a)^{d-|A|}(1-a)^{|A|}.
  \label{eq:gaussian-walsh-values}
\end{equation}
Parity has $A=\{1,\ldots,d\}$ and eigenvalue
$\mu_d=((1-a)/2)^d$.  Its squared RKHS norm is $\mu_d^{-1}$.
Since $0<1-a<1$, the stated bandwidth-uniform bound follows.
\end{proof}

The Walsh decomposition and limitations of local learning methods have
classical precedents
\citep{bengio2005variable,odonnell2014boolean}.  Here the calculation identifies
the exact normalized RKHS cost and compares it with the cost certified by a
program feature.  It does not establish a lower bound for every algorithm that
uses a Gaussian kernel, nor a preference over every other computable kernel.

\begin{Corollary}[Population Tikhonov reconstruction]
\label{cor:parity-reconstruction}
Let $L_k$ be the kernel integral operator on $L^2(\rho_d)$ and put
$R_{k,\eta}=L_k(L_k+\eta\Id)^{-1}$ for $\eta>0$.
For $\eta_d=d^{-q}$, $q>0$, and any $\gamma_d>0$,
\begin{align}
  \|R_{k_{\mathrm S,d},\eta_d}\chi_d-\chi_d\|_{L^2(\rho_d)}^2
  &\le 2^{L_{\rm par}}\eta_d\longrightarrow0,
  \label{eq:parity-program-filter}\\
  \|R_{k_{\gamma_d,d},\eta_d}\chi_d-\chi_d\|_{L^2(\rho_d)}^2
  &=\left(\frac{\eta_d}{\mu_d+\eta_d}\right)^2
    \longrightarrow1.
  \label{eq:parity-gaussian-filter}
\end{align}
\end{Corollary}
\begin{proof}
If $f=\sum_j a_j\psi_j\in\mathcal H_k$ and $\nu_j>0$ are the relevant
Mercer values, then
\begin{equation*}
  \|R_{k,\eta}f-f\|_{L^2}^2
  =\sum_j\frac{\eta^2|a_j|^2}{(\nu_j+\eta)^2}
  \le\eta\sum_j\frac{|a_j|^2}{\nu_j}
  =\eta\|f\|_{\mathcal H_k}^2.
\end{equation*}
Apply \eqref{eq:parity-program-cost}.  In the Gaussian case, parity is a
Mercer eigenfunction and $\mu_d<2^{-d}$, so $\mu_d/\eta_d\to0$.
\end{proof}

The corollary concerns reconstruction of a specified population target.
Discovering an eigenfunction from transition data is a separate statistical
problem.  In this example the eigenvalue-one eigenspace consists of functions
constant on cyclic orbits, and its \mbox{dimension is}
\begin{equation}
  \frac1d\sum_{r=0}^{d-1}2^{\gcd(d,r)}\asymp\frac{2^d}{d}.
  \label{eq:cyclic-invariant-multiplicity}
\end{equation}
The eigenvalue alone cannot distinguish parity from the other invariants.
Nor are all Walsh characters invariant: cyclic shift generally permutes their
index subsets, while full parity is fixed.  A supplied parity column and
supervised labels make sparse feature selection a natural competitor to
weighted ridge regression.  Neither theorem claims superiority over that
competitor or identifies parity without a target-selection rule.

\begin{figure}[H]
\includegraphics[width=0.88\textwidth]{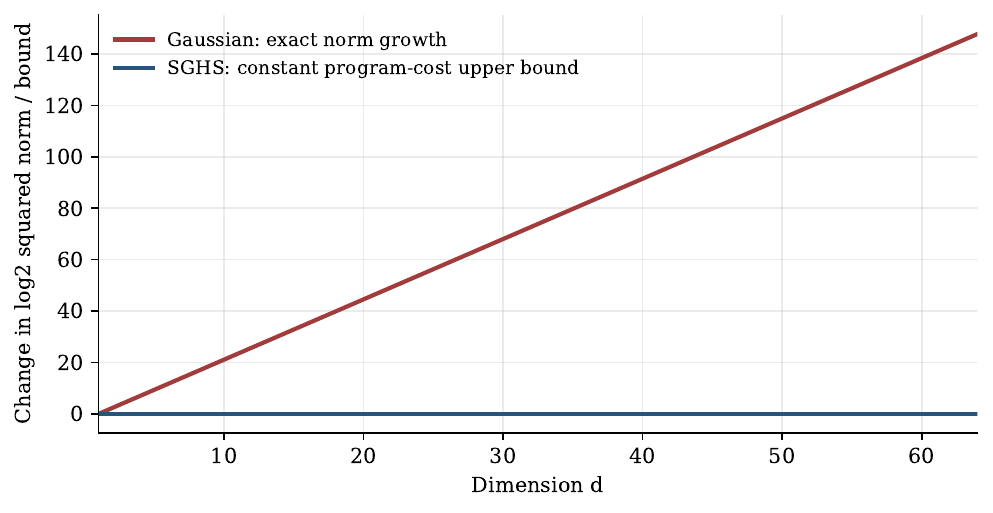}
\caption{Analytic
 parity geometry at Gaussian parameter \(\gamma=0.5\). The Gaussian curve is the change in \(\log_2\|\chi_d\|^2\) relative to \(d=1\). The SGHS curve is the change in the dimension-independent program-cost upper bound, not the unknown exact SGHS norm. The norm comparison does not measure eigenfunction discovery.}
\label{fig:parity-norm}
\end{figure}

Figure~\ref{fig:parity-norm} illustrates the analytic norm separation and its regularization consequences.

Finally, adjacent windows of a measured binary stream do not implement the
cyclic map in \eqref{eq:parity-system}.  If
$x_t=(b_t,\ldots,b_{t+d-1})$, then
\begin{equation}
  \chi_d(x_{t+1})=\chi_d(x_t)(-1)^{b_{t+d}-b_t}.
  \label{eq:sliding-window-parity}
\end{equation}
The entering and leaving bits need not agree.  The exact cyclic example
therefore supplies no invariant-parity claim for measured sliding windows.
Finite-sample operator recovery requires its own sampling, approximation, and
spectral analysis, developed only to the extent stated in the following
sections.

\section{Finite-Model Checks and Prediction Examples}
\label{sec:experiments}

The numerical studies connect the construction hierarchy in
Section~\ref{sec:three-levels} to three kinds of evidence. Exact finite-state
and Fourier checks verify operator formulas
(Sections~\ref{sec:finite-checks} and~\ref{sec:fourier-checks}). Sampled operators
test the supplied rough-conjugacy representation, whose restricted kernel has
a certified tail (Section~\ref{sec:rough-conjugacy-checks}). Supplied-target
parity regression and chronological forecasting compare finite estimators
under shared prediction targets
(Sections~\ref{sec:parity-numerics} and~\ref{sec:forecasting}).

For further held-out prediction studies, see the training-only alignment
experiment in Section~\ref{ext:sec:skaf-chronological} and the common-dictionary
comparisons in Section~\ref{sec:system-comparison}. The remaining extended
studies explain individual effects of dictionary choice, scoring, and sampling.
The executable records give the codes, seeds, splits, selected parameters,
and individual scores.

A residual measures how closely a proposed function satisfies a fitted or
known operator equation. A closure residual instead measures how well
evolution of the chosen features stays in their fitted span on the evaluated
data. A prediction error compares outputs with a specified physical target.
The studies distinguish these questions: exact finite identities test
implementation, while sampled prediction and mode recovery also depend on
the supplied representation, sampling, and regularization. RMSE denotes
root mean square error.

\subsection{Exact Finite-State Operator Checks}
\label{sec:finite-checks}

Let $X=\{0,\ldots,5\}$ and define the row-stochastic transition matrix
\[
 Q_{ij}=\frac{1-a_i-c_i}{6}
       +a_i\mathbf1_{\{j=i\}}+c_i\mathbf1_{\{j=i+1\pmod6\}},
 \qquad a_i=0.15+0.02i,\quad c_i=0.65-0.03i.
\]
All entries are positive. Its stationary probability vector is computed directly
from $\rho^\top Q=\rho^\top$ and $\sum_i\rho_i=1$. In function-value coordinates,
the exact Koopman operator is $Q$ and its $L^2(\rho)$ adjoint is
$D_\rho^{-1}Q^\top D_\rho$.

We construct two finite coded kernels. The signed observable dictionary consists
of $1$, $(-1)^x$, $x/5$, and the six state indicators. Their respective prefix
codes are \texttt{00}, \texttt{010}, \texttt{011}, and \texttt{10} followed by the
three-bit state index. The Kraft sum is $11/16$; weighting these bounded atoms by
$2^{-L_j}$ gives the finite SGHS-style kernel. Uniform weights on the same atoms
provide a representation control.

For the conditional-code profile kernel, each profile $p\in X$ assigns code
\texttt{0} to $x=p$ and the five codes \texttt{1000} through \texttt{1100} to the
other states in increasing order. Thus $\ell(x\mid p)=1$ on the diagonal and
$4$ elsewhere, with conditional Kraft sum $13/16$. Set
$q_p(x)=2^{-\ell(x\mid p)}$. The outer profile codes are
\texttt{00}, \texttt{010}, \texttt{011}, \texttt{100}, \texttt{101}, and
\texttt{110}, giving outer Kraft sum $7/8$. The kernel is
$\sum_p2^{-L_p}q_p(x)q_p(y)$. These tables define the experiment completely;
they are not inferred shortest descriptions.

Each kernel is divided by its mean diagonal over the six states. This is an
explicit numerical rescaling of its raw coded kernel. All three are positive
definite: their minimum normalized Gram eigenvalues are $0.0691$, $0.2970$,
and $0.6087$ for prefix observables, uniform observables, and conditional-code
profiles respectively. Exact covariances use all 36 transitions with probabilities
$\rho_iQ_{ij}$, so no sampling uncertainty enters this check.

In an orthonormal feature realization of each finite kernel, the unregularized
covariance constructions reproduce $Q$ and $D_\rho^{-1}Q^\top D_\rho$ with
maximum entrywise errors below $2.3\times10^{-16}$. This agreement is expected
because every kernel spans all functions on the finite state space. At regularization $\eta=0.03$, all four reduced
operator problems and their corresponding nonzero eigenfunction lifts have
relative residual below $1.4\times10^{-14}$. Probability square roots are absorbed
into the present and future feature columns, making the covariance normalization
explicit.

Two additional fixtures test cases hidden by a full present-feature span. The
first has present column $e_1$ and future column $(e_1+e_2)/\sqrt2$ at
$\eta=1$, so the future feature lies outside the present span. The second repeats
the present column and uses two different future columns, making the present
Gram matrix singular. All four regularized lifts have residual below
$8\times10^{-16}$ in these fixtures. The implementation uses no inverse of the
unregularized sample Gram.

\subsection{Fourier Verification of Classical Spectral Recovery}
\label{sec:fourier-checks}
We verify the spectral formulas on the unit circle with normalized Haar
measure and the periodic \(H^1\) kernel of
\eqref{eq:periodic-h1-kernel}. In the complex Fourier basis
\(e_m(x)=e^{2\pi imx}\), its Mercer values are
\(\sigma_m=(1+4\pi^2m^2)^{-1}\).
A rotation by \(\alpha=0.17\), followed by an independent heat increment
with diffusion time \(\nu\), has Koopman eigenvalues
\[
 \lambda_m=\exp(2\pi im\alpha-4\pi^2\nu m^2).
\]
We compare \(\nu=0\) with \(\nu=0.005\).
This is a classical reference calculation for the reduction theorems;
the program embedding is supplied analytically by
Theorem~\ref{thm:classical-program-embedding}.

Using frequencies \(-24\le m\le24\), 256 equally spaced quadrature points,
and \(\eta=0.01\), we form the feature covariance and cross-covariance
from the known conditional means of the Fourier features. These discrete
quadratures integrate the relevant Fourier products exactly in exact
arithmetic. All four ridge matrices agree with
\eqref{eq:spectral-aligned-ridge} to maximum entrywise error below
\(10^{-15}\); the weighted native matrix agrees with
\eqref{eq:spectral-weighted-matrix} to below \(1.4\times10^{-13}\).

The exact norm of the omitted operator tail after retaining \(|m|\le R\)
is \(1\) for rotation and
\(\exp[-4\pi^2\nu(R+1)^2]\) for the heat-rotation transition.
At \(R=2,4,8\), the latter errors are approximately
\(0.1692\), \(0.007192\), and \(1.138\times10^{-7}\);
the finite diagonal calculations reproduce these values.
This check distinguishes the spectral approximation of the compact
heat-rotation operator from that of the unitary rotation. Both transition
laws are specified analytically.

\subsection{Sampled Operators for a Supplied Rough Conjugacy}
\label{sec:rough-conjugacy-checks}

The stationary example of Theorem~\ref{thm:stationary-rough-extension} provides
an operator estimation problem with independently known modes. On the circle,
write $H([x])=[x^{1/4}]$, let $\alpha=\sqrt2-1$, and set
$T=H^{-1}R_\alpha H$. We generate actual transition pairs by
\[
 s\sim\mathrm{Unif}[0,1),\qquad x=s^4,\qquad
 y=((s+\alpha)\bmod1)^4.
\]
The present and future states both have the full-support invariant law
$d\rho(x)=\tfrac14x^{-3/4}\,dx$. Independent draws of $s$ yield independent
transition pairs, rather than a single trajectory. The supplied conjugacy is
part of the experimental representation. Learning it from observations is not
attempted.

For a maximum frequency $R$, the pullback dictionary consists of $1$,
$\cos(2\pi mH(x))$, and $\sin(2\pi mH(x))$ for $1\le m\le R$.
The coordinate dictionary replaces $H(x)$ with $x$, retaining the same $2R+1$
atoms and the same weights. We use the effective code in
Proposition~\ref{prop:adapted-sobolev-recovery}: the constant has code
\texttt{000}; cosine and sine at frequency $m$ have codes \texttt{0010} and
\texttt{0011}, respectively, followed by the Elias gamma code of $m$.
Consequently,
\[
 b_0=\tfrac18,\qquad
 b_m=2^{-(2\lceil\log_2(m+1)\rceil+3)}\quad(m\ge1),
\]
with equal sine and cosine weights. The infinite code has Kraft mass $1/4$.
The addition formula gives the exact uniform kernel error
\[
 \sup_{x,z}|k_{\mathrm D}(x,z)-k_{\mathrm D,R}(x,z)|
 =\sum_{m>R}b_m
 =\tfrac1{16}-\sum_{m=1}^Rb_m
 \le\frac1{8(R+1)}.
\]
Equality in the first identity is attained on the diagonal. The exact tails
for $R=2,8,16$ are $0.0234375$, $0.00732422$, and $0.00378418$.
The tail certifies uniform kernel approximation for this restricted infinite
family. The associated Koopman operator is unitary, so its finite-frequency
cutoff error in operator norm remains $1$ for every $R$.

Let $\Phi_X,\Phi_Y$ be the sampled feature matrices, with columns scaled by
$\sqrt{b_j}$. From $n$ training pairs we estimate
\[
 \widehat A_\eta=
  (\Phi_X^\top\Phi_X/n+\eta I)^{-1}\Phi_X^\top\Phi_Y/n.
\]
Thus $\Phi_X\widehat A_\eta$ predicts future features. In contrast to the
preceding quadrature check, its right-hand side contains observed future
features, not analytic conditional means. A readout $c_\eta$ of the common
present observable $g(x)=\sin(2\pi x)$ is fitted to the same training inputs
using the same ridge. The one-step prediction is
$\Phi_X\widehat A_\eta c_\eta$, scored against $g(y)$. We choose $\eta$ from
nine logarithmically spaced values from $10^{-10}$ to $10^{-2}$ using this
common validation MSE. There is no refitting after validation. Both methods
use this identical criterion, including regularization of the constant.

We use $n=64,256,1024$, $R=2,8,16$, 512 validation pairs, and 2048 test
pairs. Four independent seeds supply nested training samples and the same
validation/test samples across all conditions within a seed. This gives
72 fitted models. The known mode
$f_1(x)=\exp(2\pi iH(x))$ has eigenvalue $\exp(2\pi i\alpha)$.
After choosing the ridge, we match one eigenvector of $\widehat A_\eta$ by
maximum absolute correlation with $f_1$ on validation inputs and fit its
complex scale on those inputs. The fixed matched mode and eigenvalue are
then evaluated on test inputs. The experiment measures recovery of a known
target mode. Its validation matching is part of the protocol, and the
irrational rotation has dense eigenvalue phases on the circle.

Table~\ref{tab:rough-conjugacy} reports the sampled-operator checks for the supplied rough conjugacy.

\begin{table}[H]
\caption{Sampled
 rough-conjugacy experiment: means over four independent seeds. Both representations have $2R+1$ features and use the same pairs and ridge grid. Pullback Fourier is the supplied adapted classical basis. Common-target MSE predicts $\sin(2\pi y)$; mode MSE evaluates a validation-matched approximation to $e^{2\pi iH(x)}$.}
\label{tab:rough-conjugacy}
\small
\begin{tabularx}{\textwidth}{rr RRRR}\toprule
 & & \multicolumn{2}{c}{\textbf{Common-Target MSE}} & \multicolumn{2}{c}{\textbf{Known-Mode MSE}}\\
\cmidrule{3-6}
\bm{$n$} & \bm{$R$} & \textbf{Pullback} & \textbf{Coordinate} & \textbf{Pullback} & \textbf{Coordinate}\\\midrule
64 & 2 & $0.0435$ & $0.18$ & $5.21\times10^{-7}$ & $0.496$ \\
64 & 8 & $0.000847$ & $0.0541$ & $5.46\times10^{-7}$ & $0.173$ \\
64 & 16 & $0.000316$ & $0.0237$ & $6.45\times10^{-6}$ & $0.114$ \\
256 & 2 & $0.0432$ & $0.173$ & $5.81\times10^{-8}$ & $0.376$ \\
256 & 8 & $0.00059$ & $0.0466$ & $6.32\times10^{-9}$ & $0.163$ \\
256 & 16 & $7.1\times10^{-5}$ & $0.0215$ & $1.4\times10^{-9}$ & $0.114$ \\
1024 & 2 & $0.0426$ & $0.172$ & $6.28\times10^{-20}$ & $0.383$ \\
1024 & 8 & $0.000548$ & $0.0445$ & $3.52\times10^{-11}$ & $0.162$ \\
1024 & 16 & $6.19\times10^{-5}$ & $0.0186$ & $6.33\times10^{-11}$ & $0.109$ \\
\bottomrule\end{tabularx}
\end{table}

At $n=1024$ and $R=16$, the mean common-observable test MSE is
$6.19\times10^{-5}$ for the pullback dictionary and $1.86\times10^{-2}$
for the coordinate dictionary. The corresponding mean mode MSEs are
$6.33\times10^{-11}$ and $0.109$, and mean eigenvalue errors are
$1.66\times10^{-5}$ and $0.0774$. Increasing the pullback cutoff from $R=2$
to $R=16$ reduces the mean common-observable error from $0.0426$ to
$6.19\times10^{-5}$ at this sample size. Several selected ridges lie at
grid boundaries. The records include the boundary flags and validation
losses for the tested grid.

The prediction and mode errors estimate $L^2(\rho)$ losses under held-out
sampling. Separately, the code records future-feature residuals, the native
coefficient norm of the matched mode, and, for the invariant pullback span,
$\|\widehat A_\eta-A_R\|_2$ against its known block-rotation matrix.
The latter is a finite native operator error because the weighted independent
features form a native orthonormal basis. Since $\Phi_Y=\Phi_X A_R$ exactly
and $A_R$ is unitary, the sampled ridge fit also satisfies
\[
 \|\widehat A_\eta-A_R\|_2
 =\frac{\eta}{\lambda_{\min}(\Phi_X^\top\Phi_X/n)+\eta}.
\]
The saved diagnostics verify this finite-block bias identity for every
pullback fit. The common physical target provides the basis for comparing
the dictionaries. The supplied pullback Fourier basis is also a classical
adapted basis, and using the same basis and weights gives the identical model.
The experiment checks sampled operator recovery in that representation.

\subsection{Supervised Parity and an Elementary Sparse Comparator}
\label{sec:parity-numerics}

Here the target is supplied as a label. We draw independent uniform Boolean
vectors and observe full parity plus independent Gaussian noise of standard
deviation $0.1$. We use 400 training points, of which the last 100 select ridge
regularization, and 1000 independent test points. Each condition is repeated for
six seeds. The dictionary includes the constant, parity, every singleton and
pair character, and seeded additional subset characters, up to
$\min(600,2^d)$ distinct atoms.
Test MSE is measured against \emph{noiseless} parity. It is a clean-target
regression risk, so it may lie below the training noise variance $0.01$.

The explicit prefix code is \texttt{00} for the constant, \texttt{01} for parity,
and \texttt{1} followed by a $d$-bit mask for every other selected atom. This
valid finite code deliberately gives the supplied target a short description.
The ridge conditions use its prefix weights, uniform weights, or
$\exp(-|S|)$ weights. Each kernel has diagonal one and selects its own ridge from
nine logarithmically spaced values between $10^{-7}$ and $1$; the selected ridge
is then fitted using all 400 training labels. The sparse comparator selects the
single atom with largest absolute target correlation on the first 300 points
and refits its coefficient using all 400. It uses no code lengths or test labels.

Table~\ref{tab:parity-new} reports clean-target prediction errors for the compared representations and sparse comparator.

\begin{table}[H]
\caption{Clean-target
 parity test MSE, averaged over six independent synthetic draws. Training labels are noisy; test errors are measured against noiseless parity. All methods receive the same dictionary.}
\label{tab:parity-new}
\begin{tabularx}{\textwidth}{lRR}\toprule
\textbf{Method} & \bm{$d=8$} & \bm{$d=12$} \\\midrule
Declared prefix weights & $0.0012$ & $0.000386$ \\
Uniform weights & $0.203$ & $0.386$ \\
Degree decay & $1$ & $1$ \\
One-sparse selection & $1.18\times10^{-5}$ & $5.32\times10^{-6}$ \\
\bottomrule\end{tabularx}
\end{table}

Among the tested ridge methods, assigning a short code to the supplied parity
atom improves prediction. One-sparse selection identifies that atom in all
twelve trials and achieves the lowest test error. This supervised result shows
how an assigned prior affects estimation with a known dictionary. The
population norm separation in Section~\ref{sec:parity-example} addresses representation,
and Section~\ref{ext:sec:parity} tests sensitivity to changing the code.

\subsection{Forecasting with a Common Target and Chronological Validation}
\label{sec:forecasting}

We use the redistributed weekly Mauna Loa CO$_2$ record (2284 entries,
1958--2001) and yearly sunspot record (309 entries, 1700--2008)
\citep{keeling2004co2,ngdc2008sunspots}. Provenance and
unmodified data are included in \texttt{data/}. The prediction target is the new
observation immediately after the delay vector, rather than a coordinate already
contained in that vector. Input histories use forward imputation from strictly
earlier observations; missing targets are excluded from all methods' scores.
A linear trend and residual scale are fitted on the initial training observations
and frozen for validation and test. At each test time, previous measured values
are available for the next one-step prediction. This is not an open-loop
\mbox{multi-step forecast.}

CO$_2$ uses six delays, 1000 training targets, 200 validation targets, and 200 test
targets, at starting indices 0, 300, and 600. Sunspots uses eight delays and
150/40/40 targets at starting indices 0 and 40. Within each record the test
blocks are disjoint. They remain parts of one dependent record, so we report
block means and ranges without independence-based confidence intervals or
significance claims.

The baselines are last-observation persistence, seasonal persistence (52 weeks
or \mbox{11 years}), and linear autoregression. The monomial conditions share
all degree-at-most-two monomials in
$\tanh(z/3)$, where $z$ is the standardized delay vector. Their declared code is
\texttt{0} for the constant, \texttt{10} plus a fixed-width coordinate index for a
linear term, and \texttt{110} plus two fixed-width indices for a quadratic term,
with the pair ordered. We compare these prefix weights, uniform weights, and
$\exp(-\beta\,\mathrm{degree})$ for validation-selected
\mbox{$\beta\in\{0,0.5,1,2,4\ln2,4,8\}$}. The Gaussian--Nystr\"om condition uses 64 seeded training
landmarks and bandwidths equal to $0.5$, $1$, or $2$ times their median separation.

For this degree-two language the prefix and degree families have an exact
relation. If $w=\lceil\log_2 d\rceil$ is the coordinate-index width, the
length of an atom of degree $r\in\{0,1,2\}$ is
\[
 L_r=1+(1+w)r,\qquad
 2^{-L_r}=\tfrac12\exp[-(1+w)(\ln2)r].
\]
Both delay dimensions have $w=3$. Thus the prefix kernel is the degree-decay
kernel at $\beta=4\ln2$, up to a common factor removed by trace normalization.
We include this fixed equivalent condition as well as the expanded tuning grid.
For this declared dictionary and code, the two priors therefore specify one
normalized kernel. Independent Gram and prediction checks verify its
implementation numerically.

Every learned method fits a readout of the same new-observation target with an
unpenalized intercept. Feature centering and trace normalization use training
points only. All ridges are selected from ten logarithmically spaced values
between $10^{-8}$ and $10$, using the same validation target MSE; bandwidths and
degree parameters use that criterion too. The fitted models are retained without
refitting after validation. The reported RMSE divides errors by the training
residual scale; raw-unit RMSE and every block score are also saved.
The JSON records contain validation scores and flags for selections at grid
boundaries. The compressed prediction file stores raw per-time predictions,
time indices, observed-target masks and historical-input imputation masks.

Table~\ref{tab:forecast-new} reports the common-target forecasting errors under chronological validation.

\begin{table}[H]
\caption{One-step
 standardized RMSE: block mean [minimum, maximum]. CO$_2$ has three disjoint test blocks; sunspots has two. The ranges describe blocks, not confidence intervals.}
\label{tab:forecast-new}
\small
\begin{tabularx}{\textwidth}{lCC}\toprule
\textbf{Method} & \textbf{CO\bm{$_2$}} & \textbf{Sunspots} \\\midrule
Persistence & $0.247\;[0.240,0.252]$ & $0.737\;[0.551,0.923]$ \\
Seasonal persistence & $0.818\;[0.736,0.914]$ & $0.866\;[0.621,1.110]$ \\
Linear AR & $0.230\;[0.213,0.239]$ & $0.507\;[0.405,0.608]$ \\
Uniform monomials & $0.379\;[0.214,0.491]$ & $0.472\;[0.374,0.571]$ \\
Prefix monomials & $0.378\;[0.215,0.489]$ & $0.472\;[0.380,0.563]$ \\
Degree, fixed $\beta=4\ln2$ & $0.378\;[0.215,0.489]$ & $0.472\;[0.380,0.563]$ \\
Degree, expanded grid & $0.378\;[0.215,0.488]$ & $0.473\;[0.376,0.571]$ \\
Gaussian--Nystr\"om & $0.356\;[0.199,0.606]$ & $0.526\;[0.356,0.695]$ \\
\bottomrule
\end{tabularx}
\end{table}

Linear autoregression has the smallest mean CO$_2$ error. On sunspots the three
monomial weightings are close: their mean standardized errors are
$0.4717$, $0.4725$, and $0.4735$ for prefix, uniform, and tuned degree weighting.
The fixed equivalent degree condition reproduces the prefix predictions up to
roundoff. The expanded degree grid selects $\beta=8,4\ln2,8$ on the three
CO$_2$ blocks and $\beta=2,0$ on sunspots. Its mean CO$_2$ error is $0.3783$,
compared with $0.3785$ for the fixed prefix condition. Three of the five degree
selections lie at a grid endpoint, so these are comparisons at the stated
search budget. With only two sunspot test blocks, the small differences provide
a descriptive comparison for this record.

\subsubsection*{Reproduction}

Run \texttt{python code/run\_all.py} in the supplied directory with NumPy and
Matplotlib. The script regenerates six numerical-study JSON files, one
implementation-check JSON file, three table fragments, two compressed prediction
files and the analytic parity plot. It checks
prefix validity, finite-kernel positivity, all four eigenfunction lifts,
singular/out-of-span fixtures, causal imputation, and chronological disjoint test
splits, together with the Fourier identities, exact prefix/degree equivalence,
restricted Fourier tail bounds, and a full-pipeline future-data perturbation
test. In that test, changing current and later test observations leaves all
earlier predictions and the current one-step prediction unchanged. The suite
runs offline with the stated dependencies and uses validation data for model
selection.

\section{Sensitivity Studies, Diagnostics, and Chronological Alignment}
\label{sec:extended-experiments}

The extended studies explain why the evaluation protocol matters. The
measured-record diagnostics use retrospective interpolation, copied delay
coordinates, and method-specific closure losses. The kernel-alignment studies
include finite target-Gram fits, checks of positive semidefiniteness, and a
transductive prediction comparison. The common physical targets and held-out
protocols in Sections~\ref{sec:forecasting} and~\ref{ext:sec:skaf-chronological}
provide the corresponding forecasting comparisons. The other studies test
sensitivity to feature weights, noise, finite search, and numerical choices.

An \emph{ablation} changes one component of a method to assess its role;
an \emph{oracle} comparison uses information, such as the true target mode,
that would be unavailable in ordinary deployment. Here a closure loss
measures prediction of a method's own feature coordinates. BV denotes
functions of bounded variation: on an interval their total variation,
the supremum of sums of absolute increments over finite ordered partitions,
is finite. The usual BV norm combines this variation with the $L^1$ norm.
An empirical $L^2$ residual therefore does not supply an error bound in BV.

\noindent\textbf{Related studies and their protocols.} The parity studies trace population norm separation, supervised estimation,
code sensitivity, and measured-symbol invariance
(Sections~\ref{sec:parity-example}, \ref{sec:parity-numerics}, \ref{ext:sec:parity},
and~\ref{ext:sec:symbolic-regression}). For coordinate choice, the sampled
rough conjugacy tests a supplied classical basis, while the held-out smooth
warp tests a different supplied transformation with matched features
(Sections~\ref{sec:rough-conjugacy-checks} and~\ref{sec:system-experiment-design}).

Table~\ref{ext:tab:evidence-ledger} links each extended study to its target and
interpretation. Spread follows the sampling unit. Forecasting ranges describe
disjoint test blocks of each observed record. Synthetic tables identify
replicate spread where reported, and the chronological alignment standard
deviation describes variation across the specified initial conditions.
Appendix~\ref{sec:verification} maps these protocols to the scripts and outputs.

\begin{table}[H]

\caption{Interpretation
 of the numerical evidence.}\label{ext:tab:evidence-ledger}

\centering
\begin{tabular}{@{}L{0.20\widetw}L{0.45\widetw}L{0.62\widetw}@{}}

\toprule
\textbf{Record} & \textbf{What it Measures} & \textbf{Scope of the Conclusion}\\
\midrule

Analytic and metastable recovery &
Recovery in supplied analytic dictionaries &
Target-assisted mode matching; representation alignment, with an exact
quadratic comparator.\\ \midrule
Fixed-dictionary weights &
Weights on fixed monomial columns &
Sensitivity to a fixed ridge and feature weighting.\\ \midrule
Noisy ablation &
Noisy synthetic fits and selected ridges &
Pointwise paired comparisons; no simultaneous or measured-data guarantee.\\ \midrule
Parity experiment and handicap controls &
Regression of a supplied parity atom &
A finite prior and its sensitivity; sparse selection is a relevant comparator.\\ \midrule

Measured smooth records &
Weighted closure, copied-coordinate, and calendar diagnostics &
Closure is scored in each method's own geometry. The copied coordinate is
already observed.\\ \midrule

Measured symbol and parity-residual studies &
Current-window regression and transition residuals &
The supplied target can be fitted while failing to be dynamically invariant.\\ \midrule
Transfer resonances &
Finite-grid spectral approximations &
Known-target bandwidth selection and a true-partition oracle.\\ \midrule
Transfer residuals &
Residuals against known inverse branches &
Empirical \(L^2\) diagnostics, without a BV spectral certificate.\\ \midrule
Scaled dyadic sweep &
Changing finite dictionaries and sample sizes &
Budget sensitivity for the specified finite search.\\ \midrule
Finite-target kernel alignment &
Approximation of a supplied finite target Gram and a transductive prediction comparison &
The constrained Gram fit and the downstream scores answer distinct questions.\\ \midrule
Deduplication-grid comparison &
Full-estimator changes across deduplication grids &
Sensitivity of estimates to the deduplication grid.\\ \midrule
Chronological alignment &
Training-only alignment and chronological next-state prediction &
Trajectory-level spread. Gaussian and linear comparators have lower mean
test error than the coded mixture.\\ \midrule
Finite-matrix verification &
Agreement of finite matrix computations &
Arithmetic and conditioning checks.\\ \midrule
Optimizer verification &
Two numerical optimization outputs &
Reference-relative differences; supplemented by unperturbed-objective diagnostics.\\
\bottomrule
\end{tabular}
\end{table}

\subsection{Analytic Recovery and a Scaled Metastability Example}
\label{ext:sec:synthetic-recovery}

The five-well example is metastable: typical
paths remain near one well for a long time before switching to another.
RBF denotes a radial basis function and NRMSE a normalized root mean square
error. The specific alignment and scaling conventions are stated with each
study. Nystr\"om features use kernel evaluations at a finite landmark set;
whitening rescales their Gram directions to remove their Gram metric on the
retained range.

The analytic systems reproduce the equations of the self-contained examples in
\mbox{\citet{klus2020}}, together with a triangular ODE. They distinguish
finite-dictionary coverage from feature weighting. The first is the
Ornstein--Uhlenbeck process
\[
 dX_t=-\alpha D X_t\,dt+\sqrt{2D}\,dW_t,
 \qquad \alpha=4,\quad D=1/4,\quad\tau=1/2.
\]
The observables $x$ and $x^2-1/4$ have lagged eigenvalues $e^{-1/2}$ and $e^{-1}$.
Present states are sampled independently from $[-2,2]$, not from the stationary
law. The nonlinear map is
\[
 T(x_1,x_2)=(ax_1,bx_2+(b-a^2)x_1^2),\qquad a=0.8,\quad b=0.7,
\]
with eigenpairs $(x_1,a)$ and $(x_2+x_1^2,b)$. The continuous-time example is
\[
 \dot x_1=-0.4x_1,\qquad \dot x_2=-0.7x_2+0.1x_1^2.
\]
Its generator has the same two polynomial eigenfunctions with rates $-0.4$ and
$-0.7$. Exact lag-$0.5$ flow pairs avoid time-integration error; generator rates
are obtained from $\tau^{-1}\log\widehat\zeta$ for the selected positive modes.

The OU experiment uses 5000 pairs, a degree-eight monomial dictionary, and 180
Gaussian landmarks with bandwidth squared $0.3$. The map and ODE each use
10,000 pairs on $[-2,2]^2$, degree-four monomials, and 220 Gaussian landmarks
with bandwidth squared $0.9$. An exact quadratic dictionary is included as a
purpose-built reference. Ridges are $10^{-6}$ for OU and $10^{-8}$ for the two
deterministic systems. The summaries use eight, six, and six independent
replicates respectively. Mean kernel diagonals are normalized to one, and
Gaussian landmark features are Nystr\"om whitened using the threshold
$\max(10^{-10}\lambda_{\max},10^{-12})$.

For each analytic target, the recovery routine inspects up to twenty fitted
modes and chooses the one with largest absolute correlation with the known
target on the evaluation points. It then fits a scale against that target on
the same points. This is a best-matching-mode diagnostic with target-assisted
selection, rather than blind identification of an unknown observable. The
reported eigenfunction and associated eigenvalue errors inherit that selection.

The fourth example has potential
\[
 V(x)=\cos(5\operatorname{atan2}(x_2,x_1))+10(\|x\|_2-1)^2.
\]
It uses 12,000 Euler--Maruyama pairs at lag $0.2$, step $0.002$, and assumed
diffusion constant $D=0.1$. A $15\times15$ Gaussian RBF grid is compared with
polar harmonics through order ten and radial degree two, with ridge $10^{-5}$.
The published study used 250,000 pairs and a $50\times50$ grid and did not
specify this diffusion constant alongside the experiment. Consequently the three
replicates are a scaled qualitative example, not a replication of its
reported numerical accuracy.

Table~\ref{ext:tab:experiment-results} reports recovery in the specified analytic and metastable examples.

\begin{table}[H]
\centering
\caption{Recovery
 results: mean $\pm$ standard deviation across the independent replicates stated in the text. NRMSE is scale-aligned eigenfunction error after target-assisted selection among up to twenty modes. The five-well comparison uses 63 polar features and 225 RBFs, different effective dimensions, and an assumed diffusion constant.}
\label{ext:tab:experiment-results}
\small
\renewcommand{\arraystretch}{1.12}
\setlength{\tabcolsep}{4.9pt}

\centering
\resizebox{\linewidth}{!}{%
\begin{tabular}{@{}L{0.18\widetw}L{0.33\widetw}r r r@{}}
\toprule
\textbf{System} & \textbf{Target and Metric} & \textbf{Exact Quadratic} & \textbf{Gaussian Features} & \textbf{Coded Features} \\
\midrule
OU SDE & $x$: eigenvalue error & --- & $1.39{\times}10^{-2}\pm1.27{\times}10^{-2}$ & $8.81{\times}10^{-3}\pm7.16{\times}10^{-3}$ \\
 & $x^2-1/4$: eigenvalue error & --- & $7.79{\times}10^{-3}\pm6.88{\times}10^{-3}$ & $5.39{\times}10^{-3}\pm3.95{\times}10^{-3}$ \\
Nonlinear map & $x_1$: NRMSE & $9.03{\times}10^{-9}\pm4.46{\times}10^{-9}$ & $7.79{\times}10^{-4}\pm2.15{\times}10^{-4}$ & $3.56{\times}10^{-6}\pm3.91{\times}10^{-8}$ \\
 & $x_2+x_1^2$: NRMSE & $4.72{\times}10^{-7}\pm9.43{\times}10^{-9}$ & $7.53{\times}10^{-3}\pm2.02{\times}10^{-3}$ & $5.99{\times}10^{-4}\pm7.48{\times}10^{-6}$ \\
Nonlinear ODE & $x_1$: generator-rate error & $1.22{\times}10^{-7}\pm1.57{\times}10^{-9}$ & $5.49{\times}10^{-4}\pm6.27{\times}10^{-5}$ & $7.57{\times}10^{-6}\pm8.45{\times}10^{-8}$ \\
 & $x_2+x_1^2$: generator-rate error & $1.22{\times}10^{-7}\pm1.87{\times}10^{-9}$ & $5.57{\times}10^{-4}\pm2.93{\times}10^{-4}$ & $8.12{\times}10^{-6}\pm6.49{\times}10^{-7}$ \\
Five-well SDE & five-sector accuracy & --- & $0.9832\pm0.0049$ & $0.9937\pm0.0008$ \\
 & held-out Koopman residual & --- & $0.3837\pm0.0329$ & $0.2861\pm0.0147$ \\
\bottomrule
\end{tabular}}
\end{table}

The OU mean eigenvalue errors favor the coded monomials, but the paired
intervals include zero: $[-0.00167,0.01188]$ for $x$ and
$[-0.00403,0.00883]$ for $x^2-1/4$. Eight replicates therefore do not establish
an OU advantage. On the map the monomial dictionary reduces the displayed
Gaussian eigenfunction errors by factors of about $219$ and $12.6$; on the ODE
the rate-error factors are about $72.5$ and $68.6$. The exact quadratic reference
is better still. These are observations about representation alignment, not
isolated benefits of the \mbox{length weights.}

The five-well polar dictionary explicitly contains the angular structure. Its
clustering accuracy rises by about one percentage point and its held-out residual
falls from $0.3837$ to $0.2861$. Its effective dimension is nevertheless larger,
$47.52$ against $24.14$, despite fewer raw features. Unequal representations and
only three replicates prevent a general efficiency or statistical-superiority
claim.

\begin{figure}[H]
\includegraphics[width=0.98\textwidth]{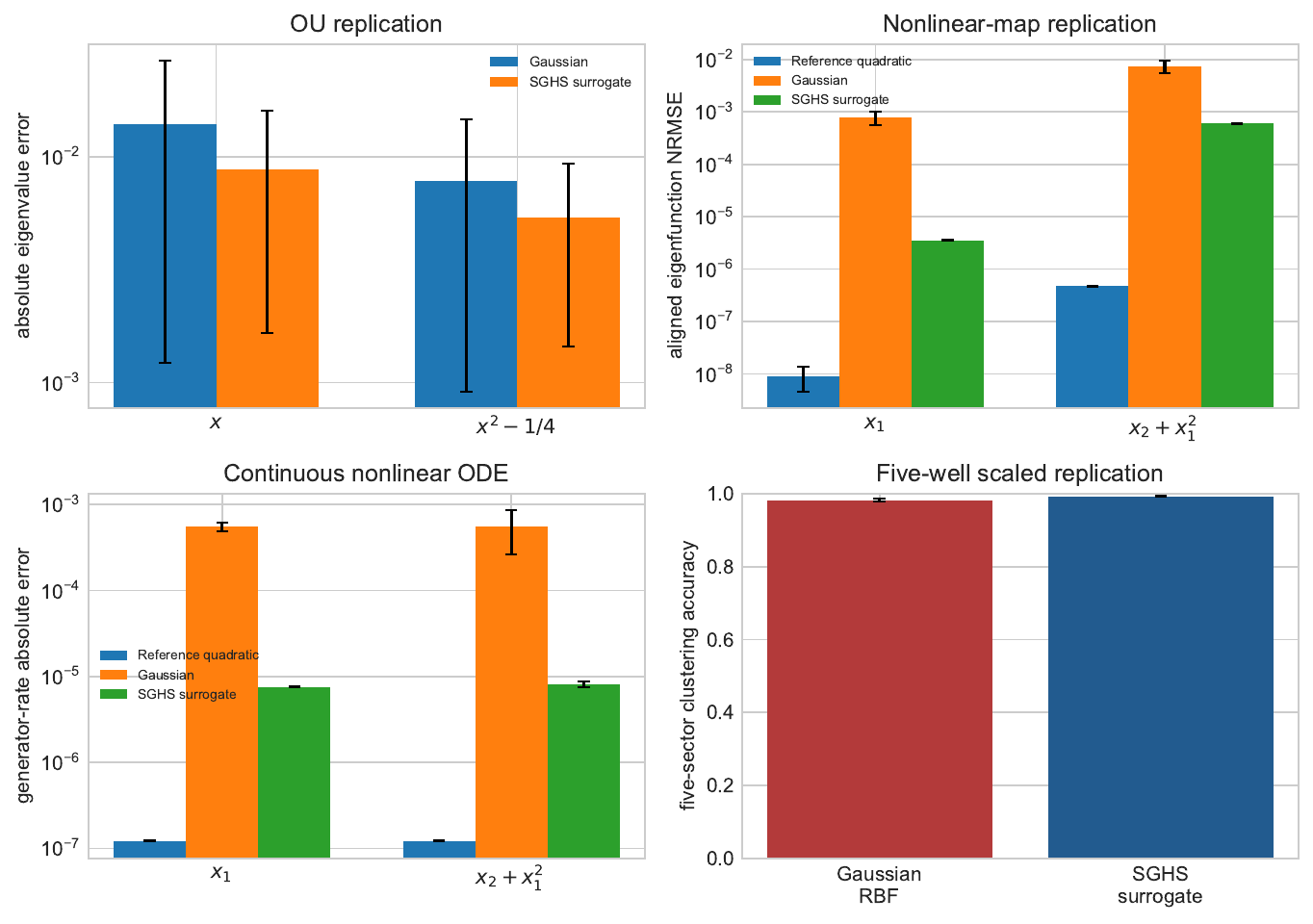}
\caption{Analytic
 recovery studies: OU diffusion, nonlinear map, nonlinear ODE, and five-well diffusion. Bars show recorded means and one standard deviation. The finite coded dictionaries contain problem-relevant features; the exact quadratic dictionary is a task-specific reference. These comparisons do not isolate a universal description-length effect.}
\label{ext:fig:experiment-gap-summary}
\end{figure}

Figure~\ref{ext:fig:experiment-gap-summary} summarizes the analytic recovery comparisons.

\subsection{Same-Dictionary Weighting and Observation Noise}
\label{ext:sec:weighting}

The weighting ablation shares all monomial columns. For multi-index $\alpha$ its
length assignment is
\[
 \ell(\alpha)=3+2|\alpha|_1+\max\{s(\alpha)-1,0\}
   +2\sum_j\lfloor\log_2(\alpha_j+1)\rfloor,
\]
where $s(\alpha)$ counts active coordinates. This is a declared finite complexity
proxy, not an evaluation of shortest universal-program length. The four conditions
use uniform weights, $2^{-\ell}$, a seeded permutation of those weights, and
$\exp(-\beta|\alpha|_1)$. The geometric parameter is chosen from present-state
covariances to match the coded effective dimension, giving $\beta=2.05$ for OU
and $2.40$ for the deterministic systems in the fixed-ridge study. No analytic
target labels enter that match. There are 30 independent data seeds; the shuffled
condition also changes its permutation.

Coordinates are transformed by $z=\operatorname{clip}(x/2,-1,1)$ before the
monomials and their square-root weights are formed, followed by global diagonal
normalization. This keeps the declared features bounded. It also means that
unclipped polynomial eigenfunctions and represented bounded observables must be
distinguished outside the sampling region. No global polynomial Koopman-invariance
claim follows merely from this \mbox{clipping convention.}

At the stated deterministic ridge $10^{-8}$, uniform weighting has the lowest
errors in all four map/ODE cells. The code and matched geometric conditions are
close for OU. Shuffling is often damaging, but this establishes sensitivity to
feature emphasis rather than optimality of the particular code. In the
unregularized full-rank finite case, invertible diagonal feature scalings yield
similar operator matrices and identical spectra. Regularization and numerical
conditioning break that invariance; the tiny deterministic errors should be
interpreted with this mechanism in mind.

Table~\ref{ext:tab:weighting-ablation} reports the fixed-ridge comparison on the shared feature dictionary.

\begin{table}[H]
\small
\caption{Fixed-ridge
 ablation, 30 replicates per cell. Every column uses the same bounded monomial features. Errors are eigenvalue error for OU, aligned NRMSE for the map, and generator-rate error for the ODE.}
\label{ext:tab:weighting-ablation}
\renewcommand{\arraystretch}{1.12}
\setlength{\tabcolsep}{9.6pt}
\begin{tabular}{@{}L{0.25\textwidth}r r r r@{}}
\toprule
\textbf{System, Target} & \textbf{Uniform} & \textbf{Code Length} & \textbf{Shuffled} & \textbf{Matched Geometric} \\
\midrule
OU, $x$ & $1.04{\times}10^{-2}$ & $6.50{\times}10^{-3}$ & $8.64{\times}10^{-2}$ & $6.69{\times}10^{-3}$ \\
OU, $x^2-1/4$ & $8.79{\times}10^{-3}$ & $7.11{\times}10^{-3}$ & $1.91{\times}10^{-1}$ & $7.13{\times}10^{-3}$ \\
Map, $x_1$ & $6.30{\times}10^{-7}$ & $3.58{\times}10^{-6}$ & $3.38{\times}10^{-4}$ & $2.50{\times}10^{-6}$ \\
Map, $x_2+x_1^2$ & $2.37{\times}10^{-5}$ & $5.96{\times}10^{-4}$ & $5.05{\times}10^{-3}$ & $1.13{\times}10^{-3}$ \\
ODE, $x_1$ & $1.33{\times}10^{-6}$ & $7.57{\times}10^{-6}$ & $6.70{\times}10^{-4}$ & $5.29{\times}10^{-6}$ \\
ODE, $x_2+x_1^2$ & $1.38{\times}10^{-6}$ & $8.51{\times}10^{-6}$ & $3.52{\times}10^{-4}$ & $7.04{\times}10^{-6}$ \\
\bottomrule
\end{tabular}
\end{table}

The noise study adds independent Gaussian observation noise at standard
deviations $0,0.02,0.05,0.1,0.2$, retains clean analytic targets only for scoring,
and selects a ridge separately for every condition by validation closure loss.
The final eigenvalue, eigenfunction, and generator errors are common target
metrics. The validation closure losses themselves use each condition's output
geometry, however, so this is a comparison of different tuned procedures rather
than a proof of jointly optimal tuning under one shared forecasting loss.

Table~\ref{ext:tab:noisy-ablation} reports the paired noise ablation.

\begin{table}[H]
\caption{Noisy-ablation
 paired differences: comparator error minus code-weighted error, over 30 independent synthetic replicates. Positive means favor the code condition. Stars denote the unadjusted pointwise 95\% intervals excluding zero; they do not provide simultaneous coverage across the sweep.}
\label{ext:tab:noisy-ablation}
\small
\renewcommand{\arraystretch}{1.12}
\setlength{\tabcolsep}{13.7pt}
\begin{tabular}{@{}l r r r r@{}}
\toprule
 & \multicolumn{2}{c}{\bm{$\sigma=0$}} & \multicolumn{2}{c}{\bm{$\sigma=0.1$}} \\
\cmidrule{2-5}
\textbf{System, Target} & \textbf{vs. Uniform} & \textbf{vs. Geometric} & \textbf{vs. Uniform} & \textbf{vs. Geometric} \\
\midrule
OU, $x$ & $+3.54{\times}10^{-3}\,^{\ast}$ & $-2.64{\times}10^{-4}$ & $+4.07{\times}10^{-3}\,^{\ast}$ & $-4.97{\times}10^{-4}$ \\
OU, $x^2-1/4$ & $-1.00{\times}10^{-1}\,^{\ast}$ & $+1.05{\times}10^{-1}\,^{\ast}$ & $-2.44{\times}10^{-1}\,^{\ast}$ & $+6.29{\times}10^{-2}$ \\
Map, $x_1$ & $+8.84{\times}10^{-5}\,^{\ast}$ & $-9.59{\times}10^{-7}\,^{\ast}$ & $+2.68{\times}10^{-3}\,^{\ast}$ & $-1.97{\times}10^{-3}\,^{\ast}$ \\
Map, $x_2+x_1^2$ & $+2.85{\times}10^{-3}\,^{\ast}$ & $+6.38{\times}10^{-4}\,^{\ast}$ & $+4.10{\times}10^{-2}\,^{\ast}$ & $+6.96{\times}10^{-3}$ \\
ODE, $x_1$ & $+3.17{\times}10^{-5}\,^{\ast}$ & $-2.02{\times}10^{-6}\,^{\ast}$ & $+6.39{\times}10^{-5}$ & $-3.74{\times}10^{-4}$ \\
ODE, $x_2+x_1^2$ & $+3.25{\times}10^{-5}\,^{\ast}$ & $-1.94{\times}10^{-7}$ & $-1.62{\times}10^{-3}$ & $-2.53{\times}10^{-3}\,^{\ast}$ \\
\bottomrule
\end{tabular}
\end{table}

Across the 30 target/noise cells the pointwise intervals favored code
weights over uniform weights in fifteen cells and uniform weights in seven.
Against matched degree weighting the counts were five and twelve. These counts
are descriptive and do not correct for multiple comparisons. The deterministic
rows reverse when the validation protocol replaces fixed ridge, already at zero
observation noise. The OU quadratic target consistently favors uniform weighting
under the validated protocol. Thus the broad conclusion is a dependence on
regularization, noise, target, and dictionary geometry; smooth low-degree problems
do not supply a general argument for code weighting.

\begin{figure}[H]
\includegraphics[width=0.98\textwidth]{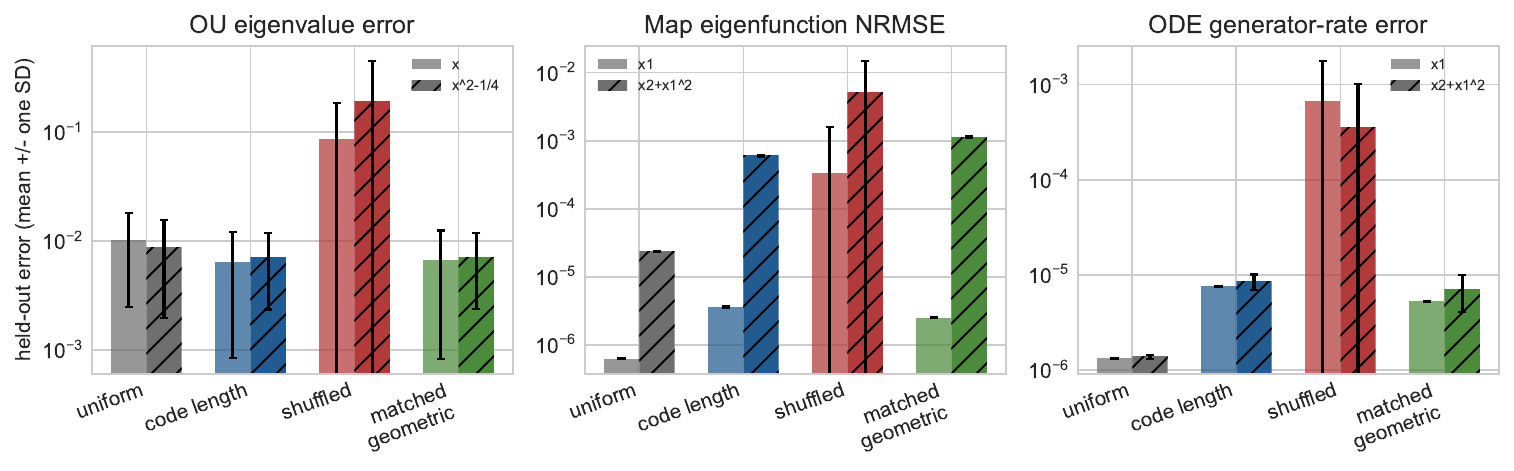}
\caption{Same-feature
 weighting ablation. Error bars are one standard deviation over 30 recorded replicates. Uniform weighting performs well on the exactly observed polynomial systems; the selected finite code is not uniformly preferable.}
\label{ext:fig:weighting-ablation}
\end{figure}

Figure~\ref{ext:fig:weighting-ablation} visualizes the same-feature weighting comparison.

\subsection{Supervised Parity Separation and Coding Controls}
\label{ext:sec:parity}

The Boolean experiment uses dimensions $8,12,16,20$, 1200 training
points, 1500 test points, label noise $0.1$, and 20 replicates. The target label
is full parity. The first four methods share the constant, all singleton and pair
Walsh characters, full parity, and up to 3000 random intermediate-size subsets;
there are 256 atoms at dimension eight and 3212 at dimension twenty. The assigned
lengths are two for the constant, six for parity, a self-delimiting-index-inspired
assignment for singletons and pairs, and $8+|S|\lceil\log_2d\rceil$ for listed
subsets.

Each method chooses its ridge on a held-out quarter of the training sample; the
isotropic Gaussian additionally chooses among five bandwidth parameters. The
matched degree condition uses population effective dimension under uniform bits.
This is noisy supervised regression of a target present in the dictionary. It
must not be described as unsupervised discovery of a Koopman eigenfunction.
Full parity is invariant under cyclic permutation, whereas generic subset Walsh
characters are permuted rather than individually fixed.

Table~\ref{ext:tab:parity-experiment} reports performance on the supplied parity target.

\begin{table}[H]
\caption{Supervised
 full-parity regression: mean relative test MSE over 20 replicates. A value near one indicates no useful target recovery. These are results of the stated ridge conditions, not a comparison with all sparse or structured learners.}
\label{ext:tab:parity-experiment}
\small
\renewcommand{\arraystretch}{1.12}
\setlength{\tabcolsep}{10.9pt}
\begin{tabular}{@{}r r r r r r@{}}
\toprule
\bm{$d$} & \textbf{Code Length} & \textbf{Uniform} & \textbf{Degree-Geometric} & \textbf{Shuffled} & \textbf{Isotropic Gaussian} \\
\midrule
$8$  & $0.0002$ & $0.0132$ & $1.0067$ & $0.0932$ & $0.0166$ \\
$12$ & $0.0002$ & $0.6690$ & $1.0039$ & $0.9369$ & $0.8284$ \\
$16$ & $0.0002$ & $0.6336$ & $1.0043$ & $0.9703$ & $0.9957$ \\
$20$ & $0.0002$ & $0.6382$ & $1.0019$ & $0.9026$ & $1.0002$ \\
\bottomrule
\end{tabular}
\end{table}

The separation grows sharply from dimension eight to twelve. At dimension
twenty the selected Gaussian parity Mercer value is about $3.0\times10^{-7}$,
compared with $3.4\times10^{-3}$ at dimension eight; the tested regularization
and data budgets do not recover that direction well. The degree-geometric
condition also suppresses it because parity has maximal degree, despite matching
the coded effective dimension at $20.9$. This illustrates a mismatch between a
smoothness prior and a supplied high-degree target.

The control targets are informative. For a listed half-size subset at dimension
sixteen, code and uniform errors are $1.0018$ and $0.6259$; the code does not favor
this target. For a short pair at dimension twenty, code and degree errors are
$0.0007$ and $0.0027$. These controls reject a claim that the same weighting is
uniformly advantageous. They do not establish that a target assigned a long code
has high Kolmogorov complexity, or that no alternative learner could recover it.
The one-sparse comparator in \Cref{sec:parity-numerics} provides a matched
alternative. A separate sparse-selection check on the extended parity protocol also finds
that ordinary feature selection can solve the supplied-target task more
accurately without description-length weights.

Two robustness checks change the finite assignment. Compressing each
subset's indicator mask with \texttt{zlib} assigns parity 88 bits, against median
136 and maximum 168 at dimension sixteen. Across ten replicates the parity errors
are $0.0001$ for compressor weights, $0.6350$ for uniform weights, and $1.0087$
for degree weights. Uniform remains better on the long-subset control. The
representation of a subset as a mask is itself a modeling choice: compressing a
constant mask cheaply is not an encoding-independent complexity estimate.

Table~\ref{ext:tab:parity-handicap} reports sensitivity to the handicap and dictionary design.

\begin{table}[H]
\caption{Sensitivity
 to increasing parity's assigned six-bit length, at $d=16$ and ten replicates. The table changes a prior within a fixed supplied dictionary; it does not estimate error in universal Kolmogorov complexity.}
\label{ext:tab:parity-handicap}
\small
\renewcommand{\arraystretch}{1.12}
\setlength{\tabcolsep}{7.9pt}
\begin{tabular}{@{}r r r r r r r r r@{}}
\toprule
\textbf{Handicap (Bits)} & \bm{$0$} & \bm{$4$} & \bm{$8$} & \bm{$12$} & \bm{$16$} & \bm{$20$} & \bm{$24$} & \bm{$32$} \\
\midrule
Relative test error & $0.0002$ & $0.0007$ & $0.0017$ & $0.0060$ & $0.0502$ & $1.0083$ & $1.0086$ & $1.0086$ \\
\bottomrule
\end{tabular}
\end{table}

The handicap result is gradual degradation through sixteen extra bits and failure
by twenty. This particular prior tolerates some reassignment while the target
remains relatively cheap; recovery fails under a twenty-bit inflation.

\begin{figure}[H]
\includegraphics[width=0.98\textwidth]{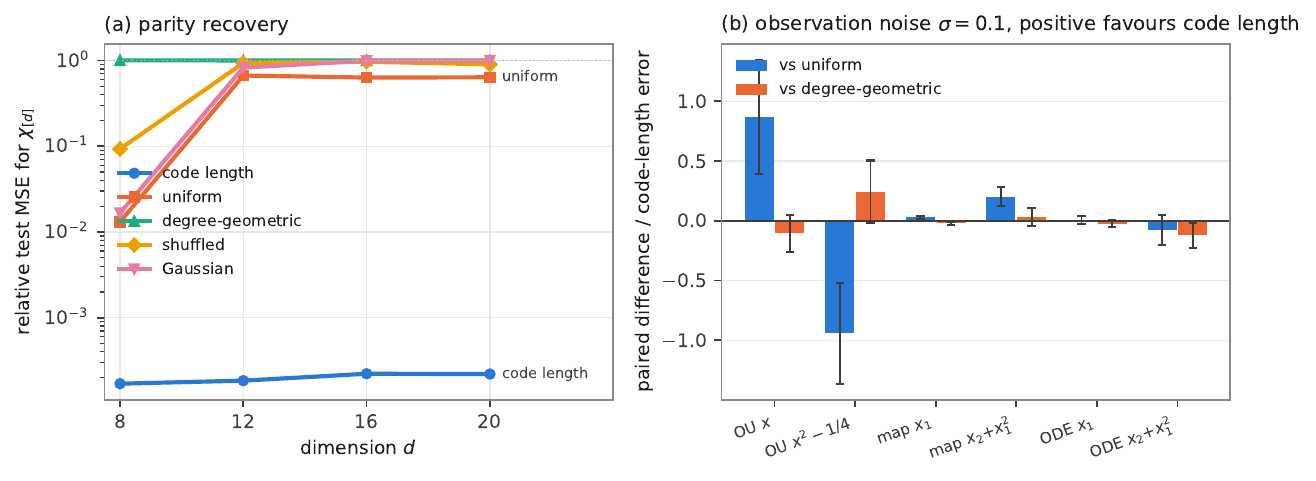}
\caption{Parity
 regression and noisy weighting comparisons. The left panel fits a supplied parity target. The right panel reports paired differences under the specified synthetic protocol; its bars and uncertainty summaries do not address dependent measured windows. The numerical language and code costs are finite and declared.}
\label{ext:fig:discriminating-experiments}
\end{figure}

Figure~\ref{ext:fig:discriminating-experiments} depicts the parity and coding comparisons.

\subsection{Measured Smooth Records: Closure and Copied-Coordinate Diagnostics}
\label{ext:sec:measured-closure}

The CO$_2$ and sunspot diagnostic runs use the public records described in
\Cref{sec:forecasting}, with delay monomials shared by four weighting conditions
and a Gaussian--Nystr\"om comparator. They fit detrending and standardization on
each initial training block, choose ridge by a validation block, and evaluate
15 CO$_2$ or nine sunspot rolling origins. The diagnostic loader linearly
interpolates missing CO$_2$ values before splitting, a retrospective convention
that can use later observations. The forecasting protocol in
\Cref{sec:forecasting} uses causal historical imputation and excludes missing
targets.

The two outcome definitions answer distinct questions. The copy column predicts
the oldest coordinate of the shifted delay vector, already known as the second
coordinate of the input. Its small error measures a copied-coordinate
reconstruction after preprocessing, not prediction of a new observation.
Transition loss is computed in each condition's own weighted feature coordinates.
If $\Phi_w=\Phi D_w/s_w$, the quantity is
$\|\Phi_{Y,w}-\Phi_{X,w}A_w\|_F^2/n$; changing $w$ changes the scoring metric.
Normalizing the mean kernel diagonal does not give a shared output loss.

Table~\ref{ext:tab:real-data} gives the measured-record closure and copied-coordinate diagnostics.

\begin{table}[H]
\caption{Measured%
-record diagnostics. The angle score chooses the fitted eigenvalue nearest a calendar annual frequency. The copy column measures an already observed delay coordinate; each closure column uses its own output geometry and must not be ranked as a common forecasting loss.}
\label{ext:tab:real-data}
\small
\renewcommand{\arraystretch}{1.12}
\setlength{\tabcolsep}{5.2pt}
\begin{tabular}{@{}L{0.38\textwidth} r r r r@{}}
\toprule
 & \multicolumn{3}{c}{\textbf{CO}\bm{$_2$}\textbf{, Weekly}} & \textbf{Sunspots} \\
\cmidrule{2-5}
\textbf{Condition} & \textbf{Angle Error} & \textbf{Copy Error} & \textbf{Own Closure} & \textbf{Own Closure} \\
\midrule
Code-length weights & $0.00527$ & $0.00563$ & $0.00067$ & $0.00330$ \\
Uniform weights & $0.00368$ & $0.00549$ & $0.02407$ & $0.06509$ \\
Shuffled code lengths & $0.00343$ & $0.00588$ & $0.02739$ & $0.03628$ \\
Degree-geometric, matched $\mathcal N_{\rm eff}$ & $0.00508$ & $0.00547$ & $0.00076$ & $0.00345$ \\
Gaussian--Nystr\"om, best bandwidth & $0.00417$ & --- & $0.00068$ & $0.00224$ \\
\bottomrule
\end{tabular}
\end{table}

The closure numbers $0.00067$ versus $0.02407$ and $0.00330$ versus $0.06509$
are method-specific diagnostics. Their ratios, about 36 and 20, are
not predictive improvement factors on a common physical task. The Gaussian
condition has the smallest sunspot closure number, but the same qualification applies to that apparent advantage. Predictions of the actual
entering observation, with common RMSE and physical baselines, are reported in
\Cref{sec:forecasting} and do not show a large code-weighting advantage.

The annual-angle score compares with $2\pi/52.1775$. Uniform, shuffled, and
Gaussian features give smaller descriptive angular errors than code weights.
A calendar seasonal frequency is a useful external reference, but does not prove
an exact unit-modulus Koopman eigenvalue for this finite observed delay model.
The recovered sunspot periods, about $10.8$--$11.1$ years, likewise describe a
spectral summary rather than an identified universal physical mode.

CO$_2$ test windows have length 200 and stride 60, and sunspot windows length 40
and stride eight. Their overlap invalidates treating origins as independent
replicates. The per-window scores describe this diagnostic calculation.

\subsection{Measured Symbol Streams as Observable Regression}
\label{ext:sec:symbolic-regression}

The symbol study replaces independent bits by the signs of first differences in
CO$_2$, monthly Ni\~no~1+2 sea temperature, and yearly sunspots. The streams have
2,283, 731, and 308 symbols, balances $0.516$, $0.486$, and $0.412$, and lag-one
correlations $0.168$, $0.627$, and $0.523$. Each state consists of twelve
consecutive symbols. The same Walsh-regression design uses current-window target
labels, noisy training labels, and chronological test blocks. The five, three,
and two test blocks are disjoint in starting index, but adjacent delay windows
share underlying symbols and are not independent trials.

The low parity errors demonstrate recovery of a supplied, short-code observable
under correlated empirical inputs. The long-subset target often favors uniform
or Gaussian weighting, while the short-pair target favors code and degree
weighting. Replacing declared lengths by compressed mask lengths yields parity
errors $0.00012$, $0.00036$, and $0.00057$. Permuting each symbol stream before
forming states gives $0.00049$, $0.00097$, and $0.00145$ under declared lengths.
This persistence after time permutation confirms that the measured temporal
law is not what the regression experiment identifies.

Table~\ref{ext:tab:symbolic-real-parity} reports current-window regression errors.

\begin{table}[H]
\caption{Regression
 of three supplied observables on measured symbol windows, using the declared finite lengths. Entries are mean relative current-window test MSE. Full parity is not invariant under the measured sliding-window dynamics.}
\label{ext:tab:symbolic-real-parity}
\small
\renewcommand{\arraystretch}{1.12}
\setlength{\tabcolsep}{2.9pt}
\begin{tabular}{@{}L{0.16\textwidth}l r r r r r@{}}
\toprule
\textbf{Target} & \textbf{Record} & \textbf{Code Length} & \textbf{Uniform} & \textbf{Shuffled} & \textbf{Degree-Geom.} & \textbf{Gaussian} \\
\midrule
Parity
 & CO$_2$, weekly     & $0.00025$ & $0.38603$ & $0.31023$ & $1.00046$ & $0.70296$ \\
 & Ni\~no~1+2, monthly  & $0.00041$ & $0.07569$ & $0.23461$ & $2.10398$ & $0.13224$ \\
 & Sunspots, yearly   & $0.00140$ & $0.29036$ & $0.75431$ & $1.01846$ & $0.49195$ \\
\midrule
Long random
 & CO$_2$, weekly     & $1.00098$ & $0.50839$ & $0.48987$ & $1.00219$ & $0.65010$ \\
 & Ni\~no~1+2, monthly  & $0.31801$ & $0.11776$ & $0.21575$ & $0.29907$ & $0.12412$ \\
 & Sunspots, yearly   & $1.07842$ & $0.47539$ & $1.07274$ & $1.08046$ & $0.45140$ \\
\midrule
Short pair
 & CO$_2$, weekly     & $0.00084$ & $0.46029$ & $0.86498$ & $0.00218$ & $0.00853$ \\
 & Ni\~no~1+2, monthly  & $0.00175$ & $0.10941$ & $0.23777$ & $0.00326$ & $0.04814$ \\
 & Sunspots, yearly   & $0.00780$ & $0.38830$ & $1.00402$ & $0.01583$ & $0.08034$ \\
\bottomrule
\end{tabular}
\end{table}

The distinction between regression and invariance follows directly from the
window dynamics. For a sliding window
$x_t=(b_t,\ldots,b_{t+d-1})$,
\[
 \chi(x_{t+1})=\chi(x_t)(-1)^{b_{t+d}-b_t}.
\]
An entering bit different from the departing bit reverses parity. The shift of a
measured stream is not cyclic rotation of a fixed vector. The transition
residuals below distinguish current-window prediction from
dynamical invariance.

Table~\ref{ext:tab:parity-residuals} reports transition residuals for the same measured-parity target.

\begin{table}[H]
\caption{Measured-parity
 transition diagnostics. Exact-target values use the full processed stream; learned residuals average the test blocks. Residuals are at $\lambda=1$ and are order one.}
\label{ext:tab:parity-residuals}
\setlength{\tabcolsep}{6.1pt}
\begin{tabular}{lrrr}\toprule
\textbf{Record} & \textbf{Windows Changing Parity} & \textbf{Target Residual} & \textbf{Learned Coded Residual}\\\midrule
CO$_2$ & $50.79\%$ & $1.4254$ & $1.4225$\\
Ni\~no~1+2 & $11.84\%$ & $0.6881$ & $0.7330$\\
Sunspots & $31.53\%$ & $1.1230$ & $1.1079$\\
\bottomrule\end{tabular}
\end{table}

The smaller degree-weighted residuals $0.36$, $0.60$, and $0.22$ do not establish
parity invariance: a nearly constant predictor can have a small invariance
residual while failing to regress parity, and the successful parity regressor
itself is not invariant. Both regression error and all methods'
dynamical residuals must be reported. These studies concern measured covariate
distributions and the dynamics of their sliding windows.

\subsection{Transfer Resonances and Finite Program Search}
\label{ext:sec:resonance}

The resonance benchmark compares a generated expression dictionary with
Gaussian and Mat\'ern kernels on piecewise affine expanding Markov maps. On the
span of the partition indicators the Perron--Frobenius operator has a finite
rational matrix, computed from branch slopes and cell images. That restriction
provides exact eigenvalues and piecewise constant invariant densities before the
sample is drawn \citep{butterley2022resonances}. It is the finite invariant
restriction, not every part of the operator spectrum, that the code \mbox{recomputes
exactly.}

The dyadic example has four equal cells and slope two, with subleading target
$(1+\sqrt5)/4=0.8090170$. The ternary example has nine equal cells and slope three,
with target approximately $-0.808958$. These target moduli are close, but the
systems also differ in branch count, slope, sign of the target, and the respective
BV essential-radius bounds $1/2$ and $1/3$. They are therefore a useful contrast
of dictionary alignment, not a controlled experiment varying partition base
alone. The piecewise interval definitions are used branchwise and almost
everywhere; they do not make binary-digit observables total computable functions
under the ordinary Cauchy representation. A symbolic Markov presentation can
encode branches, but translating a theorem to that presentation requires the
explicit domain and representation hypotheses given in the theoretical sections.

The search grammar has terminals $1,x,b_k(x)$ and operations
$u\mapsto1-u$, $u\mapsto u^2$, $(u,v)\mapsto uv$, and
$(u,v)\mapsto(u+v)/2$. All values remain in $[0,1]$. Three-bit symbol tags and
Elias gamma digit indices give declared expression lengths. Products of binary
digit terminals represent coarse dyadic indicators cheaply. This is meaningful
built-in structure, even though those indicators were not separately listed as
primitive atoms.

The implementation is a \emph{finite-grid expression search}. It merges programs
when rounded values agree on a $2^{11}$-point midpoint grid and retains at most a
resource-limited number of survivors. This is not semantic equality or exhaustive
enumeration of distinct functions. In particular, $b_{11}=1$ and $b_{12}=0$ on
that grid although both vary at fresh points, so these admitted terminals are
merged with constants. The full-estimator comparison below measures how
changing the grid affects the retained dictionary and its estimates.

\subsubsection{Finite-Grid Sensitivity}
We assess the search rule at budgets 16 and 20 bits, with a
1,000-survivor cap, using four 2,048-point grids: midpoints, shifts \(0.17\)
and \(0.71\) within each cell, and a seeded independent uniform grid.
At 16 bits the survivor counts are \(215,233,228,245\); at 20 bits they
are \(999,1000,1000,1000\). Comparing the first 128 retained expressions
with the midpoint run gives intersections \(128,120,121,116\).
After evaluating these finite kernels on 512 fresh uniform points and
normalizing their mean diagonals, their relative Frobenius differences
from the midpoint kernel are \(0,0.001905,0.001905,0.003371\).
The first 128 expressions have already appeared at 16 bits, so these
retained-kernel differences agree at the two budgets.
The fresh points also recover variation in the digit terminals collapsed
on the midpoint grid. The sensitivity calculation quantifies a change in the finite
observable geometry. The full-estimator comparison below measures its impact
on resonance scores.

The primary runs use 10,000 independent present-state samples, six seeds, rank
32, and a ridge of $10^{-10}$. The program conditions retain the 2000 shortest
surviving expressions from a 32-bit search with a 9000-survivor cap; both use the
same retained atoms before weighting and whitening. Kernel conditions use 300
training landmarks and a bandwidth grid $2^k$, $-9\le k\le3$. Each kernel is
allowed to choose bandwidth using the exact target eigenvalue error eventually
reported. This oracle-assisted choice favors the kernel baselines; it is not a
validation protocol available on unknown physical spectra. The true-partition
Ulam dictionary is a separate oracle, with only four or nine independent
indicator functions rather than 32.

On the dyadic instance the coded expression dictionary has mean eigenvalue error
$0.00506$, against $0.01456$ for Gaussian and $0.01251$ for Mat\'ern. On the
ternary instance it has $0.14967$, against $0.02054$ and $0.02431$. The contrast shows sensitivity to the chosen binary grammar. On the shared
dyadic dictionary, uniform and coded weights give resonance errors
$0.00508$ and $0.00506$, and density errors $0.07236$ and $0.07293$.
The close scores locate the apparent advantage in the representation comparison,
with little sensitivity to these two choices of weights.

Table~\ref{ext:tab:resonance} reports the finite-grid resonance approximations.

\begin{table}[H]
\caption{Resonance
 study: means over six seeds, 10,000 samples, and maximum retained rank 32. Kernel bandwidth is selected using the target resonance error. The true-partition oracle has rank four or nine. The scores describe the retained finite-grid dictionary.}
\label{ext:tab:resonance}
\small
\renewcommand{\arraystretch}{1.12}
\setlength{\tabcolsep}{5.1pt}
\begin{tabular}{@{}L{0.367\textwidth}r r r r@{}}
\toprule
\textbf{Condition} & \textbf{Resonance Error} & \textbf{Worst} & \textbf{Density Error} & \textbf{Leading Error} \\
\midrule
\multicolumn{5}{@{}l}{\emph{Dyadic map, resonance $(1+\sqrt5)/4=0.8090170$}}\\
Ulam oracle, true partition & $0.00290$ & $0.00706$ & $0.01886$ & $1.0\times10^{-10}$ \\
Program dictionary, code weights & $0.00506$
& $0.01207$ & $0.07293$ & $7.3\times10^{-8}$ \\
Program dictionary, uniform weights & $0.00508$ & $0.01248$ & $0.07236$ & $2.0\times10^{-6}$ \\
Mat\'ern 3/2, best bandwidth & $0.01251$ & $0.02491$ & $0.27646$ & $6.3\times10^{-2}$ \\
Gaussian, best bandwidth & $0.01456$ & $0.02425$ & $0.14261$ & $4.5\times10^{-3}$ \\
\midrule
\multicolumn{5}{@{}l}{\emph{Ternary map, resonance $-0.808958$}}\\
Ulam oracle, true partition & $0.00705$ & $0.01131$ & $0.03180$ & $1.0\times10^{-10}$ \\
Gaussian, best bandwidth & $0.02054$ & $0.03571$ & $0.13225$ & $3.7\times10^{-3}$ \\
Mat\'ern 3/2, best bandwidth & $0.02431$ & $0.03657$ & $0.13730$ & $5.6\times10^{-3}$ \\
Program dictionary, code weights & $0.14967$ & $0.16716$ & $0.16705$ & $1.7\times10^{-7}$ \\
Program dictionary, uniform weights & $0.16311$ & $0.18108$ & $0.16711$ & $6.5\times10^{-6}$ \\
\bottomrule
\end{tabular}
\end{table}

The near-exact leading eigenvalue is also not a substantial advantage by itself:
a preserved constant observable makes the eigenvalue one easy to represent.
Invariant-density error is more informative, although the comparison
aligns the density's sign and scale with the known answer on the sampled points.
This is a known-target diagnostic rather than unsupervised density identification.
Non-oracle regular-grid Ulam, Haar/wavelet, and adaptive-partition baselines would
be needed to determine whether expression search adds value over more direct
ways of supplying discontinuous features.

\subsubsection{Which Residual Is Being Measured}
The Koopman residual is
$\|\Psi_Yv-\lambda\Psi_Xv\|/\|\Psi_Xv\|$. For a transfer-invariant partition
dictionary it need not be small: invariance of the transfer subspace does not
imply invariance under Koopman composition. The second calculation therefore
uses the branchwise transfer action
\[
 (\mathcal Pu)(y)=\sum_{i:y\in T(I_i)}s_i^{-1}u(T_i^{-1}y),
 \qquad
 r_{\mathcal P}=\frac{\|\mathcal Pu-\lambda u\|_{L^2(\mu_n)}}
                         {\|u\|_{L^2(\mu_n)}}.
\]
The transfer eigenvector must be used: the finite matrices
$G^{-1}A$ and $G^{-1}A^\top$ have the same spectrum in the applicable real
Gram-adjoint setting, but generally different eigenvectors.

The transfer residuals rank these conditions in the same order as the known
resonance errors. That agreement is a useful diagnostic, but it does not certify
a nearby isolated eigenvalue: nonnormality requires resolvent control, empirical
quadrature has error, and the sampled $L^2$ norm differs from the BV norm in which
the isolation assertion is stated. The distinction is consistent with the
spectral and pseudospectral scope of residual-based methods
\citep{colbrook2024rigorous,colbrook2023resdmd}.

A compositional refinement augments the dictionary with
$\psi\circ T^j$, $0\le j\le m$. In the ternary run, depth three lowers
the program resonance error from about $0.146$ to $0.021$, narrowing its error
ratio to Gaussian from $4.6$ to $1.8$. This supplies map-specific structure through
additional observed compositions. The measured improvement concerns this
depth and the tested grammars.

Table~\ref{ext:tab:transfer-residual} reports residuals against the known inverse branches.

\begin{table}[H]
\caption{Residual
 diagnostics, four seeds, 8000 samples, maximum rank 32, and no compositional refinement. Transfer residuals use the known inverse branches. Empirical $L^2$ residuals are not rigorous spectral certificates on BV.}
\label{ext:tab:transfer-residual}
\small
\renewcommand{\arraystretch}{1.12}
\setlength{\tabcolsep}{6.3pt}
\begin{tabular}{@{}L{0.44\textwidth}r r r@{}}
\toprule
\textbf{Condition} & \textbf{Eigenvalue Error} & \textbf{Koopman Res. }& \textbf{Transfer Res.} \\
\midrule
\multicolumn{4}{@{}l}{\emph{Dyadic map}}\\
Ulam oracle, true partition & $0.00599$ & $0.4546$ & $0.0154$ \\%
Program dictionary, code weights & $0.00631$ & $0.4159$ & $0.0814$ \\
Gaussian, best bandwidth & $0.01984$ & $0.4267$ & $0.0873$ \\
\midrule
\multicolumn{4}{@{}l}{\emph{Ternary map}}\\
Ulam oracle, true partition & $0.00968$ & $0.6731$ & $0.0500$ \\
Gaussian, best bandwidth & $0.03138$ & $0.6528$ & $0.1297$ \\
Program dictionary, code weights & $0.14579$ & $0.7950$ & $0.1782$ \\
\bottomrule
\end{tabular}
\end{table}

\vspace{-8pt}

Table~\ref{ext:tab:scaled-sweep} reports the dyadic finite-budget sweep.

\begin{table}[H]
\caption{Dyadic
 finite-budget sweep with $n=200r$. Both the representation and sample size change along the columns. The expression dictionary improves at some intermediate budgets and deteriorates from rank 32 to 48; no asymptotic convergence rate is inferred.}
\label{ext:tab:scaled-sweep}
\small
\renewcommand{\arraystretch}{1.12}
\setlength{\tabcolsep}{10.7pt}
\begin{tabular}{@{}L{0.30\textwidth}r r r r r r@{}}
\toprule
\textbf{Rank} & $8$ & $12$ & $16$ & $24$ & $32$ & $48$ \\
Programs & $64$ & $128$ & $256$ & $512$ & $1024$ & $2048$ \\
Samples & $1600$ & $2400$ & $3200$ & $4800$ & $6400$ & $9600$ \\
Longest program, bits & $13$ & $15$ & $17$ & $19$ & $21$ & $22$ \\
\midrule
Program dictionary, code & $0.0669$ & $0.0578$ & $0.0072$ & $0.0081$ & $0.0058$ & $0.0092$ \\%
Gaussian, best bandwidth & $0.0338$ & $0.0470$ & $0.0268$ & $0.0142$ & $0.0141$ & $0.0082$ \\
\bottomrule
\end{tabular}
\end{table}

The best displayed program error occurs at rank 32; by rank 48 the Gaussian
error is slightly smaller. On the ternary comparison the program dictionary
remains behind throughout the sweep. Density error at rank eight is
$0.102$ for programs and $0.444$ for Gaussian, with the gap closing by rank 48.
These observations limit any conclusion to the tested budgets and search rule.
The fixed-sample sweep uses 6000 points. Kernel, subspace, and eigenvalue changes
relative to a richer \emph{finite} dictionary are reported separately in
\Cref{sec:budget-gaps}.

\subsubsection{Impact of the Deduplication Grid on Resonance Estimates}
We vary the deduplication grid while retaining the full 32-bit search budget,
9000-survivor cap, first 2000 expressions, maximum retained rank 32,
ridge $10^{-10}$, and six paired training seeds with 10,000 points each.
The bit budget limits expression length; the retained rank limits the
dimension of the whitened estimator. The three 2048-point grids are
$x_i=(i+a)/2048$ with $a=0.5$ or $0.17$, and one sorted uniform random grid
generated by NumPy's \texttt{default\_rng} with seed 8102026.
The configured finite-grid search is rerun through the 32-bit budget on
each grid; only the grid assignment changes. Both code and uniform weights are fitted on both maps.

The aliasing has an explicit form: for $j\geq0$,
\[
 b_{11+j}\bigl((i+a)/2^{11}\bigr)
 =\lfloor 2^{j+1}a\rfloor\bmod2,
\]
which is independent of $i$. Thus shifting this regular grid changes the
aliased digit values but does not eliminate digit aliasing. The random grid
distinguishes both $b_{11}$ and $b_{12}$ from constants. Across the union of
2,383 retained expressions, 41 midpoint-grid value classes and 23 shifted-grid
value classes contain expressions distinguished on 512 independent points;
these classes contain 155 and 104 expressions, respectively. No such class is
detected for the random grid in this finite comparison. These counts do not
decide semantic equality. The retained-expression intersections with the
midpoint dictionary are 1739 for the shifted grid and 1647 for the random
grid. On the 512 fresh points, normalized code-weighted Gram matrices differ
from the midpoint matrix by relative Frobenius errors $0.001796$ \mbox{and $0.003657$.}

Table~\ref{tab:resonance-grid-comparison} quantifies the effect on the actual
resonance estimators. The eigenvalue is selected by proximity to the known
benchmark target, as in Table~\ref{ext:tab:resonance}. Transfer residuals use
the known inverse branches and 4,096 fresh points per seed. Invariant-density
sign and scale are fitted against the known density on training points, then
evaluated on those fresh points. These are target-assisted diagnostics.
The midpoint training resonance and density scores agree with the supplied
numerical records to within $9\times10^{-15}$.

\begin{table}[H]
\small
\caption{Changing
 only the deduplication grid in the full 32-bit, 2000-expression resonance estimator. Each entry averages six paired training seeds with 10,000 points and maximum retained rank 32. Density errors and transfer residuals use 4096 independent points per seed. The density's scale is fixed on training points. All scores concern finite dictionaries.}
\label{tab:resonance-grid-comparison}
\setlength{\tabcolsep}{15.9pt}
\begin{tabular}{@{}llrrr@{}}
\toprule
\textbf{Weights} & \textbf{Grid} & \textbf{Resonance Error} & \textbf{Density Error} & \textbf{Transfer Residual} \\
\midrule
\multicolumn{5}{@{}l}{\emph{Dyadic map}}\\
Code & Midpoint & 0.00506 & 0.07344 & 0.06872 \\
Code & Shift 0.17 & 0.00505 & 0.07345 & 0.06872 \\
Code & Random & 0.00511 & 0.06873 & 0.07014 \\
Uniform & Midpoint & 0.00508 & 0.07284 & 0.06860 \\
Uniform & Shift 0.17 & 0.00496 & 0.07283 & 0.06857 \\
Uniform & Random & 0.00490 & 0.07337 & 0.07061 \\
\midrule
\multicolumn{5}{@{}l}{\emph{Ternary map}}\\
Code & Midpoint & 0.14967 & 0.16514 & 0.16684 \\
Code & Shift 0.17 & 0.14942 & 0.16513 & 0.16677 \\
Code & Random & 0.15690 & 0.19592 & 0.16344 \\
Uniform & Midpoint & 0.16311 & 0.16533 & 0.17015 \\
Uniform & Shift 0.17 & 0.16024 & 0.16531 & 0.16906 \\
Uniform & Random & 0.18447 & 0.19667 & 0.29892 \\
\bottomrule
\end{tabular}
\end{table}

The code-weighted dyadic resonance error changes little across the three grids
($0.005058$, $0.005053$, $0.005108$). Sensitivity is more visible on the ternary
map: the code-weighted error increases from $0.149674$ to $0.156902$ on the
random grid, and its fresh density error increases from $0.165143$ to
$0.195917$. With uniform weights the ternary resonance error increases from
$0.163113$ to $0.184473$, while the fresh transfer residual increases from
$0.170152$ to $0.298920$. Finite-grid changes therefore affect the scores and
can affect residuals substantially; eliminating the displayed terminal aliases
does not ensure better estimation. The opposite dyadic/ternary outcomes remain
in the three tested dictionary constructions. The interval observables use
the branchwise representation described above. The residuals assess the
sampled $L^2$ problem.

\subsection{Kernel-Alignment Studies and Positive-Semidefinite Constructions}
\label{ext:sec:skaf-empirical}

The one-dimensional SKAF study fits a finite target Gram on 240 uniform
points. Its 26 declared features are six monomials $x^a$, $0\le a\le5$, fourteen
sine/cosine features at frequencies $2^j$, $0\le j\le6$, and six dyadic square
waves. The assigned lengths are $2+a$, $4+j$, and $5+j$ respectively. Their
rank-one sum is normalized to unit diagonal. This supplied target is a finite
coded model, not an evaluated universal Solomonoff kernel.

Four nested grammars contain 41 stationary atoms, 66 smooth compositional atoms,
70 atoms after adding dyadic warps, and 76 after adding coded square-wave
features. The nonnegative mixture objective uses code-weighted mass penalty
$\lambda=2\times10^{-4}$. Ten data redraws generate the means and
standard deviations. The fits use the jitter-regularized quadratic solver
described below.
A 60-epoch minibatch schedule is evaluated separately in the optimization
comparison. The replicated script counts active weights
above $10^{-6}$.

Table~\ref{ext:tab:skaf-shadow} summarizes the finite-target kernel-alignment comparisons.

\begin{table}[H]
\caption{Finite-target
 SKAF fits: ten-replicate mean $\pm$ standard deviation. CKA is centered kernel alignment; the last column is the mean cosine of the leading ten subspaces. These one-dimensional sampled atom Grams passed the supplied PSD check.}
\label{ext:tab:skaf-shadow}
\small
\renewcommand{\arraystretch}{1.12}
\setlength{\tabcolsep}{4.2pt}
\begin{tabular}{@{}L{0.3\textwidth}r r r r r@{}}
\toprule
\textbf{Dictionary} & \textbf{Atoms} & \textbf{Active} & \textbf{Rel.\ Frobenius} & \textbf{CKA} & \textbf{Top-10 Cosine} \\
\midrule
Stationary kernels & 41 & $8.1$ & $0.0972\pm0.0024$ & $0.9640\pm0.0029$ & $0.9482\pm0.0189$ \\
Compositional cookbook & 66 & $10.4$ & $0.0771\pm0.0026$ & $0.9718\pm0.0025$ & $0.9432\pm0.0188$ \\
Cookbook plus dyadic warps & 70 & $12.3$ & $0.0738\pm0.0019$ & $0.9745\pm0.0018$ & $0.9460\pm0.0199$ \\
Cookbook plus coded feature atoms & 76 & $16.2$ & $0.0373\pm0.0013$ & $0.9953\pm0.0003$ & $0.9761\pm0.0213$ \\
\bottomrule
\end{tabular}
\end{table}

The stationary-to-cookbook step lowers Frobenius error from $0.0972$ to $0.0771$
but slightly lowers the leading-subspace cosine. Adding coded atoms gives the
largest final improvement in both quantities. This need not be a range-expansion
effect: the smaller sampled dictionaries already contain full-rank Grams. The
additional atoms can improve the constrained nonnegative fit and its penalization even
when the joint finite-sample range is already the entire sample space. Target
Gram approximation, eigenspace alignment, and downstream prediction remain
separate criteria.

The compressor study uses a length-20,000 logistic trajectory at parameter $3.9$,
with 240 windows of length 256 and stride 80. The replicated calculation
encodes each window as raw 64-bit floating-point bytes and uses 60
\texttt{zlib}-NCD landmarks, exponent five, and centered landmark responses
to produce a PSD target. The four-symbol quantization in the single-run
script defines a different encoding; the replicated means below use the
raw-byte construction. A 61-atom smooth grammar gives Frobenius error
$0.9030\pm0.0072$, CKA $0.2546\pm0.0154$, and leading-subspace cosine
$0.2072\pm0.0249$. Its reported downstream RMSE is $0.3108\pm0.0266$, versus
$0.2879\pm0.0092$ for the chosen single Gaussian and \mbox{$4.32\pm1.20$} for the target
kernel itself. Thus copying the target's geometry is not synonymous with good
prediction; in this setup the fitted geometry remains far from it.

An eigenvalue check identifies 14 indefinite high-dimensional atom Grams: six
periodic atoms, six products involving them, and two Gibbs atoms. A formula valid
on a one-dimensional distance variable need not remain a PSD radial kernel in 256
dimensions. A PSD alternative replaces those atoms by centered landmark-response
outer products and leaves the other sampled atoms unchanged. Its means are
Frobenius error $0.9037\pm0.0074$, CKA $0.2544\pm0.0154$, subspace cosine
$0.2113\pm0.0249$, and downstream RMSE $0.2995\pm0.0156$; the active count rises
from $5.9$ to $7.9$. These changes do not reverse the descriptive outcome. A
finite PSD check is not a proof of positive definiteness for a proposed formula
on every domain; the feature-outer-product construction does have that structural
guarantee.

The downstream scores have a further protocol limitation. Target landmarks,
centering, and fitted mixtures use all windows before a random 170/70 regression
split, so the construction is transductive. The Gaussian bandwidth is chosen by
the same test RMSE eventually reported, which favors that comparator. Overlapping
windows also share trajectory values. These numbers are therefore
illustrative transductive fits, not unbiased chronological forecasting estimates.
Section~\ref{ext:sec:skaf-chronological} evaluates a separate protocol with
training-only geometry, a validation block, and disjoint chronological supports.

In the associated energy comparison for a supplied rough target, Laplace
features give error $0.0005$ and energy 140, while Gaussian features give
error $0.1284$ and energy $1697.6$ at the displayed decreasing-ridge settings. It concerns the
particular target, discretization, and ridge path; it does not order all
classical RKHSs as approximations to an unspecified universal kernel. The
Mercer-optimal finite-target comparisons have their oracle
interpretation in \Cref{sec:mercer-shadows}.

\subsection{Inductive Chronological Kernel Alignment and Physical Prediction}
\label{ext:sec:skaf-chronological}

A separate finite experiment evaluates kernel alignment with a geometry fitted
only on the training block. The system is
\(x_{t+1}=3.9x_t(1-x_t)\), with five initial conditions
\(x_0=0.318+0.0007r\), \(r=0,\ldots,4\), and a burn-in of 1,000 steps.
Each input contains 256 consecutive physical states and the common target is
the immediately following scalar state. Windows have stride 80, with 170
training, 70 validation, and 70 test windows in chronological order. Relative
to the end of burn-in, the raw-time supports, including prediction targets,
are respectively \([0,13776]\), \([14033,19809]\), and
\([20066,25842]\). There are 256 unused raw values between consecutive
supports. Windows within a block overlap; the three blocks have disjoint
supports. This design removes shared raw observations across blocks but does
not make samples along a deterministic orbit independent.

\subsubsection{Training-Only Geometry}
For each initial condition, seed \(24,000+r\) selects 60 compression landmarks
and 60 atom landmarks from the training windows. Compression uses the
four-symbol encoding \(q(x)=\min(\lfloor4x\rfloor,3)\), stored as unsigned
bytes, and \texttt{zlib} at level nine. For byte \mbox{strings \(u,v\), set}
\[
 d_C(u,v)=\frac{\min\{C(uv),C(vu)\}-\min\{C(u),C(v)\}}
                    {\max\{C(u),C(v)\}},
 \qquad r_j(x)=\exp[-5d_C(q(x),q(z_j))].
\]
Subtracting each response column's training mean and normalizing each response
vector to unit Euclidean norm gives the target feature map. This is a finite
compressor construction with a specified encoding.

The mixture dictionary has 61 response functions: 35 radial responses, six
periodic responses, six linear/polynomial/neural responses, seven products,
two projected Gaussian responses, three change-point responses, and two Gibbs
responses. Every atom is defined as the outer product of its centered,
normalized responses to the training landmarks. Thus every atom is PSD on
arbitrary evaluation sets, including when the underlying radial formula is
not itself a PSD kernel in 256 dimensions. Bandwidth scales, projection scales,
change-point index bounds, and centering constants are all computed on training
windows and fixed thereafter. The two projection matrices use seed seven.

On training Grams, nonnegative weights minimize
\[
 \frac{\|K_C-\sum_a w_aK_a\|_F^2}{\|K_C\|_F^2}
       +2\times10^{-4}\sum_a c_aw_a.
\]
The declared costs have Kraft sum \(0.2867391\). A second fit uses the same
atoms and penalty coefficient with constant cost six, whose Kraft sum is
\(61/64\). These are specified finite penalties; they do not estimate
Kolmogorov complexity or account for every learned real parameter as a
complete executable description. Each fitted regression kernel is rescaled
by \(\sum_a w_a\) to give unit diagonal. The code-cost and constant-cost
mixtures therefore use the same data, atom budget, optimization tolerance,
and prediction procedure.

\subsubsection{Prediction and Selection Budgets}
For each fixed kernel, the predictor is
\[
 \widehat y(x)=\overline y_{\rm tr}
 +k(x,X_{\rm tr})(K_{\rm tr}+170\eta I)^{-1}
       (y_{\rm tr}-\overline y_{\rm tr}\mathbf1).
\]
Validation mean squared error selects \(\eta\) from
\(\{10^{-8},10^{-7},\ldots,1\}\), with no subsequent refitting. The Gaussian
baseline also selects its bandwidth from \(\{0.25,0.5,1,2,4\}\) times the
median training pairwise distance: 45 validation candidates versus nine for
each fixed kernel. Comparators include a training-centered, normalized linear
kernel on the whole window and a two-feature kernel on the final observed
state, with features \(x\) and \(x^2\), centered and scaled using training
values. The latter is a purpose-built comparator for a quadratic map; its
coefficients are learned from the training targets. Training-mean and
last-observation predictions require no selection. All fits use at most
\(170\times170\) regression Grams. Alignment uses 61 atoms with 60 response
coordinates each, and cyclic exact-coordinate minimization of the
unperturbed nonnegative quadratic objective. The cap is 100,000 sweeps, with
projected-gradient stopping tolerance \(10^{-10}\).

Table~\ref{ext:tab:skaf-chronological} reports the chronological alignment and next-state prediction comparisons.

\begin{table}[H]
\caption{Chronological
 next-state prediction: mean and sample standard
deviation of test RMSE over five declared initial conditions. The standard
deviations describe these five trajectories; they are not confidence intervals
for independent test windows.}
\label{ext:tab:skaf-chronological}
\small
\setlength{\tabcolsep}{32.5pt}
\begin{tabular}{@{}lr@{}}
\toprule
\textbf{Method} & \textbf{Test RMSE, Mean} \bm{$\pm$} \textbf{Standard Deviation}\\
\midrule
Compression landmark target & $0.30204\pm0.01193$\\
SKAF, declared code costs & $0.30376\pm0.00993$\\
SKAF, constant costs & $0.30369\pm0.00988$\\
Gaussian, validation-selected bandwidth & $0.29507\pm0.01254$\\
Linear kernel on the whole window & $0.29392\pm0.01236$\\
Quadratic kernel on the final state & $(2.742\pm0.335)\times10^{-7}$\\
Training mean & $0.30466\pm0.00997$\\
Last observation & $0.51797\pm0.01044$\\
\bottomrule
\end{tabular}
\end{table}

The declared-cost mixture has higher test error than the selected Gaussian in
four of five trajectories; its mean paired RMSE excess is \(0.00869\).
The code-cost and constant-cost fits are close, and their mean errors are
close to that of the training-mean prediction. The
quadratic final-state comparator nearly recovers the noiseless map. The
mean relative Frobenius discrepancy of the unit-diagonal code-cost mixture
from the compression target is \(0.9729\) on training Grams and \(0.9933\)
on validation-to-training cross-Grams. These gaps and the prediction rankings
give separate assessments of the supplied compression target and fitted
mixture. Ten of the thirty selected ridge values lie at a grid boundary,
including all five quadratic fits at the smallest ridge.

\subsubsection{Executable Separation Checks}
Perturbing every held-out input and label leaves the reconstructed training
landmarks, geometry parameters, centering constants, and alignment weights
exactly unchanged in all five runs. Replacing every test kernel entry \(v\)
by \(1-v\) leaves every selected hyperparameter and validation prediction unchanged;
test labels are absent from the selection function's arguments. The largest
projected-gradient residual among the ten alignment fits is
\(9.97\times10^{-11}\); the largest floating-point objective-gap bound is
\(1.19\times10^{-7}\). These are numerical optimization diagnostics.
The repeat execution and saved numerical records are documented in
Appendix~\ref{sec:verification}.

\subsection{Numerical and Optimization Diagnostics}
\label{ext:sec:audits}

Finite numerical instances check formulas on specified objects. They include a
rank-twelve Mercer cost identity on 600
points with discrepancy $3.0\times10^{-16}$; no improvement among 20,000 sampled
trace-matched perturbations; Hilbert--Schmidt and trace-gap discrepancies zero
and $2.5\times10^{-15}$; and a 40-atom empirical-Mercer calculation on 300 points
with discrepancy $4.0\times10^{-15}$. These tests check numerical identities and
sampled competitors, not the global theorem by exhaustive computation.

The same calculations cover all Walsh levels on Boolean cubes of dimensions six,
eight, and ten, with maximum eigenvalue discrepancy $4.7\times10^{-10}$ and
parity-norm discrepancy $3.4\times10^{-10}$. A random $40\times9$ finite-rank
factorization agrees to $7.8\times10^{-14}$. On a three-symbol mixing subshift,
finite-difference pressure and independently computed Markov entropy agree to
$3.6\times10^{-11}$, and the pressure derivative agrees with the potential
average to $4.5\times10^{-10}$. These are finite confirmations of the correctly
normalized pressure calculation, not support for equating worst-case reachable
cell counts with metric entropy.

A PF reconstruction fixture with 60 samples in only 14 feature dimensions can
conceal a missing future-span direction. A small residual obtained from its
singular $60\times60$ sample Gram therefore does not establish a general
reconstruction formula. The operator-by-operator factorization and the
out-of-present-span and repeated-column tests in \mbox{\Cref{sec:finite-checks}}
assess this distinction explicitly. Random tests of selectors, finite-ensemble
coding inequalities, ridge bounds, and Gram perturbations remain instance tests;
they do not establish finite-precision or computability hypotheses in broader
statements.

Table~\ref{ext:tab:verification-numeric} summarizes agreement in the finite EDMD computations.

\begin{table}[H]
\caption{EDMD
 arithmetic diagnostics. The rank-deficient instance uses ridge $10^{-8}$. Agreement between algebraically related implementations tests arithmetic and conditioning; it does not alone establish the correctness of a scientific model or eigenfunction reconstruction.}
\label{ext:tab:verification-numeric}
\small
\renewcommand{\arraystretch}{1.12}
\setlength{\tabcolsep}{8.8pt}
\begin{tabular}{@{}L{0.57\textwidth}r r@{}}
\toprule
\textbf{Check} & \textbf{Well Conditioned} & \textbf{Rank Deficient} \\
\midrule
A1 augmented ridge least squares & $1.5\times10^{-15}$ & $1.7\times10^{-7}$ \\
A2 singular value decomposition closed form & $1.5\times10^{-15}$ & $1.7\times10^{-7}$ \\
A3 generalized eigenproblem & $1.3\times10^{-14}$ & $7.3\times10^{-7}$ \\
A4 primal against dual Gram form & $3.1\times10^{-9}$ & $1.6\times10^{-6}$ \\
\bottomrule
\end{tabular}
\end{table}

Increasing the ridge to $10^{-4}$ lowers every displayed rank-deficient
discrepancy below $2\times10^{-10}$, and ridge $10^{-2}$ lowers them below
$2.5\times10^{-12}$. This exposes sensitivity to the solver's conditioning.
A separate known-spectrum test uses $dX=-X\,dt+\sqrt2\,dW$ at lag $1/2$ and a
degree-six Hermite dictionary, with exact eigenvalues $e^{-k/2}$. At sample sizes
$2\times10^3$, $2\times10^4$, and $2\times10^5$, the maximum errors are
$0.144$, $0.031$, and $0.0036$; on the leading three they are $0.053$, $0.0066$,
and $0.0030$. The constant eigenvalue is reproduced. These decreasing finite
errors are consistent with the expected approximation behavior; three sample
sizes do not prove statistical consistency.

\subsubsection{The SKAF Reference Solve}
The unperturbed objective is a nonnegative quadratic program
$F(w)=w^\top Qw-2b^\top w+1+\lambda c^\top w$. The Cholesky/NNLS
implementation first replaces $Q$ by $Q+\delta I$, where
$\delta=10^{-12}\operatorname{tr}(Q)/m$. Its numerical solution therefore targets
$F(w)+\delta\|w\|^2$, not an exact unperturbed minimizer. This matters for the
stated algebra when $Q$ is rank deficient, even if the perturbation is small in
the displayed instances. The comparison evaluates $F$ at this reference
solution and at the minibatch-flow solution.

Table~\ref{ext:tab:verification-optimizer} reports the numerical optimizer comparisons.

\begin{table}[H]
\caption{Optimizer
 comparison: the 60-epoch minibatch flow versus the jitter-regularized numerical reference. The objective columns evaluate the unperturbed quadratic objective at both returned weights. The gap is a reference-relative difference, not a rigorous certified optimality gap.}
\label{ext:tab:verification-optimizer}
\small
\renewcommand{\arraystretch}{1.12}
\setlength{\tabcolsep}{6.3pt}
\begin{tabular}{@{}L{0.32\textwidth}r r r r@{}}
\toprule
\textbf{Dictionary} & \textbf{Flow Objective} & \textbf{Reference} & \textbf{Difference} & \textbf{Active, Flow/Ref.} \\
\midrule
Stationary kernels & $0.012503$ & $0.011909$ & $5.0\%$ & $34/8$ \\
Compositional cookbook & $0.009075$ & $0.008194$ & $10.8\%$ & $46/11$ \\
Cookbook plus dyadic warps & $0.008642$ & $0.007756$ & $11.4\%$ & $49/13$ \\
Cookbook plus coded atoms & $0.003872$ & $0.003343$ & $15.8\%$ & $40/16$ \\
\bottomrule
\end{tabular}
\end{table}

The lower reference objectives and smaller supports show that the 60-epoch flow
budget had not stabilized these numerical fits. They do not establish uniqueness
of the unperturbed rank-deficient problem. Nor do forty repeated atom
permutations: those test reproducibility of an algorithm and its tie-breaking.
The active counts in this comparison use threshold $10^{-10}$, which differs
from the replicated SKAF summary's threshold. Objective values and KKT residuals
assess optimization accuracy for the stated problem, while the comparison
quantifies sensitivity to the solver and iteration budget.

\subsubsection{Unperturbed-Objective Diagnostics for the Replicated Fits}
Diagnostic computations reproduce all forty one-dimensional fits in
Table~\ref{ext:tab:skaf-shadow} and the twenty compressor fits using the direct
radial and PSD landmark constructions. For each returned nonnegative vector
\(w\), they evaluate
\(g=2Qw-2b+\lambda c\), the projected-gradient residual
\(\|w-[w-g]_+\|_\infty\), and the gap bound from
Proposition~\ref{prop:skaf-gap}.
The maximum projected-gradient residual is \(6.03\times10^{-12}\);
all sixty points satisfy the declared \(10^{-8}\) tolerance.
The maximum numerically evaluated unperturbed-objective gap bound is
\(7.53\times10^{-9}\). Recomputed relative Frobenius errors agree with
the per-replicate values to \(4.81\times10^{-14}\).
These are floating-point diagnostics, without interval-arithmetic
certification; they provide evidence about each returned point regardless
of the solver's unreported internal stopping reason.
The solver has an iteration cap. Its outputs are assessed through these
objective and residual checks. Numerical agreement cannot decide uncomputable
enumerations, supply omitted extraction precision, or establish an
operator-space hypothesis. Those issues
require the analytical assumptions and arguments stated with each result.

\subsubsection{Reproducibility and Scope}
The scripts and per-replicate outputs retain the sampling and regularization
conventions for each comparison. Appendix~\ref{sec:verification} gives the
separate commands for the core studies and the longer extended sweeps.

\section{Controlled Comparisons Across Dynamical Regimes}
\label{sec:system-experiments}
\label{sec:system-comparison}
We compare prediction and conditional-moment estimation across dynamical
regimes using the same bounded observables, data, feature budgets, and
validation rule. Classical and learned alternatives test how much a declared
description prior changes the finite fit. The matched simulations and
representation controls define the scope of the comparison.

\subsection{Systems, Sampling, and Independent Evaluation}
\label{sec:system-experiment-design}
The map examples are an irrational translation of the two-torus by
\((\sqrt2-1,\sqrt3-1)\), the cat map with matrix
\(\left(\begin{smallmatrix}2&1\\1&1\end{smallmatrix}\right)\), doubling
on the circle, and the intermittent map
\begin{equation}
 T(x)=\begin{cases}x(1+\sqrt{2x}),&0\le x<1/2,\\2x-1,&1/2\le x<1.
 \end{cases}
 \label{eq:system-lsv-map}
\end{equation}
Circle-valued outputs are interpreted modulo one. Present states for the
translation, cat map, and doubling are independent Haar draws. The intermittent
example uses independent uniform design points; we do not claim that these
are samples from its invariant law. Thus its prediction errors concern this
declared nonstationary design.

The stochastic cases are the exact stationary Ornstein--Uhlenbeck transition
\begin{equation}
 Y=e^{-\tau}X+\sqrt{1-e^{-2\tau}}\,Z,
 \qquad X,Z\sim N(0,1)\text{ independently},\quad\tau=0.1,
 \label{eq:system-ou-transition}
\end{equation}
and the periodic diffusion
\begin{equation}
 d\theta=1.2\sin(2\theta)\,dt+\sqrt{0.8}\,dW_t,
 \qquad \rho(d\theta)\propto e^{-1.5\cos(2\theta)}\,d\theta.
 \label{eq:system-circle-diffusion}
\end{equation}
For the latter, rejection sampling draws the present angle from the displayed
stationary density. Future angles use 32 Euler--Maruyama steps over lag 0.1.
The finite Euler transition is not asserted to preserve that density exactly.
At each held-out test centre, 128 independent future paths provide a 64-step
conditional-moment reference. A coupled 32/64-step comparison records numerical
discretization sensitivity separately from statistical error.

We also use three verified equations from ODEBench \citep{dascoli2024odeformer}. The benchmark source is pinned to commit
\begin{center}\texttt{4cab6369135be24a6b15444f12671861fd32fd44}\end{center}
Their contrasting phase portraits supply
conservative nonlinear dynamics and attracting oscillations; no planar
autonomous chaos is claimed. The equations and default \mbox{parameters are}
\begin{align}
 \text{ID 27:}\quad &\dot x=x(a-by),\quad\dot y=-y(c-dx),
 &(a,b,c,d)&=(1.84,1.45,3,1.62),\label{eq:system-ode27}\\
 \text{ID 28:}\quad &\dot x=y,\quad\dot y=-c\sin x,
 &c&=0.9,\label{eq:system-ode28}\\
 \text{ID 37:}\quad &\dot x=y,\quad\dot y=-x-\mu(x^2-1)y,
 &\mu&=0.43.\label{eq:system-ode37}
\end{align}
This is an adapted equation subset, not the official ODEBench scoring protocol.
We integrate whole trajectories on \([0,10]\) by RK4 with step 0.01 and use
lag 0.1. Training, validation, and test use respectively eight, four, and four
independent initial-condition draws near the two initial states provided for
each equation. The perturbation ranges expand from training to test. A scale
factor multiplies only \(a\), \(c\), or \(\mu\), respectively. Its training
values are \(0.9,1,1.1\), its validation values are \(0.85,1.15\), and its
test values are \(0.8,1.2\). This parameter is supplied to every method.
Entire trajectories and all parameter values are separated across the three
splits; overlapping windows are never split between training and test.
Step 0.005 on all four complete held-out trajectories per replicate checks integration
sensitivity.

A final paired representation control uses
\begin{equation}
 H_\gamma(x)=x+\frac{\gamma}{2\pi}\sin(2\pi x),\qquad
 T_\gamma=H_\gamma^{-1}R_{\sqrt2-1}H_\gamma,
 \label{eq:system-heldout-warp}
\end{equation}
with \(\gamma=0,0.15,0.3\) for training, validation, and test. The same
supplied transformation is available to every prior. Every method is run with
both raw Fourier coordinates and the adapted pullback coordinates. All methods
fit the same canonical sine/cosine target, then use the supplied inverse
transformation to score the same physical future circle coordinates. The raw
and pullback comparisons share all sampled states. This tests a known change
of representation; it does not discover a conjugacy.

Each regime uses four paired seeds, 256 training pairs, 128 validation pairs,
and 256 test pairs. For ODEs, those counts come from pairs within the disjoint
trajectories just described; the pairs within a trajectory remain dependent.
The reported seed standard deviations are descriptive, not calibrated
confidence intervals. Source hashes, exact seeds, trajectories, parameter
values, observation arrays, and every fitted model are retained.

\subsection{A Shared Dictionary and Seven Explicit Geometries}
\label{sec:system-shared-dictionaries}
Each method receives the same nested budgets of 9, 17, and 33 bounded atoms.
Periodic states use real Fourier modes ordered by total frequency. OU uses
bounded sine/cosine features with frequencies \(m/2\). ODE states use products
of Chebyshev polynomials of the bounded coordinates
\(\tanh((x_j-\bar x_j)/s_j)\), together with the supplied normalized parameter.
The means \(\bar x_j\) and scales \(s_j\) are fitted on training states only.
No target atom is supplied exclusively to a description-weighted method.

The seven geometries are uniform weights, an explicit prefix prior, its exact
degree-weight comparator, a classical frequency/order prior, a learned
nonnegative mixture, a permuted-code control, and a padded-code control.
For an atom of order \(r\), the declared code is a unary order, a delimiter,
and a fixed-width within-order slot. Thus, with a width fixed before fitting,
\begin{equation}
 L_r=r+1+b,\qquad 2^{-L_r}=2^{-(1+b)}e^{-(\log2)r}.
 \label{eq:system-prefix-degree-identity}
\end{equation}
For this code and the shared features, trace normalization cancels the
constant \(2^{-(1+b)}\). The prefix prior and the degree comparator thus yield
the same normalized kernel, with degree decay rate \(\log 2\).
The maximum difference between their predictions in all fits is
\(8.21\times10^{-12}\), a numerical check of that identity.

The classical periodic weights are \((1+\|m\|^2)^{-2}\).
They give a periodized Mat\'ern prior with \(\nu=2-d/2\) and the stated
frequency scale. For ODE polynomials, \((1+r)^{-2}\) penalizes the feature
order in the declared finite dictionary. The learned method fits a
nonnegative combination of three order-band kernels to the training target
Gram matrix, with a fixed training-based penalty and a positive uniform floor.
It uses no validation or test targets to fit mixture weights. The permutation
control reassigns nonconstant codes independently of labels. The padding
control appends four bits to atoms above the specified median-order threshold.
All resulting finite codes and weights \mbox{are recorded.}

For each geometry, training-centred features have weighted covariance trace
one and an unpenalized intercept. Covariance regression predicts the common
future observables, with the declared physical-coordinate decoding in the warp
control. A common grid of seven ridges from \(10^{-6}\)
to \(1\) is selected by validation normalized RMSE. Target scales come only
from training observations. The prediction score is distinct from the
separately fitted EDMD matrix: that matrix uses the same feature pairs and
selected ridge to map feature coefficients. Its nonconstant-mode residuals
are evaluated on independent conditional future-feature means. We also save
smallest singular values of \(\widehat K-zI\) on a fixed complex grid.
These diagnostics use each declared finite geometry and are not common
physical losses or certificates of full-spectrum recovery.

Only the one-dimensional raw prefix Fourier language has the following
infinite-family tail certificate. Its sine and cosine weights are
\(2^{-(m+2)}\), so truncation after frequency \(R\) gives
\begin{equation}
 \sup_{x,y}|k(x,y)-k_R(x,y)|
 =\sum_{m>R}2^{-(m+2)}=2^{-(R+2)}.
 \label{eq:system-unary-tail}
\end{equation}
Equality holds on the diagonal. This uniform kernel bound is for the
one-dimensional restricted Fourier language before centring and trace
normalization. The multivariate and polynomial codes here specify finite
models.

\subsection{Prediction, Conditional Moments, and Negative Controls}
\label{sec:system-comparison-results}
\begin{figure}[H]
 \includegraphics[width=0.99\textwidth]{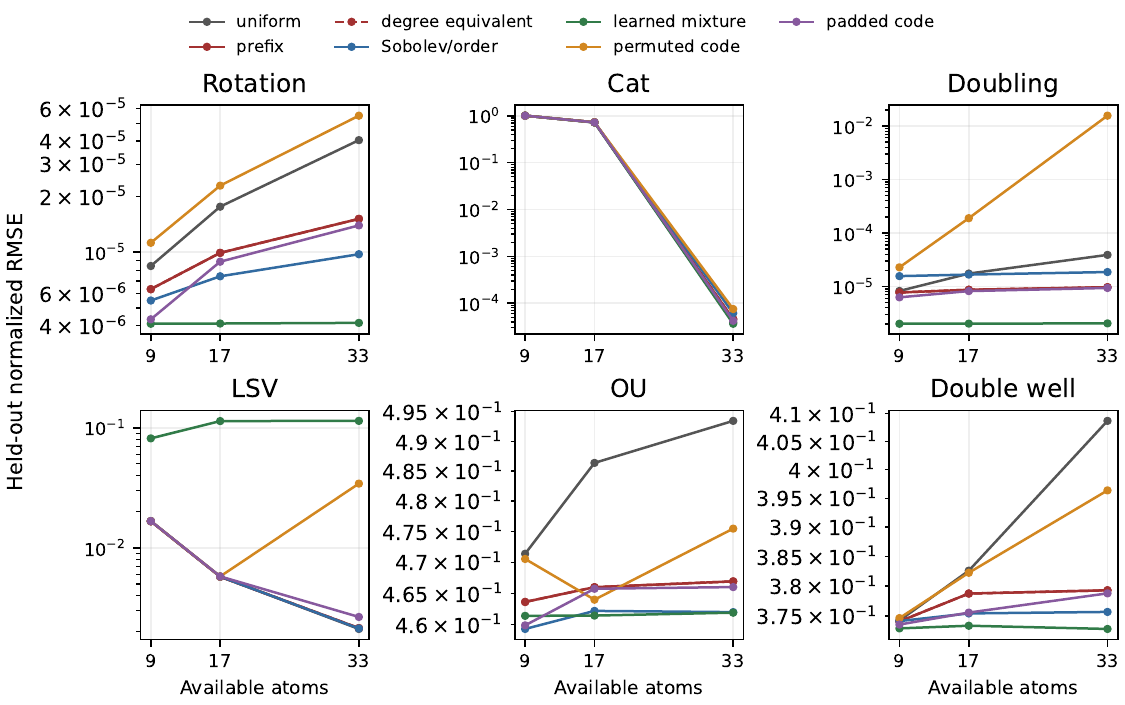}
 \caption{Common held-out normalized RMSE across map and diffusion cases.
 Each point is a mean over four paired seeds; all methods share the available
 atoms and ridge grid. Prefix and degree-equivalent curves overlap. Vertical
 scales differ between panels.}
 \label{fig:system-core-budgets}
\end{figure}

\begin{figure}[H]
 \includegraphics[width=0.99\textwidth]{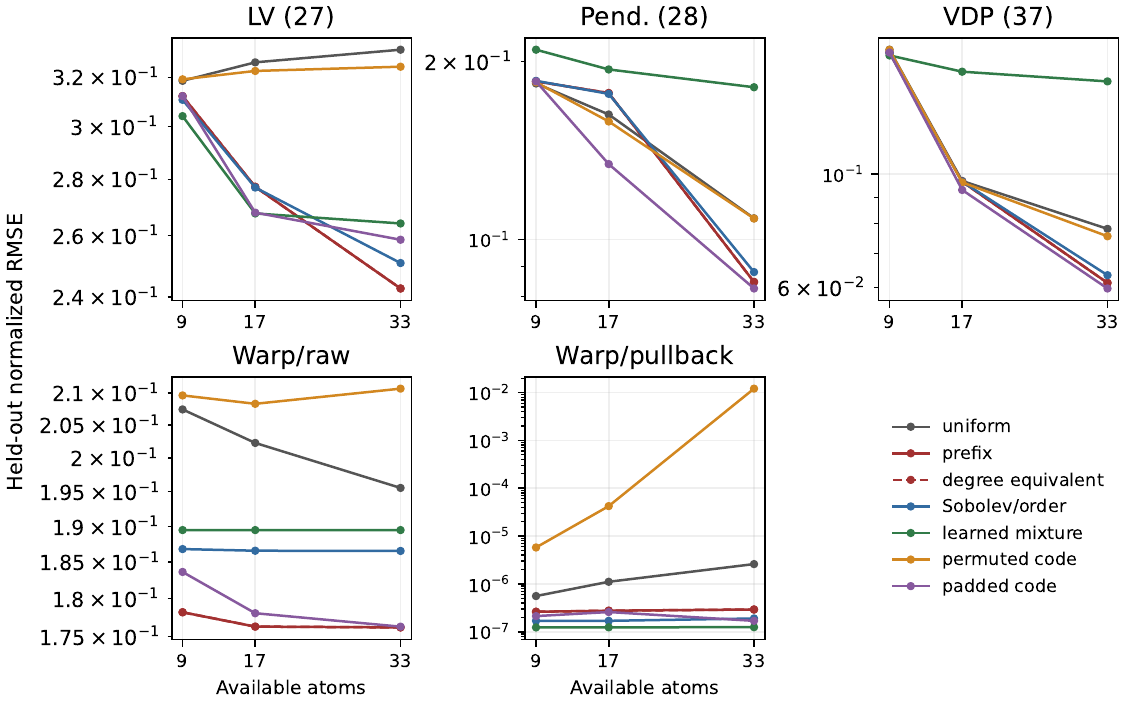}
 \caption{Adapted ODEBench-equation and held-out transformation controls.
 The parameter/trajectory splits and supplied transformation are common to all
 priors. These are the stated adapted protocols, not official benchmark scores.}
 \label{fig:system-ode-warp-budgets}
\end{figure}

Tables~\ref{tab:system-comparison-1} and~\ref{tab:system-comparison-2} report
33-atom common-target errors. Figures~\ref{fig:system-core-budgets} and~\ref{fig:system-ode-warp-budgets} show all budgets. The cat map is a
useful capacity check: small dictionaries miss the requisite transformed
frequencies, whereas the larger dictionary represents the selected target
frequencies. This is finite feature coverage, not evidence of learned point
spectral type. Rotation and doubling also expose the regularization floor
when the relevant target modes are already supplied to every method.
Prediction and eigenfunction recovery separate sharply in these data. At 33
atoms, the uniform cat and doubling models have common-target normalized
errors near \(4\times10^{-5}\), but the means of their within-fit minimum
nonconstant-mode test residuals are about \(0.886\) and \(0.740\). Those
minimum residuals are descriptive summaries over the computed candidates;
they do not certify a selected mode or the full spectrum.

There is no uniform ranking. The prefix prior lowers the 33-atom ODE errors
relative to the uniform prior, but the degree comparator reproduces the same
predictions. Padding is slightly better for the pendulum and Van der Pol
conditions. The learned mixture gives small rotation/doubling errors but
performs poorly on the intermittent map and some held-out ODE conditions.
Code permutation can substantially worsen errors without changing the
underlying full feature span. These outcomes concern the fixed prior,
normalization, and search budget; they do not establish a representation or
regularization advantage independent of those choices.

\begin{table}[H]
\small
\caption{Common held-out normalized RMSE at 33 available atoms; means over four paired seeds. Descriptive SDs and every fit are stored in the accompanying numerical records.}
\label{tab:system-comparison-1}
\setlength{\tabcolsep}{5.9pt}
\begin{tabular}{lrrrrrr}\toprule
\textbf{Method} & \textbf{Rotation} & \textbf{Cat} & \textbf{Doubling} & \textbf{LSV} & \textbf{OU} & \textbf{Double Well} \\\midrule
uniform & $4.05\times10^{-5}$
 & 3.88~$\times~10^{-5}$ & 3.9~$\times~10^{-5}$ & 0.00211 & 0.493 & 0.409 \\
prefix & 1.52~$\times~10^{-5}$ & 4.6~$\times~10^{-5}$ & 9.71~$\times~10^{-6}$ & 0.00215 & 0.467 & 0.379 \\
degree equivalent & 1.52~$\times~10^{-5}$ & 4.6~$\times~10^{-5}$ & 9.71~$\times~10^{-6}$ & 0.00215 & 0.467 & 0.379 \\
Sobolev/order & 9.76~$\times~10^{-6}$ & 6.14~$\times~10^{-5}$ & 1.86~$\times~10^{-5}$ & 0.00213 & 0.462 & 0.376 \\
learned mixture & 4.15~$\times~10^{-6}$ & 3.66~$\times~10^{-5}$ & 2.05~$\times~10^{-6}$ & 0.114 & 0.462 & 0.373 \\
permuted code & 5.49~$\times~10^{-5}$ & 7.54~$\times~10^{-5}$ & 0.0156 & 0.0342 & 0.475 & 0.396 \\
padded code & 1.4~$\times~10^{-5}$ & 4.24~$\times~10^{-5}$ & 9.4~$\times~10^{-6}$ & 0.00266 & 0.466 & 0.379 \\
\bottomrule\end{tabular}
\end{table}

\vspace{-6pt}

\begin{table}[H]
\small
\caption{Common held-out normalized RMSE at 33 available atoms; means over four paired seeds. Descriptive SDs and every fit are stored in the accompanying numerical records.}
\label{tab:system-comparison-2}

\setlength{\tabcolsep}{9.4pt}
\begin{tabular}{lrrrrr}\toprule
\textbf{Method} & \textbf{LV (27)} & \textbf{Pend. (28)} & \textbf{VDP (37)} & \textbf{Warp/Raw} & \textbf{Warp/Pullback} \\\midrule
uniform & 0.332 & 0.109 & 0.0781 & 0.196 & 2.6~$\times~10^{-6}$ \\
prefix & 0.243 & 0.0848 & 0.0612 & 0.176 & 2.92~$\times~10^{-7}$ \\
degree equivalent & 0.243 & 0.0848 & 0.0612 & 0.176 & 2.92~$\times~10^{-7}$ \\
Sobolev/order & 0.251 & 0.0881 & 0.0634 & 0.187 & 1.9~$\times~10^{-7}$ \\
learned mixture & 0.264 & 0.181 & 0.152 & 0.189 & 1.25~$\times~10^{-7}$ \\
permuted code & 0.324 & 0.109 & 0.0756 & 0.211 & 0.0121 \\
padded code & 0.259 & 0.0826 & 0.0597 & 0.176 & 1.69~$\times~10^{-7}$ \\
\bottomrule\end{tabular}
\end{table}

The supplied pullback transformation helps all the corresponding classical
and description-weighted models. For example, the prefix mean normalized
error changes from about \(0.176\) with raw coordinates to
\(2.92\times10^{-7}\) with pullback coordinates. The adapted classical
dictionary has access to the identical functions. The result therefore
supports the coordinate choice, not exclusive superiority of a program prior.

\vspace{-6pt}

Stochastic evaluation separates noisy one-step loss from conditional-moment
error (Table~\ref{tab:system-comparison-moments}). OU conditional means,
variances, and Fourier feature means are analytic. Its additional W1 score
compares the exact conditional Gaussian with the Gaussian surrogate formed
from the estimated mean and nonnegative projected variance. For the circle
diffusion, we compare sine/cosine conditional means and their covariance
matrices with the repeated-future reference; estimated covariance matrices
are projected onto the PSD cone. These moments do not specify a complete
conditional law. The reference has finite Monte Carlo error, and its
standard-error estimate is recorded. Across the four circle runs, the RMS
standard error of the reference mean is about \(0.0161\)--\(0.0164\), which
must be considered when interpreting small differences between moment errors.

\begin{table}[H]
\small
\caption{Held-out conditional-moment errors at 33 atoms, averaged over four seeds. OU variance uses absolute error and its W1 score concerns the Gaussian moment surrogate. The circle covariance score is a Frobenius error against repeated finite-Euler futures.}
\label{tab:system-comparison-moments}
\setlength{\tabcolsep}{10.5pt}
\begin{tabular}{lrrrrr}\toprule
\textbf{Method} & \textbf{OU Mean} & \textbf{OU Var.} & \textbf{OU W1} & \textbf{Circle Mean} & \textbf{Circle Cov.} \\\midrule
uniform & 0.19 & 0.0878 & 0.118 & 0.0996 & 0.0457 \\
prefix & 0.12 & 0.0727 & 0.0864 & 0.048 & 0.0239 \\
degree equivalent & 0.12 & 0.0727 & 0.0864 & 0.048 & 0.0239 \\
Sobolev/order & 0.0986 & 0.0506 & 0.0711 & 0.0398 & 0.0221 \\
learned mixture & 0.115 & 0.138 & 0.16 & 0.0357 & 0.208 \\
permuted code & 0.14 & 0.0681 & 0.108 & 0.0755 & 0.0686 \\
padded code & 0.113 & 0.068 & 0.0839 & 0.0471 & 0.027 \\
\bottomrule\end{tabular}
\end{table}

Better mean prediction need not imply better uncertainty estimates. At 33
atoms the learned mixture has the smallest circle mean error in this grid,
but its covariance error is about \(0.208\), versus \(0.0239\) for the prefix
prior and \(0.0221\) for the classical frequency prior. Its OU Gaussian-surrogate
W1 error is about \(0.160\), versus \(0.0711\) for the classical prior.
These unfavorable outcomes prevent interpreting a low conditional-mean loss
as accurate transferred distributions.

The largest complete-path RK4 step-refinement differences are
\(1.79\times10^{-4}\), \linebreak\mbox{\(6.03\times10^{-10}\)}, and
\(1.76\times10^{-8}\) for the three ODEs, respectively. The largest coupled
Euler refinement difference in the circle conditional mean embedding is
\(1.03\times10^{-4}\). These refinement differences measure numerical sensitivity at the tested step
sizes. Run \texttt{python code/system\_comparison.py} to regenerate all 924
fits, tables, figures, model arrays, and protocols.

\section{Discussion and Conclusions}
\label{sec:discussion}
Description weights set the cost of representing an observable. The
operator-theoretic question is how a given evolution changes that cost.
The weighted-feature composition theorem gives the general RKHS mechanism.
For the full program kernel, compatible injective compilers turn description
overhead into operator-norm bounds. A uniform interpreter for all iterates
controls spectral growth, and the forward and inverse bounds give the
unit-circle enclosure. Lemma~\ref{lem:universal-wrappers} constructs the
composition, iteration, and averaging wrappers for the full standard
evaluator class. Lemma~\ref{lem:machine-invariance} gives equivalent native
norms and invariant spectra under fixed-prefix changes of machine. The
chosen machine and representation still affect quantitative constants and
finite-budget costs.

Classical recovery and algorithmic extension address different questions.
Matching Mercer data gives an isometric comparison, while comparable
weights in a common basis identify the relevant spaces up to equivalent
norms. Common dynamical eigenfunctions give explicit ridge filters, and
finite invariant blocks give exact reductions under the stated rank
conditions. In the other direction, prefix-program mixtures represent
effectively described classical feature expansions. The computable
descriptor-list obstruction in Remark~\ref{rem:descriptor-short-indices}
specifies why the corresponding infinite two-sided Kolmogorov comparison
requires care.

The rough stationary conjugacy makes the choice of observable space
concrete. Composition fails on the original periodic $H^1$, acts boundedly
on the universal SGHS, and is unitary in the adapted pullback geometry.
Uniform forward and inverse iterate compilers and the computable conjugate
modes give the same unit-circle spectral set on the SGHS and the adapted
space (\Cref{thm:stationary-rough-extension,prop:adapted-sobolev-recovery,cor:rough-sghs-spectrum}).
The cat map gives a circle on the full SGHS and an annulus on the fixed
isotropic Sobolev space. The orbit-adapted classical space also realizes the
circle. For expanding maps, the uniform averaging interpreter gives the
full disk, with the approximate point spectrum on the boundary. Periodic
kernel-mean eigenvectors illustrate another distinction: they can be
singular relative to Haar and hence lie outside the density description.
These examples retain the separation between a spectral set, eigenfunction
structure, and finite-data recovery.

The operator distinctions in Section~\ref{sec:three-levels} govern the
use of these results. Density transfer is defined relative to a reference
measure, the native adjoint acts through the RKHS inner product, and
identifying an $L^2$ lift with pointwise composition uses the hypotheses in
\Cref{prop:op-pointwise-lift}. For stationary deterministic systems with
injective inclusion, \Cref{prop:spectral-deterministic-noncompact} rules out
infinite-dimensional compact Koopman lifts. Mode and invariant-block
arguments give the stated recovery results in that setting. With random
maps, integrable composition bounds instead give boundedness. Gaussian
Fourier smoothing and the reversible circle diffusion give compact action
in their specified spaces, while the explicit Ornstein--Uhlenbeck language
gives bounded noncompact action. Effective expectation requires the
effective integration assumptions in Section~\ref{sec:stochastic-extension}.

The finite studies answer questions about declared models and protocols.
The exact finite-state checks test reconstruction identities. The sampled
rough-conjugacy experiment uses a supplied coordinate map and a certified
tail for its restricted language. In supervised parity, the availability
of the target atom lets the one-sparse baseline use it directly. In
forecasting and in the shared-dictionary comparison, the specified prefix
assignments produce the same normalized weights as their matched degree
comparators. The grid diagnostic measures discretization sensitivity, and
the inductive kernel-alignment comparison evaluates prediction after
training-only selection (Tables~\ref{tab:resonance-grid-comparison}
and~\ref{ext:tab:skaf-chronological}). The evidence ledger
(Table~\ref{ext:tab:evidence-ledger}) identifies the target of each
extended study. In Section~\ref{sec:system-comparison}, held-out parameters
and independent paths test the declared regimes. The four paired seeds and
measured integration checks specify the extent of the empirical evidence.
Conditional means, moments, and transferred distributions can favor
different priors.

The information-theoretic developments connect different quantities
to this operator framework. The information questions in
Section~\ref{sec:information-questions} distinguish trajectory information,
descriptions of individual observables, and their cost in a function norm.
Conditional transition descriptions enter covariance after fixing the law
and observation representation. Brudno information belongs to symbolic
histories; effective-image decompositions describe what a representation
retains. Pressure recovers entropy when an entire weighted transfer family
is specified. A two-part code charges for the selected representation and
coefficients, Mercer truncation optimizes a static approximation, and
compositional and neural constructions search different finite model
classes. Out-of-sample operator accuracy requires the corresponding
sampling, approximation, and stability controls.

Appendix~\ref{sec:series-context-appendix} locates the present results
within the static kernel and SGHS program. The general covariance, coding,
Mercer approximation, and PAC--Bayes ingredients provide the existing
tools. The contribution here is their operator interpretation for specified
algorithmic geometries, including constructive closure, comparison, and
obstruction results. Related compiler constructions appear in the companion
Part~VI \citep{hamzi2026part6}. For finite dynamical models, the framework
identifies the evidence needed to extend these results: effective feature
families with certified approximation, Mercer information for recovery,
controls for dependent sampling, and comparisons with shared dictionaries,
losses, and selection budgets.

\section*{Author Contributions}
Conceptualization, B.H., K.D., M.H. and U.V.; Methodology, B.H., M.H. and U.V.; Writing---original draft, B.H., K.D., M.H. and U.V.; Writing---review \& editing, M.H. All authors have read and agreed to the published version of the manuscript.

\section*{Funding}
The article processing charge was paid by Gulf University for Science and Technology (GUST), P.O. Box 7207, Hawally 32093, Kuwait.

\section*{Data Availability Statement}
The accompanying reproducibility package contains the public CO$_2$, sunspot, and Ni\~no 1+2 records used in the numerical studies. Provenance, provider notices, file checksums, and handling conventions are recorded in \path{data/README.md}, \path{extended/data/README.md}, and \path{release/DATA_PROVENANCE.md}. Synthetic data are generated by the supplied scripts. The accompanying package includes editable sources, experiment scripts, numerical outputs, environment pins, and implementation checks. The six-study suite runs with \texttt{make experiments}. The proof builds from the supplied LaTeX source and figures. The isolated reproduction command \texttt{make numerical-checks} records executed commands and compares generated outputs without overwriting the supplied results. Extended studies and diagnostics have separate commands documented in \path{REPRODUCIBILITY.md}. Package integrity can be checked using \path{MANIFEST.sha256} and \texttt{make integrity}. The distribution and rights information supplied with the package is recorded in \path{release/RIGHTS.md}

\section*{Acknowledgments}
During the preparation of this manuscript, the authors used large language models (OpenAI Codex, Claude, and Gemini) under the authors’ direct supervision and iterative instruction. These tools assisted with drafting and editing the manuscript text, refining analysis code, checking the proofs, and cross-checking references. The authors designed and directed all prompts and critically reviewed and revised the AI-assisted output. They reviewed and edited the AI-assisted material within their area of contribution and verified the analyses and experiments for which they were responsible.

\section*{Conflicts of Interest}
The authors declare no conflict of interest.

\appendix
\appendixnumbering

\section{Algorithmic Information in Koopman and Transfer Representations}
\label{sec:operator-ait}

The Kolmogorov and Solomonoff kernels assign costs to observables.  A
dynamical history introduces another variable: its duration.  This section
connects the two levels without identifying them.  A typical trajectory is
priced per observed time step, a fixed operator or observable is priced at
a stated numerical accuracy, and a family of possible observables is
priced through its distribution or covering size.  Their common coding
language does not make these three quantities interchangeable.

Fix the reference prefix machine and all representation conventions.
Accuracy tolerances supplied to a program are positive rationals with
fixed finite encodings.  For a continuous object $f$ in a computably
presented metric space, define
\begin{equation}
  K_\delta(f\mid z)
  =\min\{|p|:U(p,z)\text{ outputs a finite code for }q,
                         \ d(q,f)\le\delta\}.
  \label{eq:resolution-complexity}
\end{equation}
The possible outputs are a specified effective dense family of ideal
points.  For example, they may be rational coefficient vectors in a
computable Hilbert basis.  We omit the conditional argument when it is
empty.  The metric, encoding, and any fixed auxiliary context belong to
this definition.  Kolmogorov--Sinai entropy concerns typical symbolic
histories; Kolmogorov--Tikhomirov entropy counts a covering of a function
class; Shannon entropy concerns a probability law; and
$K_\delta$ describes one realization \citep{li2019,kolmogorov1959}.

\subsection{Ensemble Information and Descriptions of Observables}

For a finite computable probability mass function $p$ and $Z\sim p$,
prefix coding gives
\begin{equation}
  H_2(p)\le\E K(Z)\le H_2(p)+K(p)+O(1).
  \label{eq:entropy-kolmogorov-bridge}
\end{equation}
The lower bound follows because shortest descriptions of distinct outputs
form a prefix code.  For the upper bound, a program describes the law and
uses a computable Shannon--Fano or arithmetic code for the outcome, with
a fixed additive coding overhead.  The cost of specifying $p$ matters:
a distribution selected to fit one object is not free side information.
Nor does an expectation bound say that every realization has the same
complexity.

\begin{Proposition}[Finite-ensemble coding bridge]
\label{prop:finite-ensemble-bridge}
Let $f_1,\ldots,f_M$ be strictly $2\delta$-separated in a computable metric
space.  Suppose a fixed program $a$, given $(j,\delta)$, outputs a
$\delta$-approximant of $f_j$.  If $p$ is a computable law on the indices
and $J_0\sim p$, then
\begin{equation}
  H_2(p)\le\E_p K_\delta(f_{J_0})
          \le H_2(p)+K(a,p,\delta)+O(1).
  \label{eq:finite-ensemble-code}
\end{equation}
In particular, the leading lower bound for the uniform law is $\log_2 M$.
\end{Proposition}
\begin{proof}
An ideal point within distance $\delta$ of one family member cannot be
within that distance of another.  A shortest approximating program
therefore serves at most one member, and the resulting programs satisfy
the prefix source-coding inequality.  For the upper bound, describe
$(a,p,\delta)$, encode the index under $p$, and run $a$.  Concatenating
the prefix descriptions adds only a fixed decoder overhead.
\end{proof}

The separation requirement is substantive.  Without it, many functions
may share one coarse approximant, so their distinct labels do not give a
lower bound on $K_\delta$.  For separated normalized Koopman observables,
the proposition supplies an interface between geometric capacity and
average description length.  It does not turn a learned probability law
over observables into an intrinsic spectrum of the dynamics.

\subsection{Brudno Information and Koopman Spectral Type}

A finite measurable partition is a finite measurement alphabet: the name
of an orbit records which cell is visited at each time. Its entropy rate
$h_\mu(T,\mathcal P)$ is the limiting Shannon entropy of a length-$n$ name
divided by $n$; system entropy $h_\mu(T)$ is the supremum over finite
partitions. A generating partition captures the state, up to null sets,
through its full orbit history. Ergodicity means that invariant measurable
sets have probability zero or one, so invariant statistical properties
cannot split the system into two positive-probability parts.

For the unitary Koopman operator of an invertible measure-preserving system,
pure point spectrum means that eigenfunctions span $L^2$ densely. An
absolutely continuous spectral component instead has spectral measures
absolutely continuous with respect to arc length on the unit circle. The
Pinsker factor used in the proof is the largest measurable factor with zero
entropy; a factor retains a collection of measurable observations and their
evolution while discarding other state information.

Let $(X,\mathcal B,\mu,T)$ be an ergodic invertible measure-preserving
transformation of a standard probability space.  Fix a finite measurable
partition $\mathcal P$, and let $\omega^n(x)$ be the first $n$ symbols of
its name along the orbit.  Brudno's theorem gives
\begin{equation}
  \lim_{n\to\infty}\frac{K(\omega^n(x))}{n}
       =h_\mu(T,\mathcal P)
       \quad\text{for }\mu\text{-almost every }x,
  \label{eq:brudno}
\end{equation}
with entropy in bits \citep{brudno1983,white1993}.  Replacing plain
complexity by prefix complexity changes the length by at most a
logarithmic term.  For each fixed partition the theorem has its own
full-measure set; we do not claim one exceptional set works for every
measurable partition simultaneously.  No computability of $T$ is needed
for this measure-theoretic statement about symbolic names.

\begin{Theorem}[Positive trajectory complexity excludes pure point spectrum]
\label{thm:trajectory-spectrum}
If $h_\mu(T)>0$, the Koopman operator on $L^2(\mu)$ has a nontrivial
absolutely continuous spectral component.  Conversely, pure point
Koopman spectrum implies $h_\mu(T)=0$, and for each fixed finite
partition $K(\omega^n(x))/n\to0$ almost surely.
\end{Theorem}
\begin{proof}
Positive entropy makes the Pinsker factor a proper factor.  The
Rokhlin--Sinai spectral theorem gives countable Lebesgue spectrum on
the orthocomplement of its $L^2$ space, which is nonzero
\citep{rokhlin1961,cornfeld1982}.  In the converse direction, an ergodic
system with pure point spectrum is measurably isomorphic to a rotation
on a compact abelian group, and that rotation has zero entropy
\citep{halmos1942,walters1982}.  Apply \eqref{eq:brudno} to the chosen
finite partition.
\end{proof}

The implication is one-way: zero-entropy mixing systems provide
continuous-spectrum counterexamples to its converse.  Moreover,
two-sided Bernoulli shifts with two and three equiprobable symbols
have unitarily equivalent Koopman operators---the constant eigenspace
plus countable Lebesgue spectrum---but their entropies are $1$ and
$\log_2 3$.  Entropy is therefore not a function of the
unitary-equivalence class of the bare Koopman operator
\citep{walters1982}.  The observable algebra and state-dependent
readout contain information that bare spectral type discards.

There is also a direct coding obstruction.  Suppose a fixed computable
operator and a fixed computable observable generate, uniformly in $n$,
a finite-resolution code $H_n$ for
$(g,\Kop g,\ldots,\Kop^{n-1}g)$.  Here the numerical resolution is fixed,
or is given by a fixed computable schedule.  One program and an encoding
of $n$ suffice, so
\begin{equation}
  K(H_n)\le K(n)+O(1)=O(\log n).
  \label{eq:fixed-operator-zero-rate}
\end{equation}
An additional free accuracy parameter must also be described.  Thus
computing longer lists of fixed operator iterates does not reproduce
the positive time-extensive complexity of a typical initial condition.
Subleading transfer resonances answer a different question again:
their decay and oscillation describe statistical relaxation on a
specified function space \citep{ruelle1986,pollicott1985,baladi2018}.

\subsection{Effective Images Retain and Lose Orbit Information}

\begin{Theorem}[Effective-image decomposition of a Brudno name]
\label{thm:effective-image}
Let $\Phi_n$ be uniformly computable maps from finite $\mathcal P$-names
to binary strings, and put $O_n(x)=\Phi_n(\omega^n(x))$.  Then
\begin{align}
  K(O_n(x))&\le K(\omega^n(x))+O(\log n),
       \label{eq:effective-image-dpi}\\
  K(\omega^n(x))&=K(O_n(x))
       +K(\omega^n(x)\mid O_n^*(x))+O(\log n),
       \label{eq:effective-image-chain}
\end{align}
where $O_n^*$ is a shortest self-delimiting description of $O_n$.
Whenever the two normalized terms have limits, almost surely
\begin{equation}
  h_\mu(T,\mathcal P)
   =\lim_n\frac{K(O_n(x))}{n}
    +\lim_n\frac{K(\omega^n(x)\mid O_n^*(x))}{n}.
  \label{eq:retained-lost-rate}
\end{equation}
Equivalently, the image retains the full partition rate precisely when
the conditional term is $o(n)$.
\end{Theorem}
\begin{proof}
A fixed interpreter computes $\Phi_n$ from the symbolic name and, if
needed, its encoded length.  This proves the first bound and gives
$K(\omega^n,O_n)=K(\omega^n)+O(\log n)$.
The prefix chain rule writes the joint complexity as
$K(O_n)+K(\omega^n\mid O_n^*)+O(1)$ \citep{li2019}.
Combining the identities, dividing by $n$, and applying Brudno's
theorem proves the claims.
\end{proof}

Three examples fix the meaning of this decomposition.  A constant image
has bounded complexity and loses the whole positive rate.  An image
with a uniformly computable inverse retains the name up to a fixed
decoder and length overhead.  For fair Bernoulli bits, retaining every
second symbol gives a retained rate of $1/2$ bit per original time step;
the chain rule assigns the other half to the omitted symbols.  A finite
delay representation that explicitly stores the entire observed name
falls into the invertible case; a fixed-dimensional summary need not.

For a finite partition $\mathcal P=\{P_a\}$, select representatives of
$\pi_a=\mathbf1_{P_a}$.  Outside an appropriate null set, the Koopman
readout satisfies
\begin{equation}
  (\Kop^t\pi_a)(x)=\mathbf1_{P_a}(T^tx).
  \label{eq:koopman-state-readout}
\end{equation}
Hence a finite measurable quantizer $q$ of an observable $g$ gives
\begin{equation}
  \lim_{n\to\infty}\frac1n K\bigl(q(g(x)),q((\Kop g)(x)),\ldots,
                          q((\Kop^{n-1}g)(x))\bigr)
       =h_\mu(T,\alpha_{g,q})
  \label{eq:koopman-brudno-readout}
\end{equation}
almost surely, where $\alpha_{g,q}$ is its induced partition.  A
generating partition gives the full system entropy.  This readout
statement is measure theoretic.  Applying the effective-image theorem
to a computed feature history additionally requires that the history
be computable from the supplied name.  Exact ideal Kolmogorov or
Solomonoff kernel evaluations do not satisfy that condition merely
because a formal kernel formula exists.

A finite Koopman-invariant subspace also has limited information
content as a factor.  If it lies in $L^2(\mu)$, invertibility makes
the Koopman restriction an isometry, and finite dimension makes it
unitary.  It therefore decomposes into finitely many eigenfunctions.
In an ergodic system the factor generated by these functions is a
compact-group rotation and has zero entropy.  Such a factor cannot
generate a positive-entropy system.  This does not prevent a finite
matrix from describing density evolution while paths remain complex:
a finite-state Markov chain has a finite transfer matrix but generally
positive path entropy.  Its path process, rather than its fixed matrix,
is the time-extensive object.

\subsection{Weighted Transfer Families and Pressure}

A potential is a real observable used to weight inverse branches of the
dynamics. Pressure balances entropy with its mean value: its variational
definition is the supremum of $h_\nu(T)+\int\varphi\,d\nu$ over invariant
probabilities $\nu$, with entropy in natural units here. An equilibrium
state attains that supremum. A subshift of finite type is a symbolic system
whose allowed adjacent symbols are specified by a finite transition rule;
a H\"older observable satisfies a bound
$|\varphi(x)-\varphi(y)|\le C d(x,y)^\alpha$ for some $C>0$ and
$\alpha>0$. The hypotheses below are the ones under which pressure is
recovered from the leading transfer spectral value.

To recover entropy from transfer spectra one must specify more than
a single unweighted operator.  Let $T$ be a topologically mixing
one-sided subshift of finite type, or a topologically mixing
$C^{1+\alpha}$ uniformly expanding map on a compact manifold.  Let
$\varphi$ be a real H\"older potential and use the usual Ruelle operator
on a suitable H\"older space:
\begin{equation}
  (\mathcal L_\varphi f)(x)=\sum_{Ty=x}e^{\varphi(y)}f(y),
  \qquad p(s)=\ln r(\mathcal L_{s\varphi}).
  \label{eq:weighted-pressure-family}
\end{equation}
Here $r$ denotes spectral radius.  The one-sided convention ensures
that the shift has the preimage branches used in this formula.
The thermodynamic hypotheses identify $p(s)$ with topological pressure,
give a unique equilibrium state near $s=1$, and give differentiability
there \citep{ruelle2004,parry1990}.  These weighted operators are not
being identified with the $L^2$ density adjoint or with the static
Mercer operator of a kernel.

\begin{Theorem}[Brudno in pressure form]
\label{thm:pressure-brudno}
Under the preceding thermodynamic hypotheses, for the equilibrium
state $\mu_\varphi$ and each fixed finite generating partition,
\begin{equation}
  \lim_{n\to\infty}\frac{K(\omega^n(x))}{n}
       =\frac{p(1)-p'(1)}{\ln2}
       \quad\text{for }\mu_\varphi\text{-almost every }x.
  \label{eq:pressure-brudno}
\end{equation}
\end{Theorem}
\begin{proof}
Pressure differentiability gives
$p'(1)=\int\varphi\,d\mu_\varphi$.  The equilibrium variational
identity is $p(1)=h_{\mu_\varphi}^{\rm nat}(T)
+\int\varphi\,d\mu_\varphi$.  Subtract, divide by $\ln2$, and use
Brudno's theorem for the stationary symbolic process.  This version
also applies to ergodic endomorphisms, or follows from their natural
extensions.
\end{proof}

For the full shift with positive symbol probabilities $p_1,\ldots,p_q$,
take $\varphi(x)=\ln p_{x_0}$.  The leading eigenvalue is
$\sum_i p_i^s$, so $p(1)=0$ and
$p'(1)=\sum_i p_i\ln p_i$.  The theorem recovers
$-\sum_i p_i\log_2p_i$.  This explicit calculation shows what the
weighted family contributes: changing $s$ retains the potential and
its equilibrium law.  A bare subleading resonance, or a kernel
eigenvalue without a declared dynamics, does not contain this data.

\subsection{Normalized Inverse Problems and Effective Selectors}

Let $B_\omega:\mathcal H\to\mathcal Y$ be a bounded residual operator
between real Hilbert spaces, and let $\Lambda(u)=\langle h,u\rangle$
with $h\ne0$.  The anchor $\Lambda(u)=1$ excludes the zero observable.
For $\eta>0$, the unique minimizer of
$\|B_\omega u\|^2+\eta\|u\|^2$ subject to this anchor is
\begin{equation}
  u_\eta=
  \frac{(Q_\omega+\eta I)^{-1}h}
       {\langle h,(Q_\omega+\eta I)^{-1}h\rangle},
  \qquad Q_\omega=B_\omega^*B_\omega.
  \label{eq:anchored-selector}
\end{equation}
Indeed, the quadratic objective defines the squared norm of
$(Q_\omega+\eta I)^{1/2}u$.  Cauchy--Schwarz under the constraint
gives the lower bound
$1/\langle h,(Q_\omega+\eta I)^{-1}h\rangle$, attained exactly at
\eqref{eq:anchored-selector}.  Strict positivity gives uniqueness.

For an effective statement, assume a computable Hilbert presentation,
computable $h$, an effectively evaluable positive operator $Q_\omega$,
a known rational bound on its norm, and a computable positive schedule
$\eta_n$.  These assumptions include effective access to the adjoint
when $Q_\omega$ is formed from $B_\omega$; computability of $B_\omega$
alone is not a substitute.  The inverse in
\eqref{eq:anchored-selector} is then computable: if
$M\ge\|Q_\omega\|$, its Neumann expansion uses contraction
$(MI-Q_\omega)/(M+\eta_n)$ with known norm below one.  The positive
normalizing denominator can be approximated until a positive rational
lower bound is found.  For this fixed effectively specified problem,
\begin{equation}
  K_\delta(u_{\eta_n})\le K(n)+K(\delta)+O(1).
  \label{eq:computable-selector-bound}
\end{equation}
The constant includes the fixed problem and solver.  Large RKHS norm
along such a computable path does not force large description length.

\begin{Proposition}[Robust finite-resolution extraction]
\label{prop:robust-target-extraction}
Consider a family of anchored observables with residual at most
$\varepsilon$, indexed by a target parameter $\omega$ in a computable
metric space.  Suppose a single effective extractor $E$, independent
of $\omega$, has the following property: from every finite code of
$q$ with $\|q-u\|\le\delta$, together with $\varepsilon,\delta$, it
outputs an ideal point within $r(\varepsilon,\delta)$ of $\omega$.
Here the positive accuracy $r$ is specified as part of the extraction
procedure.  Then
\begin{equation}
  K_\delta(u)
  \ge K_{r(\varepsilon,\delta)}(\omega)
       -K(E,\varepsilon,\delta)-O(1).
  \label{eq:target-extraction-lower}
\end{equation}
\end{Proposition}
\begin{proof}
Run a shortest program for a $\delta$-approximant of $u$, then apply
the encoded extractor with the encoded tolerances.  Its robust
hypothesis makes the output an admissible description in
$K_{r(\varepsilon,\delta)}(\omega)$.  Concatenation of the prefix
programs proves the inequality.
\end{proof}

A useful sufficient condition is a computable extractor on a neighborhood
of the admissible observables that is $L$-Lipschitz and has error at most
$c\varepsilon$ on exact admissible inputs.  Evaluating it on $q$ to
accuracy $\tau$ gives
\begin{equation}
  r(\varepsilon,\delta)=c\varepsilon+L\delta+\tau,
  \label{eq:robust-extractor-budget}
\end{equation}
with $\tau$ also included in the described procedure.  If the
extractor first renormalizes an approximate input, its continuity
estimate must control that operation and the anchor denominator too.

The dependence on $\delta$ cannot be omitted.  In $\mathbb R^2$, let
$\Lambda(u)=u_1$, $B_\omega u=u_2-\omega u_1/4$, and $E(u)=4u_2$,
where $0\le\omega\le1$.  Every anchored input of residual at most
$\varepsilon$ yields an exact-input parameter estimate within
$4\varepsilon$.  Nevertheless, all exact solutions
$u_\omega=(1,\omega/4)$ are within $\delta=1/2$ of the fixed simple
vector $(1,0)$.  Their $K_{1/2}$ is bounded, even when $\omega$ needs
many bits at accuracy $4\varepsilon$.  Extraction from exact inputs
alone therefore proves no lower bound at that coarse input accuracy.
The robust condition in Proposition~\ref{prop:robust-target-extraction}
is precisely what rules out this counterexample.

\subsection{Normalization and a Continuous Spectral Band}

Replacing a kernel $k$ by $ak$, $a>0$, leaves its functions and their
finite descriptions unchanged while multiplying squared RKHS norms
by $a^{-1}$.  Here the observation metric used in $K_\delta$ is held
fixed; choosing the rescaled RKHS norm as that metric also rescales
the accuracy parameter.  A relation between complexity and norm must therefore
fix the kernel scale, reference machine, and observation accuracy.
The fixed Kraft weighting gives one convention; a normalized finite
surrogate must still declare its own rescaling.

For a dynamical example, consider normalized product measure on
$[0,1]\times\mathbb T$ and \mbox{the shear}
\begin{equation}
  \dot r=0,\qquad \dot\theta=1+r.
  \label{eq:dephasing-shear}
\end{equation}
Its first angular sector evolves according to
\begin{equation}
  (\Kop^t[e^{i\theta}a(r)])(r,\theta)
       =e^{it(1+r)}e^{i\theta}a(r).
  \label{eq:shear-band}
\end{equation}
On that sector the generator is multiplication by $i(1+r)$, producing
an absolutely continuous frequency band on $(1,2)$.  The invariant
coordinate $r$ decomposes the system into circle rotations.  Each
component has zero entropy, and entropy decomposition gives zero
metric entropy for every fixed-lag map under product measure.
This nonergodic example complements the ergodic spectral obstructions
above: a continuous spectral band, a trajectory information rate,
and the precision needed to localize a normalized observable are
three different features of the same operator problem.

\section{Learned-Kernel KEDMD as Two-Part Algorithmic Coding}
\label{sec:kedmd-mdl}

An ideal Kolmogorov kernel or SGHS specifies an observable geometry.  An
executable calculation must additionally choose a finite representation,
numerical parameters, a regularization convention, and a data model.  These
choices describe the learned operator and must be charged when comparing
models by description length.  This section makes that accounting explicit,
then examines what ordering observables by program length does and does not
imply for operator approximation.

Minimum description length (MDL) compares models by the bits needed to
describe both the model and the data under that model. Maximum a posteriori
(MAP) selection instead maximizes posterior probability; a specified prefix
prior relates the two scores below. These are finite model-selection rules,
whereas shortest-program complexity is the ideal, generally uncomputable
description length reviewed in Section~\ref{sec:preliminaries} of the main
article.

\subsection{The Model Code and the Data Code}

Let $D$ denote a finite-resolution dataset: its alphabet, numerical precision,
and ordering are fixed or included in its description.  For lagged
observations, this includes the convention for forming present and future
states.  A finite model $\vartheta$ records a kernel or feature family, its
finite numerical parameters, and the rules used to fit or apply the operator.
The model also specifies a probability mass function $p_\vartheta(D)$ on
the declared data space.  A density value at a real observation is not that
mass; a continuous statistical model must assign probabilities to the
declared observation cells before the following coding \mbox{statement applies.}

\begin{Theorem}[Two-part coding for a learned-kernel model]
\label{thm:kedmd-mdl}
Let $\Theta$ be an effectively described countable class of finite,
quantized models with a uniform decoder and uniformly computable data laws
$p_\vartheta$.  Suppose their computable description lengths satisfy
\begin{equation}
  \sum_{\vartheta\in\Theta}2^{-L(\vartheta)}\le1.
  \label{eq:kedmd-kraft}
\end{equation}
For $p_\vartheta(D)>0$, put
\begin{equation}
  \mathsf J_D(\vartheta)
   =L(\vartheta)+\left\lceil-\log_2p_\vartheta(D)\right\rceil.
  \label{eq:kedmd-mdl}
\end{equation}
There is a fixed decoder constant such that
\begin{equation}
  K_U(D,\vartheta)
       \le\mathsf J_D(\vartheta)+O(1).
  \label{eq:kedmd-mdl-bound}
\end{equation}
The unrounded score $L(\vartheta)-\log_2p_\vartheta(D)$ is, up to a
constant independent of $\vartheta$, the negative log posterior under
$\pi(\vartheta)=2^{-L(\vartheta)}/Z$, where
$0<Z=\sum_\vartheta2^{-L(\vartheta)}\le1$.
Thus an unrounded minimizer, when one exists, is a MAP model.  A minimizer
of \eqref{eq:kedmd-mdl} has unrounded score within one bit of the optimum;
it need not be the same model.
\end{Theorem}
\begin{proof}
The effective Kraft construction provides a prefix code for the model
requests.  Conditional on a model, coding a computable probability law
gives a data code of length at most
$\lceil-\log_2p_\vartheta(D)\rceil+O(1)$, with a uniform decoder because
the laws are uniformly computable \citep{li2019,hutter2005}.  For example,
arithmetic coding selects a dyadic subinterval of the probability interval
assigned to $D$, at a fixed additive overhead.  This formulation does not
require computing the ceiling exactly at a dyadic boundary.  Concatenating
the model code and its conditional data code proves
\eqref{eq:kedmd-mdl-bound}.

Bayes' rule gives
$-\log_2\pi(\vartheta\mid D)
=L(\vartheta)-\log_2p_\vartheta(D)+\log_2 Z+\log_2p(D)$.
The last two terms do not depend on the candidate model.  Finally, rounding
increases each score by a value in $[0,1)$, which proves the stated
one-bit comparison of minima.
\end{proof}

This is a code-existence and model-selection statement.  It does not make
an infinite search over $\Theta$ computable, promise that an optimizer is
attained, or turn a declared code into Kolmogorov complexity.  On a finite
candidate family with computable positive likelihoods, the unrounded score can
be evaluated to a chosen numerical tolerance.  Zero likelihoods may be assigned
infinite score when their zeros are decidable; computability of the probabilities
alone does not decide that case.  A finite arithmetic code can be used
directly when ties or exact code lengths matter.

\subsubsection{What Belongs in the First Part}
Suppose a model uses a support $S$ from a prefix-coded kernel library with
atom lengths $\ell(i)$.  One valid construction sends the support size,
the selected atoms in canonical order, and then the quantized parameters:
\begin{equation}
  L(\vartheta)
  \le \ell_{\mathbb N}(|S|)
       +\sum_{i\in S}\ell(i)
       +L_q\bigl(q(w),q(\gamma),q(\eta),q(G)\mid S\bigr)+O(1).
  \label{eq:kedmd-model-code}
\end{equation}
Here $w$ contains mixture weights, $\gamma$ contains kernel and feature
hyperparameters, $\eta$ fixes regularization, and $G$ denotes any fitted
operator parameters that the decoder cannot reconstruct from already
available information.  The code must also specify centering, normalization,
time lag, preprocessing, retained rank, and an out-of-sample extension when
these vary between candidates.  If some quantities are fixed for the entire
comparison, they may instead enter the common auxiliary information.

Quantization is substantive.  For example, a vector of $s$ weights on a
simplex quantized in increments $1/M$ has
$\binom{M+s-1}{s-1}$ possible values.  Conditional on $s$ and $M$, its index
can be sent in at most
$\lceil\log_2\binom{M+s-1}{s-1}\rceil$ bits.  Sending unquantized real
weights for free would describe a different, nonfinite model class.  A
continuous penalty $\sum_i\ell(i)|w_i|$ is therefore a regularizer inspired
by coding, not the discrete support-and-parameter code in
\eqref{eq:kedmd-model-code}.  The same distinction applies to the SKAF
mixture objective and to neural parameter penalties.

\subsubsection{What Belongs in the Second Part}
The data term is a codelength for the declared log-loss model.  A squared
prediction error can produce such a term through an explicitly specified
noise law and observation resolution; the normalization and noise scale
then contribute to the likelihood.  Relative feature residuals evaluated
under different kernels are not automatically probabilities of the same
dataset.  They can be useful geometry diagnostics without becoming a
common MDL score.

Training parameters on $D$ is compatible with a two-part code if those
parameters are transmitted.  Sending only the training algorithm and then
requiring the decoder to know the still-unencoded $D$ would be circular.
Alternatively, a separate training sample can be declared as side
information, with the conditional data code applied to a selection or
prediction sample.  These conventions parallel the distinction between a
fixed hypothesis family and a data-dependent prior in
Appendix
~\ref{sec:neural-shadows}.

\subsection{Program Ordering and the Operator Matrix}

Composition closure is an exact statement about observable evaluations.
It is not an assertion that the universal program dictionary is a basis.
To discuss matrix localization, consider a declared family in a Hilbert
space $\mathcal V$, with
$e_p=2^{-|p|/2}u_p$, and suppose
\begin{equation}
  u_p\circ T=u_{\Gamma_T(p)},\qquad
  |\Gamma_T(p)|=|p|+c_T,
  \label{eq:mdl-composition-family}
\end{equation}
where $\Gamma_T$ is injective.  The correct scaling is
\begin{equation}
  \Kop_Te_p=2^{c_T/2}e_{\Gamma_T(p)}.
  \label{eq:mdl-scaled-composition}
\end{equation}
Thus, for the feature Gram matrix $G(q,r)=\langle e_q,e_r\rangle_{\mathcal V}$,
\begin{equation}
  F(q,p):=\langle e_q,\Kop_Te_p\rangle_{\mathcal V}
     =2^{c_T/2}G(q,\Gamma_T(p)).
  \label{eq:banding-identity}
\end{equation}
The exponent is positive.  For a nonorthogonal family, $F$ is an
\emph{analysis matrix}; its entries are not directly the expansion
coefficients of $\Kop_Te_p$ in that family.

\begin{Proposition}[Restricted basis and Gram localization]
\label{prop:orthonormal-banding}
Suppose $(e_p)$ is a Riesz basis of its closed span $\mathcal V$, with
bounds $0<a\le b<\infty$:
\begin{equation}
  a\|z\|_{\ell^2}^2
   \le\left\|\sum_pz_pe_p\right\|_{\mathcal V}^2
   \le b\|z\|_{\ell^2}^2.
  \label{eq:mdl-riesz-bounds}
\end{equation}
Assume bounded composition on $\mathcal V$ and
\eqref{eq:mdl-composition-family}.  If $E$ is the synthesis map and
$G=E^*E$, then the coordinate matrix $A=E^{-1}\Kop_T E$ satisfies
\begin{equation}
  A_{qp}=2^{c_T/2}\mathbf1\{q=\Gamma_T(p)\},
  \qquad F=GA,
  \qquad \|\Kop_T\|\le\sqrt{b/a}\,2^{c_T/2}.
  \label{eq:orthonormal-banding}
\end{equation}
If additionally
\begin{equation}
  |G(q,r)|\le C_G2^{-\gamma\,||q|-|r||},\qquad \gamma>0,
  \label{eq:gram-decay}
\end{equation}
then
\begin{equation}
  |F(q,p)|\le 2^{c_T/2}C_G
       2^{-\gamma\,||q|-|p|-c_T|}.
  \label{eq:program-banding}
\end{equation}
In the orthonormal case $G=I$, the analysis and coordinate matrices coincide,
with one nonzero entry of magnitude $2^{c_T/2}$ per column.
\end{Proposition}
\begin{proof}
Equation~\eqref{eq:mdl-scaled-composition} gives the columns of $A$.
Injectivity makes its columns orthogonal in $\ell^2$, so
$\|A\|=2^{c_T/2}$.  The synthesis bounds give
$\|E\|\le\sqrt b$ and $\|E^{-1}\|\le1/\sqrt a$.
Also $E^*\Kop_T E=E^*EA=GA$, proving the analysis identity.
Substitution of the length relation into \eqref{eq:gram-decay} gives
\eqref{eq:program-banding}.
\end{proof}

The Riesz hypothesis is not asserted for the universal program dictionary.
Semantic duplicates already violate it, and removing exact duplicates does
not establish a uniform lower bound.  Selecting or deduplicating a redundant
dictionary therefore does not establish the Riesz hypothesis.  By contrast,
every subfamily of an existing Riesz basis retains the same bounds on its own
closed span, by extending coefficient vectors by zero.  The proposition is a conditional
result for a specified restricted family, for example an executable feature
grammar whose Hilbert norm has been declared and checked.

\subsubsection{A Justified Tail Statement}
Entrywise decay must be combined with feature counts before it controls
an approximation.  Suppose
$\#\{q:|q|=m\}\le C_N2^{\alpha m}$ and $2\gamma>\alpha$.
For a fixed input feature $e_p$ and $L\ge|p|+c_T$, summing the geometric
series in \eqref{eq:program-banding} gives
\begin{equation}
 \sum_{|q|>L}|F(q,p)|^2
 \le
 \frac{2^{c_T}C_G^2C_N
       2^{2\gamma(|p|+c_T)}
       2^{-(2\gamma-\alpha)(L+1)}}
      {1-2^{-(2\gamma-\alpha)}}.
 \label{eq:mdl-analysis-tail}
\end{equation}
Let $\widetilde e_q=EG^{-1}\mathbf e_q$ be the dual basis.  The identity
$v=\sum_q\langle e_q,v\rangle\widetilde e_q$ and the bound
$\|EG^{-1}\|\le a^{-1/2}$ imply
\begin{equation}
 \left\|\Kop_Te_p-
     \sum_{|q|\le L}F(q,p)\widetilde e_q\right\|_{\mathcal V}^2
 \le a^{-1}\sum_{|q|>L}|F(q,p)|^2.
 \label{eq:mdl-dual-tail}
\end{equation}
This proves convergence for a fixed input, and for any fixed finite input
span after summing its finitely many columns.  Computing the dual basis is
an additional step; it is not replaced by treating raw inner products as
coordinates.  Uniform approximation on the entire unit ball requires
stronger compactness or two-sided operator-tail assumptions, as in
Section~\ref{sec:spectral-recovery}.

\subsubsection{Exact Sparsity Without Compact Approximation}
On the circle, take $u_n(t)=\cos(2\pi2^nt)$, $n\ge0$, with prefix
words $p_n=1^{4n}0$ and weights $2^{-(4n+1)}$.  Their restricted kernel
has RKHS orthonormal basis $e_n=2^{-(4n+1)/2}u_n$; uniqueness of Fourier
coefficients verifies independence of this representation.  For
$T(t)=2t\pmod1$,
\begin{equation}
  \Kop_Te_n=4e_{n+1},\qquad \|\Kop_T\|=4.
  \label{eq:mdl-lacunary-example}
\end{equation}
Thus the composition matrix has exactly one nonzero per column.  Nevertheless,
if $P_N$ projects onto its first $N$ basis functions, then
$\|\Kop_T-P_N\Kop_TP_N\|=4$ for every $N$: apply the difference to a
basis vector outside the retained input span, and use the shift norm for
the reverse inequality.  Length ordering gives exact action on retained
inputs once their successors are included, but no operator-norm convergence
on all inputs.  This restricted kernel is not the unrestricted universal
SGHS, where additional programs alter the norm.

\subsection{Connection to the Finite KEDMD Calculation}

The code selects the geometry and numerical conventions; the empirical
operator formulas are those in Table~\ref{tab:empirical-four}.  In particular,
the two Perron--Frobenius reconstructions must retain the future feature
sections required by their finite-rank factorizations.  Replacing them by
present-span inverses is not justified by a model code or by program
ordering.  The kernel evaluation cost changes with a chosen surrogate,
while the Gram dimensions remain determined by sample size.

In an experiment, reporting the model code together with eigenvalues is
most useful when accompanied by a common held-out loss, observable norms,
effective dimension, and sensitivity to the code and numerical precision.
For nonnormal dynamics, residuals, singular values, and resolvent-based
cluster checks complement eigenvalue comparisons.  The MDL theorem concerns
selection among fully described models; the Gram-localization result concerns
their action in a specified geometry.  Neither supplies a spectral-error
rate from codelength alone.

\section{Mercer-Optimal Spectral Approximations}
\label{sec:mercer-shadows}

The Mercer representation gives a second approximation route alongside
program truncation.  Once a kernel integral operator or a finite target Gram
matrix has been supplied, spectral truncation chooses directions by their
contribution to that target geometry.  The calculation applies to a
Kolmogorov profile kernel, a descriptor kernel, or an SGHS.  It also applies
to an ordinary classical kernel.  Its optimality is relative to the supplied
target and measure; it is not a claim that the target itself is optimal for
a dynamical task.

\subsection{Choosing Weights for a Target Observable Family}

The trace budget fixes the total kernel weight so that arbitrary rescaling
cannot make the comparison trivial. The optimization allocates that budget
among supplied orthogonal directions. Directions with larger expected squared target
coefficients receive more weight and consequently become less expensive in the
RKHS norm. The basis and target law are inputs, not outputs of this
optimization.

Fix orthonormal functions $\psi_1,\ldots,\psi_R$ in $L^2(\mu)$ with chosen
pointwise representatives.  A finite kernel on their span has the form
\begin{equation}
  h_\sigma(x,y)=\sum_{j=1}^R\sigma_j\psi_j(x)\psi_j(y),
  \qquad \sigma_j\ge0,\qquad \sum_{j=1}^R\sigma_j=\kappa>0.
  \label{eq:best-kernel-single-target}
\end{equation}
For $f=\sum_j f_j\psi_j$, its squared norm is
$\sum_j|f_j|^2/\sigma_j$, with the conventions $0/0=0$ and
$a/0=+\infty$ for $a>0$.  These conventions encode the fact that a
zero-weight direction is absent from the RKHS.

Let $\Pi$ be a law on observables in this span, with finite coordinate
energies
\begin{equation}
  c_j=\mathbb E_{f\sim\Pi}|\langle f,\psi_j\rangle_{L^2(\mu)}|^2.
  \label{eq:target-family-energy}
\end{equation}
Then $\mathbb E_\Pi\|f\|_{\mathcal H_{h_\sigma}}^2=\sum_j c_j/\sigma_j$.

\begin{Proposition}[Trace allocation for a target family]
\label{prop:target-family-kernel}
If at least one $c_j$ is positive, the unique minimizer over
\eqref{eq:best-kernel-single-target} is
\begin{equation}
  \sigma_j^\star
    =\frac{\kappa\sqrt{c_j}}{\sum_\ell\sqrt{c_\ell}},
  \qquad
  \min_\sigma\sum_j\frac{c_j}{\sigma_j}
    =\frac{(\sum_j\sqrt{c_j})^2}{\kappa}.
  \label{eq:target-family-best-kernel}
\end{equation}
If all $c_j=0$, every feasible weight vector is optimal with value zero.
If one requires $\sigma_j>0$ even for a zero-energy coordinate, the first
display describes an infimum that is not attained whenever some, but not
all, energies vanish.
\end{Proposition}
\begin{proof}
Cauchy--Schwarz gives
$(\sum_j c_j/\sigma_j)(\sum_j\sigma_j)
\ge(\sum_j\sqrt{c_j})^2$ on the positive-energy coordinates.
Equality requires $\sigma_j$ proportional to $\sqrt{c_j}$ there.
Allocating positive trace to a zero-energy coordinate reduces the trace
available to positive energies and strictly raises the optimum, proving
the zero allocations and uniqueness.  Taking those allocations to zero
proves the strict-positivity infimum statement.
\end{proof}

For a single nonzero target $f$, this becomes
\begin{equation}
  \sigma_j^\star=\frac{\kappa|f_j|}{\sum_\ell|f_\ell|},
  \qquad
  \min_\sigma\|f\|_{\mathcal H_{h_\sigma}}^2
     =\frac{\| (f_j)\|_1^2}{\kappa}.
  \label{eq:best-kernel-single-target-solution}
\end{equation}
This is the trace-constrained best-kernel calculation underlying related
kernel-learning formulations \citep{akian2022best}.  The basis, trace
budget, and target law are all part of the problem.  The next construction
uses an entire family of kernel sections as its target, rather than a
single favored eigenfunction.

\subsection{The Family of Ideal Kernel Sections}

Let $k_Q$ denote any one of the bounded algorithmic kernels defined earlier,
and let its integral operator $T_Q$ on $L^2(\mu)$ have positive eigenpairs
$\{(\nu_j,\psi_j)\}$ in nonincreasing order.  A bounded diagonal and
probability measure make $T_Q$ positive and trace class.  Its spectral
expansion is
\begin{equation}
  k_Q(x,y)=\sum_{j\ge1}\nu_j\psi_j(x)\psi_j(y)
  \quad\hbox{in }L^2(\mu\otimes\mu).
  \label{eq:ideal-mercer-expansion}
\end{equation}
All equalities involving a section below are understood for $\mu$-almost
every section index.  Pointwise extensions require the Mercer regularity
conditions stated in Section~\ref{sec:mercer}.

Retain $R$ positive eigenvalues, so $\nu_R>0$, and let $P_R$ be the
$L^2(\mu)$ projection onto their eigenfunctions.  For a trace budget
$\kappa_R>0$, consider
\begin{equation}
 k_{R,\sigma}(x,y)=\sum_{j=1}^R\sigma_j\psi_j(x)\psi_j(y),
 \qquad \sigma_j>0,\qquad \sum_{j=1}^R\sigma_j=\kappa_R.
 \label{eq:trace-budget-shadow}
\end{equation}

\begin{Theorem}[Optimal spectral approximation of kernel sections]
\label{thm:optimal-mercer-shadow}
The average squared RKHS cost of the projected sections is
\begin{equation}
 \mathcal J_R(\sigma)
   =\int\|P_R k_Q(z,\cdot)\|_{\mathcal H_{k_{R,\sigma}}}^2\,d\mu(z)
   =\sum_{j=1}^R\frac{\nu_j^2}{\sigma_j}.
 \label{eq:section-family-cost}
\end{equation}
Its unique minimizer on the stated finite span is
\begin{equation}
 \sigma_j^\star=\frac{\kappa_R\nu_j}{\sum_{\ell=1}^R\nu_\ell},
 \qquad
 \min_\sigma\mathcal J_R(\sigma)
    =\frac{(\sum_{j=1}^R\nu_j)^2}{\kappa_R}.
 \label{eq:optimal-shadow-weights}
\end{equation}
For $\kappa_R=\sum_{j=1}^R\nu_j$, the result is the Mercer truncation
\begin{equation}
 k_Q^{(R)}(x,y)=\sum_{j=1}^R\nu_j\psi_j(x)\psi_j(y).
 \label{eq:mercer-shadow}
\end{equation}
It is a best rank-at-most-$R$ positive-semidefinite approximation to $T_Q$
in Hilbert--Schmidt norm, and
\begin{align}
 \|k_Q-k_Q^{(R)}\|_{L^2(\mu\otimes\mu)}^2
     &=\sum_{j>R}\nu_j^2,\label{eq:mercer-hs-tail}\\
 \operatorname{Tr}(T_Q-T_Q^{(R)})
     &=\sum_{j>R}\nu_j,\label{eq:mercer-trace-tail}\\
 \|T_Q-T_Q^{(R)}\|_{\op}
     &=\nu_{R+1},\label{eq:mercer-operator-tail}
\end{align}
where a nonexistent next positive eigenvalue is interpreted as zero.
\end{Theorem}
\begin{proof}
Projection of a section gives
$P_Rk_Q(z,\cdot)=\sum_{j\le R}\nu_j\psi_j(z)\psi_j(\cdot)$.
Its RKHS norm divides the squared $j$th coefficient by $\sigma_j$.
Integrating $\psi_j(z)^2$ gives \eqref{eq:section-family-cost}.
Proposition~\ref{prop:target-family-kernel}, with $c_j=\nu_j^2>0$,
proves the minimizer and its value.

The positive compact operator has singular values $\nu_j$.  The
Eckart--Young approximation principle makes the retained leading singular
directions optimal among rank-at-most-$R$ operators; the displayed
approximation is positive semidefinite, so it is also optimal in that
subclass.  Orthogonality of the products $\psi_j(x)\psi_j(y)$ gives the
squared Hilbert--Schmidt tail.  The omitted positive eigenvalues give the
trace and operator-norm tails.
\end{proof}

If the target has finite rank below $R$, one can retain all its positive
directions and set the remaining weights to zero.  Requiring artificial
positive weights in null directions instead changes the attainment question
as in Proposition~\ref{prop:target-family-kernel}.  Equal Mercer eigenvalues
also allow different optimal subspaces at a cutoff; uniqueness of the
weights on a fixed chosen basis is not uniqueness of that basis.

Two optimizations coincide in the trace-matched case: minimizing average
section cost on the chosen leading span, and minimizing the global
Hilbert--Schmidt approximation error at a given rank.  Neither proves that
this rank is best for forecasting or that preserving a large static Mercer
eigenvalue preserves a particular dynamical mode.  A Koopman mode can be
important dynamically and occupy a small static kernel direction.

\subsection{Executable SVD and Out-of-Sample Formulas}%

The singular value decomposition (SVD) writes a finite feature matrix as
orthogonal left and right directions with nonnegative singular values.
Retaining its leading directions implements a finite spectral truncation.
An out-of-sample formula specifies how the retained functions are evaluated
at a new state, rather than merely giving coordinates on the training set.

Suppose an executable feature kernel is available:
\begin{equation}
 \widetilde k_Q(x,y)=\sum_{m=1}^M w_m\widetilde q_m(x)\widetilde q_m(y),
 \qquad b(x)=(\sqrt{w_m}\widetilde q_m(x))_{m=1}^M.
 \label{eq:finite-mercer-input}
\end{equation}
For sample points $x_i$, form $Z_{im}=b_m(x_i)/\sqrt n$ and a compact
singular-value decomposition $Z=USV^\top$.  For positive singular values
$s_j$, the empirical Mercer quantities are
\begin{align}
 \widehat\nu_j&=s_j^2,\label{eq:empirical-mercer-values}\\
 \widehat\psi_j(x)&=s_j^{-1}b(x)^\top v_j,
       \label{eq:empirical-mercer-functions}\\
 \widehat k_Q^{(R)}(x,y)
   &=\sum_{j=1}^R\widehat\nu_j\widehat\psi_j(x)\widehat\psi_j(y)
     =b(x)^\top V_RV_R^\top b(y).
       \label{eq:empirical-mercer-kernel}
\end{align}
Indeed $\widehat\psi_j(x_i)=\sqrt n\,U_{ij}$, so these functions are
orthonormal under $\mu_n=n^{-1}\sum_i\delta_{x_i}$.  Zero singular
directions are omitted, rather than inverted.  Small singular values affect
the normalization of individual eigenfunctions; they need not cause the
same numerical amplification in the projector formula for the kernel.

For a supplied PSD Gram target $K_\star$, write
\begin{equation}
  K_\star/n=U\operatorname{diag}(\widehat\nu_j)U^\top,
  \qquad
  K_{\star,R}=nU_R\operatorname{diag}(\widehat\nu_1,\ldots,
                                     \widehat\nu_R)U_R^\top.
  \label{eq:empirical-mercer-shadow}
\end{equation}
This matrix is optimal for the empirical target.  A Gram matrix alone does
not specify its values at an unseen point.  If the target comes from an
available kernel and $g_x=(\widetilde k_Q(x_i,x))_i$, a consistent Nystr\"om
extension is
\begin{equation}
  \widehat\psi_j(x)=\frac{u_j^\top g_x}{\sqrt n\,\widehat\nu_j},
  \qquad
  \widehat k_Q^{(R)}(x,y)
    =g_x^\top U_R\operatorname{diag}\!\left(
         \frac1{n\widehat\nu_j}\right)U_R^\top g_y.
  \label{eq:mercer-nystrom-extension}
\end{equation}
An explicit finite feature construction gives the equivalent formula above.
A target assembled only from pairwise dissimilarities requires a declared
extension or remains a transductive object.

The representer theorem then gives
\begin{equation}
 \widehat f_R(\cdot)=\sum_{i=1}^n\alpha_i
                   \widehat k_Q^{(R)}(x_i,\cdot)
       \in\operatorname{span}\{\widehat\psi_1,\ldots,
                                \widehat\psi_R\}.
 \label{eq:mercer-shadow-representer}
\end{equation}
Spectral truncation selects an observable span; ridge regression or the
finite KEDMD eigenproblem selects functions inside it.  Building the
eigenspace with test inputs is a transductive procedure.  For an inductive
prediction claim, its construction belongs inside the training split.

\subsection{Finite-Target Oracle Comparisons}

The finite-target study illustrates these identities using $240$ points.
The deterministic records and scripts are supplied in the
\path{extended} directory.  The first target is a
26-feature declared program kernel containing monomials, trigonometric
functions, and dyadic square waves.  The second is a centered landmark
feature kernel constructed from zlib-based normalized compression
dissimilarities on logistic-map windows.  The latter is an executable
compression proxy, not an evaluation of the ideal conditional complexity.

At every rank, the uniform and shuffled controls use the same leading
empirical eigenspace and retained trace as the Mercer choice.  The program
control retains features in declared code-length order; it is constrained
to those original features and need not span the optimal eigenspace.
The score is relative Frobenius error, equivalently relative empirical
$L^2(\mu_n\otimes\mu_n)$ error.

Table~\ref{tab:mercer-oracle-errors} reports the finite-target oracle errors.

\begin{table}[H]
\caption{Finite-target Mercer comparison.  Values are relative
Gram errors from the deterministic calculation.  Mercer is an oracle
for this approximation objective; this is not a predictive \mbox{performance table.}}
\label{tab:mercer-oracle-errors}
\small
\setlength{\tabcolsep}{14.6pt}

\begin{tabular}{@{}lrrrrr@{}}
\toprule
\textbf{Target} & \textbf{Rank} & \textbf{Mercer} & \textbf{Uniform} & \textbf{Shuffled} & \textbf{Code Order}\\
\midrule
Program features & 12 & 0.00906 & 0.88733 & 1.35149 & 0.06570\\
Program features & 16 & 0.00250 & 0.91500 & 1.37479 & 0.03259\\
Compression proxy & 32 & 0.2300 & 0.7220 & 1.0345 & ---\\
\bottomrule
\end{tabular}
\end{table}

For the program target, rank $16$ uniform and shuffled section costs are
$6.14$ and $118.01$ times the trace-optimal section cost.  At rank $24$,
the Mercer relative error is about $3.05\times10^{-10}$, whereas the first
24 code-ordered features have error $0.00359$.  This is an approximation
to a finite target near its numerical rank, not evidence that a universal
program sum has been exhausted.  The compression proxy is less concentrated:
its rank-$24$ error is $0.3116$, and its rank-$59$ error is $0.0164$ with
relative trace tail $0.00325$.

\begin{figure}[H]
\includegraphics[width=0.96\textwidth]{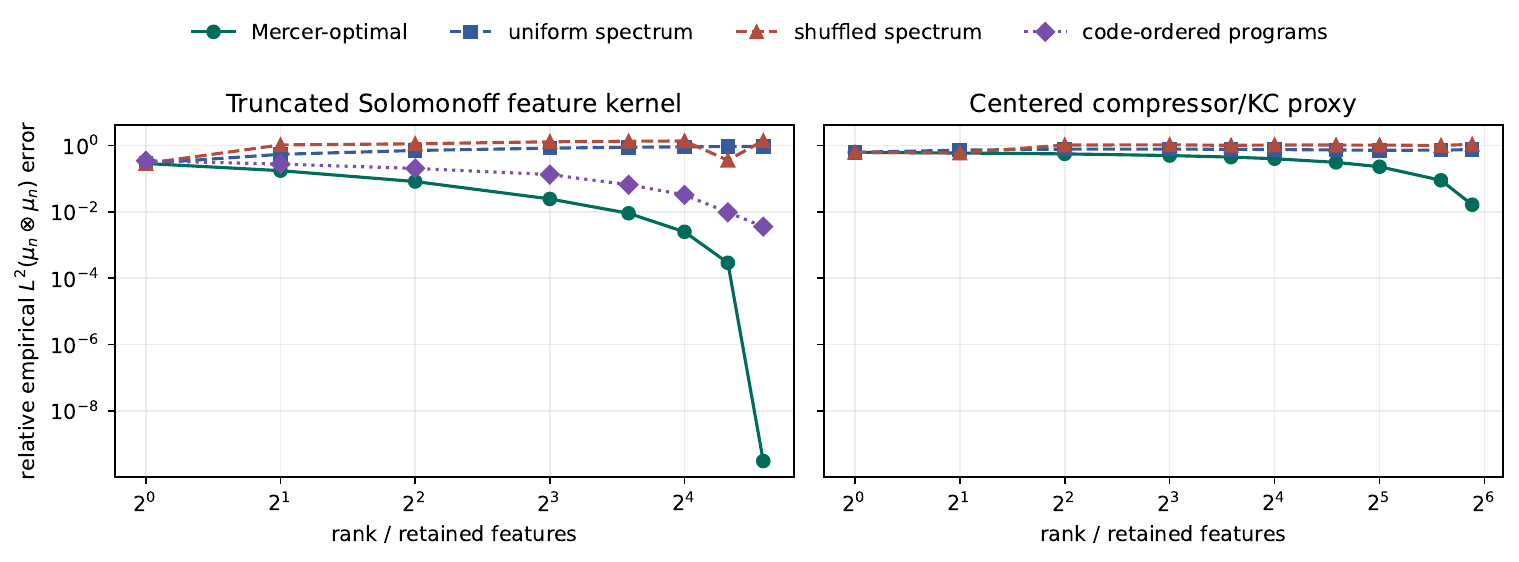}
\caption{Empirical Mercer curves for the program-feature target
and compression target.  The leading eigenspace and target matrix are
available to the oracle.  Uniform and shuffled spectra retain that
eigenspace; direct code truncation retains declared features instead.}
\label{fig:mercer-spectral-shadows}
\end{figure}

Figure~\ref{fig:mercer-spectral-shadows} shows the corresponding Mercer spectral approximations.

The implementation is \path{extended/code/run_mercer_spectral_shadows.py};
the stored record is \path{extended/results/mercer_spectral_shadows.json}.
These comparisons validate a finite-matrix approximation principle.  They
do not measure the distance of either target to an unrestricted algorithmic
kernel, and the oracle curve cannot be read as evidence of a superior
forecasting model.

Mercer truncation, SKAF mixtures, and neural basis learning solve different
constrained problems.  Mercer truncation may rotate into the target's
leading eigenspace.  A kernel grammar retains its interpretable atoms, and
a learned basis is constrained by architecture, training data, and
optimization.  An excess approximation error relative to the Mercer curve
therefore records a combination of these restrictions.  Rank, trace,
normalization, and out-of-sample conventions must be matched before that
comparison is assigned a more specific interpretation.

\section{Dynamically Learned Neural Shadows}
\label{sec:neural-shadows}

The Mercer construction chooses a finite geometry from a supplied kernel.  A
second route learns that geometry from the dynamics.  Single Autoencoder Basis
Operator Networks (SABON) jointly learn neural functions and a linear latent
operator \citep{froyland2026sabon}.  We first identify the resulting finite kernel,
then give a separate prefix-code model-selection construction.  Neither route
evaluates an ideal Kolmogorov or Solomonoff kernel.

\subsection{Learned Bases, Kernels, and Operator Error}

Let $\mathcal H=L^2(X,\nu)$, where $\nu$ is a probability measure, and let
$\mathcal L:\mathcal H\to\mathcal H$ be bounded.  Depending on the application,
$\mathcal L$ may be a finite-lag Koopman operator, a density-transfer operator,
or another bounded operator whose interpretation and reference measure have
been fixed.  The following statements do not apply automatically to an
unbounded infinitesimal generator.  Take orthonormal functions
$\phi_1,\ldots,\phi_N\in\mathcal H$ with specified pointwise representatives,
and define
\begin{align}
 P_\theta f&=(\langle f,\phi_1\rangle,\ldots,
                 \langle f,\phi_N\rangle)^\top,
 &R_\theta a&=\sum_{j=1}^N a_j\phi_j,
 &Q_\theta&=R_\theta P_\theta.
 \label{eq:neural-projection}
\end{align}
Thus $P_\theta=R_\theta^*$, $P_\theta R_\theta=I_N$, and $Q_\theta$ is the
orthogonal projection onto $V_\theta=\operatorname{span}\{\phi_j\}$.
For a learned matrix $G_\theta$, set
\begin{equation}
 \widehat{\mathcal L}_\theta=R_\theta G_\theta P_\theta.
 \label{eq:neural-operator}
\end{equation}

\begin{Proposition}[Finite kernel associated with a learned basis]
\label{prop:neural-kernel-shadow}
The kernel
\begin{equation}
 k_{\theta,N}(x,y)=\sum_{j=1}^N\phi_j(x)\phi_j(y)
 \label{eq:neural-shadow-kernel}
\end{equation}
is positive semidefinite and has rank $N$.  Its RKHS is $V_\theta$, with
$\|\sum_j a_j\phi_j\|_{\mathcal H_{\theta,N}}^2=\sum_j a_j^2$, and its
integral operator on $\mathcal H$ is $Q_\theta$.  Moreover,
\begin{align}
 \mathcal L-\widehat{\mathcal L}_\theta
  &=(I-Q_\theta)\mathcal L+Q_\theta\mathcal L(I-Q_\theta)
    +R_\theta(P_\theta\mathcal L R_\theta-G_\theta)P_\theta,
 \label{eq:neural-shadow-decomposition}\\
 \|R_\theta(P_\theta\mathcal L R_\theta-G_\theta)P_\theta\|_{\op}
  &=\|P_\theta\mathcal L R_\theta-G_\theta\|_{\op}.
 \label{eq:neural-latent-isometry}
\end{align}
\end{Proposition}
\begin{proof}
The feature vector $(\phi_1(x),\ldots,\phi_N(x))$ proves positivity.
Orthonormality makes its synthesis map injective, giving the stated RKHS norm.
Integrating a kernel section against $f$ gives
$\sum_j\phi_j\langle f,\phi_j\rangle=Q_\theta f$.  Insert
$I=Q_\theta+(I-Q_\theta)$ on both sides of $\mathcal L$ and collect terms
to obtain \eqref{eq:neural-shadow-decomposition}.  The last identity follows
because $R_\theta$ is an isometry and $P_\theta$ maps its unit ball onto the
Euclidean unit ball.
\end{proof}

Pointwise representatives matter: abstract $L^2$ equivalence classes do not
define a kernel on individual states.  A neural network defines actual
functions, so this issue is resolved by using those functions as the
representatives.  Their boundedness, and any relation to the bounded atoms of
\Cref{sec:kernels}, must still be checked.  On a compact input domain a
finite continuous network is bounded; a known bound permits rescaling and a
finite program description when its parameters and activations are computable.
An arbitrary network with unspecified real parameters need not have such a
description.  Nor does \eqref{eq:neural-shadow-kernel} by itself prove that the
learned kernel approximates the ideal SGHS kernel.

Exact orthogonality is also an assumption, not a consequence of a soft penalty.
For linearly independent learned functions $b_1,\ldots,b_N$, let
$R_b a=\sum_j a_jb_j$ and $H_b=R_b^*R_b\succ0$.  The Gram-normalized construction is
\begin{equation}
 \bar R=R_bH_b^{-1/2},\qquad
 Q_b=R_bH_b^{-1}R_b^*,\qquad
 k_b(x,y)=b(x)^\top H_b^{-1}b(y).
 \label{eq:neural-gram-correction}
\end{equation}
Then $\bar R$ is an isometry, and the proposition applies to $\bar R$ and
$\bar R^*$.  The unwhitened kernel $b(x)^\top b(y)$ instead has integral
operator $R_bR_b^*$, generally not a projection.  For an unwhitened model
$R_b G R_b^*$, its action in synthesis coordinates is $GH_b$; solving the
eigenproblem for $G$ alone therefore changes the reconstructed operator.
If $H_b$ is singular, discard its null directions or work in the corresponding
quotient.  A nearly singular $H_b$ amplifies estimation and normalization error.

The first term of \eqref{eq:neural-shadow-decomposition} measures output
directions missed by the learned subspace.  The second measures the propagation
of omitted input directions into that subspace.  The third is the error in the
latent matrix after the subspace has been fixed.  For any input $f$,
\begin{align}
 \|\mathcal Lf-\widehat{\mathcal L}_\theta f\|
 &\le \|(I-Q_\theta)\mathcal Lf\|
  +\|\mathcal L\|_{\op}\|(I-Q_\theta)f\|
  +\|P_\theta\mathcal L R_\theta-G_\theta\|_{\op}\|f\|.
 \label{eq:neural-input-error}
\end{align}
This bound identifies three quantities that require separate validation; a
small residual on the training observables controls only their aggregate
action on those observables.

\begin{Proposition}[Compact input sets and the topology of approximation]
\label{prop:neural-compact-input}
Let $\mathcal H$ be separable and let finite-rank orthogonal projections $Q_N$
converge strongly to $I$.  For every bounded $\mathcal L$ and compact set
$\mathcal A\subset\mathcal H$,
\begin{equation}
 \sup_{f\in\mathcal A}\|\mathcal Lf-Q_N\mathcal LQ_Nf\|\longrightarrow0.
 \label{eq:neural-compact-convergence}
\end{equation}
Convergence in operator norm holds if $\mathcal L$ is compact, but does not
follow for a general bounded $\mathcal L$.
\end{Proposition}
\begin{proof}
Strong convergence of the uniformly bounded operators $I-Q_N$ is uniform on
compact sets: cover such a set by a finite $\epsilon$-net and use convergence
at the net points.  Both $\mathcal A$ and $\mathcal L(\mathcal A)$ are
compact, so
\[
 \|\mathcal Lf-Q_N\mathcal LQ_Nf\|
 \le\|(I-Q_N)\mathcal Lf\|+
       \|\mathcal L\|_{\op}\|(I-Q_N)f\|
\]
proves \eqref{eq:neural-compact-convergence}.  If $\mathcal L$ is compact,
uniformity on the closure of $\mathcal L$ of the unit ball gives
$\|(I-Q_N)\mathcal L\|_{\op}\to0$.  Apply the same argument to
$\mathcal L^*$ to obtain $\|\mathcal L(I-Q_N)\|_{\op}\to0$.
For $\mathcal L=I$ on an infinite-dimensional space,
$\|I-Q_N\|_{\op}=1$ for every finite $N$, showing the distinction.
\end{proof}

\begin{Corollary}[Conditional neural coverage]
\label{cor:neural-coverage}
Suppose a class of neural functions with pointwise representatives is dense
in the real separable space $\mathcal H$.  Allow finite linear combinations
of its functions and the Gram correction
\eqref{eq:neural-gram-correction}.  For each bounded $\mathcal L$, compact
$\mathcal A\subset\mathcal H$, and $\epsilon>0$, there are a finite neural
span, its orthonormalized synthesis map $\bar R$, and a finite matrix $G$
such that
\begin{equation}
 \sup_{f\in\mathcal A}
   \|\mathcal Lf-\bar R G\bar R^*f\|<\epsilon.
 \label{eq:neural-finite-coverage}
\end{equation}
The matrix $G$ can be chosen with rational entries.
\end{Corollary}
\begin{proof}
Choose a finite orthonormal span with projection $Q$ for which
\eqref{eq:neural-compact-convergence} has error below $\epsilon/3$.
Approximate each of its $N$ basis functions by a neural function $b_j$
with $L^2$ error at most $\zeta$.  Their synthesis maps satisfy
$\|R_b-R\|_{\op}\le\sqrt N\,\zeta$, and consequently
\[
 \|R_b^*R_b-I\|_{\op}
 \le2\sqrt N\,\zeta+N\zeta^2.
\]
For small $\zeta$, the Gram matrix is invertible and
$Q_b=R_b(R_b^*R_b)^{-1}R_b^*\to Q$ in operator norm.
Since $\mathcal A$ is bounded,
$Q_b\mathcal LQ_b\to Q\mathcal LQ$ uniformly on $\mathcal A$.
Finally approximate the finite matrix $\bar R^*\mathcal L\bar R$ by
a rational matrix $G$ closely enough for the last error to be below
$\epsilon/3$, using \eqref{eq:neural-latent-isometry}.
\end{proof}

Neural coverage therefore requires a density assumption and control of the
basis Gram matrix.  This compact-set conclusion does not provide a
description-length bound, an effective search, an optimization guarantee, or
spectral convergence for a noncompact transfer operator.  Rationality of the
latent matrix alone does not make arbitrary real network parameters or
population orthonormalization computable.

\subsection{Prefix-Coded Selection of Dynamical Representations}

The following selection step compares complete finite models rather than
individual neural weights in isolation. PAC--Bayes bounds, named for
probably approximately correct (PAC) learning, compare a data-chosen
distribution over models with a
prior fixed independently of the selection sample. The complexity cost is
relative entropy. With natural logarithms,
$D_{\rm KL}(Q\|\pi)=\sum_S Q(S)\ln(Q(S)/\pi(S))$, and its binary form is
$\operatorname{kl}(a\|b)=a\ln(a/b)+(1-a)\ln((1-a)/(1-b))$.
Zero terms are interpreted by continuity, and a positive mass divided by
zero gives infinite relative entropy. The bounds concern the declared loss
and sampling assumptions; coding does not remove those assumptions.

Let $\mathcal S$ be a nonempty countable family of fully specified finite
models.  A model $S$ includes its basis, all finite-precision parameters,
normalization, latent matrix, and loss definition.  Assign prefix-code lengths
$L_{\rm code}(S)$ satisfying Kraft's inequality and define
\begin{equation}
 \pi(S)=Z_0^{-1}2^{-L_{\rm code}(S)},\qquad
 Z_0=\sum_{S\in\mathcal S}2^{-L_{\rm code}(S)}\in(0,1].
 \label{eq:shadow-prefix-prior}
\end{equation}
These are declared code lengths.  Replacing them by shortest-program lengths
defines an ideal prior but generally removes executability.  A finite model
family with explicit lengths makes the sums below computable up to the
precision of the evaluated losses.  Countability and Kraft's inequality alone
do not provide an effective tail bound or a computable normalizing constant.

For a selection sample $\mathcal D=(Z_1,\ldots,Z_n)$, use fixed losses
$\ell_S(Z)\in[0,1]$ and put
$\widehat L_n(S)=n^{-1}\sum_i\ell_S(Z_i)$.  For finite $\beta\ge0$ define
\begin{align}
 Q_\beta(S\mid\mathcal D)
  &=Z_{\beta,\mathcal D}^{-1}\pi(S)
       \exp[-\beta n\widehat L_n(S)],
 \label{eq:dynamics-solomonoff-posterior}\\
 k_{Q_\beta}(x,y)&=\sum_S Q_\beta(S\mid\mathcal D)k_S(x,y).
 \label{eq:dynamics-conditioned-kernel}
\end{align}
The first expression is a Gibbs distribution for the chosen loss.  It is a
Bayesian posterior only when the exponential factor is the specified
likelihood, up to a factor independent \mbox{of $S$.}

For the second expression, require finite weighted diagonals.  A sufficient
condition is
\begin{equation}
 \sum_S\pi(S)\sup_{x\in X}k_S(x,x)<\infty.
 \label{eq:shadow-mixture-integrability}
\end{equation}
Since $e^{-\beta n}\le Z_{\beta,\mathcal D}\le1$,
$Q_\beta(S\mid\mathcal D)\le e^{\beta n}\pi(S)$; hence
\eqref{eq:shadow-mixture-integrability} ensures that the mixture is finite and
positive semidefinite.  A uniform diagonal bound suffices.  More generally,
pointwise summability of the diagonals suffices for pointwise kernel existence.
Finite families still require each constituent kernel to be finite at the
points in question.  The inequality
$|k_S(x,y)|\le\sqrt{k_S(x,x)k_S(y,y)}$ supplies absolute convergence of the
\mbox{off-diagonal terms.}

\begin{Theorem}[PAC--Bayes selection with a prefix prior]
\label{thm:shadow-pac-bayes}
Assume $Z_1,\ldots,Z_n$ are iid, $n\ge1$, and the prior and the functions
$\ell_S:\mathcal Z\to[0,1]$ are fixed independently of this sample.
Write
\[
 L(S)=\E\ell_S(Z),\qquad
 \widehat L_n(Q)=\E_Q\widehat L_n(S),\qquad L(Q)=\E_Q L(S).
\]
For every $\delta\in(0,1)$, with probability at least $1-\delta$,
simultaneously for all distributions $Q$ on $\mathcal S$,
\begin{align}
 \operatorname{kl}(\widehat L_n(Q)\|L(Q))
 &\le\frac{D_{\rm KL}(Q\|\pi)+\log(C_n/\delta)}{n},
 \label{eq:shadow-pac-bayes-kl}\\
 L(Q)&\le\widehat L_n(Q)+
 \sqrt{\frac{D_{\rm KL}(Q\|\pi)+\log(C_n/\delta)}{2n}},
 \label{eq:shadow-pac-bayes-square-root}
\end{align}
where $C_n=n+1$ is valid for every $n\ge1$.
For $n\ge8$, one may use the sharper $C_n=2\sqrt n$.
All logarithms in this theorem are natural.  In particular,
\begin{align}
 D_{\rm KL}(\delta_S\|\pi)
   &=L_{\rm code}(S)\log2+\log Z_0
     \le L_{\rm code}(S)\log2,
 \label{eq:shadow-occam-bound}\\
 D_{\rm KL}(Q_\beta\|\pi)
   &=-\beta n\widehat L_n(Q_\beta)-\log Z_{\beta,\mathcal D}.
 \label{eq:gibbs-posterior-kl}
\end{align}
\end{Theorem}
\begin{proof}
Fix $S$ and let $p=L(S)$.  For Bernoulli losses with $0<p<1$, expansion over the number $j$
of successes gives
\begin{align*}
 \E e^{n\operatorname{kl}(\widehat L_n(S)\|p)}
 &=\sum_{j=0}^n\binom nj
       (j/n)^j(1-j/n)^{n-j}\le n+1.
\end{align*}
Each summand is the probability of one count under a binomial law with
parameter $j/n$, so is at most one.  If $p=0$ or $p=1$, the losses are
constant almost surely and the exponential moment is one.
For bounded losses, the exponential of the binary relative entropy is convex
in their sample average and hence separately convex in each observation.
Replacing each observation in turn by a Bernoulli variable with the same mean
can only increase its expectation.  Independence makes these successive
replacements valid, proving the same bound.  The sharper moment bound for
$n\ge8$ is due to \citet{maurer2004note}.

Average the moment bound under $\pi$.  Markov's inequality gives an event of
probability at least $1-\delta$ on which
$\E_\pi e^{n\operatorname{kl}(\widehat L_n(S)\|L(S))}\le C_n/\delta$.
On that event, the change-of-measure inequality gives, for every $Q$,
\[
 \E_Q n\operatorname{kl}(\widehat L_n(S)\|L(S))
 \le D_{\rm KL}(Q\|\pi)+\log(C_n/\delta).
\]
This event does not depend on $Q$.  Joint convexity of binary relative entropy
and Pinsker's inequality give the two bounds.  Substitution of
\eqref{eq:shadow-prefix-prior} and
\eqref{eq:dynamics-solomonoff-posterior} gives the final identities.
This is the standard PAC--Bayes argument with an explicit prefix prior
\citep{seeger2002pacbayes}.
\end{proof}

For $\beta>0$, the Gibbs distribution also has a precise variational meaning:
\begin{equation}
 \widehat L_n(Q)+\frac{D_{\rm KL}(Q\|\pi)}{\beta n}
 =-\frac{\log Z_{\beta,\mathcal D}}{\beta n}
   +\frac{D_{\rm KL}(Q\|Q_\beta)}{\beta n}.
 \label{eq:shadow-gibbs-variational}
\end{equation}
Thus it uniquely minimizes empirical risk plus relative-entropy complexity
over distributions, with equality interpreted on the common support.
For $\beta=0$, $Q_0=\pi$.  A point-mass restriction recovers an empirical
loss plus code-length penalty, up to the constant $\log Z_0$.

The theorem controls the expected loss of drawing $S\sim Q$.  It does not
automatically control a new predictor obtained by fitting KEDMD with the mean
kernel $k_Q$: that fit is nonlinear in the kernel and in $Q$.  If the deployed
predictor is the average of fixed predictors and its loss is convex in the
prediction, Jensen's inequality transfers the bound to that average.  A
mean-kernel refit otherwise requires its own analysis or an independent test.

The sample conditions also need literal implementation.  Independent present
states followed by independent transition draws give iid lagged pairs.  A
contiguous held-out portion of a dependent trajectory generally does not.
Trajectory use requires an appropriate dependent-data bound, with its mixing
or other hypotheses.  A basis trained on a separate independent sample may be
conditioned on before applying the theorem.  Alternatively, predeclare a
countable family of all allowed finite-precision models, code their complete
parameters, and select among them using $\mathcal D$.  Coding only the name of
a training procedure does not turn its sample-dependent output into a fixed
loss function.

\subsection{A Code-Regularized Neural Objective and Its Evidence}

For training observables $g_r$ with prescribed outputs $\mathcal Lg_r$ and
$\mathcal L^kg_r$, let $\epsilon_0>0$ be fixed and define
\begin{align}
 E_1(\theta,G)
 &=\frac1D\sum_{r=1}^D
   \frac{\|\mathcal Lg_r-R_\theta GP_\theta g_r\|_{L^2}}
        {\max\{\|\mathcal Lg_r\|_{L^2},\epsilon_0\}},\notag\\
 E_2(\theta)&=\frac1N\sum_{j=1}^N\|\phi_j\|_{L^1},\notag\\
 E_3(\theta)
 &=\frac1D\sum_{r=1}^D
   \frac{\|\mathcal L^kg_r-Q_\theta\mathcal L^kg_r\|_{L^2}}
        {\max\{\|\mathcal L^kg_r\|_{L^2},\epsilon_0\}}.
 \label{eq:neural-shadow-losses}
\end{align}
The denominator convention includes zero outputs.  A possible finite-code
objective is
\begin{equation}
 \mathcal J_{\rm neural}(\theta,G)
   =\beta_1E_1+\beta_2E_2+\beta_3E_3
       +\lambda L_{\rm code}(\theta,G).
 \label{eq:solomonoff-neural-objective}
\end{equation}
Here the code includes architecture, finite-precision weights, latent matrix,
and any fitted normalization.  A differentiable surrogate for code length is
a computational device; identifying it with an actual prefix code requires
an explicit coding construction such as \Cref{sec:kedmd-mdl}.

The first and third terms measure operator approximation and reconstruction of
iterates.  The second promotes spatial localization when the $L^2$ scale is
fixed.  Localization and description length are different: a global Fourier
mode can have a short program, while a localized function can require many
bits.  The raw relative losses need not be bounded by one.  To apply
\Cref{thm:shadow-pac-bayes}, specify in advance a bounded loss such as
$\min\{1,e_S(Z)/B\}$ with a fixed $B>0$.  Its guarantee concerns that clipped
loss and cannot be silently converted into an unbounded residual guarantee.

Published SABON experiments provide a comparison point, not a test of the new
code penalty.  A 19-function circle-rotation example recovers a Fourier-invariant
training space.  In the reported relative $L^2$ \emph{approximation} columns
for discretized invariant measures, a 324-function learned basis gives
$0.07314$ versus $0.2648$ for Fourier features on a perturbed cat map; a
676-function basis gives $0.1147$ versus $0.2414$ on its nonlinear conjugate
\citep{froyland2026sabon}.  These are attributed external results, not
reproductions here, and do not establish an $L^2$ density for an exact singular
invariant measure.  Testing \eqref{eq:solomonoff-neural-objective} requires
matched training budgets and code ablations.  The recoding bounds of
\Cref{sec:recodings} concern the ideal prior; empirical adaptation after
conjugacy is a separate question.

\section{Distance from a Finite Surrogate to the Ideal Kernel}
\label{sec:budget-gaps}

There are several distinct approximation steps between the ideal observable
geometry and a computed dynamical conclusion.  They should not be summarized
by a single unexplained kernel error.  The construction is
\begin{equation}
 \begin{gathered}
 \text{ideal algorithmic kernel}
 \ \longrightarrow\ \text{declared finite target}\\
 \longrightarrow\ \text{spectral, cookbook, or neural approximation}
 \\
 \longrightarrow\ \text{sample Gram matrices}
 \longrightarrow\ \text{regularized operator}\\
 \longrightarrow\ \text{dynamical quantities}.
 \end{gathered}
 \label{eq:full-shadow-hierarchy}
\end{equation}
The first arrow needs a valid tail certificate if it is to yield a computable
error bound.  The semantic program family does not supply such a certificate
uniformly.  The second arrow has different criteria in the three constructions:
Mercer truncation minimizes a static kernel approximation error, a cookbook fit
is restricted to a specified grammar, and neural learning uses dynamical losses
on specified observables.  None of these criteria alone bounds every later
arrow.

\subsection{Keeping Approximation, Estimation, and Spectral Errors Separate}

On a fixed sample, kernels can be compared through Gram matrices in the same
Euclidean space.  For ideal, finite-target, and fitted kernels, write those
matrices as $G_\star,G_L,G_{L,R}$, with the same scaling convention.  Then
\begin{equation}
 \|G_\star-G_{L,R}\|
 \le\|G_\star-G_L\|+\|G_L-G_{L,R}\|.
 \label{eq:shadow-gram-triangle}
\end{equation}
Only the second term is directly available when the ideal tail is unknown.
The empirical transfer matrices in \Cref{sec:empirical-algebra} depend on both
the present-state Gram matrix and a cross-Gram matrix.  Applying
\Cref{prop:empirical-gram-perturbation} therefore requires bounds for both,
together with a fixed positive ridge.  Its inverse-ridge factors explain why
a small kernel change can have a larger effect on an operator matrix.
Centering, normalizing, or changing the ridge creates additional changes that
must be included in this comparison.

Comparing population operators requires a declared common ambient space or a
specified identification between RKHSs.  Operators on different native RKHSs
cannot simply be subtracted.  In a common space, a schematic triangle
decomposition is legitimate once all its terms are defined:
\begin{equation}
 \|\widehat A_{L,R,n,\eta}-A\|
 \le\|\widehat A_{L,R,n,\eta}-A_{L,R,\eta}\|
    +\|A_{L,R,\eta}-A_\eta\|+\|A_\eta-A\|.
 \label{eq:shadow-operator-triangle}
\end{equation}
These terms are sample error, finite-model error at fixed ridge, and
regularization bias.  The first needs a sampling theorem with the actual
dependence assumptions; the second needs kernel or feature approximation and
stability; the third needs the range and convergence hypotheses discussed in
\Cref{sec:operators,sec:approximation}.  Strong convergence in the last term
is not the same as operator-norm convergence.  For the learned $L^2$ geometry,
\eqref{eq:neural-shadow-decomposition} supplies a more specific decomposition.

Spectral errors form a further step.  An isolated spectral cluster can be
controlled by a resolvent bound on a contour surrounding that cluster, as in
\eqref{eq:empirical-cluster-bound}.  For self-adjoint problems, suitable gaps
give stronger familiar eigenvalue and subspace estimates.  A general nonnormal
KEDMD matrix can be much more sensitive.  Thus an observed small Gram error
does not justify an equally small eigenvalue or invariant-subspace error
without conditioning information.

\subsection{What Nested Finite Dictionaries Can Measure}

Suppose $L<L_{\max}$ label nested, explicitly evaluated finite dictionaries.
On their common sample, define the observable stabilization score
\begin{equation}
 \widehat\delta_L
   =\frac{\|G_L-G_{L_{\max}}\|_F}{\|G_{L_{\max}}\|_F},
 \qquad \|G_{L_{\max}}\|_F>0.
 \label{eq:nested-shadow-gap}
\end{equation}
This compares two finite targets.  It is not an upper bound on
$\|G_L-G_\star\|_F/\|G_\star\|_F$ without an independently bounded remainder
beyond $L_{\max}$.  Both dictionaries may omit the same important observable.
Nested positive feature sums are ordered in the positive-semidefinite sense
before normalization, but this does not make normalized transfer spectra or
their errors monotone.

The experiments evaluate this finite comparison for four systems.
The kernel score is \eqref{eq:nested-shadow-gap}; the subspace score is the
sine of the largest principal angle between the selected finite invariant
subspaces; the eigenvalue score is the Euclidean difference between their
matched leading spectra.  The richest available dictionary supplies the
reference in each row, not the unknown ideal operator.

Table~\ref{tab:budget-gaps} summarizes the gaps across finite representation budgets.

\begin{table}[H]
\caption{Recorded stabilization relative to a richer finite dictionary.
The OU kernel entry was recorded as zero at stored precision; it is shown at
the reporting threshold.  None of these entries bounds the universal tail.}
\label{tab:budget-gaps}
\small
\setlength{\tabcolsep}{9.3pt}
\begin{tabular}{@{}lccrrr@{}}
\toprule
\textbf{System} & \textbf{Budgets} & \textbf{Features} & \textbf{Kernel} & \textbf{Subspace} & \textbf{Eigenvalues}\\
\midrule
OU SDE & degree $8/10$ & $9/11$ & $<10^{-7}$ & $6.12\times10^{-6}$ & $4.15\times10^{-8}$\\
Nonlinear map & degree $4/6$ & $15/28$ & $1.56\times10^{-5}$ & $6.61\times10^{-5}$ & $5.09\times10^{-5}$\\
Nonlinear ODE & degree $4/6$ & $15/28$ & $1.55\times10^{-5}$ & $6.72\times10^{-5}$ & $4.84\times10^{-5}$\\
Five-well SDE & harmonic $10/12$ & $63/75$ & $6.25\times10^{-3}$ & $1.05\times10^{-1}$ & $1.19\times10^{-1}$\\
\bottomrule
\end{tabular}
\end{table}

The numerical records are provided in
\path{extended/results/sghs_budget_gaps.csv}.  The polynomial examples have small
changes at the displayed budgets, while the five-well subspace differs by
$0.105$ despite a relative Gram change of $0.00625$.  This observation is
consistent with amplification by spectral conditioning; the table alone does
not identify its cause or certify convergence.  Any account of the ideal error
must additionally control the omitted feature family, sampling effects, ridge,
and spectral sensitivity.

Other applications in \citet{klus2020}, including molecular, video, and text
examples, are not claimed as replications.  Their original trajectories,
sequences, or corpora would be needed for a matched comparison.  This boundary
keeps the executable finite evidence distinct from the general operator
framework.

\begin{figure}[H]
 \includegraphics[width=0.96\textwidth]{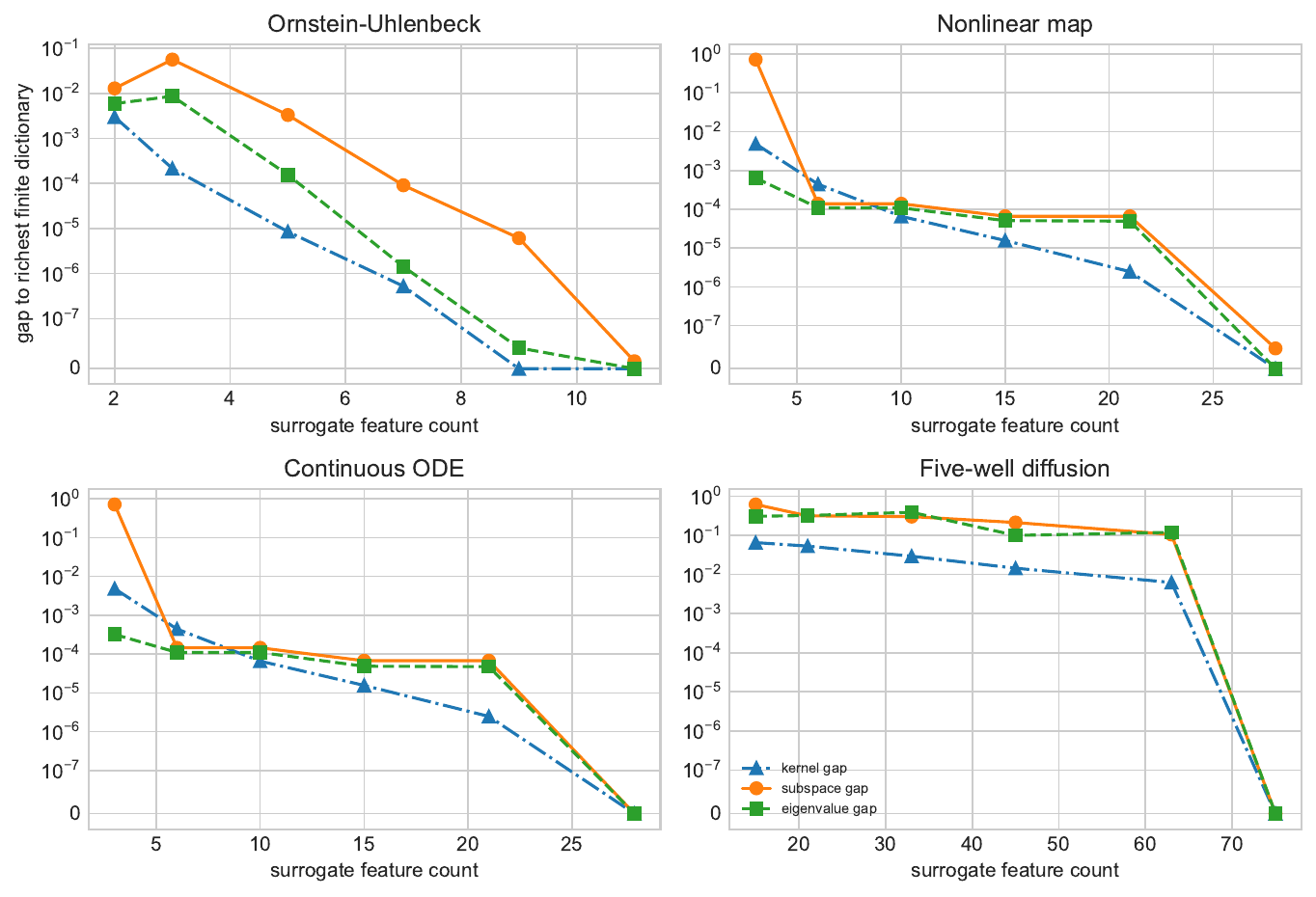}
 \caption{Kernel, subspace, and eigenvalue gaps within a finite
dictionary hierarchy.  The five-well calculation shows a larger spectral
change than its Gram change.  The figure describes the recorded finite
models, not a certified approach rate to the ideal SGHS.}
 \label{fig:budget-gaps}
\end{figure}

Figure~\ref{fig:budget-gaps} displays the budget-dependent gaps.

\section{Verification, Provenance, and Reproduction}
\label{sec:verification}

This section separates three checks. A proof establishes a statement for
every object satisfying its assumptions. A finite numerical check tests an
identity or implementation on supplied inputs. A sampled experiment assesses
a declared estimator and loss under its sampling design. Agreement in the
latter two checks supports reproducibility, while claims about the universal
kernels still require the approximation and operator assumptions of the main
article.
The evidence consists of analytic results, finite algebra checks, sampled operator studies, and measured-data experiments. Numerical identity checks test stated finite constructions; they do not establish the hypotheses of infinite-dimensional theorems.

\subsection{Finite Checks and Sampled Studies}
The executable entry point is \path{code/run_all.py}. It regenerates the following records without network access:
\begin{enumerate}[leftmargin=*]
\item \path{finite_chain.py} checks both finite coded kernel constructions, the \(L^2(\rho)\) Koopman and density-transfer orientations, all four regularized lifts, an out-of-span future feature, and a singular present Gram matrix.
\item \path{spectral_recovery.py} checks the Mercer-coordinate scaling, the four common-mode ridge filters, and the different truncation behavior of rotation and heat-rotation.
\item \path{parity_regression.py} uses a supplied noisy parity target and the same feature support for weighted ridge methods and a simple sparse comparator.
\item \path{forecasting.py} predicts the next observation in physical coordinates, using chronological preprocessing, validation, and test blocks. It exposes the exact prefix/degree equivalence, includes the equivalent comparator and a wider degree grid, and saves per-time predictions and target masks.
\item \path{rough_conjugacy.py} learns finite operators from sampled stationary transitions for the rough conjugacy in Section~\ref{sec:stationary-rough-extension}. It compares the supplied adapted and original-coordinate Fourier representations under common target and tuning conventions, and records the exact restricted-kernel tails.
\item \path{skaf_singular_check.py} checks the unperturbed singular alignment objective, its nonunique weights and unique fitted Gram, a valid objective-gap bound, and the effect of diagonal regularization.
\end{enumerate}
These six numerical studies generate six main JSON records. The separate
\path{implementation_checks.json} records implementation invariants, including
the equivalent degree kernel and causal preprocessing checks. The entry point
also generates three table fragments, the parity figure, and the saved
prediction arrays. NumPy and Matplotlib are required.
The invariant-check script verifies the recorded code masses, finite
reconstruction residuals, and the tested evaluation conventions. The numerical environment and commands are documented in \path{REPRODUCIBILITY.md}. Individual seeds, selected ridge values, and test-block scores remain in the JSON records; reporting only a mean would hide the \mbox{construction choices.}

\subsection{Extended Studies and Numerical Diagnostics}
The following paths are relative to the reproducibility package.
The larger sweeps in Section~\ref{sec:extended-experiments} have separate
entry points from the six-study suite. The finite Mercer comparison also
has a separate entry point, identified with the comparison in
Appendix~\ref{sec:mercer-shadows}. See \path{REPRODUCIBILITY.md} for commands
and dependencies.

{\small\raggedright
\begin{description}[leftmargin=0pt,style=nextline]
\item[Random translation and OU compression.]
\path{code/stochastic_fourier.py} produces
\path{results/stochastic_fourier.json} and \path{results/stochastic_fourier_arrays.npz}
for Section~\ref{sec:stochastic-fourier-language}. The two records include the
prefix words, Fourier modes and weights, operator matrices, execution
metadata and hashes, and the OU smallest-singular-value samples.

\item[Analytic recovery and weighting ablations.]
\path{extended/code/run_klus_sghs_experiments.py} produces the per-replicate
data in \path{extended/results/experiment_metrics.csv} for
Section~\ref{ext:sec:synthetic-recovery}.
The fixed-dictionary and noise ablations pair
\path{extended/code/run_weighting_ablation.py} with
\path{extended/results/weighting_ablation.json} and
\path{extended/code/run_noisy_weighting_ablation.py} with
\path{extended/results/noisy_weighting_ablation.json}.

\item[Parity and coding controls.]
\path{extended/code/run_parity_weighting.py} specifies the code assignment
and dictionary seed for \path{extended/results/parity_weighting.json}.
\path{extended/code/run_parity_code_robustness.py} saves compressor and
code-length handicap results in \path{extended/results/parity_code_robustness.json}.
The separate sparse check pairs \path{diagnostics/check_sparse_parity_baseline.py}
with \path{diagnostics/sparse_parity_results.json}.

\item[Measured records and symbolic windows.]
\path{extended/code/run_real_data_weighting.py} produces
\path{extended/results/real_data_weighting.json}, with the per-window
closure and copied-coordinate scores. \path{extended/code/run_symbolic_real_parity.py}
specifies the symbolization and saves the blockwise scores and
time-permutation controls in \path{extended/results/symbolic_real_parity.json}.
\path{diagnostics/check_measured_data.py} saves the measured-parity transition
diagnostics in \path{diagnostics/measured_data_results.json}.

\item[Resonances and finite-grid sensitivity.]
\path{extended/code/maps.py} supplies the branch definitions and finite
rational matrices. The scripts \path{extended/code/run_resonance_recovery.py},
\path{extended/code/run_transfer_residual.py}, \path{extended/code/run_budget_sweep.py},
and \path{extended/code/run_scaled_sweep.py} produce, respectively,
\path{extended/results/resonance_recovery.json},
\path{extended/results/transfer_residual.json}, \path{extended/results/budget_sweep.json},
and \path{extended/results/scaled_sweep.json}. The grid diagnostics from
\path{diagnostics/operator_diagnostics.py} appear in
\path{diagnostics/finite_grid_sensitivity.json}, with specifications of the
grids. \path{code/resonance_grid_comparison.py} saves paired scores, retained
expressions, grids and evaluation seeds in
\path{results/resonance_grid_comparison.json} and
\path{results/resonance_grid_comparison.npz}.

\item[Kernel alignment.]
\path{extended/code/run_skaf_kernel_alignment.py} and
\path{extended/code/run_skaf_psd_replicated.py} produce
\path{extended/results/skaf_kernel_alignment.json} and
\path{extended/results/skaf_psd_replicated.json}, respectively.
The finite-target energy comparison pairs
\path{extended/code/run_skaf_universal_rff.py} with
\path{extended/results/skaf_universal_rff.json}.
\path{code/skaf_chronological.py} specifies the response formulas and finite
code costs for the inductive comparison. Its JSON and prediction arrays,
\path{results/skaf_chronological.json} and
\path{results/skaf_chronological_predictions.npz}, record the selected ridges
and bandwidths, validation searches, test predictions and targets,
training geometry, raw trajectories, and optimizer diagnostics. The recorded
environment uses Python~3.12.14, NumPy~2.5.3, and \texttt{zlib}~1.2.12, without
SciPy. \path{results/skaf_chronological_validation.json} records the separation
checks and the repeat execution, which reproduced all 165 saved arrays exactly.
The command \texttt{make additional-checks} runs the full-estimator resonance
grid comparison and the inductive alignment study.

\item[Finite calculations and optimization.]
\path{extended/code/run_proof_verification.py} and
\path{extended/code/run_numerical_audit.py} produce
\path{extended/results/proof_verification.json} and
\path{extended/results/numerical_audit.json}, respectively.
The command \texttt{make diagnostics} runs \path{diagnostics/operator_diagnostics.py},
which also produces \path{diagnostics/optimizer_certificates.json}. It
records the per-fit unperturbed-objective diagnostics and convergence flags
for sixty distinct SKAF fits.
\end{description}}

\subsubsection*{SciPy-Dependent Numerical Checks}
An independent execution of \path{extended/code/run_numerical_audit.py}
uses \linebreak Python~3.12.14, NumPy~2.5.3, Matplotlib~3.11.1, and SciPy~1.18.1
on macOS arm64. The execution occurs in an isolated copy and records
the exact package list, numerical-library configuration, source hashes,
and all result differences in \path{diagnostics/environment_checks.json};
\path{diagnostics/environment_checks_requirements.txt} fixes its dependencies.
The executable driver is \path{diagnostics/environment_checks.py}.
These versions describe the tested environment; the supplied numerical
records alone do not identify the dependency versions that produced them.

All categorical outputs, including the optimizer support records, agree.
Across the 145 numeric comparisons, the largest absolute difference is
$1.253\times10^{-6}$ in the rank-deficient primal/dual eigenvalue comparison
at ridge $10^{-8}$; that comparison gives gaps $6.185\times10^{-7}$ and
$1.871\times10^{-6}$ in the two executions. The largest difference in the
SKAF objective and alignment checks is $1.544\times10^{-13}$.
Thus reproduction here means agreement at the stated floating-point precision,
with ill-conditioning visible, rather than bitwise equality.
The jittered NNLS calculation remains a perturbed optimization diagnostic;
the separate unperturbed-QP projected-gradient and objective-gap checks supply
the certificates described in the optimization section.

Each score must be interpreted through its mathematical definition. A loss
in each method's own weighted coordinates is not a common-output prediction
loss. Copying a shifted delay coordinate does not forecast an unseen
observation. Fitting a supplied parity label does not establish invariance
under the measured dynamics. Empirical residuals on a grid are not
Banach-space spectral certificates. Grid deduplication of syntax does not
decide equivalence of total computable functions. The numerical diagnostics
and counterexamples in this paper distinguish these outcomes.

\subsection{Isolated Numerical Reproduction}
\label{sec:isolated-reproduction}
The command \texttt{make numerical-checks} copies the inputs to an isolated workspace, executes \path{code/run_all.py} and \path{diagnostics/core_math_checks.py}, and preserves commands, seeds, source and data hashes, runtime configuration, logs, and generated records under \path{validation/numerical/}. An execution with Python~3.12.14, NumPy~2.5.3, and Matplotlib~3.11.1 completed both commands with all built-in assertions satisfied. This covers the six studies, including all 72 rough-conjugacy fits, and the independent prefix/tail and Sobolev checks. No pretrained model is used.

All selected parameters and categorical records agree with the supplied records. The three generated table fragments and the parity PNG are byte-identical. Of 237 saved arrays, 64 agree exactly; the largest forecast-prediction difference is \(2.39\times10^{-8}\), and the largest rough-conjugacy array difference is \(1.39\times10^{-14}\). Agreement is therefore numerical, not bitwise. Nine JSON scalar comparisons fail the stricter relative tolerance \(10^{-10}\) with absolute tolerance \(10^{-12}\); all pass the declared relative tolerance \(10^{-9}\) with the same absolute tolerance. The largest scalar difference is \(3.83\times10^{-7}\) for an unselected rough-conjugacy ridge candidate with validation MSE about 1207; the largest relative difference is \(5.69\times10^{-10}\). Both comparison levels and the actual platform configuration are retained in the record. These tolerances concern reproduction of stored floating-point outputs, not a theorem or a cross-platform accuracy guarantee.

A separate real and complex redundant-feature fixture checks Proposition~\ref{prop:weighted-feature-composition}. On three cyclically permuted states it uses two copies of the indicator basis with weights \((16,8,4,1,4,2)/64\). Its injective feature permutation gives the coefficient bound \(C=2\), while the native operator norm is about \(1.6833\). Transport and quotient identities agree within \(5.7\times10^{-14}\). This is a finite check with seed 20261117; it neither tests universal program eligibility nor replaces the proposition's proof.

\subsection{A Protocol for Future Claims}
An extension of these experiments should predeclare the target, dictionary construction, loss, kernel scale, and model-selection budget. When the representation is learned, feature selection, whitening, landmark selection, and normalization belong inside the training split. Dependence-aware uncertainty requires explicit assumptions and a suitable resampling or concentration argument; overlapping windows alone provide neither independent trials nor calibrated confidence intervals.

For spectral claims, report which space carries the true operator, which norm controls its approximation, and what isolates the target spectral set. In normal or reversible cases an appropriate gap can support perturbation results. In nonnormal cases control of a resolvent or a comparable condition is needed. Claims about the ideal algorithmic kernel additionally require a justified relation between the finite feature construction and that kernel. A finite budget-stabilization curve measures changes within the chosen approximation family and does not supply an uncomputed universal tail.

These requirements leave substantial useful work executable: checking finite algebra, testing a declared prior against matched alternatives, measuring common-target prediction, and studying classical recovery regimes with known spectra. They also state the extra evidence needed before those results can be promoted to universal or spectral-\mbox{consistency claims.}

\section{Series Context and Detailed Contribution Map}
\label{sec:series-context-appendix}

\subsection{Place Within the BAITML Series}
\label{sec:place-within-series}

The \emph{Bridging Algorithmic Information Theory and Machine Learning}
(BAITML) series studies how descriptions of data, features, and models can
determine a learning geometry, and what information can be recovered from
that geometry. The research monograph by \citet{hamzi2026monograph},
\emph{Toward an Algorithmic Theory of Machine Learning: Unifying Machine
Learning and Algorithmic Information Theory via Kernel Methods}, gives a
synthesis of this programme. The companion survey of computable approaches
to Solomonoff induction places its kernel, operator, and geometric
constructions within the broader approximation literature
\citep{hamzi2026survey}. The following map relates Parts~I--XXI to the
operator questions studied here. Published articles,
preprints, and companion manuscripts are identified as such in the
bibliography.

The references to Parts~VI--XII and~XIV--XXI position related questions; none supplies an unproved premise in the arguments here. The composition, iteration, classical-embedding, and stationary-example results used by this paper are stated and proved in Sections~\ref{sec:native-composition}--\ref{sec:classical-embedding}. Access to an unpublished companion is therefore not a prerequisite for following those results.

\subsubsection{From Description Length to Hilbert Geometry}
Part~I connects kernel learning to algorithmic description length
\citep{hamzi2024}; Part~II develops Kolmogorov-complexity kernels for
clustering and density estimation \citep{hamzi2026part2}. Part~III examines
the relation between complexity, kernel spectra, capacity, and learning
\citep{hamzi2026part3}. Part~IV introduces the Solomonoff feature mixtures,
Gaussian objects, and SGHSs used here \citep{hamzi2026part4}, while Part~V
studies approximation and learning in those spaces
\citep{hamzi2026part5}. These works supply the static starting point:
description weights determine a kernel and its observable norm. The
present paper asks how state evolution acts on that norm and when the
resulting Koopman and transfer operators recover classical RKHS theory.

\subsubsection{Learned Representations, Discrepancies, and Dynamics}
The unpublished Part~VI manuscript studies deep complexity kernels,
pullback spectra, and compiler bounds for iterated observables
\citep{hamzi2026part6}. Section~\ref{sec:native-composition} gives the full
composition and iteration bounds, with proofs for the program RKHS used
here, and derives their spectral consequences. These results are
self-contained and do not require access to the companion manuscript. Part~VII studies
algorithmic-information kernels for distributional discrepancies and
dependence measures \citep{hamzi2026part7}. Part~VIII studies Kernel Flow
iterations as random dynamical systems \citep{hamzi2026part8}. That
learning-process dynamics differs from the state-composition dynamics
studied here. Part~IX replaces quadratic Hilbert costs with coded neural
variation costs in Solomonoff--Barron spaces \citep{hamzi2026part9}; it
provides context for learned finite representations without identifying
their variation norm with the SGHS norm.

\subsubsection{Computational and Spectral Structure}
Part~X distinguishes hardness and tractability regimes for kernel-based
dynamical-system identification \citep{hamzi2026part10}. Part~XI relates
Rademacher complexity to compression of random labels
\citep{hamzi2026part11}, and Part~XII develops operator-adapted
multiresolution for Solomonoff kernels \citep{hamzi2026part12}. These
directions explain why an operator's existence, statistical estimation,
computational cost, and a useful multiscale representation are separate
questions. Our Mercer-coordinate reductions specify spectral structures
under which classical operator results are recovered; the finite-code
sections state what remains necessary for \mbox{executable approximation.}

\subsubsection{Selecting and Testing an Algorithmic Geometry}
Part~XIII develops category-native Solomonoff approximation, with a
metric--measure realization and explicit choices of comparison functional
\citep{hamzi2026part13}. Part~XIV studies continuous geometry classes and
oracle inequalities under concentration assumptions
\citep{hamzi2026part14}; Part~XV examines in-context coders and predictive
deficiency \citep{hamzi2026part15}; and Part~XVI links geometry selection
to kernel ridge regression \citep{hamzi2026part16}. Part~XVII studies
robust trimming and predictive marks in Gromov--Wasserstein comparison
\citep{hamzi2026part17}. Part~XVIII supplies a declared empirical test of
compression-geometry selection \citep{hamzi2026part18}, and Part~XIX
examines ultrametric and multiresolution geometry
\citep{hamzi2026part19}. Their connection to this paper is the explicit
choice of what a finite representation preserves: proximity of kernels or
geometries alone does not establish accurate dynamics. Here that passage
is expressed through inclusion maps, covariance operators, perturbation
bounds, and a declared common prediction target.

\subsubsection{Information Retained by an Operator Representation}
Part~XX studies algorithmic predictive components beyond covariance-only
Gaussian representations \citep{hamzi2026part20}, and Part~XXI develops
mixture information geometry and projection residuals
\citep{hamzi2026part21}. They motivate distinguishing a predictive law
from its covariance or Hilbert representation. The present
information-theoretic appendices make the corresponding distinction for
dynamical representations: an observable space, its Koopman action, a
kernel-mean adjoint, and a density-transfer operator retain different
information and use different pairings.

Within this research direction, the present paper develops the operator
branch through explicit classical recovery and extension results. It
constructs classical RKHSs inside program geometry and identifies spectral
conditions recovering familiar operators. On one stationary system, the
original Sobolev space fails under composition, an adapted classical RKHS
recovers the dynamics, and the full SGHS admits bounded action. Uniform
forward and inverse iteration, together with computable conjugate modes,
then gives the same full spectral set in the adapted classical space and
the SGHS. These are conditional links between specified spaces and
operators; they require the proofs and hypotheses given here.

\subsection{Claims, Antecedents, and the Scope of Each Construction}
\label{sec:contribution-map}

Part~IV introduced the Solomonoff feature-mixture construction, its static
kernel covariance operator, and its RKHS under the name SGHS
\citep{hamzi2026part4}. Its results on SFM well-posedness, SKCO properties,
and the SGHS definition supply the starting objects here. Part~V studies
regression, approximation, and learning in those spaces
\citep{hamzi2026part5}. In particular, its results named \emph{Exact Realization
via Orthogonal Solomonoff Kernel}, \emph{Learning Rates for Solomonoff
Kernels}, and \emph{Propagation of Truncation Error} already connect code
weights to static spectral geometry and regression under their respective
hypotheses. We use this static layer as background. A static covariance
operator does not specify the separate state evolution or prove that its
RKHS is preserved by that evolution.

The unpublished companion Part~VI develops related prefix-compilation
bounds for iterated Koopman action \citep{hamzi2026part6}. Here the full
norm bounds and polynomial iterate growth are stated and proved for the
declared program RKHS in \Cref{thm:sghs-composition,thm:sghs-iterate-spectrum}.
Their proofs require no result from that companion manuscript. We also
separate the transfer interpretations and derive the spectral-radius and
stationary classical-recovery consequences. The elementary coding and
RKHS principles underlying these arguments are not claimed as new.

The terminology also needs a crosswalk. The conditional-profile kernel in
\eqref{eq:kolmogorov-kernel} is the construction called the \emph{Canonical
Solomonoff Kernel (Conditional-KC Form)} in Part~IV, with a finite encoding
and fixed context made explicit here. It is not a new kernel formula.
The program-observable kernel in Definition~\ref{def:solomonoff} specializes
the feature-mixture viewpoint to total bounded computable evaluators.
The different names in this paper distinguish these two feature semantics;
they do not identify their RKHSs.

Table~\ref{tab:contribution-map} locates the additional operator statements
and their assumptions. The cited antecedents identify the ingredients being
used; the table makes no priority claim for the general RKHS or spectral
principles on which the proofs rely.

\begin{table}[H]

\caption{Result-level
 positioning of the theoretical core. The last column
states a consequence proved or illustrated in this paper.}
\label{tab:contribution-map}
\small
\setlength{\tabcolsep}{4pt}
\renewcommand{\arraystretch}{1.12}

\centering
\begin{tabular}{@{}L{0.2\widetw}L{0.32\widetw}L{0.42\widetw}L{0.33\widetw}@{}}

\toprule
\textbf{Statement Here} & \textbf{Closest Antecedent} & \textbf{Additional Hypotheses and Conclusion} & \textbf{Worked Consequence}\\
\midrule
Static constructions and quotient norm, Section~\ref{sec:kernels}
& Part~IV: SFM, SKCO, and SGHS; complexity-indexed kernels also precede these in \citet{kontorovich2009universal}.
& Fixed finite encodings or bounded program semantics distinguish the conditional-profile, descriptor, and program kernels. The quotient norm allows redundant features.
& A program weight certifies a representation cost; it need not be a Mercer eigenvalue.\\ \midrule
Native action and recoding, \Cref{thm:sghs-composition,prop:descriptor-composition,thm:program-recoding}
& Unpublished Part~VI: related prefix compilation; Part~IV's UTM-invariance motivation; the RKHS composition criterion; trajectory invariance in \citet{bevanda2023kkr}.
& Injective, semantics-preserving compilers with bounded overhead give PSD kernel domination and bounded state composition. Two compatible recodings give equivalent native norms.
& Computable rough maps are admissible when the declared program family contains their compiled features.\\ \midrule
Iterate growth and native spectrum, \Cref{thm:sghs-iterate-spectrum,cor:rough-sghs-spectrum}
& Self-delimiting integer codes and the spectral-radius formula; related iteration bounds in unpublished Part~VI.
& One compatible interpreter for all iterates bounds their overhead by \(K_U(n)+O_T(1)\). Forward and inverse bounds confine the spectrum to the unit circle; computable conjugate Fourier modes give equality in the rough-rotation example.
& The full SGHS and adapted Sobolev space have the same spectral set under the uniform compiler hypothesis. This does not imply equal norms, unitarity, or a common Mercer basis.\\ \midrule
Classical realization, \Cref{thm:classical-program-embedding,rem:descriptor-short-indices}
& Part~V's orthogonal exact realization and classical weighted-feature RKHSs.
& Uniformly computable bounded atoms, positive computable weights, and a supplied summability bound produce actual prefix programs. Distinct computable descriptors give a one-way embedding; an infinite two-sided coefficient law has an obstruction.
& A restricted program kernel recovers periodic Sobolev geometry up to equivalent norms and embeds it in the full SGHS.\\ \midrule
Stationary extension and recovery, \Cref{thm:stationary-rough-extension,prop:adapted-sobolev-recovery}
& Classical conjugacy and pullback kernels; unpublished Part~VI: pullback and semiconjugacy; static SGHS feature inclusion.
& A computable rough conjugacy gives full-support invariant measure, injective inclusion, bounded SGHS action, and failure of composition on the original \(H^1\). A conjugacy-adapted kernel has explicit classical Mercer and Koopman data.
& One recurrent system exhibits both extension beyond a fixed smoothness norm and recovery through an adapted classical norm.\\

\bottomrule
\end{tabular}%
\end{table}

\begin{table}[H]\ContinuedFloat
\small
\caption{\textit{Cont.}}

\setlength{\tabcolsep}{4pt}
\renewcommand{\arraystretch}{1.12}
\centering
\begin{tabular}{@{}L{0.2\widetw}L{0.32\widetw}L{0.42\widetw}L{0.33\widetw}@{}}

\toprule
\textbf{Statement Here} & \textbf{Closest Antecedent} & \textbf{Additional Hypotheses and Conclusion} & \textbf{Worked Consequence}\\
\midrule
Operator interpretation and spectral scope, \Cref{prop:op-pointwise-lift,prop:spectral-deterministic-noncompact}
& Classical inclusion/covariance factorizations and compact-operator spectral theory.
& A bounded \(L^2\) lift becomes pointwise composition under continuity and full support. Stationary deterministic isometry and injective inclusion force a compact lift to be finite dimensional.
& Finite invariant blocks remain applicable to deterministic dynamics; infinite-dimensional compact recovery requires a different setting, such as stochastic smoothing.\\ \midrule
Random maps and diffusion, Section~\ref{sec:stochastic-extension}
& Bochner integration, Fourier convolution, and reversible elliptic forms.
& Integrable composition bounds give stochastic RKHS action; effective expectation is separate. An adapted weighted $H^1$ Green kernel gives a compact nonlinear diffusion lift.
& Finite random-translation codes have certified kernel tails; a bounded OU code shows that noise alone does not imply native compactness.\\ \midrule
Broader native spectra, Section~\ref{sec:system-applicability}
& Periodic evaluation functionals, weighted shifts, and Fourier dynamics.
& Uniform interpreters plus periodic evaluation independence give the cat-map circle; a tame averaging left inverse gives an expanding-map disk.
& Fixed Sobolev norms give different annulus/disk radii. Adapted classical norms can recover tame growth, so no exclusive advantage is inferred.\\ \midrule
Finite formulas and auxiliary results, Sections~\ref{sec:empirical-algebra}--\ref{sec:cookbook-shadows}, Appendices~\ref{sec:operator-ait}--\ref{sec:budget-gaps}
& Kernel transfer estimators, coding theorems, Mercer approximation, and PAC--Bayes; static learning theory in Part~V.
& Specify the four lifts, observation accuracy, finite codes, bounded losses, and relevant operator topology before applying those tools.
& Singular-matrix checks and finite-prior experiments test the stated formulas and protocols; they do not certify a universal-kernel tail.\\
\bottomrule
\end{tabular}
\end{table}

The conditional-profile kernel uses finite state observations as arguments
of prefix complexity. The descriptor kernels assign complexity or a priori
mass to finite syntactic labels of fixed atoms. The program kernel instead
weights programs that evaluate total bounded observables. These choices fit
within the earlier feature-mixture viewpoint, but have different closure
requirements. Table~\ref{tab:construction-guarantees} keeps the distinctions
explicit. In its program column, \emph{full coverage} means that every eligible
bounded computable observable has a program in the selected family; an
arbitrary subset of a universal interpreter's programs need not have this
property.

\begin{table}[H]

\small

\caption{Constructions
 versus guarantees. Each entry refers to the stated
construction and its explicit hypotheses, rather than to every kernel bearing
the same family name.}
\label{tab:construction-guarantees}
\setlength{\tabcolsep}{4pt}
\renewcommand{\arraystretch}{1.12}

\centering
\begin{tabular}{@{}L{0.23\widetw}L{0.34\widetw}L{0.34\widetw}L{0.36\widetw}@{}}

\toprule
\textbf{Property} & \textbf{Conditional Profile} & \textbf{Finite Descriptor} & \textbf{Program Observable/SGHS}\\
\midrule
PSD kernel and native norm
& Profile feature map and quotient norm.
& Weighted atom map and quotient norm; equivalent K/M weights on common descriptors.
& Prefix-weighted feature map and quotient norm.\\
\midrule
Bounded pointwise composition
& Requires kernel domination; a general closure theorem is not established here.
& Injective computable descriptor transformation with bounded description overhead.
& Compatible injective composition compiler; full coverage alone does not specify its overhead.\\
\midrule
Iterate spectral control
& Not established here.
& No iterate-spectrum statement is asserted for this construction.
& A uniform family of iterate compilers gives subexponential norm growth; uniform inverse iteration confines the spectrum to the unit circle.\\
\midrule
Bounded \(L^2\) lift
& \multicolumn{3}{p{0.74\widetw}@{}}{For each construction, the inclusion and weighted-matrix/range conditions must hold. Pointwise identification additionally needs the hypotheses of \Cref{prop:op-pointwise-lift}.}\\

\bottomrule
\end{tabular}%
\end{table}

\begin{table}[H]\ContinuedFloat
\small
\caption{\textit{Cont.}}
\setlength{\tabcolsep}{4pt}
\renewcommand{\arraystretch}{1.12}

\centering
\begin{tabular}{@{}L{0.23\widetw}L{0.34\widetw}L{0.34\widetw}L{0.36\widetw}@{}}

\toprule
\textbf{Property} & \textbf{Conditional Profile} & \textbf{Finite Descriptor} & \textbf{Program Observable/SGHS}\\
\midrule

Density and kernel-mean transfer
& \multicolumn{3}{p{0.74\widetw}@{}}{Density transfer uses the declared \(L^2(\rho)\) adjoint. Native RKHS adjoints transport kernel means under bounded composition. A regularized covariance operator has only the interpretation justified by its own range and sampling assumptions.}\\
\midrule
Classical equality or inclusion
& Common Mercer data can give equivalent \(L^2\) images; no generic effective classical embedding is proved.
& Effective atoms give one-way inclusion; two-sided comparison requires separate hypotheses and faces \Cref{rem:descriptor-short-indices}.
& A restricted coded expansion gives equivalent classical norms; the full SGHS contains that space.\\
\midrule
Stationary strict-extension example
& Not established here.
& Not asserted for this construction.
& Established for the full universal program space with compatible compilers in \Cref{thm:stationary-rough-extension}.\\
\midrule
Executable approximation
& Exact complexity is generally unavailable; a declared proxy needs its own error analysis.
& Exact ideal weights are generally unavailable; finite declared codes are executable.
& A finite executable family is available when specified. Approximating the unrestricted sum additionally needs a tail certificate.\\
\bottomrule
\end{tabular}

\end{table}

For the full program-observable model, Lemma~\ref{lem:universal-wrappers}
constructs the compatible uniform interpreters. Mutual fixed-prefix simulation
gives the equivalent norms and invariant native spectral conclusions of
Lemma~\ref{lem:machine-invariance}; it does not identify covariance geometry
or finite regularized estimators.

Finally, \emph{machine universality}, \emph{coverage of computable features},
and \emph{density in a function space} are different properties. The first is
an interpreter property; the second concerns the selected eligible programs;
the third depends on the features and topology. None of these terms denotes
a general finite-sample prediction guarantee. In this paper, ``native
composition'' means pointwise action on the RKHS, whereas a ``bounded
\(L^2\) lift'' means the intertwining relation in
Definition~\ref{def:op-bounded-lift}. This terminology also separates both
objects from their finite regularized estimates.

\end{document}